\documentclass[a4paper,10pt]{amsart}
\makeatletter
\g@addto@macro\ps@firstpage{\advance\footskip by 10pt\relax}
\makeatother
\usepackage{amsmath,amssymb,amsthm,mathtools,mathrsfs}
\usepackage{xcolor}
\usepackage{booktabs,array,needspace}
\usepackage[shortlabels]{enumitem}
\setlist[enumerate,1]{labelindent=0pt,leftmargin=*}
\usepackage{xcolor}
\usepackage{tikz}
\definecolor{GnineBlue}{RGB}{28,65,160}
\colorlet{GnineAlgebra}{GnineBlue}
\colorlet{GnineCategory}{red!70!black}
\tikzset{gnine diagram/.style={
  x=1cm,y=1cm,semithick,
  baseline={([yshift=-.5ex]current bounding box.center)},
  every node/.style={inner sep=.5pt,text=black}}}
\usepackage{indentfirst}
\usepackage{multicol}
\usepackage[hidelinks]{hyperref}
\allowdisplaybreaks[1]
\newtheorem{maintheorem}{Theorem}

\newtheorem{theorem}{Theorem}[section]
\newtheorem{proposition}[theorem]{Proposition}
\newtheorem{lemma}[theorem]{Lemma}
\newtheorem{corollary}[theorem]{Corollary}
\theoremstyle{definition}
\newtheorem{definition}[theorem]{Definition}
\theoremstyle{remark}
\newtheorem{remark}[theorem]{Remark}
\theoremstyle{plain}
\newtheorem{example}[theorem]{Example}
\numberwithin{equation}{section}
\newcommand{\C}{\mathbb C}
\newcommand{\Z}{\mathbb Z}

\newcommand{\ii}{\mathbf i}
\newcommand{\jj}{\mathbf j}
\newcommand{\kk}{\mathbf k}
\newcommand{\uu}{\mathbf u}
\newcommand{\A}{\mathsf A}
\newcommand{\F}{\mathsf F}
\newcommand{\s}{\mathfrak s}

\newcommand{\ft}{\mathfrak  t}
\newcommand{\eps}{\varepsilon}
\newcommand{\End}{\operatorname{End}}
\newcommand{\Hom}{\operatorname{Hom}}

\newcommand{\ee}{\mathbf 1}
\newcommand{\res}{\operatorname{res}}
\newcommand{\sh}{\operatorname{sh}}

\newcommand{\Std}{\operatorname{Std}}
\newcommand{\Shape}{\operatorname{shape}}
\newcommand{\Span}{\operatorname{span}_{\C}}
\newcommand{\Ind}{\operatorname{Ind}}
\newcommand{\Res}{\operatorname{Res}}
\newcommand{\Td}{\mathcal T^{\mathrm{ud}}}
\newcommand{\pa}{\mathsf P}
\newcommand{\da}{\mathsf D}
\newcommand{\ma}{\mathsf m}
\newcommand{\U}{\mathcal U^{\imath}}
\newcommand{\Q}{\mathcal Q_\kappa}
\newcommand{\im}{\operatorname{im}}

\newcommand{\cf}[2]{\left[#1\right]_{w^{#2}}}

\newcommand{\Rat}{\mathbb Q}
\newcommand{\Nat}{\mathbb Z_{\ge0}}
\newcommand{\cA}{\mathcal A}
\newcommand{\cC}{\mathscr C}

\newcommand{\Ext}{\operatorname{Ext}}
\newcommand{\Ad}{\operatorname{Ad}}
\newcommand{\rht}{\operatorname{ht}}
\newcommand{\wt}{\operatorname{wt}}
\newcommand{\proj}{\operatorname{gproj}}
\newcommand{\lfd}{\operatorname{lfd}}
\newcommand{\shift}[1]{\langle #1\rangle}
\newcommand{\rad}{\operatorname{rad}}

\newcommand{\Cell}{\mathrm{Cell}}
\newcommand{\cellrad}{\operatorname{rad}_{\mathrm{cell}}}
\newcommand{\grHom}{\Hom^\bullet}
\newcommand{\id}{\mathrm{id}}
\newcommand{\cB}{\mathbf B}
\newcommand{\cQ}{\mathcal Q}
\newcommand{\Br}{\mathscr B}
\newcommand{\bu}{\mathbf u}
\newcommand{\bi}{\mathbf i}
\newcommand{\Ui}{\mathbf U^{\imath}}
\newcommand{\BA}{\A^\delta}
\newcommand{\gproj}{\mathrm{gproj}}
\newcommand{\grdim}{\operatorname{dim}_q}
\newcommand{\ZZ}{\mathbb Z}
\newcommand{\NN}{\mathbb N}
\newcommand{\bwi}[1]{{#1}^{\imath}_{\rm BW}}
\newcommand{\std}[1]{\delta_{#1}}
\newcommand{\topic}[1]{\par\medskip\noindent\textbf{#1.}\enspace\ignorespaces}
\title[Cyclotomic Brauer categories and $\imath$-canonical bases]
{Cyclotomic Brauer categories and $\imath$-canonical bases}
\author{Mengmeng Gao}
\author{Hebing Rui}
\address{Tongji University, Shanghai, China}
\email[Mengmeng Gao]{25160@tongji.edu.cn}
\email[Hebing Rui]{hbrui@tongji.edu.cn}

\hypersetup{pdfauthor={Mengmeng Gao and Hebing Rui},pdftitle={Cyclotomic Brauer categories and i-canonical bases}}
\date{}

\newcommand{\GnineBottom}[1]{node[anchor=north] {$\scriptstyle #1$}}

\newcommand{\GnineTop}[1]{node[anchor=south] {$\scriptstyle #1$}}

\newcommand{\GnineSequenceIdempotent}[1]{%
  \begin{tikzpicture}[gnine diagram,draw=#1]
    \draw[-] (0,-.3) \GnineBottom{i_n} -- (0,.3);
    \node at (.6,0) {$\cdots$};
    \draw[-] (1.2,-.3) \GnineBottom{i_1} -- (1.2,.3);
    \node[anchor=west,text=gray] at (1.4,0) {$\scriptstyle\kappa$};
  \end{tikzpicture}}

\newcommand{\GnineWeightedIdentity}[3]{%
  \begin{tikzpicture}[gnine diagram,draw=#1]
    \draw[-] (0,-.3) \GnineBottom{#2} -- (0,.3);
    \node[anchor=west,text=gray] at (.2,0) {$\scriptstyle #3$};
    \node[anchor=east,text=gray] at (-.2,0)
      {$\scriptstyle #3-[\alpha_{#2}]$};
  \end{tikzpicture}}

\newcommand{\GnineDot}[2]{%
  \begin{tikzpicture}[gnine diagram,draw=#1]
    \draw[-] (0,-.3) \GnineBottom{#2} -- (0,.3) \GnineTop{#2};
    \node[inner sep=0pt,text=#1] at (0,0) {$\scriptstyle\bullet$};
  \end{tikzpicture}}

\newcommand{\GnineCross}[3]{%
  \begin{tikzpicture}[gnine diagram,draw=#1]
    \draw[-] (-.3,-.3) \GnineBottom{#2} -- (.3,.3) \GnineTop{#2};
    \draw[-] (.3,-.3) \GnineBottom{#3} -- (-.3,.3) \GnineTop{#3};
  \end{tikzpicture}}

\newcommand{\GnineCapPath}[3]{%
  \draw[-,draw=#1] (-.25,-.15) \GnineBottom{#2}
    to[out=90,in=90,looseness=3] (.25,-.15) \GnineBottom{#3};}

\newcommand{\GnineCupPath}[3]{%
  \draw[-,draw=#1] (-.25,.15) \GnineTop{#2}
    to[out=-90,in=-90,looseness=3] (.25,.15) \GnineTop{#3};}

\newcommand{\GnineCap}[3]{%
  \begin{tikzpicture}[gnine diagram]
    \GnineCapPath{#1}{#2}{#3}
  \end{tikzpicture}}

\newcommand{\GnineCup}[3]{%
  \begin{tikzpicture}[gnine diagram]
    \GnineCupPath{#1}{#2}{#3}
  \end{tikzpicture}}

\NewDocumentCommand{\GnineAdjunctionCup}{o m m m}{%
  \begin{tikzpicture}[gnine diagram,draw=#4]
    \draw (-.30,.60) \GnineTop{#2}
      -- (-.30,.43) coordinate (left) -- (-.30,.24)
      .. controls (-.30,-.20) and (.30,-.20) .. (.30,.24)
      -- (.30,.43) coordinate (right) -- (.30,.60) \GnineTop{#3};
    \IfValueT{#1}{\fill[#4] (#1) circle (1.25pt);}
  \end{tikzpicture}}

\newcommand{\GnineCapCup}[3]{%
  \begin{tikzpicture}[gnine diagram]
    \begin{scope}[yshift=-.4cm]
      \GnineCapPath{#1}{-#2}{#2}
    \end{scope}
    \begin{scope}[yshift=.4cm]
      \GnineCupPath{#1}{-#3}{#3}
    \end{scope}
  \end{tikzpicture}}

\newcommand{\GblueArrows}{%
 y_s \ee_{\ii}=\GnineDot{GnineAlgebra}{i_s},\qquad
 \psi_r \ee_{\ii}=\GnineCross{GnineAlgebra}{i_{r+1}}{i_r},\qquad
 \eps_r(\jj,\ii)=\GnineCapCup{GnineAlgebra}{i_r}{j_r}}

\newcommand{\GblueComposite}[1]{%
\begin{tikzpicture}[gnine diagram,draw=GnineAlgebra,x=.84cm,y=.76cm]
\node[anchor=north] at (0.6,0) {$\scriptstyle a$};
\node[anchor=north] at (0,0) {$\scriptstyle -a$};
\draw[-] (0,0) .. controls (0,0.5848) and (0.6,0.5848) .. (0.6,0);
\draw[-] (0,1.1) .. controls (0,0.5152) and (0.6,0.5152) .. (0.6,1.1);
\draw[-] (0.6,1.1) -- (0.6,1.22);
\draw[-] (0,1.1) -- (0,1.22);
\draw[-] (0.6,1.22) -- (0.6,1.56);
\draw[-] (0,1.22) -- (0,1.56);
\node[anchor=east] at (-.06,1.11) {$\scriptstyle -b$};
\node[anchor=west] at (.66,1.11) {$\scriptstyle b$};
\ifnum#1=0\relax
  \fill[GnineAlgebra] (0,1.53) circle (1.05pt);
  \node[anchor=east] at (-.06,1.53) {$\scriptstyle d$};
\else
  \fill[GnineAlgebra] (.6,1.53) circle (1.05pt);
  \node[anchor=west] at (.66,1.53) {$\scriptstyle d$};
\fi
\draw[-] (0,1.56) .. controls (0,2.1449) and (0.6,2.1449) .. (0.6,1.56);
\draw[-] (0,2.66) .. controls (0,2.0752) and (0.6,2.0752) .. (0.6,2.66);
\node[anchor=south] at (0.6,2.66) {$\scriptstyle c$};
\node[anchor=south] at (0,2.66) {$\scriptstyle -c$};
\end{tikzpicture}}

\tikzset{Grel diagram/.style={gnine diagram,draw=GnineAlgebra,x=.92cm,y=.79cm}}

\newcommand{\GnineRelIdempotentI}{%
\begin{tikzpicture}[gnine diagram,draw=GnineAlgebra]
\draw[-] (0,-.3) node[anchor=north] {$\scriptstyle i_n$} -- (0,.3);
\node at (.6,0) {$\cdots$};
\draw[-] (1.2,-.3) node[anchor=north] {$\scriptstyle i_1$} -- (1.2,.3);
\node[anchor=west,text=gray] at (1.4,0) {$\scriptstyle\kappa$};
\end{tikzpicture}}
\newcommand{\GnineRelIdempotentJ}{%
\begin{tikzpicture}[gnine diagram,draw=GnineAlgebra]
\draw[-] (0,-.3) node[anchor=north] {$\scriptstyle j_n$} -- (0,.3);
\node at (.6,0) {$\cdots$};
\draw[-] (1.2,-.3) node[anchor=north] {$\scriptstyle j_1$} -- (1.2,.3);
\node[anchor=west,text=gray] at (1.4,0) {$\scriptstyle\kappa$};
\end{tikzpicture}}

\newcommand{\GnineRelTwo}{%
\begin{tikzpicture}[gnine diagram,draw=GnineAlgebra]
\node[anchor=north] at (0,0) {$\scriptstyle i_1$};
\draw[-] (0,0) -- (0,0.34);
\fill[GnineAlgebra] (0,0.17) circle (1.05pt);
\node[anchor=west] at (0.055,0.17) {$\scriptstyle m_{i_1}$};
\node[anchor=south] at (0,0.34) {$\scriptstyle i_1$};
\node[anchor=west,text=gray] at (0.78,0.17) {$\scriptstyle \kappa$};
\end{tikzpicture}}

\newcommand{\GnineRelThreeDot}{%
\begin{tikzpicture}[gnine diagram,draw=GnineAlgebra]
\node[anchor=north] at (0,0) {$\scriptstyle i_s$};
\draw[-] (0,0) -- (0,0.34);
\fill[GnineAlgebra] (0,0.17) circle (1.05pt);
\node[anchor=south] at (0,0.34) {$\scriptstyle i_s$};
\end{tikzpicture}}
\newcommand{\GnineRelThreeCross}{%
\begin{tikzpicture}[gnine diagram,draw=GnineAlgebra]
\node[anchor=north] at (0.6,0) {$\scriptstyle i_r$};
\node[anchor=north] at (0,0) {$\scriptstyle i_{r+1}$};
\draw[-] (0.6,0) -- (0,0.6);
\draw[-] (0,0) -- (0.6,0.6);
\node[anchor=south] at (0.6,0.6) {$\scriptstyle i_{r+1}$};
\node[anchor=south] at (0,0.6) {$\scriptstyle i_r$};
\end{tikzpicture}}
\newcommand{\GnineRelThreeCup}{%
\begin{tikzpicture}[gnine diagram,x=1.18cm]
 \begin{scope}[yshift=-.4cm]
  \GnineCapPath{GnineAlgebra}{i_{r+1}}{i_r}
 \end{scope}
 \begin{scope}[yshift=.4cm]
  \GnineCupPath{GnineAlgebra}{j_{r+1}}{j_r}
 \end{scope}
\end{tikzpicture}}

\newcommand{\GnineRelFourAa}{%
\begin{tikzpicture}[Grel diagram]
\node[anchor=north] at (1.2,0) {$\scriptstyle i_s$};
\node[anchor=north] at (0,0) {$\scriptstyle i_t$};
\draw[-] (1.2,0) -- (1.2,0.34);
\draw[-] (0,0) -- (0,0.34);
\fill[GnineAlgebra] (0,0.17) circle (1.05pt);
\draw[-] (1.2,0.34) -- (1.2,0.68);
\draw[-] (0,0.34) -- (0,0.68);
\fill[GnineAlgebra] (1.2,0.51) circle (1.05pt);
\node[anchor=south] at (1.2,0.68) {$\scriptstyle i_s$};
\node[anchor=south] at (0,0.68) {$\scriptstyle i_t$};
\node[] at (0.6,0.34) {$\scriptstyle \cdots$};
\end{tikzpicture}}
\newcommand{\GnineRelFourAb}{%
\begin{tikzpicture}[Grel diagram]
\node[anchor=north] at (1.2,0) {$\scriptstyle i_s$};
\node[anchor=north] at (0,0) {$\scriptstyle i_t$};
\draw[-] (1.2,0) -- (1.2,0.34);
\draw[-] (0,0) -- (0,0.34);
\fill[GnineAlgebra] (1.2,0.17) circle (1.05pt);
\draw[-] (1.2,0.34) -- (1.2,0.68);
\draw[-] (0,0.34) -- (0,0.68);
\fill[GnineAlgebra] (0,0.51) circle (1.05pt);
\node[anchor=south] at (1.2,0.68) {$\scriptstyle i_s$};
\node[anchor=south] at (0,0.68) {$\scriptstyle i_t$};
\node[] at (0.6,0.34) {$\scriptstyle \cdots$};
\end{tikzpicture}}
\newcommand{\GnineRelFourBa}{%
\begin{tikzpicture}[Grel diagram]
\node[anchor=north] at (1.7,0) {$\scriptstyle i_r$};
\node[anchor=north] at (1.1,0) {$\scriptstyle i_{r+1}$};
\node[anchor=north] at (0,0) {$\scriptstyle i_s$};
\draw[-] (1.7,0) -- (1.1,0.6);
\draw[-] (1.1,0) -- (1.7,0.6);
\draw[-] (0,0) -- (0,0.6);
\draw[-] (1.7,0.6) -- (1.7,0.94);
\draw[-] (1.1,0.6) -- (1.1,0.94);
\draw[-] (0,0.6) -- (0,0.94);
\fill[GnineAlgebra] (0,0.77) circle (1.05pt);
\node[anchor=south] at (1.7,0.94) {$\scriptstyle i_{r+1}$};
\node[anchor=south] at (1.1,0.94) {$\scriptstyle i_r$};
\node[anchor=south] at (0,0.94) {$\scriptstyle i_s$};
\node[] at (0.55,0.47) {$\scriptstyle \cdots$};
\end{tikzpicture}}
\newcommand{\GnineRelFourBb}{%
\begin{tikzpicture}[Grel diagram]
\node[anchor=north] at (1.7,0) {$\scriptstyle i_r$};
\node[anchor=north] at (1.1,0) {$\scriptstyle i_{r+1}$};
\node[anchor=north] at (0,0) {$\scriptstyle i_s$};
\draw[-] (1.7,0) -- (1.7,0.34);
\draw[-] (1.1,0) -- (1.1,0.34);
\draw[-] (0,0) -- (0,0.34);
\fill[GnineAlgebra] (0,0.17) circle (1.05pt);
\draw[-] (1.7,0.34) -- (1.1,0.94);
\draw[-] (1.1,0.34) -- (1.7,0.94);
\draw[-] (0,0.34) -- (0,0.94);
\node[anchor=south] at (1.7,0.94) {$\scriptstyle i_{r+1}$};
\node[anchor=south] at (1.1,0.94) {$\scriptstyle i_r$};
\node[anchor=south] at (0,0.94) {$\scriptstyle i_s$};
\node[] at (0.55,0.47) {$\scriptstyle \cdots$};
\end{tikzpicture}}
\newcommand{\GnineRelFourCa}{%
\begin{tikzpicture}[Grel diagram]
\node[anchor=north] at (1.7,0) {$\scriptstyle i_r$};
\node[anchor=north] at (1.1,0) {$\scriptstyle -i_r$};
\node[anchor=north] at (0,0) {$\scriptstyle i_s$};
\draw[-] (1.1,0) .. controls (1.1,0.5848) and (1.7,0.5848) .. (1.7,0);
\draw[-] (1.1,1.1) .. controls (1.1,0.5152) and (1.7,0.5152) .. (1.7,1.1);
\draw[-] (0,0) -- (0,1.1);
\draw[-] (1.7,1.1) -- (1.7,1.44);
\draw[-] (1.1,1.1) -- (1.1,1.44);
\draw[-] (0,1.1) -- (0,1.44);
\fill[GnineAlgebra] (0,1.27) circle (1.05pt);
\node[anchor=south] at (1.7,1.44) {$\scriptstyle j_r$};
\node[anchor=south] at (1.1,1.44) {$\scriptstyle -j_r$};
\node[anchor=south] at (0,1.44) {$\scriptstyle i_s$};
\node[] at (0.55,0.72) {$\scriptstyle \cdots$};
\end{tikzpicture}}
\newcommand{\GnineRelFourCb}{%
\begin{tikzpicture}[Grel diagram]
\node[anchor=north] at (1.7,0) {$\scriptstyle i_r$};
\node[anchor=north] at (1.1,0) {$\scriptstyle -i_r$};
\node[anchor=north] at (0,0) {$\scriptstyle i_s$};
\draw[-] (1.7,0) -- (1.7,0.34);
\draw[-] (1.1,0) -- (1.1,0.34);
\draw[-] (0,0) -- (0,0.34);
\fill[GnineAlgebra] (0,0.17) circle (1.05pt);
\draw[-] (1.1,0.34) .. controls (1.1,0.9248) and (1.7,0.9248) .. (1.7,0.34);
\draw[-] (1.1,1.44) .. controls (1.1,0.8552) and (1.7,0.8552) .. (1.7,1.44);
\draw[-] (0,0.34) -- (0,1.44);
\node[anchor=south] at (1.7,1.44) {$\scriptstyle j_r$};
\node[anchor=south] at (1.1,1.44) {$\scriptstyle -j_r$};
\node[anchor=south] at (0,1.44) {$\scriptstyle i_s$};
\node[] at (0.55,0.72) {$\scriptstyle \cdots$};
\end{tikzpicture}}

\tikzset{
  pics/grel five straight/.style={code={
    \draw (0,0) -- (0,1.06) (.78,0) -- (.78,1.06);
  }},
  pics/grel five crossing/.style={code={
    \draw (0,0) -- (0,.20)
      .. controls (0,.38) and (.78,.68) .. (.78,.86) -- (.78,1.06);
    \draw (.78,0) -- (.78,.20)
      .. controls (.78,.38) and (0,.68) .. (0,.86) -- (0,1.06);
  }},
  pics/grel five cupcap/.style={code={
    \draw (0,0) -- (0,.15)
      .. controls (0,.53) and (.78,.53) .. (.78,.15) -- (.78,0);
    \draw (0,1.06) -- (0,.91)
      .. controls (0,.53) and (.78,.53) .. (.78,.91) -- (.78,1.06);
  }}
}
\newcommand{\RfiveComposite}[5]{%
  \begin{tikzpicture}[Grel diagram,x=.92cm,y=.61cm]
    \pic at (0,0)       {grel five #1};
    \pic at (1.84,0)    {grel five #2};
    \foreach \x in {0,.78,1.84,2.62}
      \draw (\x,1.06) -- (\x,1.66);
    \pic at (0,1.66)    {grel five #3};
    \pic at (1.84,1.66) {grel five #4};
    #5
  \end{tikzpicture}%
}
\newcommand{\RfiveRow}[6]{%
  \node[anchor=#1] at (0,#2)    {$\scriptstyle #3$};
  \node[anchor=#1] at (.78,#2)  {$\scriptstyle #4$};
  \node[anchor=#1] at (1.84,#2) {$\scriptstyle #5$};
  \node[anchor=#1] at (2.62,#2) {$\scriptstyle #6$};
}
\newcommand{\RfiveInterchange}[3]{%
  \RfiveComposite{#1}{straight}{straight}{#2}{#3}
  \;=\;
  \RfiveComposite{straight}{#2}{#1}{straight}{#3}%
}

\newcommand{\GnineRelSixA}{%
\begin{tikzpicture}[Grel diagram]
\node[anchor=north] at (0.6,0) {$\scriptstyle a$};
\node[anchor=north] at (0,0) {$\scriptstyle b$};
\draw[-] (0.6,0) -- (0.6,0.34);
\draw[-] (0,0) -- (0,0.34);
\fill[GnineAlgebra] (0,0.17) circle (1.05pt);
\draw[-] (0.6,0.34) -- (0,0.94);
\draw[-] (0,0.34) -- (0.6,0.94);
\node[anchor=south] at (0.6,0.94) {$\scriptstyle b$};
\node[anchor=south] at (0,0.94) {$\scriptstyle a$};
\end{tikzpicture}}
\newcommand{\GnineRelSixB}{%
\begin{tikzpicture}[Grel diagram]
\node[anchor=north] at (0.6,0) {$\scriptstyle a$};
\node[anchor=north] at (0,0) {$\scriptstyle b$};
\draw[-] (0.6,0) -- (0,0.6);
\draw[-] (0,0) -- (0.6,0.6);
\draw[-] (0.6,0.6) -- (0.6,0.94);
\draw[-] (0,0.6) -- (0,0.94);
\fill[GnineAlgebra] (0.6,0.77) circle (1.05pt);
\node[anchor=south] at (0.6,0.94) {$\scriptstyle b$};
\node[anchor=south] at (0,0.94) {$\scriptstyle a$};
\end{tikzpicture}}
\newcommand{\GnineRelSixC}{%
\begin{tikzpicture}[Grel diagram]
\node[anchor=north] at (0.6,0) {$\scriptstyle a$};
\node[anchor=north] at (0,0) {$\scriptstyle b$};
\draw[-] (0.6,0) -- (0,0.6);
\draw[-] (0,0) -- (0.6,0.6);
\draw[-] (0.6,0.6) -- (0.6,0.94);
\draw[-] (0,0.6) -- (0,0.94);
\fill[GnineAlgebra] (0,0.77) circle (1.05pt);
\node[anchor=south] at (0.6,0.94) {$\scriptstyle b$};
\node[anchor=south] at (0,0.94) {$\scriptstyle a$};
\end{tikzpicture}}
\newcommand{\GnineRelSixD}{%
\begin{tikzpicture}[Grel diagram]
\node[anchor=north] at (0.6,0) {$\scriptstyle a$};
\node[anchor=north] at (0,0) {$\scriptstyle b$};
\draw[-] (0.6,0) -- (0.6,0.34);
\draw[-] (0,0) -- (0,0.34);
\fill[GnineAlgebra] (0.6,0.17) circle (1.05pt);
\draw[-] (0.6,0.34) -- (0,0.94);
\draw[-] (0,0.34) -- (0.6,0.94);
\node[anchor=south] at (0.6,0.94) {$\scriptstyle b$};
\node[anchor=south] at (0,0.94) {$\scriptstyle a$};
\end{tikzpicture}}
\newcommand{\GnineRelSixId}{%
\begin{tikzpicture}[Grel diagram]
\node[anchor=north] at (0.6,0) {$\scriptstyle a$};
\node[anchor=north] at (0,0) {$\scriptstyle b$};
\draw[-] (0.6,0) -- (0.6,0.6);
\draw[-] (0,0) -- (0,0.6);
\node[anchor=south] at (0.6,0.6) {$\scriptstyle a$};
\node[anchor=south] at (0,0.6) {$\scriptstyle b$};
\end{tikzpicture}}
\newcommand{\GnineRelSixCup}{%
\begin{tikzpicture}[Grel diagram]
\node[anchor=north] at (0.6,0) {$\scriptstyle a$};
\node[anchor=north] at (0,0) {$\scriptstyle -a$};
\draw[-] (0,0) .. controls (0,0.5848) and (0.6,0.5848) .. (0.6,0);
\draw[-] (0,1.1) .. controls (0,0.5152) and (0.6,0.5152) .. (0.6,1.1);
\node[anchor=south] at (0.6,1.1) {$\scriptstyle -a$};
\node[anchor=south] at (0,1.1) {$\scriptstyle a$};
\end{tikzpicture}}

\newcommand{\GnineRelSevenAa}{%
\begin{tikzpicture}[Grel diagram]
\node[anchor=north] at (0.6,0) {$\scriptstyle i_r$};
\node[anchor=north] at (0,0) {$\scriptstyle -i_r$};
\draw[-] (0,0) .. controls (0,0.5848) and (0.6,0.5848) .. (0.6,0);
\draw[-] (0,1.1) .. controls (0,0.5152) and (0.6,0.5152) .. (0.6,1.1);
\draw[-] (0.6,1.1) -- (0.6,1.44);
\draw[-] (0,1.1) -- (0,1.44);
\fill[GnineAlgebra] (0.6,1.27) circle (1.05pt);
\node[anchor=south] at (0.6,1.44) {$\scriptstyle j_r$};
\node[anchor=south] at (0,1.44) {$\scriptstyle -j_r$};
\end{tikzpicture}}
\newcommand{\GnineRelSevenAb}{%
\begin{tikzpicture}[Grel diagram]
\node[anchor=north] at (0.6,0) {$\scriptstyle i_r$};
\node[anchor=north] at (0,0) {$\scriptstyle -i_r$};
\draw[-] (0,0) .. controls (0,0.5848) and (0.6,0.5848) .. (0.6,0);
\draw[-] (0,1.1) .. controls (0,0.5152) and (0.6,0.5152) .. (0.6,1.1);
\draw[-] (0.6,1.1) -- (0.6,1.44);
\draw[-] (0,1.1) -- (0,1.44);
\fill[GnineAlgebra] (0,1.27) circle (1.05pt);
\node[anchor=south] at (0.6,1.44) {$\scriptstyle j_r$};
\node[anchor=south] at (0,1.44) {$\scriptstyle -j_r$};
\end{tikzpicture}}
\newcommand{\GnineRelSevenAc}{%
\begin{tikzpicture}[Grel diagram]
\node[anchor=north] at (0.6,0) {$\scriptstyle i_r$};
\node[anchor=north] at (0,0) {$\scriptstyle -i_r$};
\draw[-] (0.6,0) -- (0.6,0.34);
\draw[-] (0,0) -- (0,0.34);
\fill[GnineAlgebra] (0.6,0.17) circle (1.05pt);
\draw[-] (0,0.34) .. controls (0,0.9248) and (0.6,0.9248) .. (0.6,0.34);
\draw[-] (0,1.44) .. controls (0,0.8552) and (0.6,0.8552) .. (0.6,1.44);
\node[anchor=south] at (0.6,1.44) {$\scriptstyle j_r$};
\node[anchor=south] at (0,1.44) {$\scriptstyle -j_r$};
\end{tikzpicture}}
\newcommand{\GnineRelSevenAd}{%
\begin{tikzpicture}[Grel diagram]
\node[anchor=north] at (0.6,0) {$\scriptstyle i_r$};
\node[anchor=north] at (0,0) {$\scriptstyle -i_r$};
\draw[-] (0.6,0) -- (0.6,0.34);
\draw[-] (0,0) -- (0,0.34);
\fill[GnineAlgebra] (0,0.17) circle (1.05pt);
\draw[-] (0,0.34) .. controls (0,0.9248) and (0.6,0.9248) .. (0.6,0.34);
\draw[-] (0,1.44) .. controls (0,0.8552) and (0.6,0.8552) .. (0.6,1.44);
\node[anchor=south] at (0.6,1.44) {$\scriptstyle j_r$};
\node[anchor=south] at (0,1.44) {$\scriptstyle -j_r$};
\end{tikzpicture}}

\newcommand{\GnineRelEightAa}{%
\begin{tikzpicture}[Grel diagram,x=.77cm,y=.66cm]
\node[anchor=north] at (1.2,0) {$\scriptstyle a$};
\node[anchor=north] at (0.6,0) {$\scriptstyle b$};
\node[anchor=north] at (0,0) {$\scriptstyle -a$};
\draw[-] (1.2,0) -- (1.2,0.6);
\draw[-] (0.6,0) -- (0,0.6);
\draw[-] (0,0) -- (0.6,0.6);
\draw[-] (0.6,0.6) .. controls (0.6,1.1848) and (1.2,1.1848) .. (1.2,0.6);
\draw[-] (0.6,1.7) .. controls (0.6,1.1152) and (1.2,1.1152) .. (1.2,1.7);
\draw[-] (0,0.6) -- (0,1.7);
\draw[-] (0,1.7) .. controls (0,2.2849) and (0.6,2.2849) .. (0.6,1.7);
\draw[-] (0,2.8) .. controls (0,2.2152) and (0.6,2.2152) .. (0.6,2.8);
\draw[-] (1.2,1.7) -- (1.2,2.8);
\node[anchor=south] at (1.2,2.8) {$\scriptstyle b$};
\node[anchor=south] at (0.6,2.8) {$\scriptstyle c$};
\node[anchor=south] at (0,2.8) {$\scriptstyle -c$};
\end{tikzpicture}}
\newcommand{\GnineRelEightAb}{%
\begin{tikzpicture}[Grel diagram,x=.77cm,y=.66cm]
\node[anchor=north] at (1.2,0) {$\scriptstyle a$};
\node[anchor=north] at (0.6,0) {$\scriptstyle b$};
\node[anchor=north] at (0,0) {$\scriptstyle -a$};
\draw[-] (1.2,0) -- (0.6,0.6);
\draw[-] (0.6,0) -- (1.2,0.6);
\draw[-] (0,0) -- (0,0.6);
\draw[-] (0,0.6) .. controls (0,1.1848) and (0.6,1.1848) .. (0.6,0.6);
\draw[-] (0,1.7) .. controls (0,1.1152) and (0.6,1.1152) .. (0.6,1.7);
\draw[-] (1.2,0.6) -- (1.2,1.7);
\node[anchor=south] at (1.2,1.7) {$\scriptstyle b$};
\node[anchor=south] at (0.6,1.7) {$\scriptstyle c$};
\node[anchor=south] at (0,1.7) {$\scriptstyle -c$};
\end{tikzpicture}}
\newcommand{\GnineRelEightBa}{%
\begin{tikzpicture}[Grel diagram,x=.77cm,y=.66cm]
\node[anchor=north] at (1.2,0) {$\scriptstyle a$};
\node[anchor=north] at (0.6,0) {$\scriptstyle b$};
\node[anchor=north] at (0,0) {$\scriptstyle -b$};
\draw[-] (0,0) .. controls (0,0.5848) and (0.6,0.5848) .. (0.6,0);
\draw[-] (0,1.1) .. controls (0,0.5152) and (0.6,0.5152) .. (0.6,1.1);
\draw[-] (1.2,0) -- (1.2,1.1);
\draw[-] (0.6,1.1) .. controls (0.6,1.6848) and (1.2,1.6848) .. (1.2,1.1);
\draw[-] (0.6,2.2) .. controls (0.6,1.6152) and (1.2,1.6152) .. (1.2,2.2);
\draw[-] (0,1.1) -- (0,2.2);
\draw[-] (1.2,2.2) -- (1.2,2.8);
\draw[-] (0.6,2.2) -- (0,2.8);
\draw[-] (0,2.2) -- (0.6,2.8);
\node[anchor=south] at (1.2,2.8) {$\scriptstyle c$};
\node[anchor=south] at (0.6,2.8) {$\scriptstyle a$};
\node[anchor=south] at (0,2.8) {$\scriptstyle -c$};
\end{tikzpicture}}
\newcommand{\GnineRelEightBb}{%
\begin{tikzpicture}[Grel diagram,x=.77cm,y=.66cm]
\node[anchor=north] at (1.2,0) {$\scriptstyle a$};
\node[anchor=north] at (0.6,0) {$\scriptstyle b$};
\node[anchor=north] at (0,0) {$\scriptstyle -b$};
\draw[-] (0,0) .. controls (0,0.5848) and (0.6,0.5848) .. (0.6,0);
\draw[-] (0,1.1) .. controls (0,0.5152) and (0.6,0.5152) .. (0.6,1.1);
\draw[-] (1.2,0) -- (1.2,1.1);
\draw[-] (1.2,1.1) -- (0.6,1.7);
\draw[-] (0.6,1.1) -- (1.2,1.7);
\draw[-] (0,1.1) -- (0,1.7);
\node[anchor=south] at (1.2,1.7) {$\scriptstyle c$};
\node[anchor=south] at (0.6,1.7) {$\scriptstyle a$};
\node[anchor=south] at (0,1.7) {$\scriptstyle -c$};
\end{tikzpicture}}
\newcommand{\GnineRelEightCa}{%
\begin{tikzpicture}[Grel diagram,x=.77cm,y=.66cm]
\node[anchor=north] at (1.2,0) {$\scriptstyle a$};
\node[anchor=north] at (0.6,0) {$\scriptstyle b$};
\node[anchor=north] at (0,0) {$\scriptstyle -a$};
\draw[-] (1.2,0) -- (0.6,0.6);
\draw[-] (0.6,0) -- (1.2,0.6);
\draw[-] (0,0) -- (0,0.6);
\draw[-] (0,0.6) .. controls (0,1.1848) and (0.6,1.1848) .. (0.6,0.6);
\draw[-] (0,1.7) .. controls (0,1.1152) and (0.6,1.1152) .. (0.6,1.7);
\draw[-] (1.2,0.6) -- (1.2,1.7);
\draw[-] (0.6,1.7) .. controls (0.6,2.2849) and (1.2,2.2849) .. (1.2,1.7);
\draw[-] (0.6,2.8) .. controls (0.6,2.2152) and (1.2,2.2152) .. (1.2,2.8);
\draw[-] (0,1.7) -- (0,2.8);
\node[anchor=south] at (1.2,2.8) {$\scriptstyle c$};
\node[anchor=south] at (0.6,2.8) {$\scriptstyle -c$};
\node[anchor=south] at (0,2.8) {$\scriptstyle b$};
\end{tikzpicture}}
\newcommand{\GnineRelEightCb}{%
\begin{tikzpicture}[Grel diagram,x=.77cm,y=.66cm]
\node[anchor=north] at (1.2,0) {$\scriptstyle a$};
\node[anchor=north] at (0.6,0) {$\scriptstyle b$};
\node[anchor=north] at (0,0) {$\scriptstyle -a$};
\draw[-] (1.2,0) -- (1.2,0.6);
\draw[-] (0.6,0) -- (0,0.6);
\draw[-] (0,0) -- (0.6,0.6);
\draw[-] (0.6,0.6) .. controls (0.6,1.1848) and (1.2,1.1848) .. (1.2,0.6);
\draw[-] (0.6,1.7) .. controls (0.6,1.1152) and (1.2,1.1152) .. (1.2,1.7);
\draw[-] (0,0.6) -- (0,1.7);
\node[anchor=south] at (1.2,1.7) {$\scriptstyle c$};
\node[anchor=south] at (0.6,1.7) {$\scriptstyle -c$};
\node[anchor=south] at (0,1.7) {$\scriptstyle b$};
\end{tikzpicture}}
\newcommand{\GnineRelEightDa}{%
\begin{tikzpicture}[Grel diagram,x=.77cm,y=.66cm]
\node[anchor=north] at (1.2,0) {$\scriptstyle a$};
\node[anchor=north] at (0.6,0) {$\scriptstyle -a$};
\node[anchor=north] at (0,0) {$\scriptstyle b$};
\draw[-] (0.6,0) .. controls (0.6,0.5848) and (1.2,0.5848) .. (1.2,0);
\draw[-] (0.6,1.1) .. controls (0.6,0.5152) and (1.2,0.5152) .. (1.2,1.1);
\draw[-] (0,0) -- (0,1.1);
\draw[-] (0,1.1) .. controls (0,1.6848) and (0.6,1.6848) .. (0.6,1.1);
\draw[-] (0,2.2) .. controls (0,1.6152) and (0.6,1.6152) .. (0.6,2.2);
\draw[-] (1.2,1.1) -- (1.2,2.2);
\draw[-] (1.2,2.2) -- (0.6,2.8);
\draw[-] (0.6,2.2) -- (1.2,2.8);
\draw[-] (0,2.2) -- (0,2.8);
\node[anchor=south] at (1.2,2.8) {$\scriptstyle c$};
\node[anchor=south] at (0.6,2.8) {$\scriptstyle b$};
\node[anchor=south] at (0,2.8) {$\scriptstyle -c$};
\end{tikzpicture}}
\newcommand{\GnineRelEightDb}{%
\begin{tikzpicture}[Grel diagram,x=.77cm,y=.66cm]
\node[anchor=north] at (1.2,0) {$\scriptstyle a$};
\node[anchor=north] at (0.6,0) {$\scriptstyle -a$};
\node[anchor=north] at (0,0) {$\scriptstyle b$};
\draw[-] (0.6,0) .. controls (0.6,0.5848) and (1.2,0.5848) .. (1.2,0);
\draw[-] (0.6,1.1) .. controls (0.6,0.5152) and (1.2,0.5152) .. (1.2,1.1);
\draw[-] (0,0) -- (0,1.1);
\draw[-] (1.2,1.1) -- (1.2,1.7);
\draw[-] (0.6,1.1) -- (0,1.7);
\draw[-] (0,1.1) -- (0.6,1.7);
\node[anchor=south] at (1.2,1.7) {$\scriptstyle c$};
\node[anchor=south] at (0.6,1.7) {$\scriptstyle b$};
\node[anchor=south] at (0,1.7) {$\scriptstyle -c$};
\end{tikzpicture}}

\newcommand{\GnineRelNineAa}{%
\begin{tikzpicture}[Grel diagram,x=.88cm,y=.72cm]
\node[anchor=north] at (1.2,0) {$\scriptstyle a$};
\node[anchor=north] at (0.6,0) {$\scriptstyle b$};
\node[anchor=north] at (0,0) {$\scriptstyle -b$};
\draw[-] (0,0) .. controls (0,0.5848) and (0.6,0.5848) .. (0.6,0);
\draw[-] (0,1.1) .. controls (0,0.5152) and (0.6,0.5152) .. (0.6,1.1);
\draw[-] (1.2,0) -- (1.2,1.1);
\draw[-] (0.6,1.1) .. controls (0.6,1.6848) and (1.2,1.6848) .. (1.2,1.1);
\draw[-] (0.6,2.2) .. controls (0.6,1.6152) and (1.2,1.6152) .. (1.2,2.2);
\draw[-] (0,1.1) -- (0,2.2);
\draw[-] (0,2.2) .. controls (0,2.7849) and (0.6,2.7849) .. (0.6,2.2);
\draw[-] (0,3.3) .. controls (0,2.7152) and (0.6,2.7152) .. (0.6,3.3);
\draw[-] (1.2,2.2) -- (1.2,3.3);
\node[anchor=south] at (1.2,3.3) {$\scriptstyle a$};
\node[anchor=south] at (0.6,3.3) {$\scriptstyle c$};
\node[anchor=south] at (0,3.3) {$\scriptstyle -c$};
\end{tikzpicture}}
\newcommand{\GnineRelNineAb}{%
\begin{tikzpicture}[Grel diagram,x=.88cm,y=.72cm]
\node[anchor=north] at (1.2,0) {$\scriptstyle a$};
\node[anchor=north] at (0.6,0) {$\scriptstyle b$};
\node[anchor=north] at (0,0) {$\scriptstyle -b$};
\draw[-] (0,0) .. controls (0,0.5848) and (0.6,0.5848) .. (0.6,0);
\draw[-] (0,1.1) .. controls (0,0.5152) and (0.6,0.5152) .. (0.6,1.1);
\draw[-] (1.2,0) -- (1.2,1.1);
\node[anchor=south] at (1.2,1.1) {$\scriptstyle a$};
\node[anchor=south] at (0.6,1.1) {$\scriptstyle c$};
\node[anchor=south] at (0,1.1) {$\scriptstyle -c$};
\end{tikzpicture}}
\newcommand{\GnineRelNineBa}{%
\begin{tikzpicture}[Grel diagram,x=.88cm,y=.72cm]
\node[anchor=north] at (1.2,0) {$\scriptstyle a$};
\node[anchor=north] at (0.6,0) {$\scriptstyle -a$};
\node[anchor=north] at (0,0) {$\scriptstyle b$};
\draw[-] (0.6,0) .. controls (0.6,0.5848) and (1.2,0.5848) .. (1.2,0);
\draw[-] (0.6,1.1) .. controls (0.6,0.5152) and (1.2,0.5152) .. (1.2,1.1);
\draw[-] (0,0) -- (0,1.1);
\draw[-] (0,1.1) .. controls (0,1.6848) and (0.6,1.6848) .. (0.6,1.1);
\draw[-] (0,2.2) .. controls (0,1.6152) and (0.6,1.6152) .. (0.6,2.2);
\draw[-] (1.2,1.1) -- (1.2,2.2);
\draw[-] (0.6,2.2) .. controls (0.6,2.7849) and (1.2,2.7849) .. (1.2,2.2);
\draw[-] (0.6,3.3) .. controls (0.6,2.7152) and (1.2,2.7152) .. (1.2,3.3);
\draw[-] (0,2.2) -- (0,3.3);
\node[anchor=south] at (1.2,3.3) {$\scriptstyle c$};
\node[anchor=south] at (0.6,3.3) {$\scriptstyle -c$};
\node[anchor=south] at (0,3.3) {$\scriptstyle b$};
\end{tikzpicture}}
\newcommand{\GnineRelNineBb}{%
\begin{tikzpicture}[Grel diagram,x=.88cm,y=.72cm]
\node[anchor=north] at (1.2,0) {$\scriptstyle a$};
\node[anchor=north] at (0.6,0) {$\scriptstyle -a$};
\node[anchor=north] at (0,0) {$\scriptstyle b$};
\draw[-] (0.6,0) .. controls (0.6,0.5848) and (1.2,0.5848) .. (1.2,0);
\draw[-] (0.6,1.1) .. controls (0.6,0.5152) and (1.2,0.5152) .. (1.2,1.1);
\draw[-] (0,0) -- (0,1.1);
\node[anchor=south] at (1.2,1.1) {$\scriptstyle c$};
\node[anchor=south] at (0.6,1.1) {$\scriptstyle -c$};
\node[anchor=south] at (0,1.1) {$\scriptstyle b$};
\end{tikzpicture}}

\newcommand{\GnineRelTenAa}{%
\begin{tikzpicture}[Grel diagram]
\node[anchor=north] at (0.6,0) {$\scriptstyle a$};
\node[anchor=north] at (0,0) {$\scriptstyle -a$};
\draw[-] (0.6,0) -- (0,0.6);
\draw[-] (0,0) -- (0.6,0.6);
\draw[-] (0,0.6) .. controls (0,1.1848) and (0.6,1.1848) .. (0.6,0.6);
\draw[-] (0,1.7) .. controls (0,1.1152) and (0.6,1.1152) .. (0.6,1.7);
\node[anchor=south] at (0.6,1.7) {$\scriptstyle b$};
\node[anchor=south] at (0,1.7) {$\scriptstyle -b$};
\end{tikzpicture}}
\newcommand{\GnineRelTenAb}{%
\begin{tikzpicture}[Grel diagram]
\node[anchor=north] at (0.6,0) {$\scriptstyle a$};
\node[anchor=north] at (0,0) {$\scriptstyle -a$};
\draw[-] (0.6,0) -- (0.6,0.34);
\draw[-] (0,0) -- (0,0.34);
\fill[GnineAlgebra] (0,0.17) circle (1.05pt);
\node[anchor=east] at (-0.055,0.17) {$\scriptstyle t$};
\draw[-] (0,0.34) .. controls (0,0.9249) and (0.6,0.9249) .. (0.6,0.34);
\draw[-] (0,1.44) .. controls (0,0.8552) and (0.6,0.8552) .. (0.6,1.44);
\node[anchor=south] at (0.6,1.44) {$\scriptstyle b$};
\node[anchor=south] at (0,1.44) {$\scriptstyle -b$};
\end{tikzpicture}}
\newcommand{\GnineRelTenBa}{%
\begin{tikzpicture}[Grel diagram]
\node[anchor=north] at (0.6,0) {$\scriptstyle a$};
\node[anchor=north] at (0,0) {$\scriptstyle -a$};
\draw[-] (0,0) .. controls (0,0.5848) and (0.6,0.5848) .. (0.6,0);
\draw[-] (0,1.1) .. controls (0,0.5152) and (0.6,0.5152) .. (0.6,1.1);
\draw[-] (0.6,1.1) -- (0,1.7);
\draw[-] (0,1.1) -- (0.6,1.7);
\node[anchor=south] at (0.6,1.7) {$\scriptstyle b$};
\node[anchor=south] at (0,1.7) {$\scriptstyle -b$};
\end{tikzpicture}}
\newcommand{\GnineRelTenBb}{%
\begin{tikzpicture}[Grel diagram]
\node[anchor=north] at (0.6,0) {$\scriptstyle a$};
\node[anchor=north] at (0,0) {$\scriptstyle -a$};
\draw[-] (0,0) .. controls (0,0.5848) and (0.6,0.5848) .. (0.6,0);
\draw[-] (0,1.1) .. controls (0,0.5152) and (0.6,0.5152) .. (0.6,1.1);
\draw[-] (0.6,1.1) -- (0.6,1.44);
\draw[-] (0,1.1) -- (0,1.44);
\fill[GnineAlgebra] (0,1.27) circle (1.05pt);
\node[anchor=east] at (-0.055,1.27) {$\scriptstyle t$};
\node[anchor=south] at (0.6,1.44) {$\scriptstyle b$};
\node[anchor=south] at (0,1.44) {$\scriptstyle -b$};
\end{tikzpicture}}

\newcommand{\GnineRelElevenA}{%
\begin{tikzpicture}[Grel diagram]
\node[anchor=north] at (0.6,0) {$\scriptstyle p$};
\node[anchor=north] at (0,0) {$\scriptstyle -p$};
\draw[-] (0.6,0) -- (0,0.6);
\draw[-] (0,0) -- (0.6,0.6);
\draw[-] (0.6,0.6) -- (0,1.2);
\draw[-] (0,0.6) -- (0.6,1.2);
\node[anchor=south] at (0.6,1.2) {$\scriptstyle p$};
\node[anchor=south] at (0,1.2) {$\scriptstyle -p$};
\end{tikzpicture}}
\newcommand{\GnineRelElevenH}[1]{%
\begin{tikzpicture}[Grel diagram]
\node[anchor=north] at (0.6,0) {$\scriptstyle p$};
\node[anchor=north] at (0,0) {$\scriptstyle -p$};
\draw[-] (0.6,0) -- (0.6,0.65);
\draw[-] (0,0) -- (0,0.65);
\draw[densely dotted] (0,0.325) -- (0.82,0.325);
\fill[GnineAlgebra] (0,0.325) circle (.8pt);
\fill[GnineAlgebra] (0.6,0.325) circle (.8pt);
\node[anchor=west,fill=white,draw=gray,line width=.3pt,inner sep=1.5pt] at (0.82,0.325) {$\scriptstyle Q^\imath_{-p,p}(#1_{r+1},#1_r)$};
\node[anchor=south] at (0.6,0.65) {$\scriptstyle p$};
\node[anchor=south] at (0,0.65) {$\scriptstyle -p$};
\end{tikzpicture}}
\newcommand{\GnineRelElevenB}{%
\begin{tikzpicture}[Grel diagram]
\node[anchor=north] at (0.6,0) {$\scriptstyle p$};
\node[anchor=north] at (0,0) {$\scriptstyle -p$};
\draw[-] (0.6,0) -- (0.6,0.34);
\draw[-] (0,0) -- (0,0.34);
\fill[GnineAlgebra] (0,0.17) circle (1.05pt);
\node[anchor=east] at (-0.055,0.17) {$\scriptstyle B$};
\draw[-] (0,0.34) .. controls (0,0.9249) and (0.6,0.9249) .. (0.6,0.34);
\draw[-] (0,1.44) .. controls (0,0.8552) and (0.6,0.8552) .. (0.6,1.44);
\draw[-] (0.6,1.44) -- (0.6,1.78);
\draw[-] (0,1.44) -- (0,1.78);
\fill[GnineAlgebra] (0,1.61) circle (1.05pt);
\node[anchor=east] at (-0.055,1.61) {$\scriptstyle A$};
\node[anchor=south] at (0.6,1.78) {$\scriptstyle p$};
\node[anchor=south] at (0,1.78) {$\scriptstyle -p$};
\end{tikzpicture}}

\newcommand{\GnineRelTwelveA}{%
\begin{tikzpicture}[Grel diagram]
\node[anchor=north] at (0.6,0) {$\scriptstyle a$};
\node[anchor=north] at (0,0) {$\scriptstyle b$};
\draw[-] (0.6,0) -- (0,0.6);
\draw[-] (0,0) -- (0.6,0.6);
\draw[-] (0.6,0.6) -- (0,1.2);
\draw[-] (0,0.6) -- (0.6,1.2);
\node[anchor=south] at (0.6,1.2) {$\scriptstyle a$};
\node[anchor=south] at (0,1.2) {$\scriptstyle b$};
\end{tikzpicture}}
\newcommand{\GnineRelTwelveH}[1]{%
\begin{tikzpicture}[Grel diagram]
\node[anchor=north] at (0.6,0) {$\scriptstyle a$};
\node[anchor=north] at (0,0) {$\scriptstyle b$};
\draw[-] (0.6,0) -- (0.6,0.65);
\draw[-] (0,0) -- (0,0.65);
\draw[densely dotted] (0,0.325) -- (0.82,0.325);
\fill[GnineAlgebra] (0,0.325) circle (.8pt);
\fill[GnineAlgebra] (0.6,0.325) circle (.8pt);
\node[anchor=west,fill=white,draw=gray,line width=.3pt,inner sep=1.5pt] at (0.82,0.325) {$\scriptstyle Q^\imath_{b,a}(#1_{r+1},#1_r)$};
\node[anchor=south] at (0.6,0.65) {$\scriptstyle a$};
\node[anchor=south] at (0,0.65) {$\scriptstyle b$};
\end{tikzpicture}}

\newcommand{\GnineRelThirteenA}{%
\begin{tikzpicture}[Grel diagram,x=.88cm,y=.72cm]
\node[anchor=north] at (1.2,0) {$\scriptstyle i$};
\node[anchor=north] at (0.6,0) {$\scriptstyle j$};
\node[anchor=north] at (0,0) {$\scriptstyle k$};
\draw[-] (1.2,0) -- (1.2,0.6);
\draw[-] (0.6,0) -- (0,0.6);
\draw[-] (0,0) -- (0.6,0.6);
\draw[-] (1.2,0.6) -- (0.6,1.2);
\draw[-] (0.6,0.6) -- (1.2,1.2);
\draw[-] (0,0.6) -- (0,1.2);
\draw[-] (1.2,1.2) -- (1.2,1.8);
\draw[-] (0.6,1.2) -- (0,1.8);
\draw[-] (0,1.2) -- (0.6,1.8);
\node[anchor=south] at (1.2,1.8) {$\scriptstyle k$};
\node[anchor=south] at (0.6,1.8) {$\scriptstyle j$};
\node[anchor=south] at (0,1.8) {$\scriptstyle i$};
\end{tikzpicture}}
\newcommand{\GnineRelThirteenB}{%
\begin{tikzpicture}[Grel diagram,x=.88cm,y=.72cm]
\node[anchor=north] at (1.2,0) {$\scriptstyle i$};
\node[anchor=north] at (0.6,0) {$\scriptstyle j$};
\node[anchor=north] at (0,0) {$\scriptstyle k$};
\draw[-] (1.2,0) -- (0.6,0.6);
\draw[-] (0.6,0) -- (1.2,0.6);
\draw[-] (0,0) -- (0,0.6);
\draw[-] (1.2,0.6) -- (1.2,1.2);
\draw[-] (0.6,0.6) -- (0,1.2);
\draw[-] (0,0.6) -- (0.6,1.2);
\draw[-] (1.2,1.2) -- (0.6,1.8);
\draw[-] (0.6,1.2) -- (1.2,1.8);
\draw[-] (0,1.2) -- (0,1.8);
\node[anchor=south] at (1.2,1.8) {$\scriptstyle k$};
\node[anchor=south] at (0.6,1.8) {$\scriptstyle j$};
\node[anchor=south] at (0,1.8) {$\scriptstyle i$};
\end{tikzpicture}}
\newcommand{\GnineRelThirteenId}{%
\begin{tikzpicture}[Grel diagram,x=.88cm,y=.72cm]
\node[anchor=north] at (1.2,0) {$\scriptstyle i$};
\node[anchor=north] at (0.6,0) {$\scriptstyle j$};
\node[anchor=north] at (0,0) {$\scriptstyle k$};
\draw[-] (1.2,0) -- (1.2,0.6);
\draw[-] (0.6,0) -- (0.6,0.6);
\draw[-] (0,0) -- (0,0.6);
\node[anchor=south] at (1.2,0.6) {$\scriptstyle i$};
\node[anchor=south] at (0.6,0.6) {$\scriptstyle j$};
\node[anchor=south] at (0,0.6) {$\scriptstyle k$};
\end{tikzpicture}}

\newcommand{\GnineRelFourteenLeftA}{%
\begin{tikzpicture}[Grel diagram,x=.88cm,y=.72cm]
\node[anchor=north] at (1.2,0) {$\scriptstyle i$};
\node[anchor=north] at (0.6,0) {$\scriptstyle -i$};
\node[anchor=north] at (0,0) {$\scriptstyle k$};
\draw[-] (1.2,0) -- (1.2,0.6);
\draw[-] (0.6,0) -- (0,0.6);
\draw[-] (0,0) -- (0.6,0.6);
\draw[-] (1.2,0.6) -- (0.6,1.2);
\draw[-] (0.6,0.6) -- (1.2,1.2);
\draw[-] (0,0.6) -- (0,1.2);
\draw[-] (1.2,1.2) -- (1.2,1.8);
\draw[-] (0.6,1.2) -- (0,1.8);
\draw[-] (0,1.2) -- (0.6,1.8);
\node[anchor=south] at (1.2,1.8) {$\scriptstyle k$};
\node[anchor=south] at (0.6,1.8) {$\scriptstyle -i$};
\node[anchor=south] at (0,1.8) {$\scriptstyle i$};
\end{tikzpicture}}
\newcommand{\GnineRelFourteenLeftB}{%
\begin{tikzpicture}[Grel diagram,x=.88cm,y=.72cm]
\node[anchor=north] at (1.2,0) {$\scriptstyle i$};
\node[anchor=north] at (0.6,0) {$\scriptstyle -i$};
\node[anchor=north] at (0,0) {$\scriptstyle k$};
\draw[-] (1.2,0) -- (0.6,0.6);
\draw[-] (0.6,0) -- (1.2,0.6);
\draw[-] (0,0) -- (0,0.6);
\draw[-] (1.2,0.6) -- (1.2,1.2);
\draw[-] (0.6,0.6) -- (0,1.2);
\draw[-] (0,0.6) -- (0.6,1.2);
\draw[-] (1.2,1.2) -- (0.6,1.8);
\draw[-] (0.6,1.2) -- (1.2,1.8);
\draw[-] (0,1.2) -- (0,1.8);
\node[anchor=south] at (1.2,1.8) {$\scriptstyle k$};
\node[anchor=south] at (0.6,1.8) {$\scriptstyle -i$};
\node[anchor=south] at (0,1.8) {$\scriptstyle i$};
\end{tikzpicture}}
\newcommand{\GnineRelFourteenLeftCup}{%
\begin{tikzpicture}[Grel diagram,x=.88cm,y=.72cm]
\node[anchor=north] at (1.2,0) {$\scriptstyle i$};
\node[anchor=north] at (0.6,0) {$\scriptstyle -i$};
\node[anchor=north] at (0,0) {$\scriptstyle k$};
\draw[-] (0.6,0) .. controls (0.6,0.5848) and (1.2,0.5848) .. (1.2,0);
\draw[-] (0.6,1.1) .. controls (0.6,0.5152) and (1.2,0.5152) .. (1.2,1.1);
\draw[-] (0,0) -- (0,1.1);
\draw[-] (0,1.1) .. controls (0,1.6848) and (0.6,1.6848) .. (0.6,1.1);
\draw[-] (0,2.2) .. controls (0,1.6152) and (0.6,1.6152) .. (0.6,2.2);
\draw[-] (1.2,1.1) -- (1.2,2.2);
\node[anchor=south] at (1.2,2.2) {$\scriptstyle k$};
\node[anchor=south] at (0.6,2.2) {$\scriptstyle -i$};
\node[anchor=south] at (0,2.2) {$\scriptstyle i$};
\end{tikzpicture}}
\newcommand{\GnineRelFourteenRightA}{%
\begin{tikzpicture}[Grel diagram,x=.88cm,y=.72cm]
\node[anchor=north] at (1.2,0) {$\scriptstyle i$};
\node[anchor=north] at (0.6,0) {$\scriptstyle j$};
\node[anchor=north] at (0,0) {$\scriptstyle -j$};
\draw[-] (1.2,0) -- (1.2,0.6);
\draw[-] (0.6,0) -- (0,0.6);
\draw[-] (0,0) -- (0.6,0.6);
\draw[-] (1.2,0.6) -- (0.6,1.2);
\draw[-] (0.6,0.6) -- (1.2,1.2);
\draw[-] (0,0.6) -- (0,1.2);
\draw[-] (1.2,1.2) -- (1.2,1.8);
\draw[-] (0.6,1.2) -- (0,1.8);
\draw[-] (0,1.2) -- (0.6,1.8);
\node[anchor=south] at (1.2,1.8) {$\scriptstyle -j$};
\node[anchor=south] at (0.6,1.8) {$\scriptstyle j$};
\node[anchor=south] at (0,1.8) {$\scriptstyle i$};
\end{tikzpicture}}
\newcommand{\GnineRelFourteenRightB}{%
\begin{tikzpicture}[Grel diagram,x=.88cm,y=.72cm]
\node[anchor=north] at (1.2,0) {$\scriptstyle i$};
\node[anchor=north] at (0.6,0) {$\scriptstyle j$};
\node[anchor=north] at (0,0) {$\scriptstyle -j$};
\draw[-] (1.2,0) -- (0.6,0.6);
\draw[-] (0.6,0) -- (1.2,0.6);
\draw[-] (0,0) -- (0,0.6);
\draw[-] (1.2,0.6) -- (1.2,1.2);
\draw[-] (0.6,0.6) -- (0,1.2);
\draw[-] (0,0.6) -- (0.6,1.2);
\draw[-] (1.2,1.2) -- (0.6,1.8);
\draw[-] (0.6,1.2) -- (1.2,1.8);
\draw[-] (0,1.2) -- (0,1.8);
\node[anchor=south] at (1.2,1.8) {$\scriptstyle -j$};
\node[anchor=south] at (0.6,1.8) {$\scriptstyle j$};
\node[anchor=south] at (0,1.8) {$\scriptstyle i$};
\end{tikzpicture}}
\newcommand{\GnineRelFourteenRightCup}{%
\begin{tikzpicture}[Grel diagram,x=.88cm,y=.72cm]
\node[anchor=north] at (1.2,0) {$\scriptstyle i$};
\node[anchor=north] at (0.6,0) {$\scriptstyle j$};
\node[anchor=north] at (0,0) {$\scriptstyle -j$};
\draw[-] (0,0) .. controls (0,0.5848) and (0.6,0.5848) .. (0.6,0);
\draw[-] (0,1.1) .. controls (0,0.5152) and (0.6,0.5152) .. (0.6,1.1);
\draw[-] (1.2,0) -- (1.2,1.1);
\draw[-] (0.6,1.1) .. controls (0.6,1.6848) and (1.2,1.6848) .. (1.2,1.1);
\draw[-] (0.6,2.2) .. controls (0.6,1.6152) and (1.2,1.6152) .. (1.2,2.2);
\draw[-] (0,1.1) -- (0,2.2);
\node[anchor=south] at (1.2,2.2) {$\scriptstyle -j$};
\node[anchor=south] at (0.6,2.2) {$\scriptstyle j$};
\node[anchor=south] at (0,2.2) {$\scriptstyle i$};
\end{tikzpicture}}

\newcommand{\GnineRelFifteenA}{%
\begin{tikzpicture}[Grel diagram,x=.88cm,y=.72cm]
\node[anchor=north] at (1.2,0) {$\scriptstyle p$};
\node[anchor=north] at (0.6,0) {$\scriptstyle -p$};
\node[anchor=north] at (0,0) {$\scriptstyle p$};
\draw[-] (1.2,0) -- (1.2,0.6);
\draw[-] (0.6,0) -- (0,0.6);
\draw[-] (0,0) -- (0.6,0.6);
\draw[-] (1.2,0.6) -- (0.6,1.2);
\draw[-] (0.6,0.6) -- (1.2,1.2);
\draw[-] (0,0.6) -- (0,1.2);
\draw[-] (1.2,1.2) -- (1.2,1.8);
\draw[-] (0.6,1.2) -- (0,1.8);
\draw[-] (0,1.2) -- (0.6,1.8);
\node[anchor=south] at (1.2,1.8) {$\scriptstyle p$};
\node[anchor=south] at (0.6,1.8) {$\scriptstyle -p$};
\node[anchor=south] at (0,1.8) {$\scriptstyle p$};
\end{tikzpicture}}
\newcommand{\GnineRelFifteenB}{%
\begin{tikzpicture}[Grel diagram,x=.88cm,y=.72cm]
\node[anchor=north] at (1.2,0) {$\scriptstyle p$};
\node[anchor=north] at (0.6,0) {$\scriptstyle -p$};
\node[anchor=north] at (0,0) {$\scriptstyle p$};
\draw[-] (1.2,0) -- (0.6,0.6);
\draw[-] (0.6,0) -- (1.2,0.6);
\draw[-] (0,0) -- (0,0.6);
\draw[-] (1.2,0.6) -- (1.2,1.2);
\draw[-] (0.6,0.6) -- (0,1.2);
\draw[-] (0,0.6) -- (0.6,1.2);
\draw[-] (1.2,1.2) -- (0.6,1.8);
\draw[-] (0.6,1.2) -- (1.2,1.8);
\draw[-] (0,1.2) -- (0,1.8);
\node[anchor=south] at (1.2,1.8) {$\scriptstyle p$};
\node[anchor=south] at (0.6,1.8) {$\scriptstyle -p$};
\node[anchor=south] at (0,1.8) {$\scriptstyle p$};
\end{tikzpicture}}
\newcommand{\GnineRelFifteenId}{%
\begin{tikzpicture}[Grel diagram,x=.88cm,y=.72cm]
\node[anchor=north] at (1.2,0) {$\scriptstyle p$};
\node[anchor=north] at (0.6,0) {$\scriptstyle -p$};
\node[anchor=north] at (0,0) {$\scriptstyle p$};
\draw[-] (1.2,0) -- (1.2,0.6);
\draw[-] (0.6,0) -- (0.6,0.6);
\draw[-] (0,0) -- (0,0.6);
\node[anchor=south] at (1.2,0.6) {$\scriptstyle p$};
\node[anchor=south] at (0.6,0.6) {$\scriptstyle -p$};
\node[anchor=south] at (0,0.6) {$\scriptstyle p$};
\end{tikzpicture}}
\newcommand{\GnineRelFifteenLeft}{%
\begin{tikzpicture}[Grel diagram,x=.88cm,y=.72cm]
\node[anchor=north] at (1.2,0) {$\scriptstyle p$};
\node[anchor=north] at (0.6,0) {$\scriptstyle -p$};
\node[anchor=north] at (0,0) {$\scriptstyle p$};
\draw[-] (0,0) .. controls (0,0.5848) and (0.6,0.5848) .. (0.6,0);
\draw[-] (0,1.1) .. controls (0,0.5152) and (0.6,0.5152) .. (0.6,1.1);
\draw[-] (1.2,0) -- (1.2,1.1);
\draw[-] (0.6,1.1) .. controls (0.6,1.6848) and (1.2,1.6848) .. (1.2,1.1);
\draw[-] (0.6,2.2) .. controls (0.6,1.6152) and (1.2,1.6152) .. (1.2,2.2);
\draw[-] (0,1.1) -- (0,2.2);
\node[anchor=south] at (1.2,2.2) {$\scriptstyle p$};
\node[anchor=south] at (0.6,2.2) {$\scriptstyle -p$};
\node[anchor=south] at (0,2.2) {$\scriptstyle p$};
\end{tikzpicture}}
\newcommand{\GnineRelFifteenRight}{%
\begin{tikzpicture}[Grel diagram,x=.88cm,y=.72cm]
\node[anchor=north] at (1.2,0) {$\scriptstyle p$};
\node[anchor=north] at (0.6,0) {$\scriptstyle -p$};
\node[anchor=north] at (0,0) {$\scriptstyle p$};
\draw[-] (0.6,0) .. controls (0.6,0.5848) and (1.2,0.5848) .. (1.2,0);
\draw[-] (0.6,1.1) .. controls (0.6,0.5152) and (1.2,0.5152) .. (1.2,1.1);
\draw[-] (0,0) -- (0,1.1);
\draw[-] (0,1.1) .. controls (0,1.6848) and (0.6,1.6848) .. (0.6,1.1);
\draw[-] (0,2.2) .. controls (0,1.6152) and (0.6,1.6152) .. (0.6,2.2);
\draw[-] (1.2,1.1) -- (1.2,2.2);
\node[anchor=south] at (1.2,2.2) {$\scriptstyle p$};
\node[anchor=south] at (0.6,2.2) {$\scriptstyle -p$};
\node[anchor=south] at (0,2.2) {$\scriptstyle p$};
\end{tikzpicture}}
\newcommand{\GbraidDotsPlus}[3]{%
\begin{tikzpicture}[Grel diagram,x=.88cm,y=.72cm]
\node[anchor=north] at (1.2,0) {$\scriptstyle p$};
\node[anchor=north] at (0.6,0) {$\scriptstyle -p$};
\node[anchor=north] at (0,0) {$\scriptstyle p$};
\draw[-] (1.2,0) -- (1.2,0.34);
\draw[-] (0.6,0) -- (0.6,0.34);
\draw[-] (0,0) -- (0,0.34);
\fill[GnineAlgebra] (1.2,0.17) circle (1.05pt);
\node[anchor=west] at (1.255,0.17) {$\scriptstyle #3$};
\draw[-] (1.2,0.34) -- (1.2,0.68);
\draw[-] (0.6,0.34) -- (0.6,0.68);
\draw[-] (0,0.34) -- (0,0.68);
\fill[GnineAlgebra] (0,0.51) circle (1.05pt);
\node[anchor=east] at (-0.055,0.51) {$\scriptstyle #2$};
\draw[-] (0,0.68) .. controls (0,1.2649) and (0.6,1.2649) .. (0.6,0.68);
\draw[-] (0,1.78) .. controls (0,1.1952) and (0.6,1.1952) .. (0.6,1.78);
\draw[-] (1.2,0.68) -- (1.2,1.78);
\draw[-] (1.2,1.78) -- (1.2,2.12);
\draw[-] (0.6,1.78) -- (0.6,2.12);
\draw[-] (0,1.78) -- (0,2.12);
\fill[GnineAlgebra] (0,1.95) circle (1.05pt);
\node[anchor=east] at (-0.055,1.95) {$\scriptstyle #1$};
\node[anchor=south] at (1.2,2.12) {$\scriptstyle p$};
\node[anchor=south] at (0.6,2.12) {$\scriptstyle -p$};
\node[anchor=south] at (0,2.12) {$\scriptstyle p$};
\end{tikzpicture}}
\newcommand{\GnineRelFifteenPlus}{\GbraidDotsPlus{A}{B}{C}}
\newcommand{\GbraidDotsMinus}[3]{%
\begin{tikzpicture}[Grel diagram,x=.88cm,y=.72cm]
\node[anchor=north] at (1.2,0) {$\scriptstyle p$};
\node[anchor=north] at (0.6,0) {$\scriptstyle -p$};
\node[anchor=north] at (0,0) {$\scriptstyle p$};
\draw[-] (1.2,0) -- (1.2,0.34);
\draw[-] (0.6,0) -- (0.6,0.34);
\draw[-] (0,0) -- (0,0.34);
\fill[GnineAlgebra] (0.6,0.17) circle (1.05pt);
\node[anchor=east] at (0.545,0.17) {$\scriptstyle #3$};
\draw[-] (0.6,0.34) .. controls (0.6,0.9249) and (1.2,0.9249) .. (1.2,0.34);
\draw[-] (0.6,1.44) .. controls (0.6,0.8552) and (1.2,0.8552) .. (1.2,1.44);
\draw[-] (0,0.34) -- (0,1.44);
\draw[-] (1.2,1.44) -- (1.2,1.78);
\draw[-] (0.6,1.44) -- (0.6,1.78);
\draw[-] (0,1.44) -- (0,1.78);
\fill[GnineAlgebra] (0.6,1.61) circle (1.05pt);
\node[anchor=east] at (0.545,1.61) {$\scriptstyle #2$};
\draw[-] (1.2,1.78) -- (1.2,2.12);
\draw[-] (0.6,1.78) -- (0.6,2.12);
\draw[-] (0,1.78) -- (0,2.12);
\fill[GnineAlgebra] (0,1.95) circle (1.05pt);
\node[anchor=east] at (-0.055,1.95) {$\scriptstyle #1$};
\node[anchor=south] at (1.2,2.12) {$\scriptstyle p$};
\node[anchor=south] at (0.6,2.12) {$\scriptstyle -p$};
\node[anchor=south] at (0,2.12) {$\scriptstyle p$};
\end{tikzpicture}}
\newcommand{\GnineRelFifteenMinus}{\GbraidDotsMinus{A}{B}{C}}

\newcommand{\GnineActualBubble}[3]{%
 \begin{tikzpicture}[gnine diagram,draw=GnineCategory]
  \draw[-] (0,0) circle (.25);
  \fill[GnineCategory] (.25,0) circle (1.05pt);
  \node[anchor=west] at (.3,0) {$\scriptstyle #2$};
  \node[anchor=east] at (-.29,0) {$\scriptstyle #1$};
  \node[text=gray] at (0,-.44) {$\scriptstyle #3$};
 \end{tikzpicture}}

\newcommand{\GnineRelSevenBb}{%
\begin{tikzpicture}[gnine diagram,draw=GnineCategory]
\node[anchor=north] at (0.6,0) {$\scriptstyle a$};
\node[anchor=north] at (0,0) {$\scriptstyle -a$};
\draw[-] (0.6,0) -- (0.6,1.08);
\draw[-] (0,0) -- (0,1.08);
\node[inner sep=0pt,anchor=west] at (0.78,0.54) {$\GnineActualBubble{-b}{d}{}$};
\draw[-] (0,1.08) .. controls (0,1.6648) and (0.6,1.6648) .. (0.6,1.08);
\draw[-] (0,2.18) .. controls (0,1.5952) and (0.6,1.5952) .. (0.6,2.18);
\node[anchor=south] at (0.6,2.18) {$\scriptstyle c$};
\node[anchor=south] at (0,2.18) {$\scriptstyle -c$};
\end{tikzpicture}}

\newcommand{\GnineProofCurl}{%
\begin{tikzpicture}[gnine diagram,draw=GnineCategory]
\draw[-] (1.1,0) -- (1.1,0.65);
\draw[-] (0,0.65) .. controls (0,0.05) and (0.55,0.05) .. (0.55,0.65);
\draw[-] (0,0.65) -- (0,1.2);
\draw[-] (0.55,0.65) -- (1.1,1.2);
\draw[-] (1.1,0.65) -- (0.55,1.2);
\draw[-] (0,1.2) .. controls (0,1.8) and (0.55,1.8) .. (0.55,1.2);
\draw[-] (1.1,1.2) -- (1.1,1.85);
\node[anchor=north] at (1.1,0) {$\scriptstyle q$};
\node[anchor=south] at (1.1,1.85) {$\scriptstyle q$};
\node[anchor=east,text=gray] at (-0.18,0.9) {$\scriptstyle \lambda$};
\node[anchor=west,text=gray] at (1.28,0.9) {$\scriptstyle \mu_q$};
\node[anchor=east] at (-0.06,0.67) {$\scriptstyle -q$};
\end{tikzpicture}}

\newcommand{\GnineProofBraidTwoRaw}{%
\begin{tikzpicture}[gnine diagram,draw=GnineCategory]
\draw[-] (0,0) -- (0,2.65);
\node[anchor=north] at (0,0) {$\scriptstyle p$};
\node[anchor=south] at (0,2.65) {$\scriptstyle p$};
\draw[-] (2,0) -- (2,0.9);
\draw[-] (2,2.05) -- (2,2.65);
\node[anchor=north] at (2,0) {$\scriptstyle -p$};
\node[anchor=south] at (2,2.65) {$\scriptstyle -p$};
\draw[-] (2.6,0) -- (2.6,0.9);
\draw[-] (2.6,2.05) -- (2.6,2.65);
\node[anchor=north] at (2.6,0) {$\scriptstyle p$};
\node[anchor=south] at (2.6,2.65) {$\scriptstyle p$};
\draw[-] (2,0.9) .. controls (2,1.54) and (2.6,1.54) .. (2.6,0.9);
\draw[-] (2,2.05) .. controls (2,1.41) and (2.6,1.41) .. (2.6,2.05);
\node[circle,fill=GnineCategory,text=white,inner sep=1pt] at (0,2.4) {$\scriptscriptstyle \bar w$};
\node[circle,fill=GnineCategory,text=white,inner sep=1pt] at (2.6,2.4) {$\scriptscriptstyle \bar w$};
\node[circle,fill=GnineCategory,text=white,inner sep=1pt] at (2.6,0.25) {$\scriptscriptstyle \bar w$};
\draw[-,fill=GnineCategory!7] (1.04,1.46) circle (.25);
\node[] at (1.04,1.46) {$\scriptstyle w$};
\node[anchor=east] at (.75,1.46) {$\scriptstyle p$};
\node[anchor=north,text=gray] at (1.04,1.12) {$\scriptstyle \lambda$};
\end{tikzpicture}}

\newcommand{\GnineProofBraidTwoFinal}{%
\begin{tikzpicture}[gnine diagram,draw=GnineCategory]
\draw[-] (0,0) -- (0,2.65);
\node[anchor=north] at (0,0) {$\scriptstyle p$};
\node[anchor=south] at (0,2.65) {$\scriptstyle p$};
\draw[-] (0.7,0) -- (0.7,0.9);
\draw[-] (0.7,2.05) -- (0.7,2.65);
\node[anchor=north] at (0.7,0) {$\scriptstyle -p$};
\node[anchor=south] at (0.7,2.65) {$\scriptstyle -p$};
\draw[-] (1.3,0) -- (1.3,0.9);
\draw[-] (1.3,2.05) -- (1.3,2.65);
\node[anchor=north] at (1.3,0) {$\scriptstyle p$};
\node[anchor=south] at (1.3,2.65) {$\scriptstyle p$};
\draw[-] (0.7,0.9) .. controls (0.7,1.54) and (1.3,1.54) .. (1.3,0.9);
\draw[-] (0.7,2.05) .. controls (0.7,1.41) and (1.3,1.41) .. (1.3,2.05);
\node[circle,fill=GnineCategory,text=white,inner sep=1pt] at (0,2.4) {$\scriptscriptstyle \bar w$};
\node[circle,fill=GnineCategory,text=white,inner sep=1pt] at (0.7,2.4) {$\scriptscriptstyle w$};
\node[circle,fill=GnineCategory,text=white,inner sep=1pt] at (0.7,0.25) {$\scriptscriptstyle w$};
\draw[-,fill=GnineCategory!7] (2.45,0.6) circle (.25);
\node[] at (2.45,0.6) {$\scriptstyle w$};
\node[anchor=east] at (2.16,0.6) {$\scriptstyle p$};
\node[anchor=north,text=gray] at (2.45,0.23) {$\scriptstyle \lambda$};
\end{tikzpicture}}

\newcommand{\GnineProofSlideLeft}{%
\begin{tikzpicture}[gnine diagram,draw=GnineCategory]
\draw[-] (1.35,0) -- (1.35,1.4);
\node[anchor=north] at (1.35,0) {$\scriptstyle j$};
\node[anchor=south] at (1.35,1.4) {$\scriptstyle j$};
\draw[-] (0,0.7) circle (.25);
\node[anchor=east] at (-0.3,0.7) {$\scriptstyle -a$};
\node[anchor=west] at (0.3,0.7) {$\scriptstyle (w)$};
\node[anchor=north,text=gray] at (0,0.23) {$\scriptstyle \nu-[\alpha_j]$};
\end{tikzpicture}}

\newcommand{\GnineProofSlideRight}{%
\begin{tikzpicture}[gnine diagram,draw=GnineCategory]
\draw[-] (0,0) -- (0,1.4);
\node[anchor=north] at (0,0) {$\scriptstyle j$};
\node[anchor=south] at (0,1.4) {$\scriptstyle j$};
\draw[-] (1.4,0.7) circle (.25);
\node[anchor=east] at (1.1,0.7) {$\scriptstyle -a$};
\node[anchor=west] at (1.7,0.7) {$\scriptstyle (w)$};
\node[anchor=north,text=gray] at (1.4,0.23) {$\scriptstyle \nu$};
\end{tikzpicture}}

\newcommand{\GnineProofSevenBb}{{\GnineRelSevenBb}}

\newcommand{\GnineProofAdjCapSource}{%
\begin{tikzpicture}[gnine diagram,draw=GnineCategory]
\draw[-] (0,0) -- (0,0.7);
\draw[-] (0.7,0) -- (0.7,0.7);
\draw[-] (0.7,1.3) -- (0.7,2);
\draw[-] (-.2,.7) rectangle (.9,1.3);
\node[] at (0.35,1) {$\scriptstyle f$};
\node[anchor=north] at (0,0) {$\scriptstyle a$};
\node[anchor=north] at (0.7,0) {$\scriptstyle M$};
\node[anchor=south] at (0.7,2) {$\scriptstyle N$};
\end{tikzpicture}}

\newcommand{\GnineProofAdjCapImage}{%
\begin{tikzpicture}[gnine diagram,draw=GnineCategory]
\draw[-] (1.15,0) -- (1.15,0.85);
\draw[-] (0,0.65) .. controls (0,0.05) and (0.55,0.05) .. (0.55,0.65);
\draw[-] (0.55,0.65) -- (0.55,0.85);
\draw[-] (0,0.65) -- (0,2.05);
\draw[-] (.35,.85) rectangle (1.35,1.45);
\node[] at (0.85,1.15) {$\scriptstyle f$};
\draw[-] (1.15,1.45) -- (1.15,2.05);
\node[anchor=north] at (1.15,0) {$\scriptstyle M$};
\node[anchor=south] at (0,2.05) {$\scriptstyle -a$};
\node[anchor=south] at (1.15,2.05) {$\scriptstyle N$};
\node[anchor=west] at (0.55,0.73) {$\scriptstyle a$};
\end{tikzpicture}}

\newcommand{\GnineProofAdjCupSource}{%
\begin{tikzpicture}[gnine diagram,draw=GnineCategory]
\draw[-] (0.7,0) -- (0.7,0.7);
\draw[-] (0,1.3) -- (0,2);
\draw[-] (0.7,1.3) -- (0.7,2);
\draw[-] (-.2,.7) rectangle (.9,1.3);
\node[] at (0.35,1) {$\scriptstyle f$};
\node[anchor=north] at (0.7,0) {$\scriptstyle M$};
\node[anchor=south] at (0,2) {$\scriptstyle a$};
\node[anchor=south] at (0.7,2) {$\scriptstyle N$};
\end{tikzpicture}}

\newcommand{\GnineProofAdjCupImage}{%
\begin{tikzpicture}[gnine diagram,draw=GnineCategory]
\draw[-] (0,0) -- (0,1.4);
\draw[-] (1.15,0) -- (1.15,0.6);
\draw[-] (.35,.6) rectangle (1.35,1.2);
\node[] at (0.85,0.9) {$\scriptstyle f$};
\draw[-] (0.55,1.2) -- (0.55,1.4);
\draw[-] (0,1.4) .. controls (0,2) and (0.55,2) .. (0.55,1.4);
\draw[-] (1.15,1.2) -- (1.15,2.05);
\node[anchor=north] at (0,0) {$\scriptstyle -a$};
\node[anchor=north] at (1.15,0) {$\scriptstyle M$};
\node[anchor=south] at (1.15,2.05) {$\scriptstyle N$};
\node[anchor=west] at (0.55,1.32) {$\scriptstyle a$};
\end{tikzpicture}}

\newcommand{\GnineProofGaugeCross}{%
\begin{tikzpicture}[gnine diagram,draw=GnineCategory]
\draw[-] (0,0) -- (0.6,0.6);
\draw[-] (0.6,0) -- (0,0.6);
\node[anchor=north] at (0,0) {$\scriptstyle i$};
\node[anchor=north] at (0.6,0) {$\scriptstyle j$};
\node[anchor=south] at (0,0.6) {$\scriptstyle j$};
\node[anchor=south] at (0.6,0.6) {$\scriptstyle i$};
\end{tikzpicture}}

\newcommand{\GnineProofGaugeCap}{%
\begin{tikzpicture}[gnine diagram,draw=GnineCategory]
\draw[-] (0,0) .. controls (0,0.6) and (0.6,0.6) .. (0.6,0);
\node[anchor=north] at (0,0) {$\scriptstyle -i$};
\node[anchor=north] at (0.6,0) {$\scriptstyle i$};
\node[anchor=west,text=gray] at (0.82,0.25) {$\scriptstyle \lambda$};
\end{tikzpicture}}

\newcommand{\GnineProofGaugeCup}{%
\begin{tikzpicture}[gnine diagram,draw=GnineCategory]
\draw[-] (0,0.5) .. controls (0,-0.1) and (0.6,-0.1) .. (0.6,0.5);
\node[anchor=south] at (0,0.5) {$\scriptstyle -i$};
\node[anchor=south] at (0.6,0.5) {$\scriptstyle i$};
\node[anchor=west,text=gray] at (0.82,0.25) {$\scriptstyle \lambda$};
\end{tikzpicture}}

\newcommand{\GnineMoreBoundaryBottom}{%
\begin{tikzpicture}[gnine diagram,draw=GnineCategory]
\draw[-] (0,0) -- (0,0.65);
\draw[-] (0,1.05) -- (0,1.75);
\draw[-] (0.65,0) -- (0.65,0.65);
\draw[-] (0.65,1.05) -- (0.65,1.75);
\draw[-] (-0.18,0.65) rectangle (0.83,1.05);
\node[] at (0.325,0.85) {$\scriptstyle f$};
\node[anchor=north] at (0.325,-0.04) {$\scriptstyle M$};
\node[anchor=south] at (0.325,1.79) {$\scriptstyle N$};
\node[] at (0.325,0.3) {$\scriptstyle \cdots$};
\node[] at (0.325,1.43) {$\scriptstyle \cdots$};
\draw[-] (1.25,0.08) rectangle (1.75,0.43);
\node[] at (1.5,0.255) {$\scriptstyle v$};
\node[anchor=west,text=gray] at (1.95,0.85) {$\scriptstyle \kappa$};
\end{tikzpicture}}

\newcommand{\GnineMoreBoundaryTop}{%
\begin{tikzpicture}[gnine diagram,draw=GnineCategory]
\draw[-] (0,0) -- (0,0.65);
\draw[-] (0,1.05) -- (0,1.75);
\draw[-] (0.65,0) -- (0.65,0.65);
\draw[-] (0.65,1.05) -- (0.65,1.75);
\draw[-] (-0.18,0.65) rectangle (0.83,1.05);
\node[] at (0.325,0.85) {$\scriptstyle f$};
\node[anchor=north] at (0.325,-0.04) {$\scriptstyle M$};
\node[anchor=south] at (0.325,1.79) {$\scriptstyle N$};
\node[] at (0.325,0.3) {$\scriptstyle \cdots$};
\node[] at (0.325,1.43) {$\scriptstyle \cdots$};
\draw[-] (1.25,1.27) rectangle (1.75,1.62);
\node[] at (1.5,1.445) {$\scriptstyle v$};
\node[anchor=west,text=gray] at (1.95,0.85) {$\scriptstyle \kappa$};
\end{tikzpicture}}

\newcommand{\GnineMoreCupPitchLeft}{%
\begin{tikzpicture}[gnine diagram,draw=GnineCategory]
\draw[-] (0,0.65) .. controls (0,0.22) and (0.65,0.22) .. (0.65,0.65);
\draw[-] (1.3,0) -- (1.3,0.65);
\draw[-] (0,0.65) -- (0,1.3);
\draw[-] (0.65,0.65) -- (1.3,1.3);
\draw[-] (1.3,0.65) -- (0.65,1.3);
\node[anchor=north] at (1.3,-0.04) {$\scriptstyle j$};
\node[anchor=east,text=gray] at (0,0.05) {$\scriptscriptstyle \lambda-[\alpha_j]$};
\node[anchor=east] at (0.65,0.65) {$\scriptstyle -i$};
\draw[-] (0,1.3) -- (0,1.45);
\node[anchor=south] at (0,1.49) {$\scriptstyle i$};
\draw[-] (0.65,1.3) -- (0.65,1.45);
\node[anchor=south] at (0.65,1.49) {$\scriptstyle j$};
\draw[-] (1.3,1.3) -- (1.3,1.45);
\node[anchor=south] at (1.3,1.49) {$\scriptstyle -i$};
\node[anchor=west,text=gray] at (1.6,0.35) {$\scriptstyle \lambda$};
\end{tikzpicture}}

\newcommand{\GnineMoreCupPitchRight}{%
\begin{tikzpicture}[gnine diagram,draw=GnineCategory]
\draw[-] (0,0) -- (0,0.65);
\draw[-] (0.65,0.65) .. controls (0.65,0.22) and (1.3,0.22) .. (1.3,0.65);
\draw[-] (0,0.65) -- (0.65,1.3);
\draw[-] (0.65,0.65) -- (0,1.3);
\draw[-] (1.3,0.65) -- (1.3,1.3);
\node[anchor=north] at (0,-0.04) {$\scriptstyle j$};
\node[anchor=west] at (0.65,0.65) {$\scriptstyle i$};
\draw[-] (0,1.3) -- (0,1.45);
\node[anchor=south] at (0,1.49) {$\scriptstyle i$};
\draw[-] (0.65,1.3) -- (0.65,1.45);
\node[anchor=south] at (0.65,1.49) {$\scriptstyle j$};
\draw[-] (1.3,1.3) -- (1.3,1.45);
\node[anchor=south] at (1.3,1.49) {$\scriptstyle -i$};
\node[anchor=west,text=gray] at (1.6,0.35) {$\scriptstyle \lambda$};
\end{tikzpicture}}

\newcommand{\GnineMoreHookOneExpanded}{%
\begin{tikzpicture}[gnine diagram,draw=GnineCategory]
\draw[-] (0,0) .. controls (0,0.43) and (0.6,0.43) .. (0.6,0);
\draw[-] (0,0.85) .. controls (0,0.42) and (0.6,0.42) .. (0.6,0.85);
\draw[-] (1.2,0) -- (1.2,0.85);
\draw[-] (0.6,0.85) .. controls (0.6,1.28) and (1.2,1.28) .. (1.2,0.85);
\draw[-] (0.6,1.8) .. controls (0.6,1.37) and (1.2,1.37) .. (1.2,1.8);
\draw[-] (0,0.85) -- (0,1.8);
\node[anchor=east,text=gray] at (-0.15,0.22) {$\scriptscriptstyle \lambda-[\alpha_k]$};
\node[anchor=north] at (0,-0.04) {$\scriptstyle i$};
\node[anchor=north] at (0.6,-0.04) {$\scriptstyle -i$};
\node[anchor=north] at (1.2,-0.04) {$\scriptstyle k$};
\node[anchor=south] at (0,1.84) {$\scriptstyle k$};
\node[anchor=south] at (0.6,1.84) {$\scriptstyle -i$};
\node[anchor=south] at (1.2,1.84) {$\scriptstyle i$};
\node[anchor=west] at (0.04,0.85) {$\scriptscriptstyle k$};
\node[anchor=west] at (0.64,0.85) {$\scriptscriptstyle -k$};
\node[anchor=west] at (1.24,0.85) {$\scriptscriptstyle k$};
\node[anchor=west,text=gray] at (1.48,0.65) {$\scriptstyle \lambda$};
\end{tikzpicture}}

\newcommand{\GnineMoreHookOneReduced}{%
\begin{tikzpicture}[gnine diagram,draw=GnineCategory]
\draw[-] (0,0) .. controls (0,0.43) and (0.6,0.43) .. (0.6,0);
\draw[-] (1.2,0) .. controls (1.2,0.65) and (0,1.05) .. (0,1.8);
\draw[-] (0.6,1.8) .. controls (0.6,1.37) and (1.2,1.37) .. (1.2,1.8);
\node[anchor=east,text=gray] at (-0.15,0.22) {$\scriptscriptstyle \lambda-[\alpha_k]$};
\node[anchor=north] at (0,-0.04) {$\scriptstyle i$};
\node[anchor=north] at (0.6,-0.04) {$\scriptstyle -i$};
\node[anchor=north] at (1.2,-0.04) {$\scriptstyle k$};
\node[anchor=south] at (0,1.84) {$\scriptstyle k$};
\node[anchor=south] at (0.6,1.84) {$\scriptstyle -i$};
\node[anchor=south] at (1.2,1.84) {$\scriptstyle i$};
\node[anchor=west,text=gray] at (1.48,0.65) {$\scriptstyle \lambda$};
\end{tikzpicture}}

\newcommand{\GnineMoreHookTwoExpanded}{%
\begin{tikzpicture}[gnine diagram,draw=GnineCategory]
\draw[-] (0.6,0) .. controls (0.6,0.43) and (1.2,0.43) .. (1.2,0);
\draw[-] (0.6,0.85) .. controls (0.6,0.42) and (1.2,0.42) .. (1.2,0.85);
\draw[-] (0,0) -- (0,0.85);
\draw[-] (0,0.85) .. controls (0,1.28) and (0.6,1.28) .. (0.6,0.85);
\draw[-] (0,1.8) .. controls (0,1.37) and (0.6,1.37) .. (0.6,1.8);
\draw[-] (1.2,0.85) -- (1.2,1.8);
\node[anchor=east,text=gray] at (-0.15,1.58) {$\scriptscriptstyle \lambda-[\alpha_i]$};
\node[anchor=north] at (0,-0.04) {$\scriptstyle i$};
\node[anchor=north] at (0.6,-0.04) {$\scriptstyle -k$};
\node[anchor=north] at (1.2,-0.04) {$\scriptstyle k$};
\node[anchor=south] at (0,1.84) {$\scriptstyle k$};
\node[anchor=south] at (0.6,1.84) {$\scriptstyle -k$};
\node[anchor=south] at (1.2,1.84) {$\scriptstyle i$};
\node[anchor=west] at (0.04,0.85) {$\scriptscriptstyle i$};
\node[anchor=west] at (0.64,0.85) {$\scriptscriptstyle -i$};
\node[anchor=west] at (1.24,0.85) {$\scriptscriptstyle i$};
\node[anchor=west,text=gray] at (1.48,0.65) {$\scriptstyle \lambda$};
\end{tikzpicture}}

\newcommand{\GnineMoreHookTwoReduced}{%
\begin{tikzpicture}[gnine diagram,draw=GnineCategory]
\draw[-] (0.6,0) .. controls (0.6,0.43) and (1.2,0.43) .. (1.2,0);
\draw[-] (0,0) .. controls (0,0.65) and (1.2,1.05) .. (1.2,1.8);
\draw[-] (0,1.8) .. controls (0,1.37) and (0.6,1.37) .. (0.6,1.8);
\node[anchor=east,text=gray] at (-0.15,1.58) {$\scriptscriptstyle \lambda-[\alpha_i]$};
\node[anchor=north] at (0,-0.04) {$\scriptstyle i$};
\node[anchor=north] at (0.6,-0.04) {$\scriptstyle -k$};
\node[anchor=north] at (1.2,-0.04) {$\scriptstyle k$};
\node[anchor=south] at (0,1.84) {$\scriptstyle k$};
\node[anchor=south] at (0.6,1.84) {$\scriptstyle -k$};
\node[anchor=south] at (1.2,1.84) {$\scriptstyle i$};
\node[anchor=west,text=gray] at (1.48,0.65) {$\scriptstyle \lambda$};
\end{tikzpicture}}

\newcommand{\GnineMoreBubbleTermOne}{%
\begin{tikzpicture}[gnine diagram,draw=GnineCategory]
\draw[-] (0,0) .. controls (0,0.43) and (0.6,0.43) .. (0.6,0);
\draw[-] (0,1.4) .. controls (0,0.97) and (0.6,0.97) .. (0.6,1.4);
\draw[-] (2.05,0) -- (2.05,1.4);
\draw[-,fill=GnineCategory!7] (1.35,0.7) circle (.22);
\node[] at (1.35,0.7) {$\scriptstyle w$};
\node[anchor=east] at (1.1,0.7) {$\scriptstyle -p$};
\node[anchor=north,text=gray] at (1.35,0.36) {$\scriptscriptstyle \lambda-[\alpha_p]$};
\node[anchor=west,text=gray] at (2.28,0.7) {$\scriptstyle \lambda$};
\node[anchor=north] at (0,-0.04) {$\scriptstyle p$};
\node[anchor=south] at (0,1.44) {$\scriptstyle p$};
\node[anchor=north] at (0.6,-0.04) {$\scriptstyle -p$};
\node[anchor=south] at (0.6,1.44) {$\scriptstyle -p$};
\node[anchor=north] at (2.05,-0.04) {$\scriptstyle p$};
\node[anchor=south] at (2.05,1.44) {$\scriptstyle p$};
\end{tikzpicture}}

\newcommand{\GnineMoreBubbleTermTwo}{%
\begin{tikzpicture}[gnine diagram,draw=GnineCategory]
\draw[-] (0,0) -- (0,1.4);
\draw[-] (0.65,0) .. controls (0.65,0.43) and (1.25,0.43) .. (1.25,0);
\draw[-] (0.65,1.4) .. controls (0.65,0.97) and (1.25,0.97) .. (1.25,1.4);
\draw[-,fill=GnineCategory!7] (2,0.7) circle (.22);
\node[] at (2,0.7) {$\scriptstyle w$};
\node[anchor=east] at (1.75,0.7) {$\scriptstyle p$};
\node[anchor=north,text=gray] at (2,0.36) {$\scriptscriptstyle \lambda$};
\node[anchor=north] at (0,-0.04) {$\scriptstyle p$};
\node[anchor=south] at (0,1.44) {$\scriptstyle p$};
\node[anchor=north] at (0.65,-0.04) {$\scriptstyle -p$};
\node[anchor=south] at (0.65,1.44) {$\scriptstyle -p$};
\node[anchor=north] at (1.25,-0.04) {$\scriptstyle p$};
\node[anchor=south] at (1.25,1.44) {$\scriptstyle p$};
\end{tikzpicture}}

\newcommand{\GnineSeriesBubble}[4]{%
\begin{tikzpicture}[gnine diagram,draw=#1]
\draw[-] (0,0) circle (.25);
\node[anchor=east] at (-.3,0) {$\scriptstyle #2$};
\node[anchor=west] at (.3,0) {$\scriptstyle (#3)$};
\node[anchor=north,text=gray] at (0,-.43) {$\scriptstyle #4$};
\end{tikzpicture}}

\newcommand{\GnineSeriesStepLeft}[4]{%
\begin{tikzpicture}[gnine diagram,draw=#1]
\draw[-] (1.65,0) -- (1.65,1.85);
\node[anchor=north] at (1.65,-.04) {$\scriptstyle #3$};
\node[anchor=south] at (1.65,1.89) {$\scriptstyle #3$};
\draw[-] (0,.92) circle (.25);
\node[anchor=east] at (-.3,.92) {$\scriptstyle #2$};
\node[anchor=west] at (.3,.92) {$\scriptstyle (w)$};
\node[anchor=north,text=gray] at (0,.49) {$\scriptstyle #4$};
\end{tikzpicture}}

\newcommand{\GnineSeriesPlainRight}[4]{%
\begin{tikzpicture}[gnine diagram,draw=#1]
\draw[-] (0,0) -- (0,1.85);
\node[anchor=north] at (0,-.04) {$\scriptstyle #3$};
\node[anchor=south] at (0,1.89) {$\scriptstyle #3$};
\draw[-] (1.4,.92) circle (.25);
\node[anchor=east] at (1.1,.92) {$\scriptstyle #2$};
\node[anchor=west] at (1.7,.92) {$\scriptstyle (w)$};
\node[anchor=north,text=gray] at (1.4,.49) {$\scriptstyle #4$};
\end{tikzpicture}}

\newcommand{\GnineFinalInverseCapSource}{%
\begin{tikzpicture}[gnine diagram,draw=GnineCategory,x=.82cm,y=.78cm]
\draw[-] (0.7,0) -- (0.7,0.7);
\fill[white] (-0.2,0.7) rectangle (0.9,1.3);
\draw[-] (-0.2,0.7) rectangle (0.9,1.3);
\node[] at (0.35,1) {$\scriptstyle g$};
\draw[-] (0.7,1.3) -- (0.7,2);
\draw[-] (0,1.3) -- (0,2);
\node[anchor=north] at (0.7,0) {$\scriptstyle M$};
\node[anchor=south] at (0.7,2) {$\scriptstyle N$};
\node[anchor=south] at (0,2) {$\scriptstyle -a$};
\end{tikzpicture}}

\newcommand{\GnineFinalInverseCupSource}{%
\begin{tikzpicture}[gnine diagram,draw=GnineCategory,x=.82cm,y=.78cm]
\draw[-] (0,0) -- (0,0.7);
\draw[-] (0.7,0) -- (0.7,0.7);
\fill[white] (-0.2,0.7) rectangle (0.9,1.3);
\draw[-] (-0.2,0.7) rectangle (0.9,1.3);
\node[] at (0.35,1) {$\scriptstyle g$};
\draw[-] (0.7,1.3) -- (0.7,2);
\node[anchor=north] at (0.7,0) {$\scriptstyle M$};
\node[anchor=south] at (0.7,2) {$\scriptstyle N$};
\node[anchor=north] at (0,0) {$\scriptstyle -a$};
\end{tikzpicture}}

\newcommand{\GnineFinalInverseCapImage}{%
\begin{tikzpicture}[gnine diagram,draw=GnineCategory,x=.82cm,y=.78cm]
\draw[-] (0,0) -- (0,1.5);
\draw[-] (1.15,0) -- (1.15,0.65);
\fill[white] (0.35,0.65) rectangle (1.35,1.25);
\draw[-] (0.35,0.65) rectangle (1.35,1.25);
\node[] at (0.85,0.95) {$\scriptstyle g$};
\draw[-] (0.55,1.25) -- (0.55,1.5);
\draw[-] (1.15,1.25) -- (1.15,2.2);
\draw[-] (0,1.5) .. controls (0,2.13) and (0.55,2.13) .. (0.55,1.5);
\node[anchor=north] at (0,0) {$\scriptstyle a$};
\node[anchor=north] at (1.15,0) {$\scriptstyle M$};
\node[anchor=south] at (1.15,2.2) {$\scriptstyle N$};
\node[anchor=west] at (0.55,1.4) {$\scriptstyle -a$};
\end{tikzpicture}}

\newcommand{\GnineFinalInverseCupImage}{%
\begin{tikzpicture}[gnine diagram,draw=GnineCategory,x=.82cm,y=.78cm]
\draw[-] (1.15,0) -- (1.15,0.9);
\draw[-] (0,0.65) -- (0,2.2);
\draw[-] (0,0.65) .. controls (0,0.05) and (0.55,0.05) .. (0.55,0.65);
\draw[-] (0.55,0.65) -- (0.55,0.9);
\fill[white] (0.35,0.9) rectangle (1.35,1.5);
\draw[-] (0.35,0.9) rectangle (1.35,1.5);
\node[] at (0.85,1.2) {$\scriptstyle g$};
\draw[-] (1.15,1.5) -- (1.15,2.2);
\node[anchor=north] at (1.15,0) {$\scriptstyle M$};
\node[anchor=south] at (0,2.2) {$\scriptstyle a$};
\node[anchor=south] at (1.15,2.2) {$\scriptstyle N$};
\node[anchor=west] at (0.55,0.77) {$\scriptstyle -a$};
\end{tikzpicture}}

\newcommand{\Gcatpic}[1]{{\colorlet{GnineAlgebra}{GnineCategory}#1}}
\tikzset{Gproof blue/.style={gnine diagram,draw=GnineAlgebra,x=1.03cm,y=.78cm},
         Gproof four/.style={gnine diagram,draw=GnineAlgebra,x=1.06cm,y=.69cm}}
\tikzset{four strands/.style={gnine diagram,draw=GnineAlgebra,
  line cap=round,line join=round, x=1cm, y=.94cm},
  four box/.style={draw=GnineAlgebra,fill=white,minimum height=11.4pt,
    inner xsep=4pt,inner ysep=1.6pt,text=black,font=\small}}
\newcommand{\fourBundle}[3]{%
 \draw (#1,#2)--(#1,#3);}
\newcommand{\fourEnds}[1]{%
 \fourBundle{#1}{-.25}{.19}
 \fourBundle{#1}{4.31}{4.75}
 \node[anchor=north] at (#1,-.25) {$\scriptstyle\ii^\ft$};
 \node[anchor=south] at (#1,4.75) {$\scriptstyle\ii^\s$};}
\newcommand{\GclosingStep}[1]{%
 \begin{tikzpicture}[four strands,draw=GnineCategory,x=.98cm,y=.79cm]
  \draw (0,0)\GnineBottom{-v} -- (0,.06)
    .. controls (0,.55) and (.68,.55) .. (.68,.06)--(.68,0)\GnineBottom{v};
  \ifnum#1=0\relax
    \draw (0,1.63)\GnineTop{u}--(0,.94)
      .. controls (0,.39) and (.68,.39) .. (.68,.94)
      .. controls (.68,1.60) and (1.36,1.60) .. (1.36,.94)
      --(1.36,0)\GnineBottom{u};
    \node[anchor=west] at (.72,.92) {$\scriptstyle-u$};
  \else
    \draw (1.36,0)\GnineBottom{u}--(1.36,1.63)\GnineTop{u};
  \fi
 \end{tikzpicture}}
\newcommand{\GclosingPrefix}[5]{%
 \draw (1,0)--(1,1.95);
 \draw (3,0)--(3,1.66);
 \node at (0,-.20) {$\scriptstyle\ii^{#1}$};
 \node at (1,-.20) {$\scriptstyle-#2$};
 \node at (3,-.20) {$\scriptstyle\ii^{#3}$};
 \draw[fill=white] (1.68,.31) rectangle (4.32,.80);
 \node at (3,.555) {$#4$};
 \draw[fill=white] (1.68,1.17) rectangle (4.32,1.66);
 \node at (3,1.415) {$#5$};
 \draw (1,1.95) .. controls (1,2.46) and (2,2.46) .. (2,1.95)--(2,1.66);
 \node[anchor=west] at (2.05,1.93) {$\scriptstyle #2$};}
\newcommand{\GclosingRoute}[2]{%
 \draw (1,4.40)--(1,2.82)
   .. controls (1,2.30) and (2,2.30) .. (2,2.82)
   .. controls (2,3.33) and (3,3.33) .. (3,2.82)--(3,1.66);
 \draw (2,4.40)--(2,3.69)
   .. controls (2,3.18) and (3,3.18) .. (3,3.69)
   --(3,3.93) .. controls (3,4.42) and (4,4.42) .. (4,3.93)--(4,1.66);
 \node[anchor=west] at (3.04,1.93) {$\scriptstyle #1$};
 \node[anchor=west] at (4.04,1.93) {$\scriptstyle #2$};
 \node[anchor=west] at (2.03,2.78) {$\scriptstyle-#1$};
 \node[anchor=east] at (.95,3.14) {$\scriptstyle #1$};
 \node[anchor=east] at (1.95,3.63) {$\scriptstyle #2$};
 \node[anchor=east] at (2.95,3.82) {$\scriptstyle-#2$};
 \node[anchor=west] at (4.04,3.82) {$\scriptstyle #2$};
 \node[anchor=west] at (4.47,2.40) {$\scriptstyle\eps_3$};
 \node[anchor=west] at (4.47,3.25) {$\scriptstyle\eps_2$};}
\newcommand{\fourFreePath}{%
 \begin{tikzpicture}[four strands,y=.89cm]
  \draw (0,0)--(0,8.80);
  \GclosingPrefix{\upsilon}{z}{U}{P_U}{D_\zeta^*}
  \GclosingRoute{a_2}{p}
  \begin{scope}[shift={(0,8.80)},yscale=-1]
   \GclosingPrefix{\xi}{c}{T}{P_T^*}{D_\gamma}
   \GclosingRoute{b_2}{q}
  \end{scope}
  \draw[fill=white] (-.28,3.78) rectangle (2.28,4.27);
  \node at (1,4.025) {$w$};
  \node[anchor=west] at (4.47,4.40) {$\scriptstyle\eps_{q,p}$};
 \end{tikzpicture}}
\newcommand{\GclosingRemoval}[3]{%
 \draw (0,0)--(0,2.84) (4,1.66)--(4,2.84);
 \node at (1.50,2.56) {$\scriptstyle #1$};
 \node[anchor=east] at (3.90,2.18) {$\scriptstyle\ii^{#2}$};
 \draw[fill=white] (-.28,2.84)--(4.28,2.84)--(2.98,3.65)--(1.02,3.65)--cycle;
 \node at (2,3.245) {$#3$};
 \draw (2,3.65)--(2,4.40);
 \node[anchor=west] at (2.10,3.89) {$\scriptstyle\ii^\lambda$};}
\newcommand{\fourFirstRemoval}{%
 \begin{tikzpicture}[four strands,y=.89cm]
  \GclosingPrefix{\upsilon}{z}{U}{P_U}{D_\zeta^*}
  \GclosingRemoval{c_z}{\ft_j}{C_{\widehat\ft}}
  \begin{scope}[shift={(0,8.80)},yscale=-1]
   \GclosingPrefix{\xi}{c}{T}{P_T^*}{D_\gamma}
   \GclosingRemoval{c_c^*}{\s_i}{C_{\widehat\s}^*}
  \end{scope}
  \draw[fill=white] (1.02,4.15) rectangle (2.98,4.65);
  \node at (2,4.40) {$m_\lambda$};
 \end{tikzpicture}}
\newcommand{\GclosingTableauHalf}[2]{%
 \draw (0,0)--(0,.78) (0,3.39)--(0,4.40);
 \node at (0,-.20) {$\scriptstyle\ii^{#1}$};
 \node[anchor=west] at (.10,3.80) {$\scriptstyle\ii^\lambda$};
 \draw[fill=white] (-1.49,.78)--(1.49,.78)--(.86,3.39)--(-.86,3.39)--cycle;
 \node at (0,2.085) {$#2$};}
\newcommand{\GclosingTableau}{%
 \begin{tikzpicture}[four strands,y=.89cm]
  \GclosingTableauHalf{\ft}{C_\ft}
  \begin{scope}[shift={(0,8.80)},yscale=-1]
   \GclosingTableauHalf{\s}{C_\s^*}
  \end{scope}
  \draw[fill=white] (-.86,4.15) rectangle (.86,4.65);
  \node at (0,4.40) {$m_\lambda$};
 \end{tikzpicture}}

\newcommand{\fourAuxiliary}{%
\begin{tikzpicture}[four strands]
 \fourEnds{1.25}
 \fourBundle{1.25}{1.09}{2.11}
 \fourBundle{1.25}{2.39}{3.41}
 \node[anchor=west] at (1.36,1.60) {$\scriptstyle\ii^\lambda$};
 \node[anchor=west] at (1.36,2.90) {$\scriptstyle\ii^\lambda$};
 \node[four box,minimum width=1.66cm] at (1.25,2.25) {$m_\lambda$};
 \draw[fill=white] (0,.07)--(2.5,.07)--(1.99,1.16)--(.51,1.16)--cycle;
 \draw[fill=white] (0,4.43)--(2.5,4.43)--(1.99,3.34)--(.51,3.34)--cycle;
 \node at (1.25,.60) {$C_\ft$};
 \node at (1.25,3.90) {$C_\s^*$};
\end{tikzpicture}}

\newcommand{\fourAdd}[2]{%
\begin{tikzpicture}[four strands]
 \fourBundle{2.44}{0}{.50}
 \node[anchor=north] at (2.44,0) {$\scriptstyle#1$};
 \draw (.40,0)\GnineBottom{a}--(.40,2.22);
 \fourBundle{2.44}{1.07}{2.25}
 \node[anchor=west] at (2.54,1.67) {$\scriptstyle\ii^\mu$};
 \node[four box,minimum width=2.35cm,minimum height=.68cm] at (2.44,.80) {$#2$};
 \fourBundle{1.88}{2.71}{3.25}
 \node[anchor=south] at (1.88,3.25) {$\scriptstyle\ii^\lambda$};
 \node[four box,minimum width=3.75cm,minimum height=.62cm] at (1.88,2.47) {$P_\alpha$};
\end{tikzpicture}}
\newcommand{\fourRemove}{%
\begin{tikzpicture}[four strands]
 \fourBundle{2.44}{0}{.50}
 \node[anchor=north] at (2.44,0) {$\scriptstyle\ii^{\s'}$};
 \draw (.40,0)\GnineBottom{-a}--(.40,2.53)
  .. controls (.40,3.25) and (1.65,3.25) .. (1.65,2.53)--(1.65,2.03);
 \node[anchor=west] at (.47,2.43) {$\scriptstyle -a$};
 \node[anchor=east] at (1.57,2.43) {$\scriptstyle a$};
 \node at (1.02,3.33) {$\scriptstyle c_a$};
 \fourBundle{3.14}{2.03}{3.25}
 \node[anchor=south] at (3.14,3.25) {$\scriptstyle\ii^\lambda$};
 \fourBundle{2.44}{1.00}{1.69}
 \node[anchor=west] at (2.54,1.39) {$\scriptstyle\ii^\mu$};
 \node[four box,minimum width=2.35cm,minimum height=.68cm] at (2.44,.80) {$C_{\s'}$};
 \node[four box,minimum width=2.35cm,minimum height=.58cm] at (2.44,1.85) {$D_\alpha^*$};
\end{tikzpicture}}

\newcommand{\fourE}[2]{%
 \begin{scope}[shift={({#1},{#2})}]
  \draw (0,0)--(0,.135).. controls (0,.53) and (1,.53)..(1,.135)--(1,0);
  \draw (0,1)--(0,.865).. controls (0,.47) and (1,.47)..(1,.865)--(1,1);
 \end{scope}}

\newcommand{\fourPathBox}[3]{%
 \fourBundle{0}{0}{1.38}
 \node[anchor=north] at (0,0) {$\scriptstyle #2$};
 \node[anchor=south] at (0,1.38) {$\scriptstyle #3$};
 \node[four box,minimum width=1.05cm] at (0,.69) {$#1$};}
\newcommand{\fourAppended}{%
 \begin{tikzpicture}[four strands]
  \fourBundle{-1.05}{0}{1.38}
  \node[anchor=north] at (-1.05,0) {$\scriptstyle J$};
  \node[anchor=south] at (-1.05,1.38) {$\scriptstyle J$};
  \fourPathBox{v}{\nu}{\omega}
 \end{tikzpicture}}
\newcommand{\fourPrepended}{%
 \begin{tikzpicture}[four strands]
  \fourPathBox{v}{\nu}{\omega}
  \draw (1.02,0)\GnineBottom{-p} -- (1.02,1.38)\GnineTop{-p};
  \draw (1.70,0)\GnineBottom{p} -- (1.70,1.38)\GnineTop{p};
 \end{tikzpicture}}
\newcommand{\fourReflection}{%
 \begin{tikzpicture}[four strands]
  \fourPathBox{v^*}{\omega}{\nu}
 \end{tikzpicture}}
\newcommand{\fourMonomial}{%
 \begin{tikzpicture}[four strands]
  \foreach \x/\y/\j in {0/.25/m,1.91/.68/2,3.28/1.11/1}{
   \draw (\x,0)\GnineBottom{i^\lambda_{\j}} --
       (\x,1.36)\GnineTop{i^\lambda_{\j}};
   \fill[GnineAlgebra] (\x,\y) circle[radius=1.32pt];
   \node[anchor=west] at (\x+.065,\y) {$\scriptstyle h(\beta_{\j})$};}
  \node at (1.28,.67) {$\cdots$};
 \end{tikzpicture}}
\newcommand{\fourFormal}[1]{%
 \begin{tikzpicture}[four strands]
  \fourBundle{1.85}{0}{1.03}
  \node[anchor=north] at (1.85,0) {$\scriptstyle\eta$};
  \node[anchor=south] at (1.85,1.03) {$\scriptstyle\eta$};
  \ifnum#1=0\relax
   \draw (0,0)\GnineBottom{-a}--(0,.31)
      ..controls (0,1.00) and (.98,1.00)..(.98,.31)--(.98,0)\GnineBottom{a};
  \else
   \draw (0,1.03)\GnineTop{-a}--(0,.72)
      ..controls (0,.03) and (.98,.03)..(.98,.72)--(.98,1.03)\GnineTop{a};
  \fi
 \end{tikzpicture}}
\newcommand{\fourRoute}[2]{%
 \begin{tikzpicture}[four strands,x=.80cm,y=1.15cm]
  \ifnum#1=0\relax
   \begin{scope}
  \else
   \begin{scope}[shift={(0,2)},yscale=-1]
  \fi
    \fourE{0}{0}
    \draw (2,0)--(2,1) (3,0)--(3,2) (0,1)--(0,2);
    \fourE{1}{1}
    \node[anchor=west] at (1.09,1) {$\scriptstyle -b$};
  \end{scope}
  \ifnum#1=0\relax
   \foreach \x/\lab in {0/-#2,1/#2,2/b,3/a}
      \node[anchor=north] at (\x,0) {$\scriptstyle\lab$};
   \foreach \x/\lab in {0/b,1/a,2/-a,3/a}
      \node[anchor=south] at (\x,2) {$\scriptstyle\lab$};
   \node[anchor=west] at (3.28,.5) {$\scriptstyle \eps_3$};
   \node[anchor=west] at (3.28,1.5) {$\scriptstyle \eps_2$};
  \else
   \foreach \x/\lab in {0/-#2,1/#2,2/b,3/a}
      \node[anchor=south] at (\x,2) {$\scriptstyle\lab$};
   \foreach \x/\lab in {0/b,1/a,2/-a,3/a}
      \node[anchor=north] at (\x,0) {$\scriptstyle\lab$};
   \node[anchor=west] at (3.28,.5) {$\scriptstyle \eps_2$};
   \node[anchor=west] at (3.28,1.5) {$\scriptstyle \eps_3$};
  \fi
 \end{tikzpicture}}
\newcommand{\fourBoundaryPair}{%
 \begin{tikzpicture}[four strands,x=.86cm,y=2.30cm]
  \fourBundle{0}{0}{1}
  \node[anchor=north] at (0,0) {$\scriptstyle v$};
  \node[anchor=south] at (0,1) {$\scriptstyle v$};
  \fourE{1}{0}
  \node[anchor=north] at (1,0) {$\scriptstyle-p$};
  \node[anchor=north] at (2,0) {$\scriptstyle p$};
  \node[anchor=south] at (1,1) {$\scriptstyle-q$};
  \node[anchor=south] at (2,1) {$\scriptstyle q$};
 \end{tikzpicture}}

\newcommand{\GpitchMiddle}{%
\begin{tikzpicture}[Grel diagram,draw=GnineCategory]
 \draw (0,0) \GnineBottom{-a} -- (.6,.60)
   .. controls (.60,1.13) and (1.20,1.13) .. (1.20,.60)
   -- (1.20,0) \GnineBottom{a};
 \draw (.60,0) \GnineBottom{b} -- (0,.60)
   .. controls (0,1.20) and (1.20,1.18) .. (1.20,1.97) \GnineTop{b};
 \draw (0,1.97) \GnineTop{-c} .. controls (0,1.52) and (.60,1.52) .. (.60,1.97) \GnineTop{c};
\end{tikzpicture}}

\newcommand{\GnineProofDecoratedA}{%
\begin{tikzpicture}[Gproof blue]
\node[anchor=north] at (1,0) {$\scriptstyle p$};
\node[anchor=north] at (0.5,0) {$\scriptstyle -p$};
\node[anchor=north] at (0,0) {$\scriptstyle h$};
\draw[-] (0.5,0) .. controls (0.5,0.44) and (1,0.44) .. (1,0);
\draw[-] (0.5,0.85) .. controls (0.5,0.41) and (1,0.41) .. (1,0.85);
\draw[-] (0,0) -- (0,0.85);
\draw[-] (1,0.85) -- (1,1.19);
\draw[-] (0.5,0.85) -- (0.5,1.19);
\draw[-] (0,0.85) -- (0,1.19);
\fill[GnineAlgebra] (1,1.02) circle (1.05pt);
\node[anchor=west] at (1.065,1.02) {$\scriptstyle d$};
\fill[GnineAlgebra] (0.5,1.02) circle (1.05pt);
\node[anchor=east] at (0.435,1.02) {$\scriptstyle e$};
\fill[GnineAlgebra] (0,1.02) circle (1.05pt);
\node[anchor=east] at (-0.065,1.02) {$\scriptstyle f$};
\draw[-] (0,1.19) .. controls (0,1.63) and (0.5,1.63) .. (0.5,1.19);
\draw[-] (0,2.04) .. controls (0,1.6) and (0.5,1.6) .. (0.5,2.04);
\draw[-] (1,1.19) -- (1,2.04);
\draw[-] (1,2.04) -- (1,2.38);
\draw[-] (0.5,2.04) -- (0.5,2.38);
\draw[-] (0,2.04) -- (0,2.38);
\fill[GnineAlgebra] (1,2.21) circle (1.05pt);
\node[anchor=west] at (1.065,2.21) {$\scriptstyle a$};
\fill[GnineAlgebra] (0.5,2.21) circle (1.05pt);
\node[anchor=east] at (0.435,2.21) {$\scriptstyle b$};
\fill[GnineAlgebra] (0,2.21) circle (1.05pt);
\node[anchor=east] at (-0.065,2.21) {$\scriptstyle c$};
\draw[-] (0.5,2.38) .. controls (0.5,2.82) and (1,2.82) .. (1,2.38);
\draw[-] (0.5,3.23) .. controls (0.5,2.79) and (1,2.79) .. (1,3.23);
\draw[-] (0,2.38) -- (0,3.23);
\node[anchor=south] at (1,3.23) {$\scriptstyle q$};
\node[anchor=south] at (0.5,3.23) {$\scriptstyle -q$};
\node[anchor=south] at (0,3.23) {$\scriptstyle h$};
\end{tikzpicture}}
\newcommand{\GnineProofDecoratedB}{%
\begin{tikzpicture}[Gproof blue]
\node[anchor=north] at (1,0) {$\scriptstyle p$};
\node[anchor=north] at (0.5,0) {$\scriptstyle -p$};
\node[anchor=north] at (0,0) {$\scriptstyle h$};
\draw[-] (0.5,0) .. controls (0.5,0.44) and (1,0.44) .. (1,0);
\draw[-] (0.5,0.85) .. controls (0.5,0.41) and (1,0.41) .. (1,0.85);
\draw[-] (0,0) -- (0,0.85);
\draw[-] (0,0.85) .. controls (0,1.29) and (0.5,1.29) .. (0.5,0.85);
\draw[-] (0,1.7) .. controls (0,1.26) and (0.5,1.26) .. (0.5,1.7);
\draw[-] (1,0.85) -- (1,1.7);
\draw[-] (1,1.7) -- (1,2.04);
\draw[-] (0.5,1.7) -- (0.5,2.04);
\draw[-] (0,1.7) -- (0,2.04);
\fill[GnineAlgebra] (1,1.87) circle (1.05pt);
\node[anchor=west] at (1.065,1.87) {$\scriptstyle a+\ell_2$};
\fill[GnineAlgebra] (0.5,1.87) circle (1.05pt);
\node[anchor=east] at (0.435,1.87) {$\scriptstyle b$};
\fill[GnineAlgebra] (0,1.87) circle (1.05pt);
\node[anchor=east] at (-0.065,1.87) {$\scriptstyle c$};
\draw[-] (0.5,2.04) .. controls (0.5,2.48) and (1,2.48) .. (1,2.04);
\draw[-] (0.5,2.89) .. controls (0.5,2.45) and (1,2.45) .. (1,2.89);
\draw[-] (0,2.04) -- (0,2.89);
\node[anchor=south] at (1,2.89) {$\scriptstyle q$};
\node[anchor=south] at (0.5,2.89) {$\scriptstyle -q$};
\node[anchor=south] at (0,2.89) {$\scriptstyle h$};
\end{tikzpicture}}
\newcommand{\GnineProofDecoratedC}{%
\begin{tikzpicture}[Gproof blue]
\node[anchor=north] at (1,0) {$\scriptstyle p$};
\node[anchor=north] at (0.5,0) {$\scriptstyle -p$};
\node[anchor=north] at (0,0) {$\scriptstyle h$};
\draw[-] (0.5,0) .. controls (0.5,0.44) and (1,0.44) .. (1,0);
\draw[-] (0.5,0.85) .. controls (0.5,0.41) and (1,0.41) .. (1,0.85);
\draw[-] (0,0) -- (0,0.85);
\draw[-] (0,0.85) .. controls (0,1.29) and (0.5,1.29) .. (0.5,0.85);
\draw[-] (0,1.7) .. controls (0,1.26) and (0.5,1.26) .. (0.5,1.7);
\draw[-] (1,0.85) -- (1,1.7);
\draw[-] (0.5,1.7) .. controls (0.5,2.14) and (1,2.14) .. (1,1.7);
\draw[-] (0.5,2.55) .. controls (0.5,2.11) and (1,2.11) .. (1,2.55);
\draw[-] (0,1.7) -- (0,2.55);
\draw[-] (1,2.55) -- (1,2.81);
\draw[-] (0.5,2.55) -- (0.5,2.81);
\draw[-] (0,2.55) -- (0,2.81);
\fill[GnineAlgebra] (0,2.68) circle (1.05pt);
\node[anchor=east] at (-0.065,2.68) {$\scriptstyle N$};
\node[anchor=south] at (1,2.81) {$\scriptstyle q$};
\node[anchor=south] at (0.5,2.81) {$\scriptstyle -q$};
\node[anchor=south] at (0,2.81) {$\scriptstyle h$};
\end{tikzpicture}}
\newcommand{\GnineProofDecoratedD}{%
\begin{tikzpicture}[Gproof blue]
\node[anchor=north] at (1,0) {$\scriptstyle p$};
\node[anchor=north] at (0.5,0) {$\scriptstyle -p$};
\node[anchor=north] at (0,0) {$\scriptstyle h$};
\draw[-] (0.5,0) .. controls (0.5,0.44) and (1,0.44) .. (1,0);
\draw[-] (0.5,0.85) .. controls (0.5,0.41) and (1,0.41) .. (1,0.85);
\draw[-] (0,0) -- (0,0.85);
\draw[-] (1,0.85) -- (1,1.11);
\draw[-] (0.5,0.85) -- (0.5,1.11);
\draw[-] (0,0.85) -- (0,1.11);
\fill[GnineAlgebra] (0,0.98) circle (1.05pt);
\node[anchor=east] at (-0.065,0.98) {$\scriptstyle N$};
\node[anchor=south] at (1,1.11) {$\scriptstyle q$};
\node[anchor=south] at (0.5,1.11) {$\scriptstyle -q$};
\node[anchor=south] at (0,1.11) {$\scriptstyle h$};
\end{tikzpicture}}

\newcommand{\GnineProofASandwichRight}{%
\begin{tikzpicture}[Gproof blue]
\node[anchor=north] at (1,0) {$\scriptstyle d$};
\node[anchor=north] at (0.5,0) {$\scriptstyle -p$};
\node[anchor=north] at (0,0) {$\scriptstyle p$};
\draw[-] (0,0) .. controls (0,0.44) and (0.5,0.44) .. (0.5,0);
\draw[-] (0,0.85) .. controls (0,0.41) and (0.5,0.41) .. (0.5,0.85);
\draw[-] (1,0) -- (1,0.85);
\draw[-] (1,0.85) -- (1,1.11);
\draw[-] (0.5,0.85) -- (0.5,1.11);
\draw[-] (0,0.85) -- (0,1.11);
\fill[GnineAlgebra] (0.5,0.98) circle (1.05pt);
\node[anchor=east] at (0.435,0.98) {$\scriptstyle k$};
\draw[-] (0,1.11) .. controls (0,1.55) and (0.5,1.55) .. (0.5,1.11);
\draw[-] (0,1.96) .. controls (0,1.52) and (0.5,1.52) .. (0.5,1.96);
\draw[-] (1,1.11) -- (1,1.96);
\node[anchor=south] at (1,1.96) {$\scriptstyle d$};
\node[anchor=south] at (0.5,1.96) {$\scriptstyle -b$};
\node[anchor=south] at (0,1.96) {$\scriptstyle b$};
\node[anchor=east] at (-0.065,0.7) {$\scriptstyle q$};
\node[anchor=west] at (.53,.68) {$\scriptstyle -q$};
\end{tikzpicture}}
\newcommand{\GnineProofASandwichLeft}{%
\begin{tikzpicture}[Gproof blue]
\node[anchor=north] at (1,0) {$\scriptstyle d$};
\node[anchor=north] at (0.5,0) {$\scriptstyle -p$};
\node[anchor=north] at (0,0) {$\scriptstyle p$};
\draw[-] (0,0) .. controls (0,0.44) and (0.5,0.44) .. (0.5,0);
\draw[-] (0,0.85) .. controls (0,0.41) and (0.5,0.41) .. (0.5,0.85);
\draw[-] (1,0) -- (1,0.85);
\draw[-] (1,0.85) -- (1,1.11);
\draw[-] (0.5,0.85) -- (0.5,1.11);
\draw[-] (0,0.85) -- (0,1.11);
\fill[GnineAlgebra] (0,0.98) circle (1.05pt);
\node[anchor=east] at (-0.065,0.98) {$\scriptstyle k$};
\draw[-] (0,1.11) .. controls (0,1.55) and (0.5,1.55) .. (0.5,1.11);
\draw[-] (0,1.96) .. controls (0,1.52) and (0.5,1.52) .. (0.5,1.96);
\draw[-] (1,1.11) -- (1,1.96);
\node[anchor=south] at (1,1.96) {$\scriptstyle d$};
\node[anchor=south] at (0.5,1.96) {$\scriptstyle -b$};
\node[anchor=south] at (0,1.96) {$\scriptstyle b$};
\node[anchor=east] at (-0.065,0.7) {$\scriptstyle q$};
\node[anchor=west] at (.53,.68) {$\scriptstyle -q$};
\end{tikzpicture}}
\newcommand{\GnineProofATriangleB}{%
\begin{tikzpicture}[Gproof blue]
\node[anchor=north] at (1,0) {$\scriptstyle d$};
\node[anchor=north] at (0.5,0) {$\scriptstyle -p$};
\node[anchor=north] at (0,0) {$\scriptstyle p$};
\draw[-] (0,0) .. controls (0,0.44) and (0.5,0.44) .. (0.5,0);
\draw[-] (0,0.85) .. controls (0,0.41) and (0.5,0.41) .. (0.5,0.85);
\draw[-] (1,0) -- (1,0.85);
\node[anchor=south] at (1,0.85) {$\scriptstyle d$};
\node[anchor=south] at (0.5,0.85) {$\scriptstyle -b$};
\node[anchor=south] at (0,0.85) {$\scriptstyle b$};
\end{tikzpicture}}

\newcommand{\GnineProofAXFEA}{%
\begin{tikzpicture}[Gproof blue]
\node[anchor=north] at (1,0) {$\scriptstyle d$};
\node[anchor=north] at (0.5,0) {$\scriptstyle -p$};
\node[anchor=north] at (0,0) {$\scriptstyle p$};
\draw[-] (0,0) .. controls (0,0.44) and (0.5,0.44) .. (0.5,0);
\draw[-] (0,0.85) .. controls (0,0.41) and (0.5,0.41) .. (0.5,0.85);
\draw[-] (1,0) -- (1,0.85);
\draw[-] (0.5,0.85) .. controls (0.5,1.29) and (1,1.29) .. (1,0.85);
\draw[-] (0.5,1.7) .. controls (0.5,1.26) and (1,1.26) .. (1,1.7);
\draw[-] (0,0.85) -- (0,1.7);
\draw[-] (1,1.7) -- (1,1.96);
\draw[-] (0.5,1.7) -- (0.5,1.96);
\draw[-] (0,1.7) -- (0,1.96);
\fill[GnineAlgebra] (0,1.83) circle (1.05pt);
\node[anchor=south] at (1,1.96) {$\scriptstyle -q$};
\node[anchor=south] at (0.5,1.96) {$\scriptstyle q$};
\node[anchor=south] at (0,1.96) {$\scriptstyle d$};
\end{tikzpicture}}
\newcommand{\GnineProofAXFEB}{%
\begin{tikzpicture}[Gproof blue]
\node[anchor=north] at (1,0) {$\scriptstyle d$};
\node[anchor=north] at (0.5,0) {$\scriptstyle -p$};
\node[anchor=north] at (0,0) {$\scriptstyle p$};
\draw[-] (0,0) .. controls (0,0.44) and (0.5,0.44) .. (0.5,0);
\draw[-] (0,0.85) .. controls (0,0.41) and (0.5,0.41) .. (0.5,0.85);
\draw[-] (1,0) -- (1,0.85);
\draw[-] (1,0.85) -- (1,1.11);
\draw[-] (0.5,0.85) -- (0.5,1.11);
\draw[-] (0,0.85) -- (0,1.11);
\fill[GnineAlgebra] (0.5,0.98) circle (1.05pt);
\draw[-] (0.5,1.11) .. controls (0.5,1.55) and (1,1.55) .. (1,1.11);
\draw[-] (0.5,1.96) .. controls (0.5,1.52) and (1,1.52) .. (1,1.96);
\draw[-] (0,1.11) -- (0,1.96);
\node[anchor=south] at (1,1.96) {$\scriptstyle -q$};
\node[anchor=south] at (0.5,1.96) {$\scriptstyle q$};
\node[anchor=south] at (0,1.96) {$\scriptstyle d$};
\end{tikzpicture}}
\newcommand{\GnineProofAXFEC}{%
\begin{tikzpicture}[Gproof blue]
\node[anchor=north] at (1,0) {$\scriptstyle d$};
\node[anchor=north] at (0.5,0) {$\scriptstyle -p$};
\node[anchor=north] at (0,0) {$\scriptstyle p$};
\draw[-] (1,0) -- (1,0.26);
\draw[-] (0.5,0) -- (0.5,0.26);
\draw[-] (0,0) -- (0,0.26);
\fill[GnineAlgebra] (1,0.13) circle (1.05pt);
\draw[-] (0,0.26) .. controls (0,0.7) and (0.5,0.7) .. (0.5,0.26);
\draw[-] (0,1.11) .. controls (0,0.67) and (0.5,0.67) .. (0.5,1.11);
\draw[-] (1,0.26) -- (1,1.11);
\draw[-] (0.5,1.11) .. controls (0.5,1.55) and (1,1.55) .. (1,1.11);
\draw[-] (0.5,1.96) .. controls (0.5,1.52) and (1,1.52) .. (1,1.96);
\draw[-] (0,1.11) -- (0,1.96);
\node[anchor=south] at (1,1.96) {$\scriptstyle -q$};
\node[anchor=south] at (0.5,1.96) {$\scriptstyle q$};
\node[anchor=south] at (0,1.96) {$\scriptstyle d$};
\end{tikzpicture}}
\newcommand{\GnineProofAEtEA}{%
\begin{tikzpicture}[Gproof blue]
\node[anchor=north] at (1,0) {$\scriptstyle d$};
\node[anchor=north] at (0.5,0) {$\scriptstyle -p$};
\node[anchor=north] at (0,0) {$\scriptstyle p$};
\draw[-] (0,0) .. controls (0,0.44) and (0.5,0.44) .. (0.5,0);
\draw[-] (0,0.85) .. controls (0,0.41) and (0.5,0.41) .. (0.5,0.85);
\draw[-] (1,0) -- (1,0.85);
\draw[-] (1,0.85) -- (0.5,1.33);
\draw[-] (0.5,0.85) -- (1,1.33);
\draw[-] (0,0.85) -- (0,1.33);
\draw[-] (0,1.33) .. controls (0,1.77) and (0.5,1.77) .. (0.5,1.33);
\draw[-] (0,2.18) .. controls (0,1.74) and (0.5,1.74) .. (0.5,2.18);
\draw[-] (1,1.33) -- (1,2.18);
\node[anchor=south] at (1,2.18) {$\scriptstyle d$};
\node[anchor=south] at (0.5,2.18) {$\scriptstyle -b$};
\node[anchor=south] at (0,2.18) {$\scriptstyle b$};
\end{tikzpicture}}
\newcommand{\GnineProofAEtEB}{%
\begin{tikzpicture}[Gproof blue]
\node[anchor=north] at (1,0) {$\scriptstyle d$};
\node[anchor=north] at (0.5,0) {$\scriptstyle -p$};
\node[anchor=north] at (0,0) {$\scriptstyle p$};
\draw[-] (0,0) .. controls (0,0.44) and (0.5,0.44) .. (0.5,0);
\draw[-] (0,0.85) .. controls (0,0.41) and (0.5,0.41) .. (0.5,0.85);
\draw[-] (1,0) -- (1,0.85);
\draw[-] (0.5,0.85) .. controls (0.5,1.29) and (1,1.29) .. (1,0.85);
\draw[-] (0.5,1.7) .. controls (0.5,1.26) and (1,1.26) .. (1,1.7);
\draw[-] (0,0.85) -- (0,1.7);
\draw[-] (1,1.7) -- (1,2.18);
\draw[-] (0.5,1.7) -- (0,2.18);
\draw[-] (0,1.7) -- (0.5,2.18);
\draw[-] (0,2.18) .. controls (0,2.62) and (0.5,2.62) .. (0.5,2.18);
\draw[-] (0,3.03) .. controls (0,2.59) and (0.5,2.59) .. (0.5,3.03);
\draw[-] (1,2.18) -- (1,3.03);
\node[anchor=south] at (1,3.03) {$\scriptstyle d$};
\node[anchor=south] at (0.5,3.03) {$\scriptstyle -b$};
\node[anchor=south] at (0,3.03) {$\scriptstyle b$};
\end{tikzpicture}}
\newcommand{\GnineProofAEtERight}{%
\begin{tikzpicture}[Gproof blue]
\node[anchor=north] at (1,0) {$\scriptstyle d$};
\node[anchor=north] at (0.5,0) {$\scriptstyle -p$};
\node[anchor=north] at (0,0) {$\scriptstyle p$};
\draw[-] (0,0) .. controls (0,0.44) and (0.5,0.44) .. (0.5,0);
\draw[-] (0,0.85) .. controls (0,0.41) and (0.5,0.41) .. (0.5,0.85);
\draw[-] (1,0) -- (1,0.85);
\draw[-] (1,0.85) -- (1,1.33);
\draw[-] (0.5,0.85) -- (0,1.33);
\draw[-] (0,0.85) -- (0.5,1.33);
\draw[-] (0.5,1.33) .. controls (0.5,1.77) and (1,1.77) .. (1,1.33);
\draw[-] (0.5,2.18) .. controls (0.5,1.74) and (1,1.74) .. (1,2.18);
\draw[-] (0,1.33) -- (0,2.18);
\draw[-] (0,2.18) .. controls (0,2.62) and (0.5,2.62) .. (0.5,2.18);
\draw[-] (0,3.03) .. controls (0,2.59) and (0.5,2.59) .. (0.5,3.03);
\draw[-] (1,2.18) -- (1,3.03);
\node[anchor=south] at (1,3.03) {$\scriptstyle d$};
\node[anchor=south] at (0.5,3.03) {$\scriptstyle -b$};
\node[anchor=south] at (0,3.03) {$\scriptstyle b$};
\end{tikzpicture}}

\newcommand{\GnineProofPin}{%
\begin{tikzpicture}[gnine diagram,draw=GnineCategory]
\draw[-] (0,-0.35) -- (0,0.35);
\node[circle,fill=GnineCategory,text=white,inner sep=1pt] at (0,0) {$\scriptscriptstyle w$};
\end{tikzpicture}}
\newcommand{\GnineProofBarPin}{%
\begin{tikzpicture}[gnine diagram,draw=GnineCategory]
\draw[-] (0,-0.35) -- (0,0.35);
\node[circle,fill=GnineCategory,text=white,inner sep=1pt] at (0,0) {$\scriptscriptstyle \bar w$};
\end{tikzpicture}}
\newcommand{\GnineProofCurlPin}{%
\begin{tikzpicture}[gnine diagram,draw=GnineCategory]
\draw[-] (1.3,0) -- (1.3,1.6);
\node[circle,fill=GnineCategory,text=white,inner sep=1pt] at (1.3,0.8) {$\scriptscriptstyle w$};
\node[anchor=north] at (1.3,0) {$\scriptstyle q$};
\node[anchor=south] at (1.3,1.6) {$\scriptstyle q$};
\node[anchor=west,text=gray] at (1.49,0.8) {$\scriptstyle \mu_q$};
\draw[-,fill=GnineCategory!7] (0.35,0.8) circle (.25);
\node[] at (0.35,0.8) {$\scriptstyle w$};
\node[anchor=east] at (0.06,0.8) {$\scriptstyle -q$};
\node[anchor=north,text=gray] at (0.35,0.43) {$\scriptstyle \lambda$};
\end{tikzpicture}}
\newcommand{\GnineProofAdjunctionCap}{%
\begin{tikzpicture}[gnine diagram,draw=GnineCategory]
\draw[-] (0,0) -- (0,0.65);
\draw[-] (0.55,0.65) .. controls (0.55,0.05) and (1.1,0.05) .. (1.1,0.65);
\draw[-] (0,0.65) -- (0.55,1.2);
\draw[-] (0.55,0.65) -- (0,1.2);
\draw[-] (1.1,0.65) -- (1.1,1.2);
\draw[-] (0,1.2) .. controls (0,1.8) and (0.55,1.8) .. (0.55,1.2);
\draw[-] (1.1,1.2) -- (1.1,1.85);
\node[anchor=north] at (0,0) {$\scriptstyle q$};
\node[anchor=south] at (1.1,1.85) {$\scriptstyle q$};
\node[anchor=east,text=gray] at (-0.18,0.9) {$\scriptstyle \lambda$};
\node[anchor=west,text=gray] at (1.28,0.9) {$\scriptstyle \mu_q$};
\node[anchor=east] at (-0.06,0.67) {$\scriptstyle q$};
\end{tikzpicture}}
\newcommand{\GnineProofAdjunctionCup}{%
\begin{tikzpicture}[gnine diagram,draw=GnineCategory]
\draw[-] (1.1,0) -- (1.1,0.65);
\draw[-] (0,0.65) .. controls (0,0.05) and (0.55,0.05) .. (0.55,0.65);
\draw[-] (0,0.65) -- (0.55,1.2);
\draw[-] (0.55,0.65) -- (0,1.2);
\draw[-] (1.1,0.65) -- (1.1,1.2);
\draw[-] (0.55,1.2) .. controls (0.55,1.8) and (1.1,1.8) .. (1.1,1.2);
\draw[-] (0,1.2) -- (0,1.85);
\node[anchor=north] at (1.1,0) {$\scriptstyle q$};
\node[anchor=south] at (0,1.85) {$\scriptstyle q$};
\node[anchor=east,text=gray] at (-0.18,0.9) {$\scriptstyle \lambda$};
\node[anchor=west,text=gray] at (1.28,0.9) {$\scriptstyle \mu_q$};
\node[anchor=east] at (-0.06,0.67) {$\scriptstyle -q$};
\end{tikzpicture}}
\newcommand{\GnineProofSquarePins}{%
\begin{tikzpicture}[gnine diagram,draw=GnineCategory]
\draw[-] (0,0) -- (0,0.65);
\draw[-] (0.6,0) -- (0.6,0.65);
\draw[-] (0,0.65) .. controls (0,1.25) and (0.6,1.25) .. (0.6,0.65);
\draw[-] (0,1.7) .. controls (0,1.1) and (0.6,1.1) .. (0.6,1.7);
\draw[-] (0,1.7) -- (0,2.35);
\draw[-] (0.6,1.7) -- (0.6,2.35);
\node[circle,fill=GnineCategory,text=white,inner sep=1pt] at (0,0.2) {$\scriptscriptstyle w$};
\node[circle,fill=GnineCategory,text=white,inner sep=1pt] at (0,2.15) {$\scriptscriptstyle w$};
\node[anchor=north] at (0,0) {$\scriptstyle -p$};
\node[anchor=south] at (0,2.35) {$\scriptstyle -p$};
\node[anchor=north] at (0.6,0) {$\scriptstyle p$};
\node[anchor=south] at (0.6,2.35) {$\scriptstyle p$};
\draw[-,fill=GnineCategory!7] (1.65,0.4) circle (.25);
\node[] at (1.65,0.4) {$\scriptstyle w$};
\node[anchor=east] at (1.36,0.4) {$\scriptstyle p$};
\node[anchor=north,text=gray] at (1.65,0.03) {$\scriptstyle \lambda$};
\end{tikzpicture}}
\newcommand{\GnineProofBraidOne}{%
\begin{tikzpicture}[gnine diagram,draw=GnineCategory]
\draw[-] (0,0) -- (0,0.9);
\draw[-] (0,2.05) -- (0,2.65);
\node[anchor=north] at (0,0) {$\scriptstyle p$};
\node[anchor=south] at (0,2.65) {$\scriptstyle p$};
\draw[-] (0.6,0) -- (0.6,0.9);
\draw[-] (0.6,2.05) -- (0.6,2.65);
\node[anchor=north] at (0.6,0) {$\scriptstyle -p$};
\node[anchor=south] at (0.6,2.65) {$\scriptstyle -p$};
\draw[-] (3.25,0) -- (3.25,2.65);
\node[anchor=north] at (3.25,0) {$\scriptstyle p$};
\node[anchor=south] at (3.25,2.65) {$\scriptstyle p$};
\draw[-] (0,0.9) .. controls (0,1.54) and (0.6,1.54) .. (0.6,0.9);
\draw[-] (0,2.05) .. controls (0,1.41) and (0.6,1.41) .. (0.6,2.05);
\node[circle,fill=GnineCategory,text=white,inner sep=1pt] at (0,0.25) {$\scriptscriptstyle w$};
\node[circle,fill=GnineCategory,text=white,inner sep=1pt] at (0,2.4) {$\scriptscriptstyle w$};
\node[circle,fill=GnineCategory,text=white,inner sep=1pt] at (3.25,0.25) {$\scriptscriptstyle w$};
\draw[-,fill=GnineCategory!7] (1.8,0.6) circle (.25);
\node[] at (1.8,0.6) {$\scriptstyle w$};
\node[anchor=east] at (1.51,0.6) {$\scriptstyle -p$};
\node[anchor=north,text=gray] at (1.8,0.23) {$\scriptstyle \lambda'$};
\end{tikzpicture}}
\newcommand{\GnineProofBraidTwoMiddle}{%
\begin{tikzpicture}[gnine diagram,draw=GnineCategory]
\draw[-] (0,0) -- (0,2.65);
\node[anchor=north] at (0,0) {$\scriptstyle p$};
\node[anchor=south] at (0,2.65) {$\scriptstyle p$};
\draw[-] (0.7,0) -- (0.7,0.9);
\draw[-] (0.7,2.05) -- (0.7,2.65);
\node[anchor=north] at (0.7,0) {$\scriptstyle -p$};
\node[anchor=south] at (0.7,2.65) {$\scriptstyle -p$};
\draw[-] (1.3,0) -- (1.3,0.9);
\draw[-] (1.3,2.05) -- (1.3,2.65);
\node[anchor=north] at (1.3,0) {$\scriptstyle p$};
\node[anchor=south] at (1.3,2.65) {$\scriptstyle p$};
\draw[-] (0.7,0.9) .. controls (0.7,1.54) and (1.3,1.54) .. (1.3,0.9);
\draw[-] (0.7,2.05) .. controls (0.7,1.41) and (1.3,1.41) .. (1.3,2.05);
\node[circle,fill=GnineCategory,text=white,inner sep=1pt] at (0,2.4) {$\scriptscriptstyle \bar w$};
\node[circle,fill=GnineCategory,text=white,inner sep=1pt] at (0.7,2.4) {$\scriptscriptstyle w$};
\node[circle,fill=GnineCategory,text=white,inner sep=1pt] at (1.3,0.25) {$\scriptscriptstyle \bar w$};
\draw[-,fill=GnineCategory!7] (2.45,0.6) circle (.25);
\node[] at (2.45,0.6) {$\scriptstyle w$};
\node[anchor=east] at (2.16,0.6) {$\scriptstyle p$};
\node[anchor=north,text=gray] at (2.45,0.23) {$\scriptstyle \lambda$};
\end{tikzpicture}}

\newcommand{\GExchangedAdjunction}[1]{%
\begin{tikzpicture}[gnine diagram,x=.92cm,y=.92cm,draw=black]
\ifnum#1=1
  \draw (0,0) \GnineBottom{a} -- (0,1.03)
    .. controls (0,1.53) and (.63,1.53) .. (.63,1.03)
    -- (1.26,.43) .. controls (1.26,-.07) and (1.89,-.07) .. (1.89,.43)
    -- (1.89,1.46) \GnineTop{a};
  \draw (.63,0) \GnineBottom{b} -- (.63,.43)
    -- (1.26,1.03) -- (1.26,1.46) \GnineTop{b};
  \node at (1.575,.45) {$\scriptstyle -a$};
\else
  \draw (1.89,0) \GnineBottom{b} -- (1.89,1.03)
    .. controls (1.89,1.53) and (1.26,1.53) .. (1.26,1.03)
    -- (.63,.43) .. controls (.63,-.07) and (0,-.07) .. (0,.43)
    -- (0,1.46) \GnineTop{b};
  \draw (1.26,0) \GnineBottom{a} -- (1.26,.43)
    -- (.63,1.03) -- (.63,1.46) \GnineTop{a};
  \node at (.315,.45) {$\scriptstyle -b$};
\fi
\end{tikzpicture}}
\newcommand{\Bfun}{\mathsf B}
\newcommand{\GcatTableau}{\colorlet{GnineAlgebra}{GnineCategory}}
\tikzset{proof strands/.style={gnine diagram,draw=#1,line cap=round,
   line join=round,x=1cm,y=.85cm},
   proof strands/.default=GnineCategory}
\newcommand{\GproofBox}[5]{%
  \draw[fill=white] (#1,#2) rectangle (#3,#4);
  \node at ({(#1+#3)/2},{(#2+#4)/2}) {$\scriptstyle #5$};}

\newcommand{\GboundaryFactor}[4]{%
 \begin{tikzpicture}[proof strands]
  \draw (.43,0)\GnineBottom{#1}--(.43,.21);
  \GproofBox{-.16}{.21}{1.02}{.60}{#2}
  \draw (.07,.60)--(.07,1.33);
  \node[anchor=east] at (.04,.965) {$\scriptstyle H$};
  \draw (.79,.60)--(.79,.77) (.79,1.16)--(.79,1.33);
  \GproofBox{.49}{.77}{1.09}{1.16}{\gamma}
  \GproofBox{-.16}{1.33}{1.02}{1.72}{#3}
  \draw (.43,1.72)--(.43,1.93)\GnineTop{#4};
 \end{tikzpicture}}

\newcommand{\GlegDots}[3]{%
 \begin{tikzpicture}[proof strands]
  \draw (0,.39)--(0,-.02)..controls (0,-.56) and (.67,-.56)..(.67,-.02)
       --(.67,.39)..controls (.67,.93) and (0,.93)..(0,.39);
  \node[anchor=east] at (-.05,-.04) {$\scriptstyle-#1$};
  \node[anchor=west] at (.72,-.04) {$\scriptstyle #1$};
  \ifnum#3=0\relax
   \fill[GnineCategory] (0,.39) circle (1.25pt);
   \node[anchor=east] at (-.03,.39) {$\scriptstyle #2$};
  \else\ifnum#3=1\relax
   \fill[GnineCategory] (.67,.39) circle (1.25pt);
   \node[anchor=west] at (.70,.39) {$\scriptstyle #2$};
  \fi\fi
 \end{tikzpicture}}

\newcommand{\GdoubleThrough}[1]{%
 \begin{tikzpicture}[proof strands]
  \ifnum#1=0\relax
    \draw (0,0)\GnineBottom{a}--(.83,.68)--(0,1.36)\GnineTop{a};
    \draw (.83,0)\GnineBottom{\ii}--(0,.68)--(.83,1.36)\GnineTop{\ii};
  \else
    \draw (0,0)\GnineBottom{a}--(0,1.36)\GnineTop{a};
    \draw (.83,0)\GnineBottom{\ii}--(.83,1.36)\GnineTop{\ii};
  \fi
 \end{tikzpicture}}

\newcommand{\GinnerPair}[1]{%
 \begin{tikzpicture}[proof strands]
  \ifnum#1=0\relax
   \draw (0,0)\GnineBottom{-a}--(.76,.69)
     ..controls (.76,1.35) and (1.52,1.35)..(1.52,.69)--(1.52,0)\GnineBottom{a};
   \draw (.76,0)\GnineBottom{\eta}--(0,.69)--(0,1.32)\GnineTop{\eta};
  \else
   \draw (0,1.32)\GnineTop{-a}--(.76,.63)
     ..controls (.76,-.03) and (1.52,-.03)..(1.52,.63)--(1.52,1.32)\GnineTop{a};
   \draw (.76,1.32)\GnineTop{\eta}--(0,.63)--(0,0)\GnineBottom{\eta};
  \fi
 \end{tikzpicture}}

\newcommand{\GinverseFactored}{%
 \begin{tikzpicture}[proof strands]
  \draw (0,0)--(0,1.82)..controls (0,2.41) and (.65,2.41)..(.65,1.82)--(.65,1.62);
  \draw (1.38,1.62)--(1.38,2.28)\GnineTop{X_r};
  \GproofBox{.40}{1.16}{1.62}{1.62}{b_j}
  \draw (1.01,.64)--(1.01,1.16);
  \node[anchor=west] at (1.05,.90) {$\scriptstyle X_{s_j}$};
  \GproofBox{.40}{.18}{1.62}{.64}{a_j}
  \draw (1.01,0)\GnineBottom{X_{n-1}}--(1.01,.18);
 \end{tikzpicture}}

\newcommand{\GunitSlide}[1]{%
 \begin{tikzpicture}[proof strands]
  \draw (1.41,0)\GnineBottom{X_{n-1}}--(1.41,1.91)\GnineTop{X_{r-1}};
  \ifnum#1=0\relax
    \GproofBox{1.06}{1.07}{1.76}{1.55}{f}
    \draw (0,1.91)--(0,.66)..controls (0,.07) and (.65,.07)..(.65,.66)--(.65,1.91);
  \else
    \GproofBox{1.06}{.23}{1.76}{.71}{f}
    \draw (0,1.91)--(0,1.49)..controls (0,.90) and (.65,.90)..(.65,1.49)--(.65,1.91);
  \fi
 \end{tikzpicture}}

\newcommand{\GproofAdjunction}[4]{%
 \begin{tikzpicture}[proof strands]
  \ifnum#1=0\relax
   \draw (0,1.8)--(0,.67)..controls (0,.06) and (.65,.06)..(.65,.67)--(.65,.94);
   \draw (1.42,0)\GnineBottom{#3}--(1.42,.94);
   \GproofBox{.39}{.94}{1.68}{1.42}{#2}
   \draw (1.035,1.42)--(1.035,1.80)\GnineTop{#4};
  \else
   \draw (0,0)--(0,1.13)..controls (0,1.74) and (.65,1.74)..(.65,1.13)--(.65,.86);
   \draw (1.42,1.8)\GnineTop{#3}--(1.42,.86);
   \GproofBox{.39}{.38}{1.68}{.86}{#2}
   \draw (1.035,.38)--(1.035,0)\GnineBottom{#4};
  \fi
 \end{tikzpicture}}

\newcommand{\GaffineDotAdjunction}[1]{%
 \begin{tikzpicture}[proof strands]
  \draw (0,1.77)--(0,.60)..controls (0,.05) and (.64,.05)..(.64,.60)--(.64,.91);
  \draw (1.37,0)\GnineBottom{d}--(1.37,.91);
  \GproofBox{.38}{.91}{1.63}{1.39}{f}
  \draw (1.005,1.39)--(1.005,1.77)\GnineTop{r};
  \ifnum#1=0\relax
    \fill[GnineCategory] (.64,.68) circle (1.3pt);
    \node[anchor=west] at (.69,.68) {$\scriptstyle\xi$};
  \else
    \fill[GnineCategory] (0,1.53) circle (1.3pt);
    \node[anchor=east] at (-.04,1.53) {$\scriptstyle\xi$};
  \fi
 \end{tikzpicture}}

\newcommand{\GHeckeTransfer}[1]{%
 \begin{tikzpicture}[proof strands=GnineAlgebra]
  \draw (0,0)\GnineBottom{a}--(0,.46)--(.78,1.08)--(.78,1.54)\GnineTop{a};
  \draw (.78,0)\GnineBottom{c}--(.78,.46)--(0,1.08)--(0,1.54)\GnineTop{c};
  \fill[GnineAlgebra] (.78,1.31) circle (1.25pt);
  \ifnum#1=0\relax
   \fill[GnineAlgebra] (0,1.31) circle (1.25pt);
   \node[anchor=east] at (-.05,1.31) {$\scriptstyle b$};
   \node[anchor=west] at (.83,1.31) {$\scriptstyle p_{j-1}$};
  \else
   \node[anchor=west] at (.83,1.31) {$\scriptstyle\Delta_j$};
   \fill[GnineAlgebra] (0,.23) circle (1.25pt) (.78,.23) circle (1.25pt);
   \node[anchor=east] at (-.05,.23) {$\scriptstyle p_j$};
   \node[anchor=west] at (.83,.23) {$\scriptstyle b$};
  \fi
 \end{tikzpicture}}

\newcommand{\GundoCap}[2]{%
 \begin{tikzpicture}[proof strands]
  \ifnum#1=1\relax
    \def\Gsrc{\ii^{\ft'}}\def\Gtgt{\ii^\lambda}
    \def\Gout{a}
    \draw (1.62,0)\GnineBottom{\Gsrc}--(1.62,.26);
    \GproofBox{1.05}{.26}{2.19}{.76}{C_{\ft'}}
    \draw (1.62,.76)--(1.62,1.12);
    \node[anchor=west] at (1.66,.94) {$\scriptstyle\ii^\mu$};
    \GproofBox{1.05}{1.12}{2.19}{1.62}{D_\alpha^*}
  \else
    \def\Gsrc{X_s}\def\Gtgt{X_{n-1}}\def\Gout{}
    \draw (1.62,.55)\GnineBottom{\Gsrc}--(1.62,1.12);
    \GproofBox{1.05}{1.12}{2.19}{1.62}{u}
  \fi
  \draw (1.97,1.62)--(1.97,2.46)\GnineTop{\Gtgt};
  \ifnum#2=0\relax
    \draw (0,2.46)\GnineTop{\Gout}--(0,1.08)
        .. controls (0,.51) and (.64,.51) .. (.64,1.08)
        --(.64,1.93).. controls (.64,2.51) and (1.28,2.51) .. (1.28,1.93)
        --(1.28,1.62);
    \ifnum#1=1\relax
      \node[anchor=east] at (.60,1.48) {$\scriptstyle-a$};
      \node[anchor=west] at (1.33,1.84) {$\scriptstyle a$};
    \fi
  \else
    \draw (1.28,1.62)--(1.28,2.46)\GnineTop{\Gout};
  \fi
 \end{tikzpicture}}

\newcommand{\GbranchTransfer}[1]{%
 \begin{tikzpicture}[proof strands=GnineAlgebra]
  \draw (.77,0)\GnineBottom{\ii^{\Gamma_j}}--(.77,.29);
  \ifnum#1=0\relax
    \GproofBox{-.12}{.29}{1.66}{.85}{\da_\gamma^\star}
    \draw (.22,.85)--(.22,2.12)\GnineTop{c};
    \draw (1.14,.85)--(1.14,2.12)\GnineTop{\ii^\mu};
    \GproofBox{.66}{1.31}{1.62}{1.83}{\ma_\mu}
  \else
    \GproofBox{-.12}{.29}{1.66}{.85}{\ma_{\Gamma_j}}
    \draw (.77,.85)--(.77,1.31);
    \GproofBox{-.12}{1.31}{1.66}{1.83}{\pa_\gamma^\star}
    \draw (.22,1.83)--(.22,2.12)\GnineTop{c};
    \draw (1.14,1.83)--(1.14,2.12)\GnineTop{\ii^\mu};
  \fi
 \end{tikzpicture}}

\newcommand{\GsquareDots}[1]{%
 \begin{tikzpicture}[proof strands=GnineAlgebra,y=.68cm]
  \draw (0,0)\GnineBottom{p}
    ..controls (0,.55) and (.72,.55)..(.72,0)\GnineBottom{-p};
  \ifnum#1<2\relax
   \draw (0,1.02)..controls (0,.47) and (.72,.47)..(.72,1.02)
     ..controls (.72,1.57) and (1.44,1.57)..(1.44,1.02)
     --(1.44,0)\GnineBottom{d};
   \draw (0,1.02)--(0,2.60)
     ..controls (0,3.15) and (.72,3.15)..(.72,2.60)
     --(.72,2.04)..controls (.72,1.49) and (1.44,1.49)..(1.44,2.04)
     --(1.44,3.83)\GnineTop{d};
   \draw (0,3.83)\GnineTop{d}--(0,3.50)
     ..controls (0,3.02) and (.72,3.02)..(.72,3.50)--(.72,3.83)\GnineTop{-d};
   \fill[GnineAlgebra] (0,2.32) circle (1.25pt) (1.44,2.32) circle (1.25pt);
   \node[anchor=east] at (-.05,2.32) {$\scriptstyle B$};
   \node[anchor=west] at (1.49,2.32) {$\scriptstyle c$};
   \ifnum#1=0\relax
    \fill[GnineAlgebra] (0,3.48) circle (1.25pt);
    \node[anchor=east] at (-.07,3.48) {$\scriptstyle A$};
   \else
    \fill[GnineAlgebra] (.72,3.48) circle (1.25pt);
    \node[anchor=west] at (.79,3.48) {$\scriptstyle A$};
   \fi
  \else
   \draw (0,1.69)\GnineTop{d}--(0,1.16)
    ..controls (0,.61) and (.72,.61)..(.72,1.16)--(.72,1.69)\GnineTop{-d};
   \draw (1.44,0)\GnineBottom{d}--(1.44,1.69)\GnineTop{d};
   \fill[GnineAlgebra] (.72,1.42) circle (1.25pt) (1.44,1.42) circle (1.25pt);
   \node[anchor=west] at (.79,1.42) {$\scriptstyle A$};
   \node[anchor=west] at (1.51,1.42) {$\scriptstyle B+c$};
  \fi
 \end{tikzpicture}}

\newcommand{\GlastCross}[1]{%
 \begin{tikzpicture}[proof strands=GnineAlgebra]
  \draw (0,0)\GnineBottom{b}--(0,.4)--(.65,1.05)--(.65,1.45)\GnineTop{b};
  \draw (.65,0)\GnineBottom{a}--(.65,.4)--(0,1.05)--(0,1.45)\GnineTop{a};
  \ifnum#1=0\relax
   \fill[GnineAlgebra] (0,1.25) circle (1.25pt);
   \node[anchor=east] at (-.05,1.25) {$\scriptstyle k$};
  \else
   \fill[GnineAlgebra] (.65,.2) circle (1.25pt);
   \node[anchor=west] at (.70,.2) {$\scriptstyle k$};
  \fi
 \end{tikzpicture}}

\newcommand{\GlastSlide}[2][]{%
 \begin{tikzpicture}[proof strands=GnineAlgebra]
  \draw (0,2.01)\GnineTop{-q}--(0,.84)
      ..controls (0,.37) and (.62,.37)..(.62,.84)--(.62,1.19);
  \node[anchor=west] at (.69,.91) {$\scriptstyle q$};
  \draw (1.42,0)--(1.42,1.19);
  \GproofBox{.37}{1.19}{1.67}{1.65}{b#1}
  \draw (1.02,1.65)--(1.02,2.01)\GnineTop{\alpha};
  \ifnum#2=3\relax
   \draw (0,-.82)\GnineBottom{-p}--(0,0)
       ..controls (0,.45) and (.62,.45)..(.62,0)--(.62,-.09);
   \node[anchor=west] at (.69,.15) {$\scriptstyle p$};
   \node[anchor=east] at (1.38,.54) {$\scriptstyle\nu$};
   \draw (1.42,0)--(1.42,-.09);
   \GproofBox{.37}{-.54}{1.67}{-.09}{c#1}
   \draw (1.02,-.54)--(1.02,-.82)\GnineBottom{\beta};
  \else
   \draw (0,0)\GnineBottom{-p}
       ..controls (0,.45) and (.62,.45)..(.62,0)\GnineBottom{p};
   \node[anchor=north] at (1.42,0) {$\scriptstyle\nu$};
   \ifcase#2\relax
    \fill[GnineAlgebra] (0,1.83) circle (1.25pt);
   \or
    \fill[GnineAlgebra] (0,.95) circle (1.25pt);
   \or
    \fill[GnineAlgebra] (.62,.95) circle (1.25pt);
   \fi
  \fi
 \end{tikzpicture}}

\newcommand{\GlastBalance}[1]{%
 \begin{tikzpicture}[proof strands=GnineAlgebra]
  \ifnum#1=0\relax \def\Glevel{1.42}\def\Ghlevel{.44}%
  \else \def\Glevel{.54}\def\Ghlevel{1.52}\fi
  \draw (0,0)\GnineBottom{-p}--(0,{\Glevel-.41})
     ..controls (0,{\Glevel+.01}) and (.62,{\Glevel+.01})..
     (.62,{\Glevel-.41})--(.62,0)\GnineBottom{p};
  \draw (0,1.96)\GnineTop{-q}--(0,{\Glevel+.41})
     ..controls (0,{\Glevel-.01}) and (.62,{\Glevel-.01})..
     (.62,{\Glevel+.41})--(.62,1.96)\GnineTop{q};
  \draw (1.33,0)\GnineBottom{\nu}--(1.33,1.96)\GnineTop{\omega};
  \GproofBox{1.02}{\Ghlevel-.24}{1.64}{\Ghlevel+.24}{h}
 \end{tikzpicture}}

\newcommand{\GcapInterchange}[1]{%
 \begin{tikzpicture}[proof strands]
  \draw (0,0)\GnineBottom{\nu}--(0,1.68)\GnineTop{\omega};
  \ifnum#1=0\relax
    \GproofBox{-.33}{.17}{.33}{.69}{\check w}
    \def\Gcapheight{1.05}%
  \else
    \GproofBox{-.33}{.99}{.33}{1.51}{\check w}
    \def\Gcapheight{.14}%
  \fi
  \draw (.83,0)\GnineBottom{-p}--(.83,\Gcapheight)
        ..controls (.83,{\Gcapheight+.59}) and (1.5,{\Gcapheight+.59})..
        (1.5,\Gcapheight)--(1.5,0)\GnineBottom{p};
  \node[anchor=west,text=gray] at (1.64,.64) {$\scriptstyle\kappa$};
 \end{tikzpicture}}

\newcommand{\GrankProduct}{%
 \begin{tikzpicture}[proof strands]
  \draw (0,0)\GnineBottom{X_{n(b)}}--(0,2.66)\GnineTop{X_{n(a)}};
  \GproofBox{-.42}{.18}{.42}{.66}{y}
  \GproofBox{-.42}{1.09}{.42}{1.57}{h}
  \GproofBox{-.42}{2.00}{.42}{2.48}{x}
  \node[anchor=west] at (.08,.876) {$\scriptstyle p_t$};
  \node[anchor=west] at (.08,1.785) {$\scriptstyle p_s$};
  \node[anchor=east] at (-.08,.876) {$\scriptstyle X_r$};
  \node[anchor=east] at (-.08,1.785) {$\scriptstyle X_r$};
 \end{tikzpicture}}

\newcommand{\GouterDots}[4]{%
 \begin{tikzpicture}[proof strands=GnineAlgebra]
  \draw (0,0)\GnineBottom{-#1}--(0,.41)
    ..controls (0,.91) and (.65,.91)..(.65,.41)--(.65,0)\GnineBottom{#1};
  \draw (0,1.80)\GnineTop{-#2}--(0,1.39)
    ..controls (0,.89) and (.65,.89)..(.65,1.39)--(.65,1.80)\GnineTop{#2};
  \fill[GnineAlgebra] (.65,1.59) circle (1.25pt) (.65,.21) circle (1.25pt);
  \node[anchor=west] at (.72,1.59) {$\scriptstyle #3$};
  \node[anchor=west] at (.72,.21) {$\scriptstyle #4$};
 \end{tikzpicture}}
\newcommand{\GmiddleDot}[2]{%
 \begin{tikzpicture}[proof strands=GnineAlgebra]
  \draw (0,0)\GnineBottom{-#1}..controls (0,.44) and (.64,.44)..(.64,0)\GnineBottom{#1};
  \draw (0,2.06)\GnineTop{-#1}..controls (0,1.62) and (.64,1.62)..(.64,2.06)\GnineTop{#1};
  \draw (0,1.23)--(0,.83)..controls (0,.39) and (.64,.39)..(.64,.83)
    --(.64,1.23)..controls (.64,1.67) and (0,1.67)..(0,1.23);
  \node[anchor=east] at (-.07,1.30) {$\scriptstyle-#1$};
  \node[anchor=west] at (.71,1.30) {$\scriptstyle #1$};
  \ifcase#2\relax
  \or \fill[GnineAlgebra] (0,1.03) circle (1.25pt);
  \or \fill[GnineAlgebra] (.64,1.03) circle (1.25pt);
  \fi
 \end{tikzpicture}}
\newcommand{\GrankThreePair}[4]{%
 \begin{tikzpicture}[proof strands=GnineAlgebra]
  \draw (0,0)\GnineBottom{#3}..controls (0,.53) and (.62,.53)..(.62,0)\GnineBottom{#2};
  \draw (1.24,0)\GnineBottom{#1}--(1.24,1.05)
    ..controls (1.24,1.58) and (.62,1.58)..(.62,1.05)
    ..controls (.62,.52) and (0,.52)..(0,1.05)--(0,2.10)\GnineTop{#1};
  \draw (.62,2.1)\GnineTop{#4}..controls (.62,1.57) and (1.24,1.57)..(1.24,2.10)\GnineTop{#1};
  \node[anchor=east] at (.56,1.05) {$\scriptstyle #4$};
 \end{tikzpicture}}

\newcommand{\GcellProduct}[2]{%
 \begin{tikzpicture}[proof strands]
  \draw (0,2.58)\GnineTop{X_n}--(0,.05);
  \draw[fill=white] (-.78,2.38)--(.78,2.38)--(.45,1.82)--(-.45,1.82)--cycle;
  \node at (0,2.10) {$\scriptstyle C_\s^*$};
  \GproofBox{-.53}{1.08}{.53}{1.58}{m_\lambda}
  \draw[fill=white] (-.78,.28)--(.78,.28)--(.45,.84)--(-.45,.84)--cycle;
  \node at (0,.56) {$\scriptstyle C_{#1}$};
  \ifnum#2=1\relax
    \GproofBox{-.78}{-.43}{.78}{.05}{a}
    \draw (0,-.43)--(0,-.65)\GnineBottom{X_n};
  \else
    \node[anchor=north] at (0,.05) {$\scriptstyle X_n$};
  \fi
 \end{tikzpicture}}

\begin{document}
\raggedbottom
\begin{abstract}
We prove a graded analogue of Ariki's theorem for cyclotomic Brauer
categories over $\mathbb C$ at every positive level. The charges
are either all integral or all half-integral. The classes of self-dual
indecomposable projective modules  correspond to the $\imath$-canonical basis
of an irreducible highest weight module of type~$A_\infty$ restricted
to the coideal subalgebra of a quantum symmetric pair.
We obtain the grading from a cyclotomic quotient of a principal
$2$-representation. For each pair of ranks we construct a homogeneous
basis of the morphism space indexed by pairs of up--down tableaux.
At each rank we give a homogeneous presentation of the endomorphism
algebra. By decomposing the residue idempotents into primitive
idempotents of degree zero and using the rank filtration, we construct
a graded triangular basis with cyclotomic quiver Hecke algebras as
strata. Restriction to finite intervals of colors allows us to compare
projective modules   at different levels. We identify their classes using
parabolic tilting modules of type~$D$ and graded duality. For the reflection
involution in simply connected type $A_{2m+1}$, $m\ge1$, this
also identifies the $\imath$orthodox and $\imath$-canonical bases
of the modified coideal algebra for our geometric parameters.
We express the graded decomposition numbers of cell modules for the cyclotomic
Nazarov--Wenzl  algebra  in terms of type~$A$ decomposition
numbers and the coefficients of the $\imath$-canonical basis
in the ordinary canonical basis.
\end{abstract}
\maketitle
\tableofcontents

\section{Introduction}\label{sec:setup}

We prove a graded analogue of Ariki's theorem for cyclotomic Brauer
categories over $\C$ at every positive level, with all charges integral
or all half-integral. The theorem relates two bases of the same
irreducible highest weight module of type~$A_\infty$. The ordinary canonical
basis labels the simple modules and their projective covers. The
classes of the self-dual indecomposable projectives form the
$\imath$-canonical basis for the restriction of this module to the
coideal subalgebra of a quantum symmetric pair of quasi-split
type~$\mathrm{AIII}$. The coefficients of an $\imath$-canonical
vector in the ordinary canonical basis, evaluated at $q^{-1}$,
give the graded multiplicities in a standard filtration of the
corresponding projective.

A feature of the Brauer case is that a single projective can have
standard sections of several different lowest ranks. The same
filtration controls decomposition numbers at all ranks where the
simple head of the projective survives. We construct a homogeneous
basis of morphisms between arbitrary ranks and use it to obtain
these filtrations. Varying the level also allows us to answer a
question of Brundan, Wang and Webster (BWW)~\cite{BWW} in finite
type~$A_{2m+1}$ with the reflection involution. For the geometric
parameters of Corollary~\ref{cor:odd-finite}, the $\imath$orthodox
and $\imath$-canonical bases of the modified coideal algebra coincide.

\topic{Origins of the problem}
Ariki~\cite[Theorem~4.4]{Ari} proved the decomposition-number part
of the conjecture of Lascoux, Leclerc and Thibon~\cite[Conjecture~6.9]{LLT}
by identifying the classes of indecomposable projectives for
cyclotomic Hecke algebras with the specialized canonical basis.
The quiver Hecke presentation~\cite{KL09,Rouquier08,BK-klr} supplies
the grading in the theorem of Brundan and Kleshchev~\cite{BK-klra}.
In this setting the height of a basis vector determines the rank of
the algebra.

The second author's search for a Brauer analogue of Ariki's theorem
began during a year-long visit to the Research Institute for
Mathematical Sciences at Kyoto University, starting in September 2003,
with Susumu Ariki as his host. The question was how Kazhdan--Lusztig
theory in types $B$, $C$ and $D$ could be brought to bear on
decomposition numbers for Brauer algebras. During that visit,
Ariki, Mathas and Rui~\cite{AMR} introduced the cyclotomic Nazarov--Wenzl algebras,
also called cyclotomic Brauer algebras, as quotients of Nazarov's
affine Wenzl algebra~\cite{Nazarov}. They constructed the irreducible
representations for generic parameters and established cellularity.
Rui and Si~\cite{RSi08,RSi11} studied branching and used Gram
determinants to characterize semisimplicity. When a cell form is
singular and nonzero, its rank is the dimension of the corresponding
simple module. How can one compute these dimensions and the
decomposition numbers in the nonsemisimple case?

The branching rule suggests why one should consider all ranks
together. A multipartition of size $r$ labels a cell module at
each of the ranks $r,r+2,r+4,\ldots$. In an up--down tableau the
same Jucys--Murphy eigenvalue $i$ can record the addition of a node
of residue $i$ or the removal of a node of residue $-i$
\cite[Theorem~5.12]{RSi08}, \cite[Section~6.5]{GG}.
Moreover, induction between consecutive Brauer algebras need not
be exact. In 2017 these difficulties led the second author to study
the morphisms between different ranks. Rui and Song~\cite{RS-cyc}
introduced the affine and cyclotomic Brauer categories and related
them to parabolic category~$\mathcal O$ in types $B$, $C$ and~$D$.
Each algebra occurs as an endomorphism algebra, and cups and caps
connect the different ranks. In this setting adjoining a strand of
color $i$ gives an exact functor on locally finite-dimensional graded
modules (Proposition~\ref{prop:module-two-action}).

At rank $r$ the quotient by morphisms factoring through smaller ranks
is a degenerate cyclotomic Hecke algebra. In their December 2020
preprint, Gao, Rui and Song~\cite{GRS-tri} introduced weakly
triangular decompositions and used these Hecke quotients to construct
standard modules for the whole category. The complexified
Grothendieck group of modules with a finite standard filtration
is the restriction of an irreducible highest weight module for
$\mathfrak g=\mathfrak{sl}_\infty$ to the symmetric subalgebra
$\mathfrak g^\theta$. Rui and Song~\cite[Theorem~4.3]{RSBrauer}
proved this at level one and Gao, Rui and
Song~\cite[Theorem~6.5]{GRS-tri} at higher levels. In our conventions
adjoining an $i$-strand acts at $q=1$ by $F_i+E_{-i}$, one term for
each of the two moves in the branching rule.

This description determines the images of the standard classes.
Which vectors represent the individual projective covers?
Gao, Rui and Song~\cite[Introduction]{GRS-tri} proposed relating
decomposition numbers to $\imath$-canonical bases. In February 2025,
Gao and Rui~\cite[Introduction]{GRdecomp} formulated the precise
conjecture that the projective covers correspond to the
$\imath$-canonical basis and the simple modules to its dual.
Theorem~\ref{thm:main} proves this conjecture in graded form for
the two residue chains considered here.

\topic{The graded $\imath$-Ariki theorem}
Fix $\ell\ge1$ and a multicharge
$\bu=(u_1,\ldots,u_\ell)\in I^\ell$, where $I=\ZZ$ or
$\ZZ+\tfrac12$. The charges may repeat. We take the boundary scalars
$\omega_k$ determined by the $\bu$-admissibility condition
of~\cite{AMR}, written explicitly in~\eqref{eq:admissible-boundary}.
These two residue chains are precisely the connected components of
the quiver $i\longrightarrow i+1$ on $\C$ that are stable under
$\tau(i)=-i$. The involution fixes the vertex $0$ on the integral
chain and interchanges the ends of the central edge on the
half-integral chain.

Put $\cA=\ZZ[q,q^{-1}]$ and $\Lambda=\sum_{j=1}^{\ell}\Lambda_{u_j}$.
Let $V_{\cA}(\Lambda)$ be the integral form of the irreducible highest
weight module for the quantum group of type~$A_\infty$ on $I$, with
highest vector $v_\Lambda$ and canonical basis $\cB$. Write $r(b)$
for the height of $\Lambda-\wt(b)$ and
$\cB_r=\{b\in\cB\mid r(b)=r\}$. We restrict this module to the
coideal subalgebra $\Ui$ associated with $\tau$. In the embedding
\[
 B_i=F_i+q^{s_i}E_{-i}K_i^{-1}
\]
the exponents vanish away from the central vertex or edge. We take
$s_0=-1$ on $\ZZ$ and $(s_{1/2},s_{-1/2})=(1,0)$ or $(0,1)$ on
$\ZZ+\tfrac12$ according as $\ell$ is even or odd. Write $\bwi b$
for the Bao--Wang $\imath$-canonical vector with leading term
$b$~\cite{BW,BW21}.

Let $A$ be the graded category algebra constructed below, with rank
idempotents $E_r$. If a simple module $L$ has lowest rank
$r=\min\{s\mid E_sL\ne0\}$, then $E_rL$ is simple over $E_rAE_r$.
Every morphism factoring through a smaller rank acts by zero on
$E_rL$, so the action factors through the cyclotomic quiver Hecke
algebra $H_r=R_r^\Lambda$. By type~$A$ categorification
\cite{BK-klra,BKdeg,KK}, the self-dual simples $S_b$ of $H_r$ are
indexed via their projective covers by $b\in\cB_r$. Each determines
a unique self-dual simple $L_b$ of lowest rank $r$ with
$E_rL_b\simeq S_b$. Write $P_b\twoheadrightarrow L_b$ for its
degree-zero projective cover. With $(P\langle1\rangle)_j=P_{j-1}$,
set
\begin{equation}\label{eq:intrinsic}
 K_{\cA}=K_0^{\mathrm{split}}(A\text{-}\gproj),\qquad
 q[P]=[P\langle1\rangle],
\end{equation}
where $A\text{-}\gproj$ consists of finitely generated graded
projectives. Let $\Theta$ send the standard class labeled by $b$ to
$b$. The quasi-$K$-matrix $\Upsilon$ gives the map
$\Gamma=\Upsilon\Theta$ of~\eqref{eq:integral-BW-map}.

\begin{maintheorem}[Graded $\imath$-Ariki theorem]\label{thm:main}
The graded $\imath$-Kac--Moody $2$-category of Brundan, Wang and
Webster acts on the folded weight subcategories of locally
finite-dimensional graded $A$-modules. Its color functors are exact
and preserve finitely generated projectives. The $\cA$-linear
isomorphism
\begin{equation}\label{eq:main}
 \Gamma\colon K_{\cA}\xrightarrow{\ \sim\ } V_{\cA}(\Lambda),
 \qquad [P_b]\longmapsto \bwi b
\end{equation}
intertwines the induced coideal action with restriction to $\Ui$.
Projective duality $\#$ fixes each $P_b$ up to degree-zero
isomorphism and induces the $\imath$-bar. Let $\mathcal F_{\rm fl}$
be the full subcategory of finite-length objects in $A\text{-}\lfd$.
Under the pairing
$([P],[M])\mapsto\grdim\Hom^\bullet_A(P^\#,M)$,
$K_0(\mathcal F_{\rm fl})$ identifies via $\Gamma$ with
$\bigoplus_{b\in\cB}\cA(\bwi b)^*$, where $(\bwi b)^*$ is the
coordinate functional at $\bwi b$. The classes of the self-dual
simple modules $L_b$ are dual to the $\imath$-canonical basis.
More precisely,
\[
 \grdim\Hom^\bullet_A(P_a^\#,L_b)=\delta_{ab}
 \qquad(a,b\in\cB).
\]
\end{maintheorem}

For the modified forms, $\Gamma$ takes categorical weight
$[\nu+e\chi]$ to $[\nu]$ in $X/(1+\tau)X$, where $X$ is the weight
lattice, $e=\ell\bmod 2$, and $\chi=0$ on $\ZZ$ and
$\chi=\Lambda_{1/2}$ on $\ZZ+\tfrac12$.

Inducing the projective cover of $S_a$ from the stratum $H_{r(a)}$
gives the standard module $\Delta_a$. Inducing $S_a$ itself gives
the proper standard module $\bar\Delta_a$. Both have lowest rank
$r(a)$ and simple head $L_a$. If
$\bwi b=\sum_{a\in\cB}t_{ba}(q)a$, then
\[
 (P_b:\Delta_a)_q=t_{ba}(q^{-1}).
\]
The inversion of $q$ comes from the ordinary bar, as we explain
in the derivation of~\eqref{eq:flags} below.

The same basis determines the characters of the simple modules.
For $\ii=(i_1,\ldots,i_n)$, let $e_\ii$ project to the joint
generalized eigenspace of the Brauer dots with eigenvalues
$i_1,\ldots,i_n$. Corollary~\ref{cor:simple-character} gives
\begin{equation}\label{intro:characters}
 B_{i_n}\cdots B_{i_1}v_\Lambda
   =\sum_{b\in\cB}(\grdim e_\ii L_b)\,\bwi b .
\end{equation}
Summing the coefficient of $\bwi b$ over $\ii\in S_n(\uu)$,
defined in~\eqref{snnn}, gives $\grdim E_nL_b$. Setting $q=1$
gives the ordinary dimension. Up to grading shift, the nonzero
$E_nL_b$ form a complete set of pairwise nonisomorphic simple
graded $E_nAE_n$-modules (Proposition~\ref{prop:idempotent-equivalence}).
For a cell module with nonzero form, Theorem~\ref{thm:main-cells}
identifies its head via the corresponding Specht module.
Thus~\eqref{intro:characters} also computes the rank of the form.

At level one the classical Brauer algebras provide a useful point of
comparison. For integral loop parameters Martin~\cite{MartinBrauer}
determined their decomposition numbers over $\C$, all of which are
zero or one. Cox and De Visscher~\cite[Theorem~5.8]{CDVBrauer}
gave a diagrammatic description for nonzero loop parameters.
In the quasi-hereditary case Ehrig and Stroppel~\cite[Theorems~A
and~5.6]{ES-Koszul} expressed the graded multiplicities for their
grading in terms of parabolic Kazhdan--Lusztig polynomials.
On the categorical side, Rui and Song~\cite[Theorems~5.1
and~5.6]{RSBrauer} identified the ungraded projective classes
with a quasi-canonical basis of a semi-infinite wedge.
Theorem~\ref{thm:main} identifies their quasi-canonical basis with
the specialization of the $\imath$-canonical basis at $q=1$. More precisely,
if $b_\lambda$ labels the simple indexed by the partition $\lambda$,
the wedge identification $b_\lambda(1)\mapsto w_{\lambda',u_1-1/2}$
sends $(b_\lambda)^\imath_{\rm BW}(1)$ to the quasi-canonical vector
$P_{\lambda'}$ of~\cite{RSBrauer}, where $\lambda'$ is the conjugate
partition.

\topic{The graded category and the fixed-rank algebras}
There are two parts to the construction. We first work in a
cyclotomic quotient of a principal $2$-representation and construct
a basis of each morphism space. At a fixed rank we also give a
presentation by homogeneous generators and relations. The basis
in the category provides the dimension comparison needed to prove
completeness of the presentation.

The relevant $2$-category is the $\imath$-Kac--Moody $2$-category
of Brundan, Wang and Webster~\cite{BWW}. In September 2026, Gao,
Rui and Song~\cite{GRS} gave explicit formulas on the half-integral
chain for passing between affine Brauer actions and
$2$-representations in both directions.
They verified the inhomogeneous relations at the central edge
joining $-\tfrac12$ and $\tfrac12$. The following month,
Brundan, Savage and
Webster~\cite[Corollary~8.3 and Theorem~9.9]{BSW-Brauer} used
topological completions to treat arbitrary dot spectra and proved
an equivalence of deformed cyclotomic quotients
\cite[Theorem~10.8]{BSW-Brauer}. Gao, Rui, Song and Wu~\cite{GRSW}
extended the explicit construction to the integral chain, including
the nil-Brauer relations at the fixed vertex $0$, and combined the
two calculations in the mixed affine case in odd characteristic.

The forward constructions in \cite[Theorem~6.16]{GRS} and
\cite[Theorems~7.7 and~9.7]{GRSW} assume that the dot spectrum equals
the relevant index set $J$, namely $\ZZ+\tfrac12$, $\ZZ$ or
$\mathbb F_p$, respectively. For comparison with
\cite[Theorem~9.9]{BSW-Brauer}, the same constructions apply to
spectra contained in $J$, with the other hypotheses unchanged.%
\footnote{Take the direct sum with a level-one cyclotomic Brauer
action of charge $u\in J$ over the same field. The resulting spectrum
is $J$ by Lemma~\ref{U:lem:dot-spectrum} and
\cite[Lemma~10.2]{GRSW}. The weight projections, generalized
eigenspace functors and generating natural transformations act
componentwise. The $2$-action therefore restricts to the original
summand.}

We use the explicit actions of~\cite{GRS,GRSW} to work in the
cyclotomic quotient $\cQ_\kappa$ of the principal $2$-representation
at $\kappa=[\Lambda+e\chi]$. For half-integral charges at even level
the first-dot exponent at $-\tfrac12$ is the multiplicity of
$-\tfrac12$ in $\bu$, one less than the exponent in~\cite[(8.8)]{GRS}.
We use the action of~\cite[Theorem~6.16]{GRS} and prove full
faithfulness for this quotient independently in
Proposition~\ref{U:prop:halfquotient}. Remark~\ref{U:rem:unmodified-boundary}
explains the difference at rank one.

Write $I=I_\delta=\ZZ+\delta$, with $\delta=0$ or $\tfrac12$.
Let $\Lambda_{\ell,n}$ consist of the $\ell$-multipartitions of $n-2f$
for $0\leq f\leq\lfloor n/2\rfloor$. For $\lambda\in\Lambda_{\ell,n}$,
write $\Td_n(\lambda)$ for the set of up--down tableaux
$\s=(\s_0,\ldots,\s_n)$ from $\varnothing$ to $\lambda$. Each step
adds or removes one node. A node in row $a$ and column $b$ of
component $c$ has residue $u_c+b-a$. The sequence $\ii^\s$ records
this residue at an addition and its negative at a removal. With
$(-1)!!=1$, put
\begin{equation}\label{snnn}
 S_n(\uu)=\{\ii^\s:\lambda\in\Lambda_{\ell,n},\
                      \s\in\Td_n(\lambda)\},\qquad
 N_n=\ell^n(2n-1)!!.
\end{equation}

The algebra $\BA_n(\bu)$ is generated by residue idempotents
$\ee_{\bi}$ for $\bi\in S_n(\bu)$, dots $y_s\ee_{\bi}$, crossings
$\psi_j\ee_{\bi}$ and cup--caps $\varepsilon_j(\mathbf k,\bi)$.
A crossing interchanges two consecutive entries. A cup--cap replaces
an adjacent pair $(a,-a)$ by $(c,-c)$, where $a$ and $c$ may be
distinct. The cyclotomic relation is
\[
 y_1^{m_{i_1}}\ee_{\bi}=0,\qquad m_i=\#\{a\mid u_a=i\}.
\]
The fifteen families of homogeneous relations in
Section~\ref{M:sec:graded-algebra} define this algebra independently
of the $2$-representation.

For $\ii=(i_1,\ldots,i_n)\in I_\delta^n$, put
\begin{equation}\label{MnXnQn}
 M_\ii=B_{i_n}\cdots B_{i_1}1_\kappa,\qquad
 X_n=\bigoplus_{\substack{\ii\in I_\delta^n\\M_\ii\ne0}} M_\ii,\qquad
 Q_n=Q_n^\delta(\uu)=\End^\bullet_{\Q}(X_n).
\end{equation}
The sum is finite by Lemma~\ref{G:lem:finsupp}.
The locally unital graded algebra of the category is
\[
 A=\bigoplus_{m,n\geq0}\Hom^\bullet_{\Q}(X_m,X_n),
 \qquad E_n=1_n=1_{X_n},\qquad Q_n=E_nAE_n .
\]

\begin{maintheorem}[Presentation and tableau basis]\label{U:thm:spanning}
The cyclotomic Brauer algebra $\Br_{\ell,n}(\bu)$ admits a grading
for which there are graded algebra isomorphisms
\[
 \BA_n(\bu)\ \xrightarrow{\ \sim\ }\ E_nAE_n
       \ \xrightarrow{\ \sim\ }\ \Br_{\ell,n}(\bu).
\]
For all $m,n$ the space $E_nAE_m$ has a homogeneous basis
$C_{\mathfrak s}^{*}m_\lambda C_{\mathfrak t}$ indexed by pairs of
up--down tableaux of lengths $n,m$ with the same final shape $\lambda$.
The elements with $|\lambda|\le r$ form a basis of the subspace of
maps factoring through sums of objects of ranks at most $r$.
For $\ii\in I^n$ we have $M_\ii\ne0$ precisely when
$\ii\in S_n(\uu)$. At $m=n$ the basis is graded cellular
and $\dim_\C\BA_n(\bu)=N_n$. The quotient by the cup--cap
ideal is isomorphic to $H_n$ as a graded algebra.
\end{maintheorem}

The isomorphism on the right transports the grading to the classical
cyclotomic Brauer algebra (Theorem~\ref{G:thm:evaluation}). The
isomorphism on the left proves the presentation
(Corollary~\ref{S:prop:unrestricted-identification}).

For a tableau $\ft$ ending at a shape $\lambda$ of size $r$, we
construct $C_\ft$ recursively in $\Q$. The ungraded adjunction
sequence~\eqref{G:eq:short} separates the two possible last steps.
Adding a node corresponds to induction from $H_{r-1}$ and removing
one to restriction from $H_{r+1}$. This reduces the construction
to the branching filtrations of type~$A$ Specht modules
\cite{BKW,HM,HMind}. Here $m_\lambda$ is a dot monomial and $*$
denotes horizontal reflection. With $a_\lambda=\tfrac12\deg m_\lambda$
the degrees are
\[
 d_\lambda(\ft)=a_\lambda+\deg C_\ft,\qquad
 \deg(C_\s^*m_\lambda C_\ft)=d_\lambda(\s)+d_\lambda(\ft).
\]
At an addition the degree of $C_\ft$ changes by the degree of the
diagram inserting the new node. At a removal the cap contributes
the adjunction shift as well (Definition~\ref{S:def:auxiliary-tableau}).

For earlier cellular bases and branching results see
\cite{AMR,RSi08,GG,Goodman,EG}. Ehrig and Stroppel~\cite{ES-NW}
constructed gradings on certain level-two Nazarov--Wenzl algebras.
At level one Li~\cite[Definition~2.7]{Li} defined the degree of an
up--down tableau and proposed extending the graded presentation
and cellular basis to higher levels~\cite[pp.~83--84]{Li}.
One obstruction already occurs at rank one. At level one the Hecke
stratum over $\C$ is $\C\mathfrak S_r$, and the nilpotent parts of
its Jucys--Murphy elements vanish. In the initial case of
\cite[Lemma~5.2]{Li}, multiplication by a dot gives a linear
combination of terms with more removals. For $\bu=(a,a)$ the
rank-one stratum is $\C[y]/(y^2)$, where $y=t-a$. There are no
removals, yet $1\cdot y=y\ne0$. We discuss the tableau reduction
further in Remark~\ref{S:rem:li-reduction}.

Let $J_n$ be the cup--cap ideal in $\BA_n(\bu)$, so that
$\BA_n(\bu)/J_n\simeq H_n$. Let $\vartheta$ adjoin a strand
and let $\varepsilon_{n-1}$ be the sum of the last cup--caps.
For $n\ge2$ we prove, after forgetting the grading,
\[
 \BA_{n-1}(\bu)\otimes_{\BA_{n-2}(\bu)}\BA_{n-1}(\bu)
       \ \xrightarrow{\ \sim\ }\ J_n,\qquad
 b\otimes c\longmapsto \vartheta(b)\varepsilon_{n-1}\vartheta(c).
\]
In the proof we first allow all residue sequences. The
relations force the idempotents outside $S_n(\uu)$ to vanish.
They reduce every element of $J_n$ to a sum of such
products. Comparison with the morphisms through $X_{n-2}$ proves
injectivity and completes the induction on $n$.

\topic{The graded triangular basis}
The common final shape in Theorem~\ref{U:thm:spanning} gives
a filtration of every morphism space by rank. The ungraded
weakly triangular decomposition of Gao, Rui and Song
\cite[Definition~2.1, Lemma~2.4 and Proposition~6.3]{GRS-tri}
describes the three factors in a basis of products $xhy$.
The middle factor consists of lifts from the Hecke quotient.
As Brundan and Stroppel~\cite[Remark~5.30]{BS-strata} explain,
when all distinguished idempotents are special, choosing bases
in the three factors gives a triangular basis. To apply the graded
theory of Brundan~\cite{Brundan-GTB}, we need to control multiplication
and the grading shifts in each layer.

Put
\[
 F_{\le r}=\sum_{s\le r}AE_sA,\qquad F_{<r}=\sum_{s<r}AE_sA,
 \qquad A^{(r)}=A/F_{<r}.
\]
At rank $r$, killing the cup--caps identifies
$T_r=E_rA^{(r)}E_r$ with $H_r$. Multiplication describes the entire
layer, including the maps between unequal ranks.

\begin{maintheorem}[Graded triangular basis]\label{U:thm:graded-triangular}
Multiplication induces a graded isomorphism
\begin{equation}\label{intro:rank}
 E_n A^{(r)}E_r\otimes_{H_r} E_r A^{(r)} E_m
 \xrightarrow{\ \sim\ } E_n(F_{\le r}/F_{<r})E_m .
\end{equation}
The two factors are graded projective as right and left
$H_r$-modules, respectively. On refining the residue idempotents
into primitive idempotents of degree zero, $A$ admits a graded
triangular basis in the sense of Brundan~\cite{Brundan-GTB}, with strata
$H_r$ for $r\ge0$.
\end{maintheorem}

Both factors in~\eqref{intro:rank} are free after forgetting the
grading. The grading explains the need to refine the idempotents.
For example, when $\bu=(0,1)$ we have $H_1\simeq\C\oplus\C$ in
degree zero. The components of the right $H_1$-module
$E_3A^{(1)}E_1$ have graded dimensions $3+q+2q^2$ and $4+q+q^2$.
Both have dimension six, but a homogeneous free basis over $H_1$
would force the two polynomials to agree
(Example~\ref{C:ex:primitive-rank}).

For $b\in\cB_r$ let $P_r(b)$ be the projective cover of $S_b$
over $H_r$. The standard and proper standard modules are
\[
 \Delta_b=A^{(r)}E_r\otimes_{H_r}P_r(b),\qquad
 \bar\Delta_b=A^{(r)}E_r\otimes_{H_r}S_b .
\]
Each $P_b$ has a finite standard filtration with one copy of
$\Delta_b$ in degree shift zero. The other sections are shifts of
standard modules of lower rank. By Proposition~\ref{prop:Kgroups},
inclusion identifies $K_{\cA}$ with the Grothendieck group of modules
admitting a finite standard filtration. Writing $\std a=[\Delta_a]$
in this group, we obtain
\begin{equation}\label{eq:std}
 [P_b]=\std b+\sum_{r(a)<r(b)}D_{ba}(q)\std a,\qquad
 D_{ba}(q)=(P_b:\Delta_a)_q\in\NN[q,q^{-1}].
\end{equation}
Here $\NN=\ZZ_{\ge0}$. In the standard coordinates
$\Theta\colon\std a\mapsto a$, adjoining an $i$-strand acts by
$F_i+q^{-s_i}E_{-i}K_i$. Its two terms come from induction at $i$
and restriction at $-i$. The quasi-$K$-matrix $\Upsilon$ intertwines
this operator with $B_i$, giving $\Gamma=\Upsilon\Theta$.
Under the forgetful functor, $\Theta$ at $q=1$ recovers the earlier
identifications of the standard classes in~\cite{RSBrauer,GRS-tri}
(Proposition~\ref{prop:ungraded-interface}).

Let $\psi$ denote the ordinary bar. Since $\Upsilon\psi$ fixes
$\bwi b$, Theorem~\ref{thm:main} gives
$\Theta([P_b])=\Upsilon^{-1}\bwi b=\psi(\bwi b)$. The bar $\psi$
fixes every $a\in\cB$ and sends $q$ to $q^{-1}$. Graded BGG
reciprocity therefore gives
\begin{equation}\label{eq:flags}
 (P_b:\Delta_a)_q=[\bar\Delta_a:L_b]_q=t_{ba}(q^{-1}).
\end{equation}
Here the middle term denotes $\grdim\Hom^\bullet_A(P_b,\bar\Delta_a)$.
For $a\ne b$ a nonzero coefficient requires $r(a)<r(b)$ and lies
in $q\NN[q]$. For finite highest weight modules the positivity of
the change of basis is due to Bao~\cite[Corollary~0.2]{BaoPos}.
Formula~\eqref{eq:flags} realizes the individual coefficients as
graded multiplicities in the cyclotomic Brauer category.

\topic{Identifying individual projectives}
The remaining question is how to distinguish the class of a single
indecomposable projective among the bar-invariant elements of
$K_{\cA}$. Put $c_b=\Gamma^{-1}(\bwi b)$. By
Proposition~\ref{prop:canonical-candidates}, $c_b$ is bar invariant
and has the expansion
\[
 c_b=\std b+\sum_{r(a)<r(b)}C_{ba}(q)\std a,\qquad
 C_{ba}(q)\in q\ZZ[q].
\]
The filtration in~\eqref{eq:std} gives nonnegative multiplicities
but leaves open the degrees in which they occur. To prove
$[P_b]=c_b$, we first establish the equality at $q=1$ for even
levels. As in the work of Brundan and Kleshchev on degenerate
cyclotomic Hecke algebras~\cite{BKdeg}, we use Schur--Weyl duality
and character formulas in category~$\mathcal O$. Here we must
compare several ranks at once and change the level while preserving
the projectives in those ranks.

Fix $R$ and choose a finite symmetric interval $J$ containing all
colors that occur in supported sequences of length at most $R$.
Imposing the cyclotomic relations using only colors in $J$ gives
the full subcategory on sequences in $J$, with no bound on their
length (Lemma~\ref{lem:interval-restriction}). We prove this by
induction on the source length using the rank layers at every
intermediate rank. The proof uses the categorical basis of
Section~\ref{S:sec:paths} and is independent of the presentation
at fixed rank. We obtain two graded comparisons through rank $R$
(Proposition~\ref{prop:remote}). Appending an even number of copies
of a sufficiently large charge $v$ preserves the full subcategory
on the original sequences. Replacing $\bu$ by $(-\bu,w)$ for
sufficiently large $w$ changes the parity of the level. The latter
comparison sends $i$ to $-i$ and each dot to its negative, and
preserves the normalized projective covers under this relabeling.

The use of parabolic tilting modules to compute ungraded
decomposition numbers was developed in~\cite{GRdecomp,RSdecomp}.
Motivated by the proof of~\cite[Theorem~B]{RSdecomp}, at even level
we append $\ell$ copies of $v$ and take a parabolic subalgebra of
$\mathfrak{so}_{2d}$ with Levi block sizes $d_j=u_j+v$ and
$d=\sum_jd_j$. After ordering the charges, the Harish--Chandra
coordinates of the inducing module form nested intervals, with
$j$th interval
\[
 -v+\tfrac12,\ -v+\tfrac32,\ \ldots,\ u_j-\tfrac12 .
\]
The nesting allows us to apply Jantzen's criterion to prove
simplicity of the inducing parabolic Verma module. The comparison
of levels and the Schur--Weyl duality of Rui and
Song~\cite[Lemma~5.2 and Theorem~5.4]{RS-cyc} then give a fully
faithful functor taking the underlying ungraded modules of the
$P_b$ with $r(b)\le R$ to indecomposable parabolic tilting modules
(Proposition~\ref{prop:tilting-functor}).

The common lower endpoint of the intervals has a second use.
In the exterior power realization of the characters it gives an
initial segment of positions occupied in every factor. Deleting
these positions leaves a tensor product of exterior powers on a
finite symmetric interval. The highest weight embedding $j$ into
this tensor product is based, intertwines the $\imath$-bars and
splits over $\cA$ (Lemma~\ref{lem:window}). Thus it takes the
$\imath$-canonical basis to a subset of the tensor product
$\imath$-canonical basis and remains injective at $q=1$.

Starting from Bao's type~$D$ character formula
\cite[Theorem~4.15(1)]{Bao}, we derive the parabolic formula in
the exterior power realization
(Lemmas~\ref{lem:tilting-wedge-coefficients}--\ref{lem:parabolic-characters}).
Each tilting character is a single specialized $\imath$-canonical
vector in the tensor product. Adjoining a strand corresponds to
translation on tilting modules, so the character map agrees with
$j_1\Theta_1$, where the subscript denotes specialization at $q=1$.
The properties of $j$ now show that each such character comes from
a single specialized basis vector of the highest weight module.
The leading standard section determines its label $b$.

To recover the grading we use the argument of Brundan and
Kleshchev~\cite[Theorem~5.14]{BK-klra}. Write
$[P_b]-c_b=\sum_{r(a)<r(b)}u_a(q)c_a$. Bar invariance gives
$u_a(q)=u_a(q^{-1})$ and specialization gives $u_a(1)=0$.
If the difference is nonzero, choose $a$ of maximal rank with
$u_a\ne0$. Comparing the coefficients of $\std a$ gives
$u_a=D_{ba}-C_{ba}$. In nonpositive degrees its coefficients
are those of $D_{ba}$, hence nonnegative. Symmetry then forces
$u_a(1)>0$, a contradiction (Lemma~\ref{lem:rigidity}).
The graded comparison with $(-\bu,w)$ gives the result at odd level.

\topic{From highest weight modules to the modified coideal algebra}
Bao, Shan, Wang and Webster~\cite[Section~1.4]{BSWW} proposed
categorifying the restrictions of simple highest weight modules
to coideal subalgebras together with their $\imath$-canonical
bases. For the modified coideal algebra itself, Brundan, Wang
and Webster~\cite[pp.~5--6 and Remark~6.20]{BWW} ask when the
$\imath$orthodox basis, defined by self-dual indecomposable
$1$-morphisms, coincides with the algebraic $\imath$-canonical
basis.

The finite symmetric intervals on the half-integral chain have
type~$A_{2m}$. In this case Bao, Shan, Wang and
Webster~\cite[Theorem~6.5]{BSWW} proved the basis identification
for the modified algebra. For the corresponding parameters,
Watanabe~\cite[Theorem~6.2.8 and Remark~6.2.9]{Wat} proved that
evaluation on a highest weight vector sends each algebraic
$\imath$-canonical vector to an $\imath$-canonical vector or to
zero. Lemma~\ref{lem:finite-type-evaluation} and
Remark~\ref{rem:finite-half-recognition} compare this evaluation
with our projectives at even level. At odd level, in addition to
interchanging the two central colors in the comparison of levels,
one must translate the categorical weights by $-[\chi]$ to obtain
the modified algebra action in Theorem~\ref{thm:main}.

On the integral chain every symmetric interval contains the fixed
vertex $0$. Here we can pass from the highest weight modules to
the modified algebra. Corollary~\ref{cor:odd-finite} proves that
over $\C$ the $\imath$orthodox and $\imath$-canonical bases
coincide in simply connected type~$A_{2m+1}$ for every $m\ge1$,
with $\tau(i)=-i$, the geometric parameters~\eqref{D:eq:QH}
restricted to $[-m,m]\cap\ZZ$, and $r_{ij}=1$.
The freedom to vary the level is essential to this argument.
For a fixed right idempotent $1_\xi$, we realize every sufficiently
large dominant weight in the class $\xi$ by a multicharge.
Fullness of graded evaluation preserves indecomposability whenever
the image is nonzero. The leading term determines the label and
the grading shift. Theorem~\ref{thm:main} thus identifies the
evaluations, and Watanabe's characterization
\cite[Theorem~3.2.7]{Wat} identifies the elements of the modified
algebra.

\topic{Decomposition numbers at fixed rank}
A cell module at rank $n$ involves two changes of basis. The
ungraded factorization already appears in the theory of weakly
triangular categories~\cite[Proposition~4.3(2) and Remark~6.9]{GRS-tri}.
We determine the two factors with their gradings.

Let $\lambda$ be an $\ell$-multipartition of $r=n-2f$, where
$0\le f\le\lfloor n/2\rfloor$. Write $S^L_\lambda$ for the left
graded Specht module of $H_r$ and put
$d^A_{\lambda a}(q)=[S^L_\lambda:S_a]_q$. The left cell module
for the basis in Theorem~\ref{U:thm:spanning} is
\[
 \Cell_n^L(\lambda)\simeq
 E_n A^{(r)}E_r\otimes_{H_r}S^L_\lambda .
\]
By Theorem~\ref{U:thm:graded-triangular}, the right $H_r$-module
in this expression is projective. A graded composition series of
$S^L_\lambda$ therefore gives a filtration by shifts of the
$E_n\bar\Delta_a$. Applying~\eqref{eq:flags} to its sections gives,
for $E_nL_b\ne0$,
\begin{equation}\label{eq:cell}
 [\Cell_n^L(\lambda):E_nL_b]_q
   =\sum_{a\in\cB_r}d^A_{\lambda a}(q)\,t_{ba}(q^{-1}).
\end{equation}
When $r(b)=r$ this reduces to the type~$A$ multiplicity.
At level one the Specht modules over $\C$ are simple, so just one
term occurs for each $\lambda$. At higher levels the order of the
charges can affect the Specht factor while leaving the second factor
unchanged. In Example~\ref{ex:higher-level-cell}, interchanging
the last two entries of $(0,0,0,0,3,4)$ changes a multiplicity
from $q^2+q^6$ to $q+q^5$. Both specialize to $2$.

The second factor alone can give arbitrarily large multiplicities.
For $2k$ zero charges and $b=F_0^{(2)}v_{2k\Lambda_0}$,
\eqref{eq:rank-two-empty} gives
\[
 [\Cell_2^L(\varnothing):E_2L_b]_q
   =\sum_{j=0}^{k-1}q^{4j+1}.
\]
Thus the $k$ copies occur in distinct degrees. Two different
Specht factors can also contribute in the same degree. In
Example~\ref{ex:central-pair-cell}, take
$\bu=(-\tfrac12,-\tfrac12,\tfrac12,\tfrac12)$,
$\lambda=(\varnothing,(1),\varnothing,(1))$ and
$b=F_{-1/2}F_{1/2}^{(2)}F_{-1/2}v_\Lambda$. Then
\[
 [\Cell_4^L(\lambda):E_4L_b]_q
    =1\cdot(q+q^3)+q\cdot q^2=q+2q^3 .
\]
Each of the two Specht composition factors contributes one of
the two copies in degree three.

\topic{The quantum case}
In joint work with Wenjia Hao and Linliang Song, we study related
questions for Kauffman categories~\cite{KCat} and cyclotomic
BMW algebras~\cite{BMWCanonical}.

\topic{Organization}
Sections~\ref{M:sec:data}--\ref{S:sec:paths} construct the
graded category and its morphism basis. We use the rank filtration
in two ways. In Section~\ref{sec:standards} it gives the triangular
basis and the standard filtrations. In
Sections~\ref{M:sec:graded-algebra} and~\ref{M:sec:spanning}
it gives the presentation and graded cellularity.
Sections~\ref{sec:duality} and~\ref{sec:pure-coordinates} compute
the coideal action. Sections~\ref{sec:remote}--\ref{sec:recognition}
identify projective classes and prove Theorem~\ref{thm:main}.
Section~\ref{sec:idempotent} applies this result at fixed rank.
The appendix gives examples in small ranks.

\topic{Acknowledgments}
The second author first learned of Susumu Ariki's proof of the LLT
conjecture when they met in 1998. He is deeply grateful to Professor
Ariki for his hospitality at RIMS and for the lasting influence of
their discussions on his research over the past two decades.

The authors used ChatGPT (OpenAI) to help develop the proof of the
spanning result in Section~\ref{M:sec:spanning} for the algebra
defined by the fifteen families of homogeneous relations
(R1)--(R15). ChatGPT also assisted in working out and checking
certain technical details of the categorification and other proofs
in the paper. It was further used to organize and edit the
manuscript, check references, and prepare the \LaTeX{} source.
The authors take full responsibility for the mathematical content
and correctness of the paper.

\section{Root data and the principal cyclotomic quotient}\label{M:sec:data}

In a product the rightmost factor acts first.
{We compose diagrams from bottom to top. We number the strands
from right to left, with $i_1$ on the rightmost strand.
Red diagrams denote categorical morphisms. We use blue for the
generators of the cyclotomic quiver Hecke algebra $H_n$ in
Subsection~\ref{S:sec:reductions} and for the vertices and arrows of
the path algebras $\F_n$ and $\widetilde{\F}_n$ in
Definitions~\ref{F-alg} and~\ref{S:def:free-paths}. We use the
same blue diagrams for their images in the corresponding quotients
$\A_n^\delta(\uu)$ and $\widetilde{\A}_n$.
A line labeled by a sequence $(i_1,\ldots,i_d)$ represents $d$
parallel strands with $i_1$ on the right. We omit it if $d=0$.}
Write
\begin{equation}\label{ideltab}I=I_\delta, \quad
\ii_{\leq r}=(i_1,\ldots,i_r),\quad
 \ii_{>r}=(i_{r+1},\ldots,i_n)\end{equation}
 where $\ii=(i_1,\ldots,i_n)\in I^n$
and $0\leq r\leq n$.
Thus $\ii=(\ii_{\leq r},\ii_{>r})$ by concatenation, with
$\ii_{\leq0}=\ii_{>n}=\emptyset$.

\subsection{Root data and \texorpdfstring{$\imath$}{i}-Kac--Moody
\texorpdfstring{$2$}{2}-categories}\label{D:sec:integer-data}
Let $e\in\{0,1\}$ be determined by $e\equiv\ell\pmod 2$.

The cyclotomic polynomial is $\prod_{j=1}^{\ell}(t-u_j)$.
The boundary scalars $\omega_k$ satisfy the $\uu$-admissibility
identity \cite[Definition~1.8, (1.32)]{RS-cyc}
\begin{equation}\label{eq:admissible-boundary}
 \sum_{k\ge0}\omega_k z^{-k}+z-\tfrac12
 =\bigl(z-\tfrac12(-1)^\ell\bigr)
       \prod_{j=1}^{\ell}\frac{z+u_j}{z-u_j},
\end{equation}
expanded at $z=\infty$. In particular,
$\omega_0=2\sum_j u_j+e$. Here $\omega_k$ is the value of
the uncolored boundary bubble with $k$ dots on its right leg.
Lemma~\ref{lem:tilting-mirror} identifies its reflection
with the bubble in \cite[(1.24)]{RS-cyc}.

\subsubsection{Root data} The residue quiver has vertex set $I$, arrow $i\rightarrow i+1$.  The involution $\tau(i)=-i$ of the underlying Dynkin diagram reverses the chosen orientation. The  Cartan matrix has entries
$a_{ij}=2\delta_{ij}-\delta_{i,j+1}-\delta_{i,j-1}$ with
$d_i=1$. Set \[
 X=\bigoplus_{i\in I}\Z\Lambda_i,\qquad
 Y=\bigoplus_{i\in I}\Z h_i,
\]
with pairing $h_i(\Lambda_j)=\delta_{ij}$. Thus $Y$ is the
restricted dual of $X$ for this basis.  The simple roots are  $\alpha_i=2\Lambda_i-\Lambda_{i-1}-\Lambda_{i+1}$. The involution acts on $X$ by
 $\tau(\Lambda_i)=\Lambda_{-i}$ and on $Y$ by  $
 \tau^*(h_i)=h_{-i}$. In particular, $\tau(\alpha_i)=\alpha_{-i}$.
Given a finite set  $S\subset I$ and a weight $\nu\in X$,
choose a finite interval $J=-J\subset I$ containing
$S\cup\operatorname{supp}(\nu)$. Set
\[
  X_K=\bigoplus_{a\in K}\mathbb Z\Lambda_a,
  \qquad K=J\cup\{\min J-1, \max J+1\}.
\]
Then $X_K$ contains  $\nu$ and all simple roots $\alpha_j$ with $j\in J$. Thus $\nu+\sum_{j\in J}\mathbb Z\alpha_j\subseteq X_K$.
In Subsection~\ref{C:sec:quotient} we take $S$ to be the colors of
a diagram and $\nu$ a lift of the rightmost weight. This allows us
to apply the finite rank results of~\cite{BWW}.

\subsubsection{The weight lattice $X^\imath$ and the boundary weight}\label{D:sec:weights}
Write $[\nu]$ for the class of $\nu$ in
$X^\imath=X/(1+\tau)X$, and set $\overline\Lambda_i=[\Lambda_i]$.
For a lift $\widehat\lambda$ of $\lambda\in X^\imath$, put
$\lambda_i=(h_i-h_{-i})(\widehat\lambda)$, as in
\cite[(3.3)--(3.6)]{BWW}. These coordinates are independent of
the lift and satisfy $\lambda_{-i}=-\lambda_i$.
For each $a>0$, the relation
$\overline\Lambda_{-a}=-\overline\Lambda_a$ leaves one free
generator $\overline\Lambda_a$, with coordinate $\lambda_a$.
On the integral lattice, $2 \Lambda_0 $ and $\Lambda_1+\Lambda_{-1}$ are in
$(1+\tau)X$, and hence
$[\alpha_0]=0$.
There is also a summand
$(\Z/2\Z)\overline\Lambda_0$ with coordinate
$t_0(\lambda)=h_0(\widehat\lambda)\bmod 2$, taken in $\{0,1\}$.
In particular, $\lambda_0=0$ while $t_0(\lambda)$ records the
coefficient of $\overline\Lambda_0$.

We follow the region weights from right to left. Formula~\eqref{D:eq:cross-torsion}
records the changes of the torsion coordinate in the integral case.
In the half-integral case \eqref{D:eq:cross-parity} gives the invariance
of the parity of $\sum_{a>0}\lambda_a$.

Since $\tau(\alpha_j)=\alpha_{-j}$, we have
$[\alpha_{-j}]=-[\alpha_j]$. A strand of color $j$ with
right-hand weight $\lambda$ has left-hand weight
$\lambda-[\alpha_j]$, and
\begin{equation}\label{D:eq:cross-region}
 (\lambda-[\alpha_j])_i=\lambda_i-a_{ij}+a_{-i,j}.
\end{equation}
On the integral lattice,
$h_0(\alpha_j)=2\delta_{j,0}-\delta_{j,1}-\delta_{j,-1}$ gives
\begin{equation}\label{D:eq:cross-torsion}
 t_0(\lambda-[\alpha_j])\equiv
 t_0(\lambda)+\delta_{j,1}+\delta_{j,-1}\pmod 2.
\end{equation}
On the half-integral lattice, put $h=\tfrac12$ and
\[
 X^\imath_{\mathrm{ev}}
 =\{\lambda\in X^\imath:\textstyle\sum_{a>0}\lambda_a\in2\Z\}.
\]
Since
\begin{equation}\label{D:eq:cross-parity}
 \sum_{i>0}[\alpha_j]_i
 =\sum_{i>0}(a_{ij}-a_{-i,j})
 =2(\delta_{j,h}-\delta_{j,-h})\in 2\Z
 \qquad(j\in I),
\end{equation}
$X^\imath_{\mathrm{ev}}$ is stable under all root translations
\cite[Definition~3.3 and Lemma~3.4]{GRS}.
Given the multicharge $\uu$, we label the rightmost region
of the diagram by the weight $\kappa=[\widehat\kappa]$, where
\begin{equation}\label{D:eq:torsion}
 \widehat\kappa=\sum_{i\in I}m_i\Lambda_i+
 \begin{cases}
  0 & \text{if }\delta=0,\\
  e\Lambda_{1/2} & \text{if }\delta=\tfrac12.
 \end{cases}
\end{equation}
Here $m_i=\#\{b:u_b=i\}$.
For $\ii=(i_1,\ldots,i_n)\in I^n$, the region
reached after crossing the first $r$ strands from right to left
has weight
\begin{equation}\label{D:eq:prefix-region}
 \lambda^{(r+1)}(\ii)
 =\kappa-\sum_{s=1}^{r}[\alpha_{i_s}],
 \qquad 0\leq r\leq n.
\end{equation}
In particular, $\lambda^{(1)}(\ii)=\kappa$.
By \eqref{D:eq:torsion},
$$\kappa_a=(h_a-h_{-a})(\widehat\kappa)
          =m_a-m_{-a}+e\delta_{a,1/2}$$ for all $a\in I$ with $a>0$ and
 $t_0(\kappa)\equiv m_0\bmod2$ if $0\in I$.
For $\delta=0$, this is the weight in \cite[(10.7)]{GRSW}.
For $\delta=\tfrac12$, it is the negative of the weight in
\cite[(8.4)]{GRS} under the identification in
Lemma~\ref{U:lem:boundary-dots}. For $\delta=\tfrac12$, we have $\sum_{a>0}\kappa_a\equiv\ell+e\equiv0\pmod2$, so $\kappa\in X^\imath_{\mathrm{ev}}$.

\subsubsection{Parameters for the $2$-category}
We fix the parameters used in the dot polynomials of
Subsection~\ref{D:sec:coeff} and the defining relations of
Section~\ref{M:sec:graded-algebra}.
We take the geometric KLR polynomials of \cite[Example~2.3]{BWW} for
the quiver $i\to i+1$. Following
\cite[(3.24)]{BWW}, we set
\begin{equation}\label{D:eq:QH}
\begin{aligned}
 Q_{ij}(x,y)&=
 \begin{cases}
 0&i=j,\\ x-y&j=i+1,\\ y-x&j=i-1,\\ 1&|i-j|>1,
 \end{cases}
 &Q_{ij}^\imath(x,y)&=(-1)^{\delta_{i,-j}}Q_{ij}(x,y),\\
 d(i,j)&=\delta_{j,i+1}-\delta_{j,i-1},
 &\widetilde d(i,j)&=(-1)^{\delta_{i,-j}}d(i,j).
\end{aligned}
\end{equation}
Here $d(i,j)$ and $\widetilde d(i,j)$ are the coefficients
of $x$ in $Q_{ij}(x,y)$ and $Q^\imath_{ij}(x,y)$, respectively.
In particular, for opposite colors we have
\begin{equation}\label{U:eq:oppositeH}
 Q^\imath_{p,-p}(x,y)=
 \begin{cases}
 0&p=0,\\ 2p(x-y)&p=\pm\tfrac12,\\
 -1&p\ne0,\ |p|\ne\tfrac12 .
 \end{cases}
\end{equation}

For $\nu=\sum_j v_j\Lambda_j$, define the characters $c_i:X\to\{1,-1\}$ by
\begin{equation}\label{D:eq:characters}
 c_i(\nu)=(-1)^{f_i(\nu)},\qquad
 f_i(\nu)=
 \begin{cases}
 \displaystyle\sum_{\substack{j\le i-2\\j-i\in2\Z}}v_j,&i\ge0,\\[4pt]
 \displaystyle\sum_{\substack{j\ge i\\j-i\in2\Z}}v_j,&i<0.
 \end{cases}
\end{equation}
With $t_{ii}=1$ and $t_{ij}=Q_{ij}(1,0)$ for $i\ne j$, the
constants of \cite[(2.18)]{BWW} are
\begin{equation}\label{tij-1}
 t_{ij}=(-1)^{\delta_{j,i-1}},\qquad r_{ij}=c_i(\alpha_j)/t_{ij}.
\end{equation}
For $\lambda=[\widehat\lambda]$, set
\begin{equation}\label{D:eq:zeta}
\begin{aligned}
 \varsigma_i&=\delta_{i,1/2}-\delta_{i,0},
 &\qquad \zeta_i&=
 \begin{cases}
  1,&i>0,\\
  -\tfrac12,&i=0,\\
  2,&i=-\tfrac12,\\
  -1,&i<-\tfrac12,
 \end{cases}\\
 \gamma_i(\lambda)
   &=(-1)^{h_{-i}(\widehat\lambda)}
     \frac{c_i(\widehat\lambda)}{c_{-i}(\widehat\lambda)},
 & z_i(\lambda)&=\zeta_i\gamma_i(\lambda).
\end{aligned}
\end{equation}
The integers $\varsigma_i$ satisfy
$\varsigma_i+\varsigma_{-i}=-a_{i,-i}$ and are nonnegative for
$i\ne-i$, as in \cite[(3.2)]{BWW}. We write $z_i(\lambda)$ for the
scalar denoted by $\zeta_i(\lambda)$ in \cite[(3.20)--(3.23)]{BWW}.
See also \cite[Section~2.2]{GRSW} for the integral parameters.
     The following lemma verifies \cite[Hypothesis~3.3 and (3.19)]{BWW}
on both lattices and shows that $\gamma_i(\lambda)$ is independent
of the lift.
\begin{lemma}\label{U:lem:parameters}
Take the parameters in \eqref{D:eq:QH}--\eqref{D:eq:zeta} on either lattice $I$. Let $i, j\in I$ and $\lambda\in X^\imath$.
\begin{itemize} \item [(1)] We have $
 c_{i}(\alpha_j)=(-1)^{\delta_{j, i-1}}=t_{ij}$. If $i\neq 0$, then
$ c_{-i}(\tau\nu)=(-1)^{h_i(\nu)}c_i(\nu)$ for every  $\nu\in X$.
\item [(2)] $r_{ij}=1$ and
the following identities hold.
\begin{itemize}\item [(a)] $ Q_{-i,-j}(x,y)
  =r_{ij}r_{ji}r_{i,-j}r_{j,-i}Q_{ij}(-x,-y)
 =Q_{ij}(-x,-y)$.
 \item [(b)] $
x^{a_{i,-i}}Q_{-i,i}(x,-x)
     =(-1)^{\varsigma_i+1}\zeta_i\zeta_{-i}\in\C^\times,  \quad i\neq0$.\end{itemize}
\item [(3)]
Each $\gamma_i$ is a character of $X^\imath$ and
$\gamma_i(\lambda)\gamma_{-i}(\lambda)=(-1)^{\lambda_i}$. If $0\in I$, then
$\zeta_0=-\tfrac12$, $\gamma_0(\lambda)=(-1)^{t_0(\lambda)}$ and $
z_0(\lambda)=\tfrac12(-1)^{t_0(\lambda)+1}$.
\item [(4)] Translation by $-[\alpha_j]$ gives
$ \frac{z_i(\lambda-[\alpha_j])}{z_i(\lambda)}=\gamma_i(-[\alpha_j])
   =(-1)^{\delta_{j,i-1}+\delta_{j,1-i}}$.
\end{itemize}
\end{lemma}

\begin{proof}
Let $S_i$ be the set of indices in the sum defining $f_i$
in \eqref{D:eq:characters}. Thus
\[
 S_i=\begin{cases}
 \{i-2,i-4,\ldots\},&i\ge0,\\
 \{i,i+2,\ldots\},&i<0.
 \end{cases}
\]
Since $\alpha_j=2\Lambda_j-\Lambda_{j-1}-\Lambda_{j+1}$, we have
\[
 f_i(\alpha_j)\equiv
 \#\bigl(\{j-1,j+1\}\cap S_i\bigr)\pmod 2.
\]
Exactly one of $j-1,j+1$ lies in $S_i$ if and only if
\[
 \begin{cases}
 j-1=\max S_i=i-2,&i\ge0,\\
 j+1=\min S_i=i,&i<0.
 \end{cases}
\]
In either case this is equivalent to $j=i-1$.
For $i>0$, the reflection of the range for $f_{-i}$ is obtained
by adjoining $i$ to the range for $f_i$. For $i<0$, it is obtained
by deleting $i$.
Hence, for $i\ne0$,
$f_{-i}(\tau\nu)\equiv f_i(\nu)+h_i(\nu)\pmod 2$.
This proves (1).

By \textup{(1)} and \eqref{tij-1}, we have $r_{ij}=1$ on both
lattices. Reflection interchanges the cases $j=i+1$ and $j=i-1$,
and replacing $(x,y)$ by $(-x,-y)$ interchanges $x-y$ and $y-x$.
The other cases in \eqref{D:eq:QH} are unchanged.
This proves \textup{(a)}.
For \textup{(b)}, put $h=\tfrac12$. If $|i|>h$, the vertices $i$
and $-i$ are nonadjacent, and both sides are $1$ by \eqref{D:eq:QH}
and \eqref{D:eq:zeta}.
Indeed, $a_{i,-i}=0$ and $Q_{-i,i}(x,-x)=1$, while
$\varsigma_i=0$ and $\zeta_i\zeta_{-i}=-1$.
At the central edge, $a_{h,-h}=a_{-h,h}=-1$
and \eqref{D:eq:QH} gives
\[
  x^{-1}Q_{-h,h}(x,-x)=2,\qquad
  x^{-1}Q_{h,-h}(x,-x)=-2.
\]
These are the values of $(-1)^{\varsigma_i+1}\zeta_i\zeta_{-i}$
at $i=h$ and $i=-h$, respectively, since
$(\varsigma_h,\varsigma_{-h})=(1,0)$ and
$(\zeta_h,\zeta_{-h})=(1,2)$. This proves (2).

By \textup{(1)} and \textup{(2)}, together with
$\zeta_0=-\tfrac12$ when $0\in I$, the parameters satisfy
Hypothesis~3.3 and~(3.19) of \cite{BWW}.
The characters and normalizations are as in
\cite[(3.20)--(3.23)]{BWW}.  For $i\ne0$, applying part~\textup{(1)}
to $\tau\widehat\lambda$ yields
\[
  c_{-i}(\widehat\lambda)
  =(-1)^{h_{-i}(\widehat\lambda)}c_i(\tau\widehat\lambda).
\]
Substituting into \eqref{D:eq:zeta}, we obtain
\[
  \gamma_i(\lambda)
  =c_i(\widehat\lambda-\tau\widehat\lambda).
\]
Since $(1-\tau)(1+\tau)=0$, this expression is independent of
the lift and defines a character on $X^\imath$.
For $i=0$, the two characters in the quotient cancel, and
$h_0((1+\tau)\nu)=2h_0(\nu)$. Thus
$\gamma_0(\lambda)=(-1)^{t_0(\lambda)}$ is a character on
$X^\imath$, and $z_0(\lambda)=-\tfrac12(-1)^{t_0(\lambda)}$.
Finally, multiplying the defining expressions for $\gamma_i$
and $\gamma_{-i}$ yields
\[
  \gamma_i(\lambda)\gamma_{-i}(\lambda)
  =(-1)^{h_i(\widehat\lambda)+h_{-i}(\widehat\lambda)}
  =(-1)^{\lambda_i},
\]
since the two exponents differ by $2h_{-i}(\widehat\lambda)$.
This proves (3).

\textup{(4)}
Since $\gamma_i$ is a character, the translation factor is
$\gamma_i(-[\alpha_j])$. On either lattice, we use $-\alpha_j$
as a lift of $-[\alpha_j]$ and apply \eqref{D:eq:zeta} and
part~\textup{(1)}:
\[
\begin{aligned}
  \frac{z_i(\lambda-[\alpha_j])}{z_i(\lambda)}
  &=\gamma_i(-[\alpha_j])
  =(-1)^{-h_{-i}(\alpha_j)}
    \frac{c_i(-\alpha_j)}{c_{-i}(-\alpha_j)}\\
  &=(-1)^{a_{-i,j}}\frac{t_{-i,j}}{t_{ij}}=(-1)^{\delta_{j,i-1}+\delta_{j,1-i}}.
\end{aligned}
\]
The last equality uses \eqref{tij-1} and
$a_{-i,j}\equiv\delta_{j,-i-1}+\delta_{j,1-i}\pmod 2$.
For the integral case, see also \cite[Remark~2.3]{GRSW}.
This completes the proof of (4).
\end{proof}

Let
$\U$ be the graded $\C$-linear $2$-category defined by the
generators and relations of \cite[Definition~3.5]{BWW} with the
parameters fixed above. Its objects are the weights in $X^\imath$,
and its generating $1$-morphisms are
\[
 B_j1_\lambda\colon \lambda\longrightarrow\lambda-[\alpha_j]
 \qquad (j\in I,\ \lambda\in X^\imath).
\]

\subsection{Up--down tableaux}\label{D:sec:tableaux}

Recall that an $\ell$-multipartition is an ordered tuple
$\lambda=(\lambda^{(1)},\ldots,\lambda^{(\ell)})$ of partitions,
of size $|\lambda|=\sum_{b=1}^{\ell}|\lambda^{(b)}|$.
A node is a triple $\alpha=(r,c,b)$, where $r,c\geq1$ and
$1\leq b\leq\ell$. It is addable to $\lambda$ if it is outside
$\lambda$ and adjoining it gives an $\ell$-multipartition, and
removable from $\lambda$ if it belongs to $\lambda$ and removing
it gives an $\ell$-multipartition.
Its residue is $\res\alpha=u_b+c-r\in I$. Set
\[
\operatorname{res}_{\uu}^{\uparrow}(\alpha):=\res\alpha,
\qquad
\operatorname{res}_{\uu}^{\downarrow}(\alpha):=-\res\alpha,
\]
for addition and removal, respectively.

For $n\geq0$, let
$
\Lambda_{\ell,n}
=\left\{
\lambda\mid
\lambda\text{ is an }\ell\text{-multipartition},
|\lambda|\leq n,\ \
n-|\lambda|\in2\Z_{\geq0}
\right\}$.
Fix $\lambda\in\Lambda_{\ell,n}$. An up--down $\lambda$-tableau
of length $n$ is a sequence of $\ell$-multipartitions
$
 \s=(\s_0,\s_1,\ldots,\s_n)$ with
 $\s_0=\varnothing$ and $ \s_n=\lambda$.
At each step $\s_k$ is obtained from $\s_{k-1}$ by adding one
addable node or deleting one removable node, for $1\leq k\leq n$.
Write $\alpha_k$ for the unique node changed at step $k$.
Denote the set of these tableaux by $\Td_n(\lambda)$ and put
$\Shape(\s)=\s_n$.
We also use $\mu+\alpha$ and $\mu-\alpha$ for
$\mu\cup\{\alpha\}$ and $\mu\setminus\{\alpha\}$.
The signed residue sequence of $\s$ is
$\ii^\s=(i_1^\s,\ldots,i_n^\s)$, where
\[
 i_k^\s=
 \begin{cases}
  \res_\uu^\uparrow(\alpha_k),&\s_k=\s_{k-1}+\alpha_k,\\
  \res_\uu^\downarrow(\alpha_k),&\s_k=\s_{k-1}-\alpha_k.
 \end{cases}
\]
The shapes distinguish additions from removals even when
$\res\alpha_k=0$. In the corresponding diagram, the strands are colored from right to left by
$i_1^\s,\ldots,i_n^\s$.
Recall $S_n(\uu)$ from \eqref{snnn}.
This set is finite since there are only finitely many up--down tableaux
of length $n$. Distinct tableaux may have the same residue sequence.
At rank zero, set
$S_0(\uu)=\{\emptyset\}$.

Following \eqref{ideltab},
 write
 $(\s_{\leq k},\xi)
 :=(\s_0,\ldots,\s_k,\nu_1,\ldots,\nu_r)$ for $0\leq k\leq n$ if
$\s_{\leq k}=(\s_0,\ldots,\s_k)$ and
if $\xi=(\nu_1,\ldots,\nu_r)$ continues $\s_{\leq k}$ by
single-node additions or removals. With starting shape $\mathfrak s_k$ understood, if
$\xi=(\s_{k+1},\ldots,\s_n)$, then
$\ii^\xi=(\ii^\s)_{>k}$.
If $\s$ has no removal steps, it is identified with a standard
multipartition tableau by entering $k$ in the unique node of $\s_k\setminus\s_{k-1}$.

For $\ii,\jj\in I^n$, the notation
$\jj\overset r\sim\ii$ means
\begin{equation}\label{D:eq:E-support}
  j_q=i_q\quad(q\ne r,r+1),\qquad
  i_{r+1}=-i_r,\qquad j_{r+1}=-j_r.
\end{equation}
Write $s_r\mathbf i$ for the sequence obtained by interchanging entries $r$ and $r+1$ of $\mathbf i$.

\subsection{Weights and dot polynomials}\label{D:sec:coeff}
Fix $\ii=(i_1,\ldots,i_n)\in I^n$, $a\in I$ and $1\le r\le n+1$.

By \eqref{D:eq:prefix-region} we obtain
\begin{equation}\label{D:eq:region}
 \lambda^{(r)}(\ii)_a
 =\kappa_a-\sum_{q<r}(a_{a,i_q}-a_{-a,i_q}).
\end{equation}
Set
\begin{equation}\label{D:eq:b-prefix}
 b_{a,r}(\ii):=\varsigma_a-\lambda^{(r)}(\ii)_a.
\end{equation}
Put
\begin{equation}\label{D:eq:g-shift}
 g(p;\nu)=1+\varsigma_{-p}+\nu_p,
\end{equation}
so $g(-a;\lambda^{(r)}(\ii))=1+b_{a,r}(\ii)$.
For each $\ii$ take the free associative algebra with identity
$\ee_\ii$ on symbols $y_q(\ii)=y_q\ee_\ii$ for $1\le q\le n$.
We consider formal Laurent series in a central variable $w$ of the form
\begin{equation}\label{D:eq:laurent-prefix}
 G(w)=\sum_{k\leq N} a_k w^k,\qquad N\in\Z.
\end{equation}
We fix the order of the factors for later evaluation in the free
algebras of Subsection~\ref{D:sec:free}, where dots on distinct
strands need not commute. Set
\begin{equation}\label{faq}
 \begin{aligned}
 F_{a,q}(w;\ii)&:=
 (w\ee_\ii-y_q(\ii))^{a_{a,i_q}}
 (w\ee_\ii+y_q(\ii))^{-a_{-a,i_q}},\\
 N_{a,r}(w;\ii)&:=
 w^{\varsigma_a-\kappa_a}
 F_{a,r-1}(w;\ii)\cdots F_{a,1}(w;\ii).
 \end{aligned}
\end{equation}

We expand negative powers at $w=\infty$.

For $r=1$, the product is empty and
$N_{a,1}(w;\ii)=w^{\varsigma_a-\kappa_a}\ee_{\ii}$.
For $1\leq q<r$, the ordered product in~\eqref{faq} gives
$N_{a,q+1}(w;\ii)=F_{a,q}(w;\ii)\,N_{a,q}(w;\ii)$.

Expanding the factors in~\eqref{faq} in powers of
$w^{-1}$ and
using~\eqref{D:eq:region}, we obtain
\[
  N_{a,r}(w;\ii)
  = w^{b_{a,r}(\ii)}\ee_{\ii}
    + \sum_{s\geq 1} N_{a,r}^{(s)}(\ii)\,w^{b_{a,r}(\ii)-s},
\]
where  $N_{a,r}^{(s)}(\ii)$ is a finite linear combination
of ordered monomials $y_{r-1}(\ii)^{v_{r-1}}\cdots y_1(\ii)^{v_1}$
with $\sum_{i=1}^{r-1} v_i=s$.

For $G=G(w)$ as in \eqref{D:eq:laurent-prefix}, write $[G]_{w^k}=a_k$ for the coefficient of
$w^k$, and $[G]_{\geq0}$ and $[G]_{<0}$ for its nonnegative and
negative parts, respectively. With $G=z_a(\lambda^{(r)}(\ii))N_{a,r}(w;\ii)$,
set
\begin{equation}\label{D:eq:P} P_{a,r}(w;\ii)=[G]_{\geq0}-\frac{\delta_{a,0}}{2w}\ee_{\ii},
 \quad
 D_{a,r}(w;\ii)=[G]_{<0}+\frac{\delta_{a,0}}{2w}\ee_{\ii}.
 \end{equation}
Thus $
 P_{a,r}(w;\ii)+D_{a,r}(w;\ii)
 =z_a(\lambda^{(r)}(\ii))N_{a,r}(w;\ii)$. See
\cite[(3.26)--(3.27)]{BWW} for the fixed-vertex convention.
Define the
\emph{dot polynomials} $\pi_{a,r}^{(k)}(\ii)$ and
$\beta_{a,r}^{(d)}(\ii)$ by the expansions
\begin{equation}\label{D:eq:pi-beta}
\begin{aligned}
 P_{a,r}(w;\ii)
 &=\sum_{k\geq0}\pi_{a,r}^{(k)}(\ii)w^k
   -\frac{\delta_{a,0}}{2w}\ee_\ii,\\
 D_{a,r}(w;\ii)
 &=\sum_{d\geq0}\beta_{a,r}^{(d)}(\ii)w^{-d-1}.
\end{aligned}
\end{equation}
These are ordered polynomials in $y_q\ee_\ii$ with $q<r$.
Lemmas~\ref{C:lem:transport} and~\ref{C:lem:bubble-leg} give their
categorical interpretation.

\begin{lemma}\label{D:lem:zero-loop}
Fix $\ii\in I^n$ and $1\leq r\leq n+1$, and put
$\lambda=\lambda^{(r)}(\ii)$. For $a\in I$, write
$b=b_{a,r}(\ii)=\varsigma_a-\lambda_a$ and $z=z_a(\lambda)$.
Set $N_{a,r}^{(0)}(\ii)=\ee_\ii$ and $N_{a,r}^{(s)}(\ii)=0$ for $s<0$.
Assign degree $0$ to $\ee_\ii$ and degree $2$ to each $y_q(\ii)$.
\begin{enumerate}[label=\textup{(\arabic*)},leftmargin=*,itemsep=2pt]
\item For integers $k,d\geq0$,
$\pi_{a,r}^{(k)}(\ii)=zN_{a,r}^{(b-k)}(\ii)$ and $
 \beta_{a,r}^{(d)}(\ii)=zN_{a,r}^{(b+d+1)}(\ii)
                       +\frac{\delta_{a,0}\delta_{d,0}}{2}\ee_\ii $.
In particular, $\pi_{a,r}^{(k)}(\ii)=0$ for $k>b$.
Both coefficients are finite linear
combinations of ordered monomials in the dots $y_q(\ii)$ with $q<r$.
When nonzero, they are homogeneous of degrees $2(b-k)$ and
$2(b+d+1)$, respectively. For $r=1$ they lie in $\C \ee_\ii$.
\item If $0\in I$, then $\pi_{0,r}^{(k)}(\ii)=0$ for every $k\geq0$ and
$
 \beta_{0,r}^{(0)}(\ii)
  =\frac{1-(-1)^{\,m_0+\#\{1\leq q<r\,\mid\,i_q=\pm1\}}}{2}\,\ee_\ii $.
\end{enumerate}
\end{lemma}

\begin{proof}
For \textup{(1)}, factor out $w^{a_{a,i_q}-a_{-a,i_q}}$
from each $F_{a,q}(w;\ii)$ in \eqref{faq}. This gives
\[
 F_{a,q}(w;\ii)=w^{a_{a,i_q}-a_{-a,i_q}}
 (\ee_\ii-y_q(\ii)w^{-1})^{a_{a,i_q}}
 (\ee_\ii+y_q(\ii)w^{-1})^{-a_{-a,i_q}}.
\]
In the remaining
series, the coefficient of $w^{-v}$ is a scalar multiple of
$y_q(\ii)^v$, with constant term $\ee_\ii$. This follows by
expanding the two factors in $y_q(\ii)w^{-1}$, using formal
inverses for negative exponents. By \eqref{D:eq:region}, the
leading exponent of $N_{a, r}(w; \ii)$ 
is
\[
  \varsigma_a-\kappa_a
  +\sum_{q<r}(a_{a,i_q}-a_{-a,i_q})
  =\varsigma_a-\lambda_a=b.
\]
Its leading coefficient is $\ee_\ii$.

Thus the term with index $s$ in $N_{a,r}(w;\ii)$ is
$N_{a,r}^{(s)}(\ii)w^{b-s}$.
Since $k\geq0$, the coefficient of $w^k$ in $P_{a,r}$ is
that of $w^k$ in $zN_{a,r}$. This selects $s=b-k$.
Similarly, since $-d-1<0$, the negative part of $zN_{a,r}$
contributes $zN_{a,r}^{(b+d+1)}(\ii)$ to the coefficient of
$w^{-d-1}$ in $D_{a,r}$.
The correction term in $D_{a,r}$
contributes $\ee_\ii/2$ precisely when $a=d=0$.

Each monomial contributing to $N_{a,r}^{(s)}(\ii)$ in the ordered
product~\eqref{faq} has the form
$y_{r-1}(\ii)^{v_{r-1}}\cdots y_1(\ii)^{v_1}$,
where the $v_q$ are nonnegative integers with $\sum_{q<r}v_q=s$.
Only finitely many tuples occur for each $s$, and each such
monomial has degree $2\sum_{q<r}v_q=2s$. Taking $s=b-k$ and
$s=b+d+1$ gives the asserted degrees of the two coefficients.
The correction term $\ee_\ii/2$ occurs only when $a=d=0$.
In that case $b=-1$, so $2(b+d+1)=0$.
For $r=1$, the product in \eqref{faq} is empty, so
$N_{a,1}^{(s)}(\ii)=0$ for $s>0$ and the resulting coefficients
are scalar multiples of $\ee_\ii$.
If $k>b$, then $b-k<0$ and $N_{a,r}^{(b-k)}(\ii)=0$.

For \textup{(2)}, $\lambda_0=0$ and $\varsigma_0=-1$, so $b_{0,r}=-1$.
Part~\textup{(1)} gives the vanishing of all $\pi_{0,r}^{(k)}(\ii)$.
Taking $d=0$ in part~\textup{(1)} selects
$N_{0,r}^{(0)}(\ii)=\ee_\ii$ and includes the correction $\ee_\ii/2$.
Hence
\begin{equation}\label{beta0}
  \beta_{0,r}^{(0)}(\ii)
  =\left(z_0(\lambda)+\frac12\right)\ee_\ii.
\end{equation}
By \eqref{D:eq:zeta} and Lemma~\ref{U:lem:parameters},
\begin{equation}\label{z_01}
  z_0(\lambda)=\zeta_0\gamma_0(\lambda)
              =-\frac12(-1)^{t_0(\lambda)}.
\end{equation}
To compute $t_0(\lambda)$, take
$\widehat\lambda=\widehat\kappa-\sum_{q<r}\alpha_{i_q}$
as a lift. We have $h_0(\widehat\kappa)=m_0$ and
\[
  h_0(\alpha_j)=2\delta_{j,0}-\delta_{j,1}-\delta_{j,-1}.
\]
Thus only the strands of color $1$ or $-1$ contribute to the
change of parity, and
\begin{equation}\label{t01}
  t_0(\lambda)
  \equiv t_0(\kappa)-\sum_{q=1}^{r-1}h_0(\alpha_{i_q})
  \equiv m_0+\#\{1\leq q<r\mid i_q=\pm1\}
  \pmod 2.
\end{equation}
Substituting \eqref{z_01} and \eqref{t01} into \eqref{beta0}
gives the formula in \textup{(2)}.
\end{proof}

\subsection{The principal quotient}
\label{C:sec:quotient}
We use the parameters of Subsection~\ref{D:sec:integer-data}
and the fixed-vertex relation \cite[(3.53)]{BWW}.
Red diagrams represent $2$-morphisms in $\U$ or their images
in the principal cyclotomic quotient $\Q$ of Definition~\ref{C:def:quotient}.
For example,
\[
 1_{B_i1_\lambda}=\GnineWeightedIdentity{GnineCategory}{i}{\lambda}.
\]
The following table gives the generating $2$-morphisms of
$\U$ and their degrees \cite[Table~3]{BWW}.
The rightmost region in each diagram has weight $\lambda$.
Put $b=\varsigma_i-\lambda_i$.
\begin{center}
  \begin{tabular}{@{}l@{\quad}c@{\qquad}l@{\qquad}c@{}}
    \toprule
    Generator & Diagram & Source and target & Degree \\
    \midrule
    Dot
      & \GnineDot{GnineCategory}{i}
      & $B_i1_\lambda \Rightarrow B_i1_\lambda$
      & $2$ \\[2pt]
    Crossing
      & \GnineCross{GnineCategory}{i}{j}
      & $B_i B_j1_\lambda \Rightarrow B_j B_i1_\lambda$
      & $-a_{ij}$ \\[2pt]
    Cup
      & \GnineCup{GnineCategory}{-i}{i}
      & $1_\lambda \Rightarrow B_{-i}B_i1_\lambda$
      & $1+\varsigma_i-\lambda_i$ \\[2pt]
    Cap
      & \GnineCap{GnineCategory}{-i}{i}
      & $B_{-i}B_i1_\lambda \Rightarrow 1_\lambda$
      & $1+\varsigma_i-\lambda_i$ \\[2pt]
    Bubble ($0\leq n\leq b$)
      & \begin{tikzpicture}[gnine diagram]
          \draw[GnineCategory] (0,0) circle (.27);
          \node at (0,0) {$\scriptstyle n$};
          \node[anchor=east] at (-.30,0) {$\scriptstyle -i$};
          \node[anchor=west] at (.30,0) {$\scriptstyle i$};
        \end{tikzpicture}
      & $1_\lambda \Rightarrow 1_\lambda$
      & $2n$ \\
    \bottomrule
  \end{tabular}
\end{center}
The label $n$ specifies the degree $2n$. A loop with $d$ dots on
its right leg has degree $2(b+1+d)$. Thus for $n\ge\max\{0,b+1\}$
the bubble of degree $2n$ is a loop with $d=n-b-1$ dots on its
right leg. If $b<0$, there is no bubble generator of index $i$ at
$\lambda$. A loop with $d\geq0$ and $b+1+d<0$ vanishes by
\cite[(3.27) and (3.30)]{BWW}.

In the generating series for dotted loops, the coefficient of
$w^{-d-1}$ is the loop with $d$ dots on its right leg.
Assigning degree $2$ to $w$ gives $2(b+d+1)-2(d+1)=2b$.
Hence the generating series is homogeneous of degree $2b$.

For $\ii=(i_1,\ldots,i_n)\in I^n$, the corresponding sequence object
in \eqref{MnXnQn} is
\[
 M_\ii=B_{i_n}\cdots B_{i_1}1_\kappa
 \colon\kappa\longrightarrow\lambda^{(n+1)}(\ii).
\]
We number the strands from right to left. The region with $r-1$
strands to its right has weight $\lambda^{(r)}(\ii)$, with
$\lambda^{(1)}(\ii)=\kappa$. Thus appending $a$ to $\ii$ adds a
strand on the far left. When we list the colors of a diagram from
left to right, they occur in the reverse of the residue order.
We compose diagrams from bottom to top.

\subsubsection{The boundary ideal}
The principal $2$-representation has categories
$\mathcal P_\kappa(\lambda)=\Hom_{\U}(\kappa,\lambda)$, with
$\U$ acting by horizontal composition on the left. We allow finite
direct sums and grading shifts. Write $\ast$ for horizontal
composition and $\circ$ for vertical composition, and put
$\Hom^\bullet=\bigoplus_{d\in\Z}\Hom^d$.

A bubble of index $a$ has left color $-a$ and right color $a$.
At $\kappa$ the normalized series of \cite[(3.26)--(3.30)]{BWW} is
\begin{equation}\label{eq:boundary-series}
 \mathcal N_a(w;\kappa)
 =w^{b_a}1_{1_\kappa}+\sum_{s\geq1} n_{a,s}w^{b_a-s},
 \qquad b_a=\varsigma_a-\kappa_a .
\end{equation}
Here $n_{a,s}\in\End^{2s}_{\U}(1_\kappa)$ and
$b_a=b_{a,1}(\emptyset)$ by \eqref{D:eq:region}.

\begin{definition}[The principal cyclotomic quotient]\label{C:def:quotient}
Let $\mathcal I_\kappa$ be the smallest family of ideals of
$\mathcal P_\kappa$ closed under grading shifts and horizontal
composition on the left and containing
\[
 x^{m_i}1_{B_i1_\kappa}\quad(i\in I),\qquad
 n_{a,s}\quad(a\in I,\ s\geq1),
\]
where $x$ denotes the dot on $B_i1_\kappa$. Put
$\Q(\lambda)=\mathcal P_\kappa(\lambda)/\mathcal I_\kappa(\lambda)$
and let $\Q$ be the additive direct sum of these categories.
\end{definition}

In $\Q$ we have
\[
 \GnineSeriesBubble{GnineCategory}{-a}{w}{\kappa}
   =w^{\varsigma_a-\kappa_a}1_{1_\kappa}.
\]
Adding the remaining strands to the left of
$x^{m_{i_1}}1_{B_{i_1}1_\kappa}=0$ gives
$x_1^{m_{i_1}}1_{M_\ii}=0$. In particular, $1_{B_i1_\kappa}=0$
if $m_i=0$.

For $M,N\in\mathcal P_\kappa(\lambda)$, the space
$\mathcal I_\kappa(M,N)$ is spanned by composites
\[
 M\xrightarrow{\,v\,}HS\xrightarrow{\,1_H\ast\gamma\,}HT
   \xrightarrow{\,u\,}N
\]
and their grading shifts. Here $\gamma:S\Rightarrow T$ runs through
the generators in Definition~\ref{C:def:quotient} and $H$ runs through
composable $1$-morphisms. This span contains the generators and is
closed under composition with arbitrary morphisms on either end
and under the left action of $1$-morphisms. For $\theta:H\Rightarrow K$
and $f\in\mathcal I_\kappa(M,N)$, interchange gives
$\theta\ast f=(1_K\ast f)\circ(\theta\ast1_M)$.
Thus the left action descends. The generators are homogeneous of
degrees $2m_i$ and $2s$, so $\Q$ is graded.

Throughout this section we attach all exterior strands to a local
identity in $\U$ before taking its image in $\Q$. In particular, the
rightmost region of the resulting diagram has weight $\kappa$.

\begin{lemma}[Reflection]\label{G:lem:reflection}
Horizontal reflection gives degree-preserving $\C$-linear maps
\[
 *:\Hom^\bullet_{\Q}(M_\ii,M_\jj)\longrightarrow
 \Hom^\bullet_{\Q}(M_\jj,M_\ii),\qquad
 (fg)^*=g^*f^*,\quad f^{**}=f.
\]
It fixes dots and boundary bubble coefficients, interchanges cups
and caps, and reverses each crossing.
\end{lemma}
\begin{proof}
By Lemma~\ref{U:lem:parameters}, $r_{ij}=1$. Thus the primed
parameters of \cite[Section~3.3]{BWW} agree with ours, and the crossing
factor $r_{ji}^{-1}$ in \cite[(3.51)]{BWW} is $1$. That symmetry
fixes the normalized series, hence each $n_{a,s}$, and fixes
$x^{m_i}1_{B_i1_\kappa}$. For $\gamma=x^{m_i}1_{B_i1_\kappa}$,
\[
 \GboundaryFactor{M}{v}{u}{N}
   \ \xmapsto{\ *\ }\quad
 \GboundaryFactor{N}{u^*}{v^*}{M}
 =v^*(1_H\ast\gamma)u^*\in\mathcal I_\kappa .
\]
For $\gamma=n_{a,s}$ the same calculation holds with no strand
through $\gamma$. Thus reflection descends to $\Q$. Its square fixes each
generator. On matrices we also transpose the summand indices.
\end{proof}

\subsubsection{The boundary bubble algebra}
At $\kappa$ the infinite-Grassmannian identity \cite[(3.31)]{BWW} is
\[
 \underbrace{\GnineSeriesBubble{GnineCategory}{a}{w}{\kappa}}
     _{\mathcal N_{-a}(w;\kappa)}
 \circ
 \underbrace{\GnineSeriesBubble{GnineCategory}{-a}{-w}{\kappa}}
     _{\mathcal N_a(-w;\kappa)}
 =(-1)^{b_a}w^{-a_{a,-a}}1_{1_\kappa}.
\]
The prescribed monomials satisfy it since
$b_a+b_{-a}=\varsigma_a+\varsigma_{-a}=-a_{a,-a}$.
At $a=0$ their product is $-w^{-2}$. By \cite[(3.26), (3.27) and
(3.53)]{BWW} the undotted loop of color zero is
$(z_0(\kappa)+\tfrac12)1_{1_\kappa}
=\tfrac{1-(-1)^{m_0}}2\,1_{1_\kappa}$.

Write $G_a(t)=1+\sum_{s\ge1}n_{a,s}t^s$. Removing the leading
powers gives $G_{-a}(t)G_a(-t)=1$.

We need only the action of the boundary coefficients in $\Q$.
Choose the positive representatives of the two-element orbits.
The positive-degree generators of the polynomial algebra $R^\imath$
of \cite[Definition~5.8 and (5.17)]{BWW} act at $\kappa$ by
\[
 n_{a,s}\quad(a>0,\ s\ge1),\qquad
 n_{0,2s-1}\quad(0\in I,\ s\ge1).
\]
For $f:M\to N$ and a boundary coefficient $v$, interchange gives
\[
 \GnineMoreBoundaryBottom=\GnineMoreBoundaryTop,\qquad
 f\circ(1_M\ast v)=(1_N\ast v)\circ f .
\]
Thus the right $R^\imath$-action on morphisms in $\Q$ factors
through the augmentation by Definition~\ref{C:def:quotient}.
Here and below we apply the finite-rank results to a symmetric
interval $J$ containing the colors of a given diagram and the
support of $\widehat\kappa$. Use $X_K$ from
Subsection~\ref{D:sec:integer-data} and its dual
$Y_K=\bigoplus_{a\in K}\Z h_a$. All region weights lie in $X_K$,
and the roots and coroots indexed by $J$ have the same pairings
as in the full lattice. The defining relations on these colors
are unchanged.

\subsubsection{Evaluation of bubbles}
Write $\mathcal N_a(w;\lambda)$, $P_a(w;\lambda)$ and
$D_a(w;\lambda)$ for the normalized series, the shaded bubble
series and the series of dotted loops in \cite[(3.26)--(3.27)]{BWW}.
Thus $z_a(\lambda)\mathcal N_a=P_a+D_a$. For $a=0$ we have
$P_0(w;\lambda)=-1_{1_\lambda}/(2w)$.

For $\ii\in I^n$ evaluate the ordered dot polynomials of
\eqref{D:eq:pi-beta} by sending $\ee_\ii$ to $1_{M_\ii}$ and
$y_q\ee_\ii$ to the dot $x_q$ on strand $q$ of $M_\ii$. We retain the
notation for these polynomials after evaluation.

\begin{lemma}\label{C:lem:transport}
Let $a\in I$, $\ii\in I^n$ and $1\leq r\leq n+1$.
In the region of weight $\lambda=\lambda^{(r)}(\ii)$ with
$r-1$ strands to its right, the three series have images
\[
 \mathcal N_a(w;\lambda)\longmapsto N_{a,r}(w;\ii),\qquad
 P_a(w;\lambda)\longmapsto P_{a,r}(w;\ii),\qquad
 D_a(w;\lambda)\longmapsto D_{a,r}(w;\ii)
\]
in $\End^\bullet_{\Q}(M_\ii)((w^{-1}))$.
In particular, the coefficients of $w^k$ in $P_a$ and $w^{-d-1}$
in $D_a$ give $\pi_{a,r}^{(k)}(\ii)$ and $\beta_{a,r}^{(d)}(\ii)$
for $k,d\geq0$.
\end{lemma}
\begin{proof}
For \eqref{D:eq:QH}, the rational function of \cite[(2.36)]{BWW} is
$R_{a,j}(w,x)=(w-x)^{-a_{a,j}}$, including $a=j$. Hence the
one-strand slide \cite[(3.32)]{BWW} multiplies the normalized series by
\[
 (-1)^{a_{-a,j}}\frac{R_{-a,j}(-w,x)}{R_{a,j}(w,x)}
   =(w-x)^{a_{a,j}}(w+x)^{-a_{-a,j}} .
\]
Here $x$ is the dot on the $j$-strand. The series $R_{a,j}(w,x)$ is
invertible at $w=\infty$ since its leading coefficient is $1$.
With $\nu$ the weight on the right, the identity is
\[
 \GnineProofSlideLeft
   =(w-x)^{a_{a,j}}(w+x)^{-a_{-a,j}}\GnineProofSlideRight .
\]
For $1\leq q<r$ take $j=i_q$ and $\nu=\lambda^{(q)}(\ii)$.
Attach the first $q-1$ strands on the right and the last $n-q$
on the left. If $Z_q$ denotes the image of the normalized series
with $q-1$ strands to its right, then in $\Q$ we have
\[
 Z_1=w^{\varsigma_a-\kappa_a}1_{M_\ii},\qquad
 Z_{q+1}=F_{a,q}(w;\ii)Z_q.
\]
Hence $Z_r=N_{a,r}(w;\ii)$ in the order of \eqref{faq}.
This also covers $r=1$ and $r=n+1$.

Splitting $z_a(\lambda)Z_r$ as in \eqref{D:eq:P} gives the images
of $P_a$ and $D_a$ by \cite[(3.26)--(3.27)]{BWW}.
Formula~\eqref{D:eq:pi-beta} gives the coefficients. For
$b=b_{a,r}(\ii)$ they are finite sums of dot monomials of degrees
$2(b-k)$ and $2(b+d+1)$, respectively, by
Lemma~\ref{D:lem:zero-loop}.

At $a=0$ the normalized series starts with $w^{-1}1_{M_\ii}$.
Since $P_{0,r}(w;\ii)=-1_{M_\ii}/(2w)$, we have
$\pi_{0,r}^{(k)}(\ii)=0$ for $k\geq0$. The term $1_{M_\ii}/(2w)$ in $D_{0,r}$ gives
\[
 \beta_{0,r}^{(0)}(\ii)
 =\bigl(z_0(\lambda)+\tfrac12\bigr)1_{M_\ii}
 =\frac{1-(-1)^{m_0+\#\{q<r\,\mid\,i_q=\pm1\}}}{2}\,1_{M_\ii}
\]
by the torsion calculation in Lemma~\ref{D:lem:zero-loop}.
\end{proof}

\begin{lemma}[Dots on a closed loop]\label{C:lem:bubble-leg}
Let $\nu\in I^m$, $b\in I$ and $1\leq r\leq m+1$. Insert $(b,-b)$
after the first $r-1$ entries of $\nu$ to obtain $\jj$. In $\Q$ let
\[
 U_b:M_\nu\longrightarrow M_\jj,\qquad
 C_b:M_\jj\longrightarrow M_\nu
\]
be the cup and cap on these strands. For $d\geq0$,
\[
 C_b x_r^d U_b=\beta_{b,r}^{(d)}(\nu),\qquad
 C_b x_{r+1}^d U_b=(-1)^d\beta_{b,r}^{(d)}(\nu).
\]
\end{lemma}
\begin{proof}
By \cite[(3.34)]{BWW} and Lemma~\ref{C:lem:transport}, suppressing
the exterior strands, we have
\[
 C_b x_{r+1}^d U_b
 =\GlegDots{b}{d}{0}
 =(-1)^d\GlegDots{b}{d}{1}
 =(-1)^d\cf{D_{b,r}(w;\nu)}{-d-1}
 =(-1)^d\beta_{b,r}^{(d)}(\nu).
\]
The second loop is $C_b x_r^d U_b$.
\end{proof}

For $\ii\overset r\sim\jj\overset r\sim\kk$, delete positions
$r,r+1$ to obtain $\nu$. Put $(a,b,c)=(i_r,j_r,k_r)$.
With $C_a:M_\ii\to M_\nu$ and $U_c:M_\nu\to M_\kk$ we obtain
\[
 \Gcatpic{\GblueComposite{0}}
   =(-1)^d\Gcatpic{\GblueComposite{1}}
   =(-1)^d\,\GnineProofSevenBb
   =(-1)^d\,U_c C_a\,\beta_{b,r}^{(d)}(\ii).
\]
The loop in the third diagram is in the region of weight
$\lambda^{(r)}(\ii)$. Interchange gives
$\beta_{b,r}^{(d)}(\nu) C_a=C_a\beta_{b,r}^{(d)}(\ii)$,
since the polynomial involves only the first $r-1$ entries,
which are common to $\ii$ and $\nu$.

\section{Adjunction and the rank filtration}\label{G:sec:rank}
We work in $\Q$ throughout this section. All tensor products over
a graded algebra use the ordinary balancing relation, without a sign.

\subsection{Finite sums and adjunction}
\begin{lemma}\label{G:lem:finsupp}
At every rank $n$ only finitely many $\ii\in I^n$ satisfy $M_\ii\ne0$.
\end{lemma}
\begin{proof}
If $M_{(\ii,a)}\ne0$, then $M_\ii\ne0$ by left stability. Moreover
\[
 a\in\{u_1,\ldots,u_\ell\}\cup
 \bigcup_{s=1}^n\{i_s,-i_s,i_s-1,i_s+1\}.
\]
Otherwise each crossing of $a$ with an $i_s$ squares to the
identity by \cite[(3.38)]{BWW}. Moving $a$ to the right and back gives
\[
 1_{M_{(\ii,a)}}=\GdoubleThrough{1}=\GdoubleThrough{0}=0,
\]
since the middle sequence is $(a,\ii)$ and $m_a=0$.
Induct on $n$, starting with the empty sequence.
\end{proof}

On finite direct sums of sequence objects, put
$\Bfun=\bigoplus_{a\in I}B_a$.
Thus $\Bfun X_n=X_{n+1}$, with zero summands omitted. Forgetting
degrees, $\Bfun$ is self-adjoint. Write
\[
 \eta_M:M\longrightarrow\Bfun^2 M,\qquad
 \epsilon_M:\Bfun^2M\longrightarrow M
\]
for the sum of the cups and the sum of the caps, respectively.
In diagrams for $\Bfun$, an unlabeled strand denotes the sum over
colors. Only opposite pairs contribute to a cup or cap.
The triangle identities reduce
on each color to \cite[(3.33)]{BWW}. In particular
$\epsilon_M=\eta_M^*$. We first compute the degree shifts
for each color separately.

\begin{lemma}\label{C:lem:strand-adjunction}
Let $\mu=\nu-[\alpha_a]$, $F=B_a1_\nu$ and $G=B_{-a}1_\mu$.
For $M=M_\ii$, $N=M_\jj$ and $d\in\Z$, adjunction gives
\[
\begin{aligned}
 \Hom^d_{\Q}(FM,N)&\cong\Hom^{d+g(-a;\nu)}_{\Q}(M,GN)
    &&(M\in\Q(\nu),\ N\in\Q(\mu)),\\
 \Hom^d_{\Q}(M,FN)&\cong\Hom^{d+g(-a;\nu)}_{\Q}(GM,N)
    &&(M\in\Q(\mu),\ N\in\Q(\nu)).
\end{aligned}
\]
\end{lemma}
\begin{proof}
Let $(\eta,\epsilon)$ and $(\bar\eta,\bar\epsilon)$ be the units and
counits of $F\dashv G$ and $G\dashv F$, respectively. By
\cite[Table~3]{BWW} and $\varsigma_a+\varsigma_{-a}=-a_{a,-a}$,
\[
 \deg\eta=\deg\bar\epsilon=g(-a;\nu),\qquad
 \deg\epsilon=\deg\bar\eta=g(a;\mu)
 =1+\varsigma_{-a}+\nu_a-(2-a_{a,-a})=-g(-a;\nu).
\]
The maps and their inverses are
\[\scalebox{0.85}{$
 \begin{array}{c@{\qquad\qquad}c}
 f\mapsto (Gf)\eta_M & g\mapsto\epsilon_N(Fg)\\[3pt]
 \GnineProofAdjCapSource\ \longmapsto\ \GnineProofAdjCapImage&
 \GnineFinalInverseCapSource\ \longmapsto\ \GnineFinalInverseCapImage\\[4pt]
 f\mapsto\bar\epsilon_N(Gf)&g\mapsto(Fg)\bar\eta_M\\[3pt]
 \GnineProofAdjCupSource\ \longmapsto\ \GnineProofAdjCupImage&
 \GnineFinalInverseCupSource\ \longmapsto\ \GnineFinalInverseCupImage
 \end{array}$}
\]
These maps descend to $\Q$ by left stability of the ideal in
Definition~\ref{C:def:quotient}. The triangle identities show that
the maps in each row are inverse.
\end{proof}

In particular, for each $M,N$ we have inverse vector space maps
\begin{equation}\label{G:eq:ungraded-adjunction}
 \Hom^\bullet(\Bfun M,N)
 \underset{g\mapsto\epsilon_N\Bfun(g)}{\overset{f\mapsto\Bfun(f)\eta_M}
 {\rightleftarrows}}
 \Hom^\bullet(M,\Bfun N).
\end{equation}
We omit $\Q$ from the notation. There need not be a common
degree shift for all colors.

\subsection{The quotient at rank \texorpdfstring{$r$}{r}}\label{S:sec:reductions}

Let $A=\bigoplus_{m,n\ge0}\Hom^\bullet_{\Q}(X_m,X_n)$, with
multiplication by composition and anti-involution $*$ from
Lemma~\ref{G:lem:reflection}. Put $1_r=1_{X_r}$ and
\[
 F_{\le r}=\sum_{s=0}^r A1_sA,\qquad F_{<r}=\sum_{0\le s<r}A1_sA,\qquad
 A^{(r)}=A/F_{<r},\qquad T_r=1_rA^{(r)}1_r .
\]
We call $F_{\le r}/F_{<r}$ the rank-$r$ layer. The ideals
are homogeneous. The filtration of $1_nA1_m$ ends at
$\min(m,n)$, since every morphism factors through each endpoint.
Write
\[
 U_{n,r}=1_nA^{(r)}1_r,\qquad V_{r,m}=1_rA^{(r)}1_m,\qquad
 c_{n,r}=
 \begin{cases}
 \binom nr(n-r-1)!!\,\ell^{(n-r)/2},&n-r\in2\Z_{\ge0},\\
 0,&\text{otherwise},
 \end{cases}
\]
where $(-1)!!=1$.

For $n<r$ the modules $U_{n,r},V_{r,n}$ are zero. They also vanish
when $n-r$ is odd, since the generators preserve the parity of
the number of strands. For the moment we use only the natural
surjection $Q_r=1_rA1_r\twoheadrightarrow T_r$.

Let $H_n=H_n(\uu)$ be the ordinary cyclotomic type-$A_\infty$
KLR algebra, with dots $\widehat y_r$, crossings $\widehat\psi_r$,
and cyclotomic exponents $m_a$. Set $H_0=\C$. We take the direct
sum over residue contents of size $n$, so the local relations
apply to all $\ii\in I^n$. Only finitely many residue idempotents
are nonzero.
Indeed a final color distinct from, and nonadjacent to, all earlier
colors can be moved to the first position by invertible crossings.
It must then be a charge. Induction on $n$ gives finiteness as in
Lemma~\ref{G:lem:finsupp}. We use the square
polynomials $Q_{a,b}(u,v)$ of~\eqref{D:eq:QH}.
Our nilHecke convention is
\[
 (\widehat\psi_r\widehat y_{r+1}-\widehat y_r\widehat\psi_r)\ee_{\ii}
 =(\widehat y_{r+1}\widehat\psi_r-\widehat\psi_r\widehat y_r)\ee_{\ii}
 =\delta_{i_r,i_{r+1}}\ee_{\ii}.
\]
Accordingly, its braid defect at $\ii$,
$(\widehat\psi_{r+1}\widehat\psi_r\widehat\psi_{r+1}
-\widehat\psi_r\widehat\psi_{r+1}\widehat\psi_r)\ee_{\ii}$,
equals $\delta_{i_r,i_{r+2}}
(\delta_{i_{r+1},i_r+1}-\delta_{i_{r+1},i_r-1})\ee_{\ii}$.

We use the inclusion $\iota_r:H_r\to H_{r+1}$ obtained by adding a
leftmost strand and summing over its color. To compare with
\cite[Definition~3.1]{HMind}, fix the idempotents and send
$\widehat y_s\mapsto-y_s^{\rm HM}$ and
$\widehat\psi_s\mapsto-\psi_s^{\rm HM}$. The maps commute with
$\iota_r$. In the half-integral case we translate all residues
and charges by $-\tfrac12$ when applying type~$A$ results.
By \cite[Theorem~5.8]{HM} and \cite[(4.5)]{BKW},
after forgetting the grading,
\begin{equation}\label{G:eq:heckefree}
 \dim H_r=\ell^r r!,\qquad
 {}_{H_r}H_{r+1}\cong {}_{H_r}H_r^{\oplus\ell(r+1)},\qquad
 (H_{r+1})_{H_r}\cong (H_r)_{H_r}^{\oplus\ell(r+1)} .
\end{equation}
In the Hecke realization at a parameter of infinite order, the last
Jucys--Murphy element $X$ commutes with $H_r$. By length additivity
the basis following \cite[(2.7)]{BKW} gives a right $H_r$-basis
$T_dX^a$, where $0\le a<\ell$ and $d$ runs over the minimal coset
representatives for $\mathfrak S_{r+1}/\mathfrak S_r$.
The Hecke anti-involution gives left freeness.

In diagrams in $\Q$ write $\ee_\ii=1_{M_\ii}$,
$y_s=x_s$ for the dot and $\psi_s$ for the crossing in positions
$s,s+1$. Brackets denote reduction in the indicated rank quotient.

\begin{lemma}\label{G:lem:hecke}
There is a graded surjection $\pi_n:H_n\twoheadrightarrow T_n$ given by
\begin{equation}\label{S:eq:gauge}
 \ee_\ii\mapsto[\ee_\ii],\quad
 \widehat y_s\ee_\ii\mapsto[y_s\ee_\ii],\quad
 \widehat\psi_s\ee_\ii\mapsto
 \eta(i_s,i_{s+1})[\psi_s\ee_\ii],\qquad
 \eta(a,b)=\begin{cases}-1&a<0,\ b=-a,\\1&\text{otherwise}.\end{cases}
\end{equation}
The map $\overline{\Bfun}:T_r\to T_{r+1}$ induced by $\Bfun$ satisfies
$\overline{\Bfun}\pi_r=\pi_{r+1}\iota_r$.
\end{lemma}
\begin{proof}
In $T_n$ every composite through rank $n-2$ vanishes. In particular,
with the other strands suppressed,
\[
 \left[\,\GnineCapCup{GnineCategory}{a}{b}\,\right]=0 .
\]
The correction terms containing a horizontal pair
in \cite[(3.35)--(3.39)]{BWW} vanish by the same factorization.
For source colors $a,b,c$ in residue order, the remaining relations are
\[
 \begin{aligned}
 (\psi_s y_{s+1}-y_s\psi_s)\ee_\ii
   &=(y_{s+1}\psi_s-\psi_s y_s)\ee_\ii=\delta_{a,b}\ee_\ii,\\
 \psi_s^2\ee_\ii&=Q^\imath_{b,a}(y_{s+1},y_s)\ee_\ii,\\
 (\psi_{s+1}\psi_s\psi_{s+1}-\psi_s\psi_{s+1}\psi_s)\ee_\ii
   &=\delta_{a,c}\widetilde d(a,b)\ee_\ii .
 \end{aligned}
\]
Here and below the first two rows only require two colors.
In the divided difference in the braid relation, the coefficient
of the diagram with three through strands is the coefficient of the
first variable in $Q^\imath_{a,b}$ when $a=c$. Every other term has a lower
cap and an upper cup, possibly with dots or a bubble. Dots and
disjoint crossings commute by interchange. The first-dot relation
holds by Definition~\ref{C:def:quotient}.
The product $\eta(a,b)\eta(b,a)$ is $-1$ exactly for distinct
opposite colors. This corrects the square since
$Q^\imath_{b,a}(v,u)=(-1)^{\delta_{a,-b}}Q_{a,b}(u,v)$.
Both triple products acquire the same factor
$\eta(a,b)\eta(a,c)\eta(b,c)$. When $a=c$ this is the factor
for the square. At $a=b=0$ both square polynomials and both
divided differences vanish. Since $\eta(a,a)=1$, these are
precisely the type~$A$ relations.

By \cite[Lemma~5.9 and (5.18)]{BWW}, it suffices to take one
reduced drawing per matching, with one normally ordered dot
position on each component.
Indeed the boundary coefficients act by the augmentation of
Subsection~\ref{C:sec:quotient}. We may work in a finite symmetric
interval containing all colors of a given diagram and the support
of a lift of $\kappa$, as in that subsection. For a bottom
pair enclosing no complete pair, let $\eta$ be the intervening
sequence. Use the first drawing below and repeat on the remaining
endpoints. Use the reflected drawing for the top pairs.
\[
 \GinnerPair{0}\qquad\qquad\GinnerPair{1}
\]
Join the remaining endpoints by a reduced permutation. Each arc
crosses precisely the strands with one endpoint between its ends,
each once. Thus the drawing is reduced. A bottom pair gives a factorization
through rank $n-2$. The remaining drawings use only dots and
crossings. This proves surjectivity, also for the empty diagram.

Applying $\Bfun$ to a factorization through rank $s<r$ gives one
through rank $s+1<r+1$. The compatibility now follows on the
generators from~\eqref{S:eq:gauge}.
\end{proof}

\subsection{The last strand}
The last strand in the order of the residue sequence is the
leftmost strand in the diagram.
We regard $V_{r,n}$ as a left $H_r$-module and $U_{n,r}$ as a
right $H_r$-module via $\pi_r$. For $h\in H_r$ let $\widetilde h\in Q_r$
be any lift of $\pi_r(h)$.

\begin{proposition}\label{G:prop:right}
For $n\ge1$ and $r\ge0$ the following sequence of left $H_r$-modules
is exact after forgetting the grading:
\begin{equation}\label{G:eq:right}
 H_r\otimes_{H_{r-1}}V_{r-1,n-1}
 \xrightarrow{\alpha} V_{r,n}
 \xrightarrow{\beta}\Res^{H_{r+1}}_{H_r} V_{r+1,n-1}\longrightarrow 0,
\end{equation}
where the first term is zero for $r=0$ and
\[
 \alpha(h\otimes[f])=[\widetilde h\,\Bfun(f)],\qquad
 \beta([u])=[\Bfun(u)\eta_{X_{n-1}}].
\]
\end{proposition}
\begin{proof}
Replacing $\widetilde h$ by another lift changes the composite by
a map factoring through objects of smaller rank. The same holds if
we add to $f$ a map factoring through ranks below $r-1$, since
$\Bfun$ raises ranks by one. Similarly, adding to $u$ a map factoring
through ranks below $r$ changes its image by a map factoring through
ranks below $r+1$. Lemma~\ref{G:lem:hecke} gives the balancing over $H_{r-1}$
for $\alpha$ and $H_r$-linearity for $\beta$, since
\[
 [\Bfun(\widetilde h\,u)\eta_{X_{n-1}}]
 =\pi_{r+1}(\iota_r h)[\Bfun(u)\eta_{X_{n-1}}].
\]
Surjectivity of $\beta$ follows from~\eqref{G:eq:ungraded-adjunction}.
For $r\ge1$, sliding $f$ past the cup gives
\[
 \Bfun^2(f)\eta_{X_{n-1}}
 =\GunitSlide{0}=\GunitSlide{1}=\eta_{X_{r-1}}f .
\]
Thus $\Bfun(\widetilde h\,\Bfun(f))\eta_{X_{n-1}}$ factors through
$X_{r-1}$, so $\beta\alpha=0$.

Conversely, if $\beta([u])=0$, write
\[
 \Bfun(u)\eta_{X_{n-1}}=\sum_j b_j a_j,\qquad
 X_{n-1}\xrightarrow{a_j}X_{s_j}\xrightarrow{b_j}X_{r+1},
 \qquad s_j<r+1.
\]
Parity gives $s_j\le r-1$. Applying the inverse in~\eqref{G:eq:ungraded-adjunction}
\emph{before} passing to the rank quotient gives
\[
 u=\sum_j\ \GinverseFactored
   =\sum_j\epsilon_{X_r}\Bfun(b_j)\Bfun(a_j).
\]
Terms with $s_j<r-1$ vanish in $V_{r,n}$. For $s_j=r-1$ choose
$h_j\in H_r$ with $\pi_r(h_j)=[\epsilon_{X_r}\Bfun(b_j)]$.
Then $[u]=\sum_{s_j=r-1}\alpha(h_j\otimes[a_j])$.
For $r=0$ this sum is empty.
\end{proof}

\subsection{An upper bound}
The integers $c_{n,r}$ defined above satisfy
\begin{equation}\label{G:eq:rec}
 c_{n,r}=c_{n-1,r-1}+\ell(r+1)c_{n-1,r+1}
 \qquad(n\ge1,\ c_{n,-1}=0).
\end{equation}
Indeed $c_{n,r}$ counts partial matchings on $n$ points with $r$
unpaired points and one of $\ell$ labels on each pair. Delete the
last point, either leaving the other points unchanged or freeing
its partner.

\begin{proposition}\label{C:prop:finite}
After forgetting degrees, $V_{r,n}$ and $U_{n,r}$ are quotients
of $c_{n,r}$ copies of the left and right regular $H_r$-modules,
respectively. In particular
\begin{equation}\label{G:eq:bound}
 \dim 1_nA1_m\ \le\ \sum_{r\ge0}c_{n,r}c_{m,r}\ell^r r!
 =\begin{cases} N_{(m+n)/2}&m+n\text{ even},\\0&m+n\text{ odd}.\end{cases}
\end{equation}
All morphism spaces between sequence objects are finite dimensional
and their dots are nilpotent.
\end{proposition}
\begin{proof}
For $n=0$ use $\pi_0$ and $V_{r,0}=0$ for $r>0$.
Induct on $n$ in~\eqref{G:eq:right}. Its first term is generated
by at most $c_{n-1,r-1}$ elements. By~\eqref{G:eq:heckefree} its last
nonzero term is generated by at most $\ell(r+1)c_{n-1,r+1}$ elements.
Lifting the latter generators proves the assertion for $V_{r,n}$.
Reflection preserves the rank ideals and exchanges $V_{r,n}$ and
$U_{n,r}$. Since $\pi_r$ is onto, reflecting a generating family
therefore gives a generating family on the right.

Composition gives a graded surjection
\begin{equation}\label{G:eq:multsur}
 U_{n,r}\otimes_{H_r} V_{r,m}
 \twoheadrightarrow 1_n(F_{\le r}/F_{<r})1_m .
\end{equation}
Indeed each summand factors through $X_r$ modulo smaller ranks.
The source is a quotient of $c_{n,r}c_{m,r}$ copies of $H_r$
as a vector space. Sum these bounds over the rank filtration.
The sum counts matchings between $m$ bottom and $n$ top endpoints
with $r$ through strands, summed over $r$. The two partial matchings
determine the horizontal pairs, $r!$ bijections join the remaining
endpoints, and each through strand has $\ell$ possible labels.
This proves~\eqref{G:eq:bound}. A dot has degree two in a
finite-dimensional graded endomorphism algebra, so it is nilpotent.
\end{proof}

\section{Comparison with the cyclotomic Brauer category}\label{C:sec:comparison}
We prove equality in~\eqref{G:eq:bound} by comparing the category
obtained by forgetting the grading with the classical cyclotomic
Brauer category. The comparison requires neither a description of
the support $S_n(\uu)$ nor a presentation of $Q_n$.

\subsection{The integral case}

\begin{lemma}[The integral cyclotomic ideal]\label{C:lem:integral-quotient}
For $\delta=0$, the parameters of Subsection~\ref{D:sec:integer-data}
identify the ideals of \cite[Definition~10.3]{GRSW} and
Definition~\ref{C:def:quotient} in the principal $2$-representation
at $\kappa$. The identification fixes $M_\ii$ and the unoriented dots.
\end{lemma}
\begin{proof}
Use the quiver $i\to i+1$, the characters in \eqref{D:eq:characters}
and the scalars $\zeta_i=1$ for $i>0$, $\zeta_i=-1$ for $i<0$ and
$\zeta_0=-\tfrac12$. These give the same $Q_{ij}$ and $r_{ij}=1$.
For $i\ne0$ the normalization character of \cite{GRSW} is
\[
 c_i(\widehat\lambda-\tau\widehat\lambda)
 =(-1)^{h_{-i}(\widehat\lambda)}
   \frac{c_i(\widehat\lambda)}{c_{-i}(\widehat\lambda)}
 =\gamma_i(\lambda)
\]
by Lemma~\ref{U:lem:parameters}. At zero both characters are
$(-1)^{t_0(\lambda)}$.

Put $t=t_0(\kappa)\in\{0,1\}$. Over $\C$,
\cite[(10.1), (10.5)--(10.8)]{GRSW} give
\[
 \epsilon_a=m_a\quad(a\in I),\qquad
 c_\kappa=t\equiv m_0\pmod 2,\qquad
 \phi_i=m_{-i},\quad h_i=-\kappa_i\quad(i>0).
\]
Thus the boundary weight is $\kappa$ and the first-dot exponent
at every $a$ is $m_a$, including at $a=0$.

For $i>0$ write $C_i,D_i$ for the series $C_{\kappa,i},D_{\kappa,i}$
in \cite[(10.10)]{GRSW}. The label on a circle in
\cite[(2.13)]{GRSW} is its left color, while $\mathcal N_a$ uses
its right color. By \cite[Remark~2.3]{GRSW} and
$z_i(\kappa)z_{-i}(\kappa)=-(-1)^{\kappa_i}$,
\[
 C_i(w)=\GnineSeriesBubble{GnineCategory}{-i}{w}{\kappa}
      =\mathcal N_i(w;\kappa),\qquad
 D_i(w)=(-1)^{\kappa_i}\GnineSeriesBubble{GnineCategory}{i}{-w}{\kappa}
      =(-1)^{\kappa_i}\mathcal N_{-i}(-w;\kappa).
\]
Hence \cite[(10.10)]{GRSW} is equivalent to
$\mathcal N_{\pm i}(w;\kappa)=w^{\mp\kappa_i}1_{1_\kappa}$.
At zero $b_0=-1$, so \eqref{D:eq:P} gives the series of dotted
loops
\[
 D_0(w;\kappa)=z_0(\kappa)\mathcal N_0(w;\kappa)
                        +\frac{1}{2w}1_{1_\kappa}.
\]
Since $z_0(\kappa)=-(-1)^t/2$ and $z_0(\kappa)+\tfrac12=t$,
\[
 D_0(w;\kappa)-\frac{t}{w}1_{1_\kappa}
 =z_0(\kappa)\bigl(\mathcal N_0(w;\kappa)-w^{-1}1_{1_\kappa}\bigr).
\]
Thus \cite[(10.11)]{GRSW} gives the same relations at zero.
Both ideals are generated by these dot and bubble relations
under left horizontal composition and grading shifts.
\end{proof}

\subsection{Half-integral weights, dots and normalizations}
\label{U:sec:half-parameters}
Let $I=\Z+\tfrac12$ and $h=\tfrac12$. Write
$\mathcal U^{\imath,\mathrm o}$ for the signed $2$-category with
parameters \cite[(3.67)--(3.71)]{BWW}.
On a finite symmetric interval, \cite[Theorem~3.12]{BWW} identifies
the oriented presentation of \cite[Definitions~3.1 and~3.3]{BSWW},
including the relation on three strands at the central edge, with
this signed presentation. To apply the formulas to a given
relation, take an interval containing its colors, their neighbors
and the supports of its weight lifts. The roots occurring in the
relation then have both neighbors in the interval. The formulas
and their inverses are unchanged on these generators under
enlargement. We change from $\mathcal U^{\imath,\mathrm o}$ to
our parameters in Lemma~\ref{U:lem:globalgauge} below.

\subsubsection{Boundary weights and dot powers}
The identification in \cite[Theorem~3.12]{BWW} reverses the weight and
sends the oriented strands and dots, for $a>0$, to
\[
 E_a1_\lambda\longmapsto B_a1_{-\lambda},\qquad
 F_a1_\lambda\longmapsto B_{-a}1_{-\lambda},\qquad
 y_a\longmapsto x_a,\quad y'_a\longmapsto-x_{-a}.
\]
Thus $x=\operatorname{sgn}(p)y$ at signed color $p$, with
$y$ the corresponding oriented dot. Let $e=\ell\bmod 2$.
In the notation of \cite[(8.2)--(8.5)]{GRS}, the multiplicity
of $a>0$ in $\bigl(t-(-1)^\ell h\bigr)\prod_{b=1}^\ell(t+u_b)$
and the oriented boundary coordinate are
\[
 \varphi_a=m_{-a}+(1-e)\delta_{a,h},\qquad
 \kappa_a^{\mathrm{or}}=\varphi_a-m_a-\delta_{a,h}.
\]
Let $L=L_1$ be the classical dot on the rank-one projective
$1_1B_\uu$ of Subsection~\ref{U:sec:half-comparison} and let
$V_p$ be its generalized $p$-eigenspace.

\begin{lemma}[Boundary weights and first dots]\label{U:lem:boundary-dots}
\leavevmode
\begin{enumerate}[label=\textup{(\arabic*)}]
\item $\kappa_a^{\mathrm{or}}=-\kappa_a$ for $a>0$.
\item At color $p\in I$ the first-dot exponent in
\cite[(8.8)]{GRS} is $m_p+(1-e)\delta_{p,-h}$.
\item On $V_p$ the signed dot satisfies $x=L-p$ and $x^{m_p}=0$.
\end{enumerate}
\end{lemma}
\begin{proof}
By \eqref{D:eq:torsion},
$-\kappa_a^{\mathrm{or}}=m_a-m_{-a}+e\delta_{a,h}=\kappa_a$.
The weights in the principal representation belong to
$X^\imath_{\mathrm{ev}}$ by Subsection~\ref{D:sec:integer-data}.
So do their negatives, as required in \cite[Definition~3.3]{GRS}.
The upward and downward exponents in \cite[(8.8)]{GRS} are
$m_a$ and $\varphi_a$, proving (2).

By \cite[Definition~5.7(1)]{GRS}, the oriented dots act by
$L-a$ on $V_a$ and $-L-a$ on $V_{-a}$. Hence $x=L-p$ on $V_p$.
The classical cyclotomic relation gives
\[
 0=\prod_{b=1}^\ell(L-u_b)=(L-p)^{m_p}\prod_{u_b\ne p}(L-u_b).
\]
The last product is invertible on $V_p$, so $x^{m_p}=0$ there.
In particular, $V_p=0$ if $m_p=0$.
\end{proof}

\subsubsection{Bubble factors at the central edge}
\begin{lemma}[Half-integral bubble multipliers]\label{U:lem:half-bubble}
For $a,p\in I$, set
$F_{a,p}(w,x)=(w-x)^{a_{a,p}}(w+x)^{-a_{-a,p}}$.
\begin{enumerate}[label=\textup{(\arabic*)}]
\item When the normalized series of index $a$ moves from right
to left across a strand of color $p$, its multiplier is
$F_{a,p}(w,x)$. For $p=i_q$ and $x=x_q$, this is the factor
$F_{a,q}(w;\ii)$ in \eqref{faq}.
\item
For $a>0$,
\(
 F_{a,p}(w,\operatorname{sgn}(p)y)
  =(w-y)^{\operatorname{sgn}(p)a_{a,|p|}}
   (w+y)^{-\operatorname{sgn}(p)a_{-a,|p|}}
\).
\item For a formal variable $u$ and $L=p+x$, we have
\[
 \prod_{a\in I}F_{a,p}(u-a,x)
 =\frac{(u-L)^2}{(u-L-1)(u-L+1)}
   \frac{(u+L-1)(u+L+1)}{(u+L)^2}.
\]
\end{enumerate}
\end{lemma}
\begin{proof}
Lemma~\ref{C:lem:transport} gives (1). Substitution of
$x=\operatorname{sgn}(p)y$ and the symmetry
$a_{i,j}=a_{-i,-j}$ give (2). In (3) only $a=\pm p,\pm p\pm1$
can contribute. The exponents of $u-a-x$ at $a=p,p-1,p+1$
are $2,-1,-1$. Those of $u-a+x$ at $a=-p,-p-1,-p+1$
are $-2,1,1$. Multiplying the two sets of factors separately
gives (3) even when the index sets overlap. This is the multiplier
in \cite[Lemma~2.9(2)]{GRS}.
\end{proof}

At $a=|p|=h$ the multiplier in (2) is
$(w-y)^{2\operatorname{sgn}(p)}(w+y)^{\operatorname{sgn}(p)}$.
For $\uu=(h,h,h,h)$ we have $b_h=1-4=-3$. Moving this series
to the left of a strand of color $h$ gives
\[
\begin{aligned}
\scalebox{0.7} {$\GnineSeriesStepLeft{GnineCategory}{-\frac12}{\frac12}
   {\kappa-[\alpha_{1/2}]}$}
 &=(w-x)^2(w+x)
   \scalebox{0.7}{$\GnineSeriesPlainRight{GnineCategory}{-\frac12}{\frac12}{\kappa}$}
 =\bigl(1-xw^{-1}-x^2w^{-2}+x^3w^{-3}\bigr)
   \GnineWeightedIdentity{GnineCategory}{\frac12}{\kappa}.
\end{aligned}
\]
By $\uu$-admissibility and \cite[Theorem~C]{RS-cyc},
$1,L,L^2,L^3$ are linearly independent in $1_1B_\uu 1_1$.
This algebra acts faithfully by left multiplication on $1_1B_\uu$,
as evaluation at $1_1$ shows. Since $(L-h)^4=0$, the minimal
polynomial is $(t-h)^4$. Thus $-x,-x^2,x^3$ are all nonzero
on this projective.

\subsubsection{Change of parameters}
In $\mathcal U^{\imath,\mathrm o}$ we have
$\zeta_{-h}^{\mathrm o}=-2$, whereas $\zeta_{-h}=2$ and
$r_{ij}=1$ in $\U$. We give the rescaling of
\cite[Remark~3.13]{BWW} explicitly for $I$.

\begin{lemma}[Change of half-integral parameters]\label{U:lem:globalgauge}
\leavevmode
\begin{enumerate}[label=\textup{(\arabic*)}]
\item There is a graded $2$-isomorphism $\Xi\colon\mathcal U^{\imath,\mathrm o}\to\U$ fixing
objects, strands and dots and preserving the normalized bubble series.
\item For the same first-dot exponents and normalized boundary series at
$\kappa$, $\Xi$ identifies the cyclotomic ideals and induces an isomorphism
of the principal quotients.
\end{enumerate}
\end{lemma}

In this comparison $i,j$ are the bottom colors from left to
right, with residue pair $(j,i)$. Set
\[
 \rho_{ij}=(-1)^{\mathbf1_{\{i<0,\ j=i+1\}}},\qquad
 \sigma_{ij}=\rho_{ij}\rho_{ji},\qquad s_i=(-1)^{\mathbf1_{\{|i|=1/2\}}}.
\]
In these terms $Q^{\mathrm o}_{ij}=\sigma_{ij}Q_{ij}$ and
${Q^{\imath,\mathrm{o}}_{ij}}=\sigma_{ij}{Q^\imath_{ij}}$. The other parameters are
\[
 c_i^{\mathrm o}(\widehat\lambda)=
 \begin{cases}1&i>0,\\(-1)^{h_i(\widehat\lambda)}&i<0,\end{cases}
 \quad r^{\mathrm o}_{ij}=(-1)^{\mathbf1_{\{j=i-1,\ i\ne1/2\}}},
 \quad
 \zeta_i^{\mathrm o}=\begin{cases}
 1&i>0,\\-2&i=-\tfrac12,\\-1&i<-\tfrac12.
 \end{cases}
\]
For $\lambda=[\widehat\lambda]$ put
\[
 q_i(\lambda)=\frac{z_i^{\mathrm o}(\lambda)}{z_i(\lambda)},\qquad
 \chi_{i,j}=(-1)^{\delta_{j,|i|-1}+\delta_{j,1-|i|}}.
\]
Both parameter systems satisfy \cite[Hypothesis~3.3]{BWW}, so the
ratio depends only on $\lambda$. For $a>0$ and
$\widehat\lambda=\sum_j v_j\Lambda_j$, \eqref{D:eq:characters}
and \eqref{D:eq:zeta} give
\[
 q_a(\lambda)=(-1)^{v_{-a}+f_a(\widehat\lambda)+f_{-a}(\widehat\lambda)},
 \qquad q_{-a}(\lambda)=s_aq_a(\lambda).
\]
In particular $q_a$ is a character. Since $c_i(\alpha_j)=t_{ij}$,
\[
 q_a([\alpha_j])=(-1)^{a_{-a,j}}t_{-a,j}/t_{a,j}
 =(-1)^{\delta_{j,1-a}+\delta_{j,a-1}}=\chi_{a,j}.
\]
Thus for either sign of $i$,
\begin{equation}\label{U:eq:globalq}
\begin{split}
 q_i(\lambda\pm[\alpha_j])&=\chi_{i,j}q_i(\lambda),\quad
 q_i(\lambda)q_{-i}(\lambda)=s_i,\qquad \chi_{i,i}=s_i,\quad
 q_i(\lambda)q_{-i}(\lambda-[\alpha_i])=1.
\end{split}
\end{equation}

For a cap or cup with colors $(-i,i)$ from left to right and
weight $\lambda$ on the right, put
\[
{\mathsf c_i^{\mathrm{cap}}}(\lambda)=
 \begin{cases}q_i(\lambda)&i>0,\\1&i<0,\end{cases}
 \qquad
 \mathsf u_i(\lambda)=
 \begin{cases}1&i>0,\\q_i(\lambda)&i<0.\end{cases}
\]
Fix objects, strands and dots. Multiply each bubble generator
of index $i$ at $\lambda$ by $q_i(\lambda)$, including the
generator of degree zero when present. On crossings, caps and
cups use
\[
\begin{aligned}
 (\GnineProofGaugeCross)^{\mathrm o}
     &\longmapsto\rho_{ij}\GnineProofGaugeCross,\quad
 (\GnineProofGaugeCap)^{\mathrm o}
     \longmapsto{\mathsf c_i^{\mathrm{cap}}}(\lambda)\GnineProofGaugeCap,\quad
 (\GnineProofGaugeCup)^{\mathrm o}
     \longmapsto\mathsf u_i(\lambda)\GnineProofGaugeCup .
\end{aligned}
\]

\begin{lemma}[Bubbles, adjunction and dots]\label{U:lem:gauge-adjunction}
The assignments preserve the normalized bubble series and the
relations in \cite[(3.30)--(3.36)]{BWW}.
\end{lemma}
\begin{proof}
The cap and cup of a dotted loop of index $i$ contribute
$\mathsf c_i^{\mathrm{cap}}(\lambda)\mathsf u_i(\lambda)=q_i(\lambda)$.
A bubble generator has the same factor. As
$z_i^{\mathrm o}(\lambda)=q_i(\lambda)z_i(\lambda)$, the normalized
series is fixed, proving compatibility with (3.30) and (3.31).
For $i\ne j$, $t_{ij}^{\mathrm o}=\sigma_{ij}t_{ij}$ and
$Q_{ij}^{\mathrm o}=\sigma_{ij}Q_{ij}$, so
$R_{ij}=t_{ij}^{-1}Q_{ij}$ is unchanged. For $i=j$ both
systems use $(w-x)^{-2}$. This proves (3.32).

By \eqref{U:eq:globalq}, the two products in (3.33) satisfy
\[
 \mathsf c_i^{\mathrm{cap}}(\lambda)\mathsf u_{-i}(\lambda-[\alpha_i])
 =\mathsf u_i(\lambda)\mathsf c_{-i}^{\mathrm{cap}}(\lambda-[\alpha_i])=1.
\]
Each identity in (3.34) has the same cap or cup on both sides.
In $\U$ we have $r_{ij}=1$, so the cup identity in (3.35) is
\[ \scalebox{0.8}{$
 \GnineMoreCupPitchLeft=\GnineMoreCupPitchRight$}
\]
The cup has right color $-i$ and its exterior weight changes
from $\lambda-[\alpha_j]$ to $\lambda$. For the cap with the
same right color, use the cap identity of (3.35) with indices
$-i,j$. Thus the two scalar identities to check are
\begin{equation}\label{U:eq:globalpitch}
 \mathsf u_{-i}(\lambda-[\alpha_j])\rho_{-i,j}
 =r^{\mathrm o}_{ij}\mathsf u_{-i}(\lambda)\rho_{j,i}, \quad
{\mathsf c_{-i}^{\mathrm{cap}}}(\lambda-[\alpha_j])\rho_{j,-i}
 =r^{\mathrm o}_{-i,j}{\mathsf c_{-i}^{\mathrm{cap}}}(\lambda)\rho_{i,j}.
\end{equation}
Divide the first equality by $\mathsf u_{-i}(\lambda)$ and the
second by $\mathsf c_{-i}^{\mathrm{cap}}(\lambda)$. Substitution of
$\rho$, $r^{\mathrm o}$ and \eqref{U:eq:globalq} gives the following
exponents of $-1$ on both sides, modulo $2$, with $a=|i|$.
\[
\begin{array}{c|cc}
 & i=a & i=-a\\ \hline
 \text{cup} & \delta_{j,a-1} & 0\\
 \text{cap} & \delta_{j,-a-1}
            & \mathbf1_{\{a\ne1/2\}}\delta_{j,a-1}+\delta_{j,1-a}
\end{array}
\]
For (3.36) the identity term requires $\rho_{ii}=1$.
For the bottom colors $(i,-i)$ the cup--cap reverses the two
colors and its scalar is
\[
 \mathsf u_i(\lambda)\mathsf c_{-i}^{\mathrm{cap}}(\lambda)
 =\begin{cases}1&i>0,\\s_i&i<0\end{cases}
 =\rho_{i,-i}.
\]
Thus both dot--crossing identities are preserved.
\end{proof}

\begin{lemma}[Crossings with cups and caps, squares and braids]\label{U:lem:gauge-crossings}
The assignments preserve the relations in \cite[(3.37)--(3.39)]{BWW}.
\end{lemma}
\begin{proof}
In (3.37) the intermediate colors are $(i,i,-i)$ from left to
right. Both the cup and the cap have right color $-i$ and
exterior weight $\lambda$. The crossing has scalar $\rho_{ii}=1$.
Thus the left side has factor $q_{-i}(\lambda)$, as does the
shaded bubble of index $-i$ on the right.

In (3.38) the two crossings contribute
$\rho_{ij}\rho_{ji}=\sigma_{ij}$, the factor of the polynomial
$Q^\imath_{ij}$. For $j=-i$, the cup and cap have right color
$-i$ and the bubble has index $i$. Together they contribute
$q_{-i}(\lambda)q_i(\lambda)=s_i=\sigma_{i,-i}$.

In (3.39) let the bottom colors be $(i,j,k)$ from left to right,
so the residue sequence is $(k,j,i)$. Each pair crosses once in
either diagram. The common factor is
$T(i,j,k)=\rho_{ij}\rho_{ik}\rho_{jk}$.
For $i=k$ it is $\sigma_{ij}$, the factor of the first divided
difference. The last two terms occur for $j=-i$ and $j=-k$,
respectively. The triangle identities reduce their diagrams as
follows, with the polynomial factors omitted.
\[\scalebox{0.8}{$
 \GnineMoreHookOneExpanded=\GnineMoreHookOneReduced,\qquad
 \GnineMoreHookTwoExpanded=\GnineMoreHookTwoReduced .$}
\]
The remaining cup and cap factors are
\[
 K_1(i,k)=\mathsf u_i(\lambda)\mathsf c_{-i}^{\mathrm{cap}}(\lambda-[\alpha_k]),
 \qquad
 K_2(k,i)=\mathsf c_k^{\mathrm{cap}}(\lambda)\mathsf u_{-k}(\lambda-[\alpha_i]).
\]
Including the coefficients in (3.39) and the factors from the
divided differences, we must check
\begin{equation}\label{U:eq:globalhooks}
\begin{split}
 T(i,-i,k)&=r^{\mathrm o}_{-i,k}\sigma_{-i,k}K_1(i,k),\quad
 T(i,-k,k)=(r^{\mathrm o}_{k,i})^{-1}\sigma_{-k,i}K_2(k,i).
\end{split}
\end{equation}
For the first equality, use the cup identity in
\eqref{U:eq:globalpitch} with indices $-i,k$ and put
$\nu=\lambda-[\alpha_k]$. For the second use it with indices
$k,i$. The right sides of \eqref{U:eq:globalhooks} become
\[
 \begin{aligned}
 \rho_{ik}\rho_{-i,k}\,
    \mathsf u_i(\nu)\mathsf c_{-i}^{\mathrm{cap}}(\nu)
    &=\rho_{ik}\rho_{-i,k}\rho_{i,-i},\\
 \rho_{i,-k}\rho_{ik}\,
    \mathsf c_k^{\mathrm{cap}}(\lambda)\mathsf u_{-k}(\lambda)
    &=\rho_{i,-k}\rho_{ik}\rho_{-k,k},
 \end{aligned}
\]
by the last calculation in Lemma~\ref{U:lem:gauge-adjunction}.
These are exactly $T(i,-i,k)$ and $T(i,-k,k)$.

For $(p,-p,p)$ the dot series are fixed. For each coefficient
$\gamma$ of the second bubble and $Y=B_{-p}B_p1_\lambda$,
interchange gives
$(\gamma\ast1_Y)U C=U\gamma C=U C(1_Y\ast\gamma)$,
where $U:1_\lambda\to Y$ and $C:Y\to1_\lambda$ are the cup and cap.
Moving this bubble to the right and omitting the dot marks gives
\[\scalebox{0.8}{$
 \GnineMoreBubbleTermOne,\qquad \GnineMoreBubbleTermTwo .$}
\]
With $\lambda'=\lambda-[\alpha_p]$, the two factors satisfy
\[
 q_{-p}(\lambda')q_p(\lambda')
 =q_p(\lambda)q_{-p}(\lambda)
 =s_p=T(p,-p,p)
\]
by \eqref{U:eq:globalq}. This common sign is $-1$ for
$|p|=h$ and $1$ for $|p|>h$.
\end{proof}

\begin{proof}[Proof of Lemma~\ref{U:lem:globalgauge}]
By Lemmas~\ref{U:lem:gauge-adjunction} and~\ref{U:lem:gauge-crossings},
each defining relation maps to the corresponding relation times
a common nonzero scalar. Disjoint operations preserve each other's
exterior weights. All scalars have degree zero, and their reciprocals
give the inverse assignments. This proves (1).

For (2), $\Xi$ and its inverse fix the dots and each coefficient
of $\mathcal N_a(w;\kappa)$. For the same first-dot exponents
they identify the ideals generated as in
Definition~\ref{C:def:quotient} and descend to inverse maps on
the quotients.
\end{proof}

\subsection{The half-integral cyclotomic comparison}\label{U:sec:half-comparison}
 Let $h=\tfrac12$, $I=h+\Z$ and $\uu\in I^\ell$.
Put $f_\uu(t)=\prod_{b=1}^\ell(t-u_b)$. Write $\mathrm{CB}_\uu$
for the $\uu$-admissible cyclotomic Brauer category and $B_\uu$
for its path algebra.
We use the left tensor ideal of \cite[Definition~8.2]{GRS}.
Reflecting the diagrams of \cite[(1.17), (1.24) and Definition~1.7]{RS-cyc}
from left to right puts the first dot and the dots on a boundary
circle on the right. The reflected skein relation is
\cite[Lemma~2.2(3)]{GRS}.

Put $B=B_\uu$ and $P=1_0B$. In $1_nB1_n$ let $e_\ii$ denote the
joint primary idempotent of the commuting classical dots
$L_1,\ldots,L_n$ at $\ii\in\C^n$, with $e_\ii=0$ if the sequence
does not occur. Thus $P_\ii=e_\ii B$ and $P_\varnothing=P$.
\subsubsection{The dot spectrum and boundary evaluation}
Locally finite-dimensional right $B$-modules carry the affine Brauer action of \cite[Proposition~8.3]{GRS}.
Write $E$ for the generating functor and $E_a$ for the generalized
$a$-eigenspace functor of its dot.

\begin{lemma}\label{U:lem:dot-spectrum}
The dot spectrum of this action is
$\bigcup_{n\geq1}\operatorname{Spec}(L_n\mid 1_nB)=I$.
\end{lemma}
\begin{proof}
Let $\xi$ be the affine dot and $\eta:0\to2$ the cup.
At $d$ the isomorphism $E(1_rB)\cong1_{r+1}B$ is given by
\[
 \theta_{r,d}:\Hom_{\mathrm{CB}_\uu}(1+d,r)
       \xrightarrow{\ \sim\ }\Hom_{\mathrm{CB}_\uu}(d,1+r),
 \qquad f\longmapsto(1_1\otimes f)(\eta\otimes1_d).
\]
By \cite[Propositions~8.1 and~8.3]{GRS} the dot acts by
$f\mapsto-f(\xi\otimes1_d)$. The lines labeled $d$ and $r$ represent
that many uncolored strands. By \cite[Lemma~2.2(1)]{GRS},
\[
 \theta_{r,d}(-f(\xi\otimes1_d))
 =-\GaffineDotAdjunction{0}
 =\GaffineDotAdjunction{1}
 =L_{r+1}\theta_{r,d}(f).
\]
Also $\theta_{s,d}(bf)=(1_1\otimes b)\theta_{r,d}(f)$ for
$b\in1_sB1_r$. Thus $E$ adds a strand on the left, preserves all
previous dots and gives $E_{i_n}\cdots E_{i_1}P\cong P_\ii$.

Every simple is a quotient of some $1_rB$, and $E_a$ is exact.
By \cite[Lemmas~4.8 and~4.10]{GRS}, $E_a$ is nonzero on a simple
if and only if $E_a(1_rB)\ne0$ for some $r$. This gives the stated
union. The minimal polynomial of $L_n$ is the same on $1_nB$ and
$1_nB1_n$, since both contain $1_n$.

Consider the regular module of the cyclotomic Nazarov--Wenzl
algebra $1_nB1_n$ \cite[(4.45)]{RS-cyc}. Suppose $r$ is the least
index for which $L_r$ has an eigenvalue $b\notin I$.
Since $f_\uu(L_1)=0$, we have $r>1$. Since the dots commute, choose a common eigenvector
$v\ne0$ with $L_rv=bv$ and $L_{r-1}v=av$, where $a\in I$.
Write $S,T$ for the crossing and contraction in these positions.
As $a+b\ne0$, the relations
\cite[Definition~2.1(a), (e), (i)]{AMR} give
\[
 T(L_{r-1}+L_r)=0,\qquad Tv=0,\qquad
 (L_{r-1}-b)Sv=(T-1)v=-v .
\]
By minimality of $r$, $L_{r-1}-b$ is invertible. Hence
$Sv=(b-a)^{-1}v$. Now $S^2=1$ forces $b-a=\pm1$, contrary to
$b\notin I$.

Conversely, setting all contractions to zero gives the degenerate
cyclotomic Hecke quotient \cite[p.~61]{AMR}. For either fixed
choice of sign, $S_j\mapsto\pm1$ and
$L_k\mapsto u_1\pm(k-1)$ define a character. The resulting
eigenvalues of $L_n$ exhaust $I$ as $n$ varies.
\end{proof}

 For $a\in I$ with $a>0$, put $\Delta=\delta_{a,h}$.
The boundary parameters in \cite[(8.2)--(8.4)]{GRS} are
$\epsilon_a=m_a$ and $\varphi_a=m_{-a}+(1-e)\Delta$, where
$e=\ell\bmod 2$. By~\eqref{D:eq:torsion},
$b_p=\varsigma_p-\kappa_p$ satisfies
$b_a=\varphi_a-\epsilon_a$ and $b_{-a}=\Delta-b_a$.

\begin{lemma}[The boundary bubble ideals]\label{U:lem:boundary-bubble-ideals}
Under the change of generators in
Subsection~\ref{U:sec:half-parameters}, prescribing the oriented
boundary series $w^{b_a}$ and $2^\Delta w^{b_{-a}}$ for $a>0$
generates the same ideal as imposing $n_{p,s}=0$ for
$p\in I$ and $s\ge1$.
\end{lemma}
\begin{proof}
For $p=\pm a$ and $s\ge1$ with $s>b_p$, put $d=s-b_p-1$.
The coefficient of $w^{b_p-s}$ is a nonzero scalar multiple of
the first loop below.
\[
 \GlegDots{p}{d}{1}=(-1)^d\GlegDots{p}{d}{0}
 \qquad\text{by \cite[(3.34)]{BWW}.}
\]
These are exactly the loops of positive degree. Changing the dot
sign or rescaling the cup and cap only multiplies the loop by a unit.
By \cite[Theorem~3.12]{BWW} and Lemma~\ref{U:lem:globalgauge},
both ideals contain the ideal generated by these loops.

Modulo this last ideal, only the leading term remains if $b_p\le0$.
If $b_p>0$, then $b_{-p}=\Delta-b_p\le0$ and the opposite series
determines the series for $p$. The oriented series have product
$2^\Delta w^\Delta$ and leading coefficients $1,2^\Delta$
\cite[Definition~3.1(4)]{GRS}. The signed series satisfy
$G_{-p}(t)G_p(-t)=1$ after removing the leading powers by
Subsection~\ref{C:sec:quotient}. Both prescriptions follow.
\end{proof}

\begin{lemma}\label{U:lem:boundary-evaluation}
After forgetting the grading, evaluation at $P$ gives a functor
\[
 F:\left.\Q\right|_{\{M_\ii\}}\longrightarrow
       \operatorname{Mod}\text{-}B,\qquad
 M_\ii\longmapsto P_\ii,\qquad
 F(x_s1_{M_\ii})=(L_s-i_s)|_{P_\ii}
 \quad(1\le s\le n).
\]
\end{lemma}
\begin{proof}
By \cite[Theorem~C]{RS-cyc}, $\mathrm{CB}_\uu$ has finite-dimensional
morphism spaces, so its locally finite-dimensional module category
is locally Schurian. Lemma~\ref{U:lem:dot-spectrum} and
\cite[Theorem~6.16(1)--(2)]{GRS} give a nilpotent oriented action
on finitely generated modules. As in Subsection~\ref{U:sec:half-parameters},
restrict weight coordinates to a finite symmetric interval $J$.
All restricted weights are allowed in
\cite[Definitions~3.1 and~3.3]{BSWW}, and the signed assignments of
\cite[Theorem~3.12]{BWW} agree under enlargement of $J$.
Apply Lemma~\ref{U:lem:globalgauge} at the original weights.

The oriented weight of $P$ is $-\kappa$ by \cite[(8.2)--(8.5)]{GRS}.
Lemma~\ref{U:lem:boundary-dots} gives signed weight $\kappa$ and
$x^{m_p}=0$ on $E_pP$. By \cite[Theorem~C]{RS-cyc},
$\End_B(P)=\C$ and $1_1B1_1=\C[L]/(f_\uu(L))$, where $L=L_1$.
Thus the minimal polynomial $m_P$ and the bubble series $O_P$ of
\cite[(8.1)--(8.3)]{GRS} satisfy
\[
 m_P(t)=f_\uu(t),\qquad
 O_P(t)m_P(t)=(t-(-1)^\ell h)\prod_{b=1}^{\ell}(t+u_b).
\]
Thus $a>0$ occurs with multiplicities $\epsilon_a,\varphi_a$,
respectively, before any cancellation. Since $\End_B(P)=\C$,
the local factor of $O_Pm_P$ is $(t-a)^{\varphi_a}$, giving the
two series in Lemma~\ref{U:lem:boundary-bubble-ideals} by
\cite[Definition~5.9(4)]{GRS}.
Each generator $\gamma$ of the boundary ideal now acts by zero at
$P$, and $1_H\ast\gamma$ acts by $H(\gamma_P)=0$. Thus evaluation
factors through $\Q$. Under the identifications in the proof of
Lemma~\ref{U:lem:dot-spectrum}, the signed dot on the new strand
acts by $L_s-i_s$ at step $s$ by \cite[Definition~5.7(1)]{GRS}.
Adding the remaining strands on the left preserves this operator.
\end{proof}

\subsubsection{Full faithfulness of evaluation}
\begin{proposition}\label{U:prop:halfquotient}
 For every $\ell\ge1$ and $\uu\in(\Z+\tfrac12)^\ell$,
ungraded evaluation gives an equivalence
\[
 F:\left.\Q\right|_{\{M_\ii\}}
       \xrightarrow{\ \sim\ }
       \left.(\operatorname{Mod}\text{-}B)\right|_{\{P_\ii\}},
 \qquad M_\ii\longmapsto P_\ii .
\]
It induces algebra isomorphisms $F_n:\End^\bullet_{\Q}(X_n)
\xrightarrow{\ \sim\ }\mathscr B_{\ell,n}(\uu)$ for $n\ge0$.
\end{proposition}
\begin{proof}
 Extend the functor $F$ of Lemma~\ref{U:lem:boundary-evaluation} to
finite direct sums. We identify
\[
 \Hom_B(P_\ii,P_\jj)\xrightarrow{\ \sim\ } e_\jj B e_\ii,
 \qquad f\longmapsto f(e_\ii).
\]
The inverse is left multiplication. We recover the primary components
of the classical generators from the action in
\cite[Definitions~5.7 and~5.9]{GRS}. Since $F(B_p f)=E_pF(f)$,
the image of $F$ is stable under $E_p$.

Fix $\nu=(i_1,\ldots,i_r)$ with $V=P_\nu\ne0$.
Lemma~\ref{U:lem:boundary-evaluation} gives
\[
 F(1_{M_\nu})=e_\nu,\qquad F((i_s+x_s)1_{M_\nu})=L_s e_\nu .
\]
Write $\theta^{(k)}$ for $k$ iterations of the adjunction in
Lemma~\ref{U:lem:dot-spectrum}. For an affine generator $g:k\to k'$
and $f:k+d\to r$, the action of \cite[Proposition~8.3]{GRS} satisfies
\[
 \theta^{(k')}\bigl(f(\iota(g)\otimes1_d)\bigr)
      =(g\otimes1_r)\theta^{(k)}(f),
\]
where $\iota$ rotates diagrams by $180^\circ$ and negates dots.
For the dot this is the calculation in Lemma~\ref{U:lem:dot-spectrum}.
For cups and caps use the triangle identities. For a crossing use
the two slides in \cite[Definition~2.1(3)]{GRS}.

\emph{Cups and caps.}
Sliding the affine circle to the right by \cite[Lemma~2.9(2)]{GRS} gives
\[
 O_V(t)=O_P(t)\prod_{s=1}^r
 \frac{((t+L_s)^2-1)(t-L_s)^2}{((t-L_s)^2-1)(t+L_s)^2}
 \quad\text{on }V .
\]
Since $O_P(t)$ is scalar, the coefficients of $O_V(t)$ lie in the
image of $F$. They generate $Z_{\mu,V}$ for the oriented weight
$\mu$ of $V$ \cite[(2.2), Definitions~4.21 and~4.23]{GRS}.

Let $m_V$ be the minimal polynomial of the affine dot $\xi$ on $EV$.
For $i>0$ let $m_{V,i},n_{V,i}$ be the factors left after removing the
$i$-primary factors of $m_V,O_Vm_V$ over $Z_{\mu,V}$, respectively
\cite[(4.12) and Corollary~4.29]{GRS}. On $E_iV\ne0$ put
\[
 A_{V,i}=\frac{n_{V,i}(\xi)}{\xi m_{V,i}(\xi)},
\]
where coefficients act via $E_i$. The numerator and denominator are units by
\cite[Lemma~4.30]{GRS} and $i\ne0$. Their inverses are polynomials
in them since $\End_B(E_iV)$ is finite dimensional
\cite[Theorem~C]{RS-cyc}. Thus $A_{V,i}^{\pm1}$ lie in the image.

We transport oriented generators by Subsection~\ref{U:sec:half-parameters}
before applying $F$. Write $U_{a,b},C_{a,b}$ for the affine cup and
cap with colors $a,b$ from left to right, and $\widehat U_{a,b},\widehat C_{a,b}$
for the images of the corresponding oriented maps. Only opposite
colors occur. By \cite[Lemma~4.7 and Definitions~5.6--5.7]{GRS}, for $i>0$
\[
 \begin{aligned}
 U_{-i,i}&=\widehat U_{-i,i},&
 U_{i,-i}&=A_{E_{-i}V,i}^{-1}\widehat U_{i,-i},\\
 C_{i,-i}&=\widehat C_{i,-i},&
 C_{-i,i}&=\widehat C_{-i,i}\,E_{-i}(A_{V,i}).
 \end{aligned}
\]
We omit zero summands and use the same argument for $E_{-i}V$.

\emph{Crossings.}
 Let $S_{a,b}(V):E_aE_bV\to E_bE_aV$ be the component of
the affine crossing interchanging $a,b$. Write $X,Y$ for the left
and right affine dots on each summand. For $i,j>0$, put $D=X-Y$
on $E_jE_iV$ and let $\tau_{j,i}$ be the image of the oriented
upward crossing at $V$.
Solving \cite[Definition~5.9(1)]{GRS} for $S_{j,i}(V)$ gives
\[
 S_{j,i}(V)=
 \begin{cases}
 \tau_{j,i}(1+D)-1,&j=i,\\
 \tau_{j,i}D^{-1},&j=i+1,\\
 \tau_{j,i}(1-D)D^{-1},&j\ne i,i+1 .
 \end{cases}
\]
For $j\ne i$, $D^{-1}$ is a polynomial in $D$ since $D-(j-i)$
is nilpotent. The crossing slides and triangle identities in
\cite[Definition~2.1(1),(3)]{GRS} give, after projection,
\[
 \GExchangedAdjunction{1}\ =\ \GnineCross{black}{a}{b}\
 =\ \GExchangedAdjunction{2}.
\]
 Since cups and caps pair opposite colors, the two diagrams give
\[
\begin{aligned}
S_{a,b}(V)
&= C_{a,-a}(E_bE_aV)
   \circ E_a\bigl(S_{b,-a}(E_aV)\bigr)
   \circ E_aE_b\bigl(U_{-a,a}(V)\bigr)\\
&= E_bE_a\bigl(C_{-b,b}(V)\bigr)
   \circ E_b\bigl(S_{-b,a}(E_bV)\bigr)
   \circ U_{b,-b}(E_aE_bV).
\end{aligned}
\]
The outer factors in each composite lie in the image of $F$
by the cup and cap formulas and stability under each $E_p$.
Induct on the number of negative colors, simultaneously for all $V$.
Use the left diagram if $a<0$ and the right diagram if $b<0$.
Each step removes one negative color. In particular, both
$S_{-h,h}(V)$ and $S_{h,-h}(V)$ use the inner crossing
$S_{h,h}(E_{-h}V)$.

For any remaining component $T:E_aE_bV\to E_cE_dV$, let $H$ be
the same component of $1-UC$, where $U,C$ are the affine cup
and cap. By \cite[Lemma~4.11]{GRS},
\[
 TX-YT=H,\qquad XT-TY=H .
\]
The operators $R\mapsto RX-YR$ and $R\mapsto XR-RY$ preserve
the image of $F$. They are $(a-d)\mathrm{id}$ and $(c-b)\mathrm{id}$
plus nilpotent operators, since left and right multiplication commute.
Since $(c,d)\ne(b,a)$, at least one is invertible. Its inverse is a
polynomial in the operator, so $H\in\operatorname{im}F$ gives
$T\in\operatorname{im}F$.

 Insert the joint primary idempotents between consecutive
generators. By naturality each generator preserves the primary
summands on its right, and applying $E_p$ adds a strand on its left.
Thus every component of every classical diagram lies in the image.
By Lemma~\ref{U:lem:dot-spectrum}, $\sum_{\ii\in I^n}e_\ii=1_n$,
so $F(X_n)\cong1_nB$. Hence for all $m,n\ge0$ we have a surjection
\[
 F:\Hom^\bullet_{\Q}(X_m,X_n)\twoheadrightarrow 1_nB1_m .
\]
If $m+n=2k$, then \eqref{G:eq:bound} and \cite[Theorem~C]{RS-cyc} give
\[
 \dim_\C\Hom^\bullet_{\Q}(X_m,X_n)
 \le \ell^k(2k-1)!!=\dim_\C 1_nB1_m .
\]
If $m+n$ is odd, both spaces vanish. Thus $F$ induces an
isomorphism on these spaces and hence on each pair of primary
summands. Every $P_\ii$ is in the image. For $m=n$ we use
$1_nB1_n\cong\mathscr B_{\ell,n}(\uu)$ by \cite[(4.45)]{RS-cyc}.
\end{proof}

\begin{remark}\label{U:rem:unmodified-boundary}
 In signed generators, write $\mathcal Q(\uu)$ and
$\mathcal O(\uu)$ for the quotients in Definition~\ref{C:def:quotient}
and \cite[(8.8)]{GRS}, respectively, restricted to finite sums of
shifts of sequence objects. By Lemmas~\ref{U:lem:boundary-dots}
and~\ref{U:lem:boundary-bubble-ideals} the two sets of relations
agree except at even level, where the first-dot exponents at $-h$
are $m=m_{-h}$ and $m+1$, respectively.

For even $\ell$ put $\mathbf v=(\uu,-h)$. Since
$\kappa(\mathbf v)-\kappa(\uu)=\overline\Lambda_{-h}+\overline\Lambda_h=0$,
we obtain the quotient functor
\begin{equation}\label{U:eq:even-signed-quotient}
 \mathcal O(\uu)\cong\mathcal Q(\mathbf v)
 \xrightarrow{\ \pi\ }\mathcal Q(\uu),
 \qquad x^m1_{B_{-h}1_\kappa}\longmapsto0 .
\end{equation}
At rank one $\pi X_1(\mathbf v)\cong X_1(\uu)$, and $\pi$ preserves
$t=p+x$ on each $p$-primary summand with nonzero image. Applying
Lemma~\ref{U:lem:boundary-evaluation} and Proposition~\ref{U:prop:halfquotient}
to both charge lists gives the induced map on endomorphism algebras
\begin{equation}\label{U:eq:rank-one-boundary-map}
 \phi:\C[t]/\bigl((t+h)f_\uu(t)\bigr)
 \twoheadrightarrow\C[t]/\bigl(f_\uu(t)\bigr),\qquad
 [a(t)]\longmapsto[a(t)] .
\end{equation}
The kernel $\C\,\overline{f_\uu(t)}$ is supported at $-h$, where
$x=t+h$ and
\[
 \phi_{-h}:\C[x]/(x^{m+1})\twoheadrightarrow\C[x]/(x^m),
 \qquad \ker\phi_{-h}=\C\,\overline{x^m}.
\]
For $m=0$ the entire $-h$ summand maps to zero.

For example, take $\uu=(h,h)$. On the extra summand of
$\mathcal O(\uu)$ at rank one we have $t=-h$, so
$f_\uu(t)=(t-h)^2=1$. Thus the reverse construction for the
quotient in \cite[(8.8)]{GRS} does not factor through the
cyclotomic relation for this $\uu$. At even level the functor in
Proposition~\ref{U:prop:halfquotient} uses the action of
\cite[Theorem~6.16]{GRS}. Its full faithfulness is proved here
independently of \cite[Theorem~8.6 and Corollary~8.7]{GRS}.
\end{remark}

\subsection{Multiplication in the rank layers}
\begin{theorem}\label{G:thm:evaluation}
Let $B$ be the path algebra of the $\uu$-admissible cyclotomic
Brauer category. After forgetting the grading, evaluation gives
isomorphisms compatible with composition
\begin{equation}\label{C:eq:evaluation}
 \Hom^\bullet_{\Q}(M_\ii,M_\jj)
    \xrightarrow{\ \sim\ }e_\jj B e_\ii
 \qquad(\ii\in I^m,\ \jj\in I^n,\ m,n\ge0).
\end{equation}

In particular, $Q_n\cong\mathscr B_{\ell,n}(\uu)$ and
$\dim Q_n=N_n$.
\end{theorem}
\begin{proof}

For integral charges, Lemma~\ref{C:lem:integral-quotient}
identifies our quotient with that of \cite[Definition~10.3]{GRSW}
over $\C$. Now \cite[Lemma~10.7 and Theorem~10.8]{GRSW} give
\eqref{C:eq:evaluation}, and \cite[(10.9) and Corollary~10.9]{GRSW}
identify $X_n$ with the Brauer object $n$ after forgetting the grading.
For half-integral charges apply Proposition~\ref{U:prop:halfquotient}.
The last assertions follow from \cite[(4.45)]{RS-cyc}
and \cite[Theorem~A]{AMR}.
\end{proof}

Transport the grading of $Q_n$ to $\mathscr B_{\ell,n}(\uu)$ by
this isomorphism. If $m+n$ is even, repeated use of
\eqref{G:eq:ungraded-adjunction} gives
\[
 \dim 1_nA1_m=\dim Q_{(m+n)/2}=N_{(m+n)/2}.
\]
Thus equality holds in~\eqref{G:eq:bound} for all $m,n$.

\begin{lemma}[Multiplication in a rank layer]\label{C:lem:rank-layer-multiplication}
The map $\pi_r:H_r\xrightarrow{\sim}T_r$ is a graded isomorphism.
For $m,n,r\ge0$, multiplication induces a graded isomorphism
\begin{equation}\label{C:eq:rank-layer-multiplication}
 U_{n,r}\otimes_{T_r} V_{r,m}
 \xrightarrow{\ \sim\ }1_n(F_{\le r}/F_{<r})1_m .
\end{equation}
The two factors are graded projective over $T_r$ on the right and
left, respectively. After forgetting the grading they are free of
ranks $c_{n,r}$ and $c_{m,r}$, and $\dim_\C T_r=\ell^r r!$.
\end{lemma}

\begin{proof}
For fixed $m,n$, each layer has dimension at most the corresponding
summand in~\eqref{G:eq:bound}. Equality of the sums forces equality
in each layer. Take $m=n=r$.
Then $\dim T_r=\dim H_r$, so $\pi_r$ is an isomorphism. Next take
$m=r$ and $n\ge r$. The entire rank-$r$ layer is $U_{n,r}$, of
dimension $c_{n,r}\dim H_r$. The right module surjection in
Proposition~\ref{C:prop:finite} is therefore an isomorphism.
Interchanging $m,n$ proves the assertion for $V_{r,n}$. For
arbitrary $m,n$ the source and target of~\eqref{G:eq:multsur}
now have the same dimension. Since $\pi_r$ is an isomorphism this
proves~\eqref{C:eq:rank-layer-multiplication}.
An ungraded splitting of a graded surjection onto either module
has a degree-zero component which is still a splitting and is
$T_r$-linear. This proves graded projectivity.
\end{proof}

\begin{corollary}[The adjunction sequences]\label{G:cor:short}
For $n\ge1$ and $r\ge0$ there are short exact sequences of
ungraded left and right $H_r$-modules, respectively,
\begin{equation}\label{G:eq:short}
\begin{aligned}
0&\longrightarrow H_r\otimes_{H_{r-1}} V_{r-1,n-1}
 \xrightarrow{\alpha} V_{r,n}
 \xrightarrow{\beta} \Res_{H_r}^{H_{r+1}}V_{r+1,n-1}\longrightarrow0,\\
0&\longrightarrow U_{n-1,r-1}\otimes_{H_{r-1}} H_r
 \xrightarrow{\alpha'} U_{n,r}
 \xrightarrow{\beta'} \Res_{H_r}^{H_{r+1}}U_{n-1,r+1}\longrightarrow0 .
\end{aligned}
\end{equation}
The terms involving $r-1$ are zero for $r=0$. The maps in the
first row are those of Proposition~\ref{G:prop:right}, and
\[
 \alpha'([f]\otimes h)=[\Bfun(f)\widetilde h],\qquad
 \beta'([u])=[\epsilon_{X_{n-1}}\Bfun(u)].
\]
\end{corollary}
\begin{proof}
By Lemma~\ref{C:lem:rank-layer-multiplication} and
\eqref{G:eq:heckefree}, the three ranks over $H_r$ in the first
row are $c_{n-1,r-1},c_{n,r},\ell(r+1)c_{n-1,r+1}$.
Equation~\eqref{G:eq:rec} and exactness of~\eqref{G:eq:right}
give injectivity of $\alpha$. Reflect the first row in $\Q$,
using $\pi_r$ to identify $H_r$ with $T_r$. In particular, for
$u:X_n\to X_r$,
\[
 (\Bfun(u)\eta_{X_{n-1}})^*
   =\left(\GproofAdjunction{0}{u}{X_{n-1}}{X_r}\right)^*
   =\GproofAdjunction{1}{u^*}{X_{n-1}}{X_r}
   =\epsilon_{X_{n-1}}\Bfun(u^*).
\]
Thus $\beta$ reflects to $\beta'$. Since reflection commutes with
$\Bfun$, it respects balancing and sends $\alpha$ to $\alpha'$.
Both rows split after forgetting degrees, since their last modules are free.
\end{proof}

The reflection used here need not correspond to the usual KLR
anti-involution. We keep track of both in Section~\ref{S:sub:reflection}.

\paragraph{Comparison with the deformed cyclotomic quotient.}
Brundan, Savage and Webster prove an equivalence for deformed
cyclotomic quotients with arbitrary spectra \cite[Theorem~10.8]{BSW-Brauer}.
They discuss its independent development and the overlap with the
half-integral construction of Gao, Rui and Song in
\cite[pp.~4--5]{BSW-Brauer}. In the notation of the proof of
Proposition~\ref{U:prop:halfquotient}, the bubble series
in \cite[(2.10)]{BSW-Brauer} is $O_V(t)/t$. On each indecomposable
summand of $V$, removing the local factor at $i>0$ leaves
$n_{V,i}(t)/(t m_{V,i}(t))$ by uniqueness of the local factorization
\cite[Corollary~1.2 and Lemma~9.6]{BSW-Brauer}. Setting $t=\xi$
on $E_iV$ gives $A_{V,i}$, the product over $j\ne i$ of the first
internal bubble in \cite[(7.7)]{BSW-Brauer} with $x=\xi-i$.

Their proofs of the second and third Reidemeister
relations use \cite[Corollaries~2.4 and~2.7]{GRS} (see
\cite[Remark~2.5 and Lemmas~8.11--8.14]{BSW-Brauer}).
For the third relation these identities reduce the calculation to
reversed colors as in \cite[Lemma~7.23]{GRS}. The filtration by
crossing number then rules out a nonzero leading term of the difference.
This argument concerns the reconstructed affine Brauer crossing.
We compute the braid corrections for the homogeneous crossings
in Theorem~\ref{C:thm:realization}.

For finite $S=-S$ and $n\ge2$, let $T$ be the sum of the objects
indexed by $S^n$ and $J$ the ideal of maps factoring through sums
of objects indexed by $S^{n-2}$. The proof of
\cite[Lemma~10.6]{BSW-Brauer} gives a surjection from the deformed
cyclotomic quiver Hecke algebra on $S$ onto $\End(T)/J$.

In $\Q$, choose $S$ to contain all colors occurring in nonzero
$M_\ii$ of ranks $n$ and $n-2$ (Lemma~\ref{G:lem:finsupp}).
Omitting zero summands gives $T=X_n$, and
Proposition~\ref{G:prop:tensor} gives $J=1_nF_{<n}1_n$.
Thus by Lemma~\ref{C:lem:rank-layer-multiplication},
$\End^\bullet_{\Q}(T)/J=T_n\cong H_n$.

\paragraph{Boundary parameters over $\C$.}
\hypertarget{C:sub:boundary-comparison-note}{}Take the coefficient
algebra $\C$ and $f(t)=\prod_{a=1}^\ell(t-u_a)$ in
\cite[Definitions~10.1 and~10.5]{BSW-Brauer}. Extend $m_i$ by zero to $\C\setminus I_\delta$.
Then $f_i(x)=x^{m_i}$ and the first dot at $i$ is $i+x$.
For $h=\tfrac12$ and $e=\ell\bmod2$, the weight
$\sum_i m_i\varpi_i+e\varpi_h$ restricts to $\kappa$ on $I_\delta$
by \eqref{D:eq:torsion}. For integral charges, $\varpi_h$ lies on
another component and $t_0(\kappa)\equiv m_0\pmod2$.
The normalized series in \cite[(10.4)]{BSW-Brauer} is $w^{b_i}$, with
\[
 b_i=m_{-i}-m_i-\delta_{i,0}+(1-e)\delta_{i,h}+e\delta_{i,-h}
     =\varsigma_i-\kappa_i=b_{i,1}(\emptyset)\qquad(i\in I_\delta).
\]
At zero $b_0=-1$ and the series of dotted loops includes the term
$1_{1_\kappa}/(2w)$ of \eqref{D:eq:P}.
At $-h$ our scalar is $\zeta_{-h}=2$, whereas
\cite[(3.13)]{BSW-Brauer} uses $-2$. The equivalence in
\cite[Theorem~10.8]{BSW-Brauer} intertwines the classical dots at the
boundary, hence also their joint spectral idempotents. It therefore
selects the same Brauer summands as \eqref{C:eq:evaluation}.

\section{A homogeneous basis of morphism spaces}\label{S:sec:paths}
We construct the morphisms in Theorem~\ref{U:thm:spanning}.
Tensoring~\eqref{G:eq:short} with a Specht module separates the last
addition from the last removal. The branching filtrations then
identify the classes of the corresponding diagrams.
In this section $*$ on diagrams denotes the reflection of
Lemma~\ref{G:lem:reflection}. Write $\ii\vee a=(\ii,a)$.

\subsection{Insertion of a node}
\begingroup
\GcatTableau
Let $\lambda$ be an $\ell$-multipartition of size $m$. The \emph{row-initial tableau} $\mathfrak t^\lambda$
fills components $1,\ldots,\ell$ in order, each row from left to
right and the rows from top to bottom.
Let $\beta_q$ be the node
containing $q$ and put $\ii^\lambda=\ii^{\mathfrak t^\lambda}$.
For example, if $\lambda=((3,2),(2,1))$, then
\[
\setlength{\arraycolsep}{4.5pt}
\renewcommand{\arraystretch}{1.2}
\mathfrak t^\lambda=
\left(
\begin{array}{|c|c|c|}
	\hline
	1&2&3\\ \hline
	4&5\\ \cline{1-2}
\end{array}
\,,\,
\begin{array}{|c|c|}
	\hline
	6&7\\ \hline
	8\\ \cline{1-1}
\end{array}
\right),
\qquad
\beta_5=(2,2,1),\quad \beta_6=(1,1,2).
\]

\begin{definition}
	For a node $\beta=(r,c,b)$ of $\lambda$, set
	\(
	\operatorname{comp}(\beta)=b\) and \(
	h(\beta)=\#\{d\mid b<d\leq\ell,\ u_d=\res\beta\}\), and
	define
	\begin{equation}\label{S:eq:core}
		m_\lambda=\ee_{\ii^\lambda}
		y_1^{h(\beta_1)}\cdots y_m^{h(\beta_m)},
		\qquad m_\varnothing=1.
	\end{equation}
\end{definition}
In the above example, if $\uu=(0,0)$, then
\(
\ii^\lambda=(0,1,2,-1,0,0,1,-1)\) and
\( m_\lambda=\ee_{\ii^\lambda}y_1y_5\).
The following diagram illustrates \eqref{S:eq:core}.
A dot labeled $h(\beta_q)$ represents $h(\beta_q)$ dots
on strand $q$ and is omitted if $h(\beta_q)=0$.
Put $a_\lambda=\sum_{\beta\in\lambda}h(\beta)$, so $\deg m_\lambda=2a_\lambda$.
\[
 m_\lambda=\fourMonomial
 \quad\in \End^\bullet_{\Q}(M_{\ii^\lambda}).
\]
In type~$A_\infty$, $h(\beta_q)$ is the exponent of $y_q$
in the Hu--Mathas monomial $y_\lambda$
\cite[Definitions~4.9 and~4.15]{HM}.

Let $\alpha$ be an addable node of $\mu$. Set
\[
\lambda=\mu+\alpha,\qquad m=|\lambda|,
\qquad a=\res\alpha,\qquad
\beta_q=(\mathfrak t^\lambda)^{-1}(q)
\quad(1\leq q\leq m).
\]

\begin{definition}\label{S:def:insertion} Suppose that $\alpha=\beta_k$.
	Define
	$P_\alpha,D_\alpha\in
	\Hom^\bullet_{\Q}(B_a M_{\ii^\mu},M_{\ii^\lambda})$
	by
	\begin{equation}\label{S:eq:Palpha}
		\begin{aligned}
			P_\alpha
			&=\ee_{\ii^\lambda}
			\left(\prod_{r=k}^{m-1}\psi_r\right)
			\ee_{\ii^\mu\vee a},\quad
			D_\alpha
			=\ee_{\ii^\lambda}
			\left(\prod_{r=k}^{m-1}y_r^{\Delta_r}\psi_r\right)
			y_m^{p_{m-1}}\ee_{\ii^\mu\vee a}.
		\end{aligned}
	\end{equation}
	where  $p_{k-1}=h(\alpha)$ and, for $k\leq r<m$, 	\[
	p_r=
	\begin{cases}
		h(\beta_{r+1}),&\res\beta_{r+1}=a,\\
		p_{r-1},&\res\beta_{r+1}\ne a,
	\end{cases}
	\qquad
	\Delta_r=p_{r-1}-p_r.
	\]
	In both products $r$ increases from left to right.
\end{definition}
For nodes of residue $a$, the function $h$ is weakly
decreasing in the component index. Hence $\Delta_r\geq0$.
Since
\[
p_{m-1}+\sum_{r=k}^{m-1}\Delta_r=h(\alpha),
\]
we have $\deg D_\alpha=\deg P_\alpha+2h(\alpha)$.
For $k=m$, \eqref{S:eq:Palpha} gives
$P_\alpha=\ee_{\ii^\lambda}$ and
$D_\alpha=y_m^{h(\alpha)}P_\alpha$.

\begin{example}\label{S:ex:insertion}
	Continuing the above example, take
	\(
	\uu=(0,0)\), $	\lambda=((3,2),(2,1))$ and $
	\alpha=\beta_5=(2,2,1)$. Then
	$\mu=((3,1),(2,1))$ and
	$
	\res\beta_5=\res\beta_6=0$,  $	h(\beta_5)=1$  and $h(\beta_6)=0$.
	Thus
	\(
	(p_4,p_5,p_6,p_7)=(1,0,0,0)\) and
	$	(\Delta_5,\Delta_6,\Delta_7)=(1,0,0)$.
		By \eqref{S:eq:Palpha},
	$
	P_\alpha=
	\ee_{\ii^\lambda}\psi_5\psi_6\psi_7
	\ee_{\ii^\mu\vee0}$ and $
	 D_\alpha=y_5P_\alpha$.
	The following diagram shows positions $8,7,6,5$
	from left to right. The labels at the endpoints
	are the strand colors.
	\[
	D_\alpha=\scalebox{0.83}{
	\begin{tikzpicture}[four strands,x=1.05cm,y=.85cm]

		\draw (0,0)\GnineBottom{0}
		--(0,.40)
		--(1,1.10)
		--(1,1.45)
		--(2,2.15)
		--(2,2.50)
		--(3,3.20)
		--(3,4.00)\GnineTop{0};

		\draw (1,0)\GnineBottom{-1}
		--(1,.40)
		--(0,1.10)
		--(0,4.00)\GnineTop{-1};

		\draw (2,0)\GnineBottom{1}
		--(2,1.45)
		--(1,2.15)
		--(1,4.00)\GnineTop{1};

		\draw (3,0)\GnineBottom{0}
		--(3,2.50)
		--(2,3.20)
		--(2,4.00)\GnineTop{0};

		\fill[GnineAlgebra] (3,3.60)
		circle[radius=1.6pt];

		\node[anchor=west] at (3.28,.75)
		{$\scriptstyle\psi_7$};
		\node[anchor=west] at (3.28,1.80)
		{$\scriptstyle\psi_6$};
		\node[anchor=west] at (3.28,2.85)
		{$\scriptstyle\psi_5$};
		\node[anchor=west] at (3.28,3.60)
		{$\scriptstyle y_5$};

	\end{tikzpicture}}
	\]
	\end{example}

For an $\ell$-multipartition $\lambda$ of size $m$,
write $\Std(\lambda)$ for the set of
standard $\lambda$-tableaux.

\begin{definition}\label{S:def:PT}
	Set $P_{(\varnothing)}=1_{M_\varnothing}$.
	For $m\geq1$ and $T\in\Std(\lambda)$, define
	\begin{equation}\label{S:eq:PT}
		P_T=P_\alpha B_a(P_{T'})
		=
		\scalebox{0.7}{%
			\begin{tikzpicture}[four strands]

				\draw (.40,0)\GnineBottom{a}
				--(.40,2.47);

				\fourBundle{2.44}{0}{2.47}
				\node[anchor=north] at (2.44,0)
				{$\scriptstyle\ii^{T'}$};
				\node[anchor=west] at (2.54,1.65)
				{$\scriptstyle\ii^\mu$};

				\fourBundle{1.88}{2.47}{3.25}
				\node[anchor=south] at (1.88,3.25)
				{$\scriptstyle\ii^\lambda$};

				\node[four box,minimum width=2.35cm,
				minimum height=.68cm] at (2.44,.80)
				{$P_{T'}$};

				\node[four box,minimum width=3.75cm,
				minimum height=.62cm] at (1.88,2.47)
				{$P_\alpha$};

		\end{tikzpicture}}
		\quad\in
		\Hom^\bullet_{\Q}(M_{\ii^T},M_{\ii^\lambda}).
	\end{equation}
	where
	$
	T'=T_{\leq m-1}$, $
	\alpha=T^{-1}(m)$, $	\mu=\lambda-\alpha$ and $	a=\res\alpha$.
\end{definition}

Following \cite[Section~3.3]{HM}, let
$d(T)\in\mathfrak S_m$ be determined by
$\mathfrak t^\lambda d(T)=T$.
If $\alpha=\beta_k$, then
\[
d(T)=s_k\cdots s_{m-1}d(T'),\qquad
\ell(d(T))=\ell(d(T'))+m-k.
\]
Replacing each $\psi_r$ in $P_T$ by $s_r$ and omitting
the vertex idempotents gives a reduced expression for $d(T)$.
Indeed the successive transpositions move the entry $k$ to $m$
and preserve the order of the other entries. The $m-k$ inversions
involving $m$ are disjoint from those counted by $d(T')$.
In particular, $P_{\mathfrak t^\lambda}=\ee_{\ii^\lambda}$.

\subsection{The morphism of a tableau}
\begin{definition}\label{S:def:auxiliary-arcs}
For $a\in I$ and $\eta\in I^d$ let
\[
 c_a:B_{-a}B_aM_\eta\longrightarrow M_\eta,\qquad
 c_a^*:M_\eta\longrightarrow B_{-a}B_aM_\eta
\]
be the cap and cup on the two leftmost strands:
\[
 c_a=\fourFormal{0},\qquad c_a^*=\fourFormal{1},\qquad
 \deg c_a=\deg c_a^*=g(-a;\lambda^{(d+1)}(\eta)).
\]
\end{definition}

For $\s\in\Td_n(\lambda)$ distinguish the signed residue sequence
$\ii^{\s_{\le k}}=(i_1^\s,\ldots,i_k^\s)$ from the row-initial
sequence $\ii^{\s_k}=\ii^{\mathfrak t^{\s_k}}$.
For example, if $\uu=(0)$ and
$\s=(\varnothing,(1),(1,1),(2,1),(2))$, then
$\ii^{\s_{\le3}}=(0,-1,1)$ and $\ii^{\s_3}=(0,1,-1)$.

\Needspace{18\baselineskip}
\begin{definition}\label{S:def:auxiliary-tableau}
For $\s\in\Td_n(\lambda)$ define
$C_\s:M_{\ii^\s}\to M_{\ii^\lambda}$ recursively.
Set $C_{(\varnothing)}=1_{M_\varnothing}$. For $n>0$ let
$\s'=\s_{\le n-1}$, $\mu=\s_{n-1}$ and $a=\res\alpha$, where
$\alpha$ is the node changed at the last step. Put
\begin{equation}\label{S:eq:Cplus}
 C_\s=
 \begin{cases}
 P_\alpha B_a(C_{\s'}), & \lambda=\mu+\alpha,\\[2pt]
 c_a B_{-a}(D_\alpha^* C_{\s'}), & \mu=\lambda+\alpha .
 \end{cases}
\end{equation}
In the second line $D_\alpha$ inserts $\alpha$ into $\lambda$
and $c_a$ has $\eta=\ii^\lambda$. Diagrammatically,
\[
 \begin{array}{c@{\qquad\qquad}c}
 \lambda=\mu+\alpha & \mu=\lambda+\alpha\\[3pt]
 C_\s=\fourAdd{\ii^{\s'}}{C_{\s'}} & C_\s=\fourRemove .
 \end{array}
\]
\end{definition}
Each composition takes place in $\Q$. In the second line
$D_\alpha^*:M_{\ii^\mu}\to B_a M_{\ii^\lambda}$, so the two
strands entering the cap are $-a,a$ from left to right.
The new strand comes from the source. Thus $C_\s$ has no cups
and $C_\s^*$ has no caps. If $n=|\lambda|$, then $C_\s=P_\s$.
Starting with $\deg C_{(\varnothing)}=0$, the diagram degrees satisfy
\[
 \deg C_\s-\deg C_{\s'}=
 \begin{cases}
 \deg P_\alpha,&\lambda=\mu+\alpha,\\
 \deg D_\alpha+g(-a;\lambda^{(|\lambda|+1)}(\ii^\lambda)),
   &\mu=\lambda+\alpha.
 \end{cases}
\]

\begin{definition}\label{G:def:pair}
For $\s\in\Td_n(\lambda)$ and $\ft\in\Td_m(\lambda)$ put
\begin{equation}\label{G:eq:pair}
 b^\lambda_{\s,\ft}=C_\s^*m_\lambda C_\ft
   =\scalebox{.76}{$\fourAuxiliary$}
 \ \in\ \Hom^\bullet_{\Q}(M_{\ii^\ft},M_{\ii^\s}).
\end{equation}
\end{definition}
All caps are below all cups. Consequently this drawing has no
closed component. The common target weight of the two sequence
objects is $\kappa-\sum_{\alpha\in\lambda}[\alpha_{\res\alpha}]$.
The degree of the displayed composite is
$\deg C_\s+2a_\lambda+\deg C_\ft$.
\par\endgroup

\subsection{Representatives for the branching filtrations}

For multipartitions $\lambda,\mu$ of the same size, write
$\lambda\unrhd\mu$ if
\[
 \sum_{b<c}|\lambda^{(b)}|+\sum_{s=1}^{r}\lambda_s^{(c)}
 \ \geq\
 \sum_{b<c}|\mu^{(b)}|+\sum_{s=1}^{r}\mu_s^{(c)}
 \qquad(1\leq c\leq\ell,\ r\geq1).
\]
Write $\lambda\triangleright\mu$ for strict dominance.
A node $(r,s,b)$ is below $(r',s',b')$ if $b>b'$, or if
$b=b'$ and $r>r'$. If $A_1,\ldots,A_t$ are the addable $c$-nodes of $\mu$ from
top to bottom, then $\mu+A_1\triangleright\cdots\triangleright\mu+A_t$.
The type-$A$ branching theorems over $\C$ in quantum characteristic
zero apply also to repeated charges. In the half-integral case,
translation of all residues and charges by $-\frac12$ gives
the usual integer-indexed type-$A_\infty$ datum.

For induction at color $c$, put
\[
 e_c^{(r)}=\sum_{\ii\in I^r}\ee_{(\ii,c)},\qquad
 \theta_c(h)=e_c^{(r)}\iota_r(h)=\iota_r(h)e_c^{(r)},\qquad
 \iota_r(h)=\sum_{c\in I}\theta_c(h).
\]
Only finitely many summands are nonzero. For a right module $M$,
$\Ind_c M=M\otimes_{H_r}e_c^{(r)}H_{r+1}$. Left induction uses
$H_{r+1}e_c^{(r)}$. We suppress the superscript
when the rank is clear.

By~\eqref{G:eq:heckefree} induction is exact. Each $\Ind_c$
is an exact direct summand, since $e_c^{(r)}$ commutes with
$\iota_r(H_r)$. We do not need $\theta_c$ to be injective.

Use the hatted generators in \eqref{S:eq:core}--\eqref{S:eq:PT} and
denote the resulting products in $H_n$ by
$\ma_\lambda,\pa_\alpha,\da_\alpha,\pa_T$, respectively. Replace $B_a$ by $\theta_a$ in the recursion.
Here $\star$ is the anti-involution fixing the idempotents, dots and
crossings. For $\lambda=\mu+\alpha$ of size $n$ and $a=\res\alpha$,
we have the following identities in $H_n$.

\begin{equation}\label{S:eq:coretransport}
 \ma_\lambda\pa_\alpha
       =\da_\alpha\theta_a(\ma_\mu),\qquad
 \theta_a(\ma_\mu)\da_\alpha^\star
       =\pa_\alpha^\star \ma_\lambda.
\end{equation}
For $k\le j<n$ put $c=\res\beta_{j+1}$ and $b=h(\beta_{j+1})$.
In the following diagrams the dots and crossings are those of $H_n$.
A dot labeled $0$ is omitted. At the indicated source we have
\[
 \begin{array}{c@{\quad}c@{\quad}c}
  \GHeckeTransfer{0} &=& \GHeckeTransfer{1}\\[2pt]
  \widehat y_j^{p_{j-1}}\widehat y_{j+1}^{b}\widehat\psi_j
    &=&\widehat y_j^{\Delta_j}\widehat\psi_j
       \widehat y_j^b\widehat y_{j+1}^{p_j}.
 \end{array}
\]
If $a\ne c$, all dots slide through the crossing and $p_j=p_{j-1}$.
If $a=c$, then $p_j=b$ and $(\widehat y_j\widehat y_{j+1})^b$
commutes with $\widehat\psi_j$, leaving $\Delta_j=p_{j-1}-b$ dots
above the crossing. Iterating for $j=k,\ldots,n-1$ proves the first
equality of~\eqref{S:eq:coretransport}. Apply $\star$ for the
second. In $\Q$ a dot slide past a crossing of opposite colors
can introduce a cup--cap. We use~\eqref{S:eq:coretransport} only
in $H_n$.

For $\lambda$ an $\ell$-multipartition of $r$, put
\[
 \mathsf C^\lambda_{S,T}=\pa_S^\star \ma_\lambda\pa_T
 \in H_r\qquad(S,T\in\Std(\lambda)).
\]
The graded cellular basis theorem
\cite[Theorem~5.8]{HM}, in the convention used here, states that
these elements form a homogeneous cellular basis of $H_r$.
In particular,
\[
 \dim H_r=\sum_{\lambda\vdash_\ell r}|\Std(\lambda)|^2=\ell^r r!.
\]
Define the cellular ideal of strictly larger shapes by
\[
 H_r^{\triangleright\mu}
 =\Span\{\mathsf C^\lambda_{S,T}:
        \lambda\triangleright\mu,\ S,T\in\Std(\lambda)\}.
\]
Choose a linear extension of dominance with larger shapes first.
The corresponding cellular ideals filter $H_r$. Write
\[
 R_\mu=\ma_\mu H_r,\quad K_\mu=R_\mu\cap H_r^{\triangleright\mu},
 \quad\Delta_\mu^R=R_\mu/K_\mu,
 \quad v_\mu=\ma_\mu+K_\mu.
\]
The standard vectors are $v_T=v_\mu\pa_T$ for $T\in\Std(\mu)$.
Give $\Delta_\mu^L$ the left action obtained from $\Delta_\mu^R$
by $\star$. Denote the vector corresponding to $v_\mu$ by $v_\mu^L$
and put $v_T^L=\pa_T^\star v_\mu^L$. The cellular subquotient is
$\Delta_\mu^L\otimes_\C\Delta_\mu^R$ as an ungraded bimodule.
With the quotient grading on $R_\mu/K_\mu$ and its reflected
left module, this tensor product requires the shift
$-\deg\ma_\mu=-2a_\mu$. We let $\langle j\rangle$ raise degrees by $j$.

For $|\mu|=r$, fill the column-initial tableau $t_\mu$
in component order $\ell,\ldots,1$, down each column and then from left
to right, with the original multicharge. For $A_k=t_\mu^{-1}(k)$ put
\[
 h^\vee(A)=\#\{b<\operatorname{comp}(A):u_b=\res A\},\qquad
 \mathfrak d_\mu=\ee_{\ii^{t_\mu}}
                 \prod_{k=1}^{r}\widehat y_k^{h^\vee(A_k)}.
\]
In this order, among the nodes of residue $\res A_k$ above $A_k$
in the same component, the number of addable nodes equals the number
of removable nodes. The components with smaller indices are still
empty and contribute $h^\vee(A_k)$. Under
the convention $\widehat y_k\mapsto-y_k^{\mathrm{HM}}$ used in
the proof of Proposition~\ref{S:prop:branch}, the image of
$\mathfrak d_\mu$ is the dual cellular element of
\cite[Definitions~3.4 and~4.1]{HMind} multiplied by
$(-1)^{\sum_{A\in\mu}h^\vee(A)}$. Set
$k_\mu=\mathfrak d_\mu\pa_{t_\mu}^\star $ and $z_\mu=k_\mu\ma_\mu$.

\begin{lemma}[The cyclic Specht module]\label{S:lem:cyclic-specht}
There is a right $H_r$-module isomorphism of degree $\deg z_\mu-\deg\ma_\mu$
\begin{equation}\label{S:eq:cyclic-specht}
 \Delta_\mu^R\longrightarrow z_\mu H_r,\qquad
 \ma_\mu h+K_\mu\longmapsto z_\mu h .
\end{equation}
\end{lemma}
\begin{proof}
By \cite[Corollary~3.8]{HMind}, a nonzero product of
$\mathfrak d_\mu$ with $\mathsf C^\lambda_{S,T}$ requires
$t_\mu$ to dominate $S$, hence $\mu\unrhd\lambda$.
Thus $\mathfrak d_\mu H_r^{\triangleright\mu}=0$ and
$k_\mu K_\mu=0$, since $H_r^{\triangleright\mu}$ is an ideal.
The displayed map is surjective. Its source has dimension $|\Std(\mu)|$
by cellularity, and its target is a shift of the same Specht module
by \cite[Lemma~4.2]{HMind}.
\end{proof}

For $\mu\vdash_\ell r$ and $c\in I$, list the addable $c$-nodes
$A_1,\ldots,A_t$ from top to bottom. Put $\Gamma_j=\mu+A_j$ and
$b_{j,T}=v_\mu\otimes\da_{A_j}^\star \pa_T$ for $T\in\Std(\Gamma_j)$.
For $\Gamma\vdash_\ell r+1$, list its removable nodes $B_1,\ldots,B_s$
from bottom to top and put $\mu_j=\Gamma-B_j$.

\begin{proposition}[Induction and restriction of Specht modules]\label{S:prop:branch}
\leavevmode
\begin{enumerate}[label=\textup{(\arabic*)}]
\item The $b_{j,T}$ form a basis of $\Ind_c\Delta_\mu^R$.
The subspaces $F_j=\Span\{b_{k,T}\mid k\le j\}$ form a graded
$H_{r+1}$-module filtration. The isomorphism
$
 \Delta_{\Gamma_j}^R\xrightarrow{\sim}F_j/F_{j-1}$,
 $ v_T\longmapsto [b_{j,T}]$
has degree $\deg v_\mu+\deg\da_{A_j}-\deg v_{\Gamma_j}$.

\item The subspaces $V_j=\Span\{v_T\mid T^{-1}(r+1)\in\{B_1,\ldots,B_j\}\}$
form a graded $H_r$-module filtration of
$\Res_{H_r}^{H_{r+1}}\Delta_\Gamma^R$. The isomorphism
$
 V_j/V_{j-1}\xrightarrow{\sim}\Delta_{\mu_j}^R$,
 $ [v_\Gamma\pa_{B_j}\theta_{\res B_j}(\pa_U)]\longmapsto v_U$, for
 $U\in\Std(\mu_j)$
has degree $\deg v_{\mu_j}-\deg v_\Gamma-\deg\pa_{B_j}$.
\end{enumerate}
\end{proposition}

\begin{proof}
For $r=0$ use $H_1=\bigoplus_{c:m_c>0}\C[\widehat y_1]/(\widehat y_1^{m_c})$.
The $j$th addable $c$-node gives $\widehat y_1^{m_c-j}$ in its factor,
so the filtration is by powers of $\widehat y_1$. Restriction is immediate.
For $r>0$ we use~\eqref{S:eq:PT}. In the notation of
\cite[Definition~4.1]{HMind}, take the reverse of the expression
for $d(t_\mu)$ for $w_{\mu'}=d(t_\mu)^{-1}$.

The map
\[
 \Omega:\Ind_c\Delta_\mu^R\xrightarrow{\sim}
 \theta_c(z_\mu)H_{r+1},\qquad
 v_\mu\otimes h\longmapsto\theta_c(z_\mu)h
\]
is an isomorphism up to shift. Indeed, apply the exact functor
$\Ind_c$ to~\eqref{S:eq:cyclic-specht} and to
$z_\mu H_r\hookrightarrow H_r$. Under
$\Ind_c H_r=e_c^{(r)}H_{r+1}$ the latter map is multiplication.
For $\gamma=A_j$ put $s=(t_\mu,\Gamma_j)$, so
$\pa_s=\pa_\gamma\theta_c(\pa_{t_\mu})$. In $H_{r+1}$ the second
identity of~\eqref{S:eq:coretransport} gives
\[
 \theta_c(\ma_\mu)\da_\gamma^\star
    =\GbranchTransfer{0}
    =\GbranchTransfer{1}
    =\pa_\gamma^\star\ma_{\Gamma_j}.
\]
Hence
\begin{equation}\label{G:eq:hm-rep}
\begin{aligned}
 \Omega(b_{j,T})
 &=\theta_c(\mathfrak d_\mu)\theta_c(\pa_{t_\mu}^\star)
       \theta_c(\ma_\mu)\da_\gamma^\star\pa_T\\
 &=\theta_c(\mathfrak d_\mu)\pa_s^\star\ma_{\Gamma_j}\pa_T
\end{aligned}
\end{equation}
This is the representative
$e_{c,r}y'_{\mu'}\psi_{sT}$ of \cite[Proposition~4.5]{HMind}
in our generator convention. The proof of the Main Theorem there
gives the filtration and the map on its $j$th quotient. In particular
the initial vector is represented by $v_\mu\otimes\da_\gamma^\star$.
Its degree gives the shift in (1). Applying $\star$ gives the left
representative $\pa_T^\star\da_\gamma\otimes v_\mu^L$.

For restriction, take a Hecke parameter of infinite order over $\C$.
Under the right-module identification of \cite[Corollary~5.10 and its proof]{HM},
\cite[Theorem~4.11]{BKW} gives the filtration $V_j$. The map on
$V_j/V_{j-1}$ deletes the last node. For $U\in\Std(\mu_j)$,
\eqref{S:eq:PT} gives
$v_{(U,\Gamma)}=v_\Gamma\pa_{B_j}\theta_{\res B_j}(\pa_U)$.
Taking $U=\mathfrak t^{\mu_j}$ gives the degree in part~(2).

Under the sign convention of Subsection~\ref{S:sec:reductions}
both dots and crossings acquire a minus sign. Write $L=r+1-k$ for a node in
row-initial position $k$. Then $\da_\gamma^\star$ alone has
sign $(-1)^{L+h(\gamma)}$. With the row generator represented
by $\ma_\mu$, the ratios of the signs on the two sides of the
branching maps are
\[
 \begin{array}{ll}
 \text{induction:}&
 (-1)^{a_\mu+L+h(A_j)-a_{\Gamma_j}}=(-1)^L,\\
 \text{restriction:}&
 (-1)^{a_\Gamma+L-a_{\mu_j}}=(-1)^{L+h(B_j)} .
 \end{array}
\]
The signs of $\pa_T$ and $\pa_U$ cancel against the same factors
on the other side. The common factor $k_\mu$ in the cyclic
realization is fixed by the choice $\Omega(v_\mu\otimes e_c^{(r)})
=\theta_c(z_\mu)$. Hence each ratio is constant on its entire
subquotient and can be absorbed in the isomorphism.
\end{proof}

\subsection{Crossing signs under reflection}\label{S:sub:reflection}
For $\lambda=\mu+\alpha$, let $a=\res\alpha$, $\alpha=\beta_k$
in $\mathfrak t^\lambda$ and put
\[
 N_\alpha=\#\{j>k:\res\beta_j=-a\},\qquad
 \epsilon_\alpha=(-1)^{\mathbf1_{a>0}N_\alpha},\qquad
 \bar\epsilon_\alpha=(-1)^{\mathbf1_{a<0}N_\alpha}.
\]
For $r=|\lambda|$, the map~\eqref{S:eq:gauge} gives
\begin{equation}\label{G:eq:inssign}
\begin{aligned}
 \pi_r(\pa_\alpha)&=\epsilon_\alpha[P_\alpha],&
 \pi_r(\da_\alpha)&=\epsilon_\alpha[D_\alpha],\\
 \pi_r(\pa_\alpha^\star)&=\bar\epsilon_\alpha[P_\alpha^*],&
 \pi_r(\da_\alpha^\star)&=\bar\epsilon_\alpha[D_\alpha^*].
\end{aligned}
\end{equation}
At each crossing put $c=\res\beta_j$ for $j=r,\ldots,k+1$.
With the exterior strands understood, the crossing in $H_r$ and
its reflection give, by~\eqref{S:eq:gauge},
\[
 \GnineCross{GnineAlgebra}{a}{c}\ \xmapsto{\ \pi_r\ }\
   \eta(c,a)\left[\GnineCross{GnineCategory}{a}{c}\right],
 \qquad
 \GnineCross{GnineAlgebra}{c}{a}\ \xmapsto{\ \pi_r\ }\
   \eta(a,c)\left[\GnineCross{GnineCategory}{c}{a}\right].
\]
Only $c=-a$ can contribute a minus sign. Dots have sign $1$.
For example, if $\uu=(1,-1)$ and
$\alpha$ is added to the first component of $(\varnothing,(1))$,
then $\epsilon_\alpha=-1$ and $\bar\epsilon_\alpha=1$.
At $a=0$ both signs are $1$.

\subsection{A basis for each factor of the rank layer}
For $\lambda\vdash_\ell r$ put
\[
 W^R_n(\lambda)=\Delta_\lambda^R\otimes_{H_r} V_{r,n},\qquad
 W^L_n(\lambda)=U_{n,r}\otimes_{H_r}\Delta_\lambda^L .
\]
These are right and left $Q_n$-modules, respectively.

\begin{lemma}\label{G:lem:one}
For $\ft\in\Td_n(\lambda)$ set
\[
 w_\ft^R=v_\lambda\otimes[C_\ft],\qquad
 w_\ft^L=[C_\ft^*]\otimes v_\lambda^L .
\]
These are homogeneous bases of $W^R_n(\lambda)$ and $W^L_n(\lambda)$,
respectively. Both vectors have degree $2a_\lambda+\deg C_\ft$.
\end{lemma}
\begin{proof}
Induct on $n$. For $n=0$ only the empty shape contributes,
and the assertion follows from $H_0=T_0=\C$.
Tensor the first row of~\eqref{G:eq:short} with $\Delta_\lambda^R$.
The original row splits over $H_r$ after forgetting degrees, giving
an exact sequence of vector spaces
\begin{equation}\label{G:eq:branch}
 0\longrightarrow
 \Res\Delta_\lambda^R\otimes_{H_{r-1}}V_{r-1,n-1}
 \longrightarrow W_n^R(\lambda)
 \longrightarrow
 \Ind\Delta_\lambda^R\otimes_{H_{r+1}}V_{r+1,n-1}
 \longrightarrow0 .
\end{equation}
Here $\Res$ is restriction to $H_{r-1}$ and
$\Ind=\bigoplus_a\Ind_a$ is induction to $H_{r+1}$. The first term
after zero is omitted for $r=0$. The last identification sends $v\otimes z$
to $(v\otimes1)\otimes z$. Lemma~\ref{C:lem:rank-layer-multiplication}
allows us to tensor the two branching filtrations with the indicated
modules without losing injectivity.

Let $\mu=\ft_{n-1}$, $\ft'=\ft_{\le n-1}$ and $a=\res\alpha$,
where $\alpha$ is the last node changed.
If $\lambda=\mu+\alpha$, the section of the restriction filtration
for $\alpha$ is $W^R_{n-1}(\mu)$ up to shift. By
Proposition~\ref{S:prop:branch}(2) and~\eqref{G:eq:inssign},
the indicated lift of $w^R_{\ft'}$ maps under the injection to
\[
 (v_\lambda\pa_\alpha)\otimes[C_{\ft'}]
 \longmapsto
 \epsilon_\alpha v_\lambda\otimes[P_\alpha B_a(C_{\ft'})]
 =\epsilon_\alpha w^R_\ft .
\]
The source idempotent of $\pa_\alpha$ selects $B_a(C_{\ft'})$
from $\Bfun(C_{\ft'})$.

If $\mu=\lambda+\alpha$, put $g=D_\alpha^*C_{\ft'}$. By~\eqref{S:eq:Cplus},
$C_\ft=c_a B_{-a}(g)$. On the indicated summands the triangle
identity in $\Q$ gives
\[
 \Bfun(C_\ft)\eta_{X_{n-1}}
 =\GundoCap{1}{0}=\GundoCap{1}{1}=g .
\]
The cup and cap share one endpoint, so no loop occurs.
Thus $w_\ft^R$ maps in~\eqref{G:eq:branch} to
\[
 (v_\lambda\otimes1)\otimes[D_\alpha^*C_{\ft'}]
 =\bar\epsilon_\alpha
    (v_\lambda\otimes\da_\alpha^\star)\otimes[C_{\ft'}].
\]
The equality uses balancing over $H_{r+1}$. By
Proposition~\ref{S:prop:branch}(1) its class in the section for
$\alpha$ is $\bar\epsilon_\alpha w^R_{\ft'}$ under the branching
identification. The scalars $\epsilon_\alpha,\bar\epsilon_\alpha$ are units.
By induction the vectors corresponding to additions form a basis
of the kernel, and those corresponding to removals project to a
basis of the quotient. This proves the assertion for right modules.

For left modules use the second row of~\eqref{G:eq:short}
and the left branching maps obtained using $\star$ in $H_r$.
For an addition the lift $[C_{\ft'}^*]\otimes\pa_\alpha^\star
v_\lambda^L$ maps to $\bar\epsilon_\alpha w_\ft^L$.
For a removal, reflect the preceding diagrams in $\Q$ to get
$\beta'([C_\ft^*])=[C_{\ft'}^*D_\alpha]$. The resulting
tensor is $\epsilon_\alpha[C_{\ft'}^*]\otimes
(\da_\alpha\otimes v_\lambda^L)$. This proves the assertion for left modules.
Finally the degrees follow directly from the representatives,
without assigning a uniform shift to~\eqref{G:eq:branch}.
\end{proof}

\subsection{Pairs of tableaux}\label{C:sec:rectangular}
\begin{theorem}\label{C:cor:rectangular}
The morphisms~\eqref{G:eq:pair} with $|\lambda|=r$ give a
homogeneous basis of $1_n(F_{\le r}/F_{<r})1_m$.
For any upper set of multipartitions of $r$ in dominance order,
the corresponding classes form a basis of the subspace obtained
by inserting the associated cellular ideal of $H_r$ in the middle
of~\eqref{C:eq:rank-layer-multiplication}.
\end{theorem}
\begin{proof}
Use $\pi_r$ to identify $H_r=T_r$. Filter the middle factor of
\[
 U_{n,r}\otimes_{H_r}H_r\otimes_{H_r}V_{r,m}
 \xrightarrow{\ \sim\ }1_n(F_{\le r}/F_{<r})1_m,\qquad
 u\otimes h\otimes v\longmapsto u\pi_r(h)v
\]
by cellular ideals in a linear extension of dominance, larger shapes
first. Both outer factors are flat by
Lemma~\ref{C:lem:rank-layer-multiplication}. The section for $\lambda$
is therefore
\begin{equation}\label{G:eq:cellsection}
 \bigl(W^L_n(\lambda)\otimes_\C W^R_m(\lambda)\bigr)
       \langle-2a_\lambda\rangle,\qquad
 w_\s^L\otimes w_\ft^R\longmapsto [b^\lambda_{\s,\ft}] .
\end{equation}
Indeed $v_\lambda^L\otimes v_\lambda$ represents $\ma_\lambda$,
and $\pi_r(\ma_\lambda)=[m_\lambda]$ with no sign.
Apply Lemma~\ref{G:lem:one} and lift through the filtration.
An arbitrary upper set may be placed first in the linear extension,
proving the second assertion.
\end{proof}

\begin{proof}[Proof of the support and morphism assertions of Theorem~\ref{U:thm:spanning}]
Lift through the finite rank filtration using
Theorem~\ref{C:cor:rectangular}. Each $b^\lambda_{\s,\ft}$
already factors through rank $|\lambda|$, and
\[
 1_{M_\jj} b^\lambda_{\s,\ft}1_{M_\ii}
 =\delta_{\jj,\ii^\s}\delta_{\ii,\ii^\ft} b^\lambda_{\s,\ft}.
\]
At equal lengths this gives $1_{M_\ii}=0$ outside $S_n(\uu)$.
Conversely, if $\ii=\ii^\ft$ the basis element
$b^\lambda_{\ft,\ft}$ is nonzero. This proves the support assertion.
In particular Theorem~\ref{G:thm:evaluation} gives
$\sum_{\lambda\in\Lambda_{\ell,n}}|\Td_n(\lambda)|^2
=\dim Q_n=N_n$.
\end{proof}

\begin{corollary}\label{C:cor:morphisms}
For $\ii\in I^m$, $\jj\in I^n$, the pairs with
$\ii^\ft=\ii$ and $\ii^\s=\jj$ give a basis of
$\Hom^\bullet_{\Q}(M_\ii,M_\jj)$. Put
$K_{\lambda,\ii}(q)=\sum_{\ft\in\Td_m(\lambda),\,\ii^\ft=\ii}q^{\deg C_\ft}$.
Then
\[
 \operatorname{grdim}1_{M_\jj}(F_{\le r}/F_{<r})1_{M_\ii}
 =\sum_{\substack{\lambda\in\Lambda_{\ell,n}\cap\Lambda_{\ell,m}\\|\lambda|=r}}
 q^{2a_\lambda}K_{\lambda,\jj}(q)K_{\lambda,\ii}(q).
\]
\end{corollary}
\begin{proof}
Apply the two endpoint projections and sum $q^{\deg b^\lambda_{\s,\ft}}$
over the pairs of tableaux with the prescribed residue sequences.
\end{proof}

\subsection{Iterated adjunction}\label{gtb:sec:iterated-adjunction}

For $a\in I$ and $\nu\in X^\imath$, write the degree shift in the
adjunction for a strand of color $a$ as
\[
 h(a,\nu)=g(-a;\nu)=1+\varsigma_a-\nu_a .
\]
Here $\nu$ is the weight immediately to the right of the strand.
We also write $\nu^{(s)}(\ii)=\lambda^{(s)}(\ii)$ for this region
weight at position $s$.
For $\boldsymbol a=(a_1,\ldots,a_t)$ and $0\le k\le t$, put
\[
 H_{\boldsymbol a,k}=\sum_{s=k+1}^{t}
          g\bigl(-a_s;\lambda^{(s)}(\boldsymbol a)\bigr),
\]
with $\lambda^{(s)}$ as in Subsection~\ref{D:sec:weights}.
For $\ii\in I^m$ and $\jj\in I^n$ with $m+n=2k$, each adjunction
deletes the last entry of the longer sequence and appends its
negative to the shorter sequence. Repeating this operation until
both sequences have length $k$ gives
\[
 \begin{array}{c|ccc}
       &\ii'&\jj'&H\\ \hline
 n\ge m &(i_1,\ldots,i_m,-j_n,\ldots,-j_{k+1})
          &\jj_{\le k}&H_{\jj,k}\\
 m>n   &\ii_{\le k}&(j_1,\ldots,j_n,-i_m,\ldots,-i_{k+1})
                    &H_{\ii,k}
 \end{array}
\]
When $m=n$ the sequences are unchanged and $H=0$.

\begin{corollary}\label{C:cor:adjunction}
Let $\ii\in I^m$ and $\jj\in I^n$. For every $d\in\Z$,
\[
 \Hom^d_{\Q}(M_\ii,M_\jj)\cong
 \begin{cases}
  0,
    & \text{if } m+n \text{ is odd or }
      \lambda^{(m+1)}(\ii)\ne\lambda^{(n+1)}(\jj),\\[3pt]
  \Hom^{d+H}_{\Q}(M_{\ii'},M_{\jj'}),
    & \text{otherwise}.
 \end{cases}
\]
In the second case, the inverse adjunction map sends the
degree-$(d+H)$ elements of the basis in
Corollary~\ref{C:cor:morphisms} to a basis of
$\Hom^d_{\Q}(M_\ii,M_\jj)$.
\end{corollary}

\begin{proof}
Different target weights give zero morphism spaces, and an odd
number of endpoints admits no matching. Otherwise apply
Lemma~\ref{C:lem:strand-adjunction} $|m-n|/2$ times and use
Corollary~\ref{C:cor:morphisms}. At each step the targets agree
since $[\alpha_{-a}]=-[\alpha_a]$, and the shifts sum to $H$.
\end{proof}

For example, let $\uu=(1,1)$. We have $\kappa_1=2$ and
$(\kappa-[\alpha_1])_{-1}=0$, so $g(1;\kappa-[\alpha_1])=1$.
Applying adjunction to the last strand, of color $-1$, gives
\[
 \Hom^d_{\Q}(M_{\emptyset},M_{(1,-1)})
 \cong \End^{d+1}_{\Q}(M_{(1)})
 \cong \bigl(\C[x]/(x^2)\bigr)_{d+1},
 \qquad \deg x=2 .
\]
The inverse is given by
\[
  1\longmapsto\underbrace{\GnineAdjunctionCup{-1}{1}{GnineCategory}}_{\deg=-1},
  \qquad
  x\longmapsto\underbrace{\GnineAdjunctionCup[right]{-1}{1}{GnineCategory}}_{\deg=1}.
\]
For degree-zero idempotents $e\in\End^0_{\Q}(M)$ and
$f\in\End^0_{\Q}(N)$, the idempotent completion has morphism space
\[
 \Hom^\bullet\bigl((M,e),(N,f)\bigr)=f\Hom^\bullet_{\Q}(M,N)e .
\]
A maximal linearly independent subset of the $fbe$, with $b$
in a homogeneous basis of $\Hom^\bullet_{\Q}(M,N)$, is a homogeneous basis.

\section{The graded triangular basis and standard modules}
\label{sec:standards}\label{sec:triangular-construction}

The multiplication isomorphism expresses each rank layer as a
tensor product. We decompose the two factors into graded projective
modules over $T_r$ and lift their generators to $A$. The resulting
triangular basis determines the strata from which we induce
standard modules.

\subsection{A graded triangular basis for the category algebra}
\label{C:sec:triangular}

Write $S_n=S_n(\uu)$.

\begin{lemma}[Primitive idempotents in degree zero]\label{gtb:lem:primitive}\label{C:lem:degree-zero-idempotents}
Let $T$ be a finite-dimensional unital $\Z$-graded complex algebra
and $J=\rad T$. Then $J$ is homogeneous,
$\rad(T_0)=J\cap T_0$, and
\[
 T/J\cong\bigoplus_j\End_\C(V_j)
\]
as graded algebras, for finite-dimensional graded vector spaces $V_j$.
Every primitive idempotent of $T_0$ is primitive in $T$.
Its image in every quotient of $T$ is either zero or primitive.
\end{lemma}
\begin{proof}
For $z\in\C^\times$, the automorphism acting by $z^d$ in degree
$d$ preserves $J$, so $J$ is homogeneous. The grading derivation
of $T/J$ preserves each simple block. On a matrix block it is
inner, say $[D,-]$. Since this derivation is diagonalizable,
the nilpotent part of $D$ commutes with every matrix and hence
vanishes. Thus $D$ is diagonalizable, and its eigenvalue
differences are integers.
After subtracting a scalar, its eigenvalues give the degrees of a basis
of $V_j$. Thus $(T/J)_0=\bigoplus_{j,d}\End_\C((V_j)_d)$ is semisimple.
The map $T_0\to (T/J)_0$ is onto with nilpotent kernel $J\cap T_0$.
A primitive idempotent $p\in T_0$ therefore has rank-one image in one
block of $T/J$, so $pTp$ is local.
For the image $\bar p$ in a quotient $\bar T$, the algebra
$\bar p\bar T\bar p$ is a quotient of $pTp$. If $\bar p\ne0$,
this algebra is local, so $\bar p$ is primitive.
\end{proof}

For $\ii\in S_n$, decompose $1_{M_\ii}$ into orthogonal primitive
idempotents $p_a$ in $\End^0_{\Q}(M_\ii)$ and put $n(a)=n$.
Let $\mathcal I$ index all these idempotents. With bars denoting
images in $A^{(r)}$, set
\[
 \mathcal S_r=\{s\in\mathcal I\mid n(s)=r,\ \bar p_s\ne0\},
 \qquad \mathcal S=\bigsqcup_{r\ge0}\mathcal S_r,\qquad
 \partial(s)=r\quad(s\in\mathcal S_r).
\]
Since $p_aAp_a=p_a\End^\bullet_{\Q}(M_\ii)p_a$ for each summand,
Lemma~\ref{C:lem:degree-zero-idempotents} shows that the
$\bar p_s$ for $s\in\mathcal S_r$ form a complete family of
orthogonal primitive idempotents of $T_r$.

\begin{corollary}[Graded triangular basis]\label{C:cor:graded-triangular}
For $\delta=0$ or $\tfrac12$ the following hold.
\begin{enumerate}[label=\textup{(\arabic*)}]
\item $T_r\cong H_r$ as graded algebras for all $r\ge0$, where
$H_r$ is the cyclotomic quiver Hecke algebra of Subsection~\ref{S:sec:reductions}.
\item With the idempotents $p_a$, the algebra $A$ has a graded
triangular basis in the sense of \cite[Definition~1.1]{Brundan-GTB}.
The strata are indexed by the nonnegative integers in their usual order.
\end{enumerate}
\end{corollary}
\begin{proof}

(1) Apply Lemma~\ref{C:lem:rank-layer-multiplication}.

(2) We have $A=\bigoplus_{a,b\in\mathcal I}p_aAp_b$. Each summand
is finite-dimensional, hence bounded below, by
Proposition~\ref{C:prop:finite}.
The usual order on $\Z_{\ge0}$ is lower finite. Each fiber
$\mathcal S_r$ of $\partial$ is finite by Proposition~\ref{C:prop:finite}
and nonempty by (1).

Fix $r$. By Lemma~\ref{C:lem:rank-layer-multiplication},
$p_aA^{(r)}1_r$ and $1_rA^{(r)}p_b$ are graded projective over
$T_r$, being direct summands of $U_{n(a),r}$ and $V_{r,n(b)}$.
Decompose them into shifts of $\bar p_s T_r$ and $T_r\bar p_t$,
respectively, with $s,t\in\mathcal S_r$. Such decompositions exist
by graded Krull--Schmidt applied to finite sums of shifts of $T_r$.

For each copy of $\bar p_sT_r$ choose a homogeneous lift
$x\in p_aAp_s$ of the image of its generator $\bar p_s$.
Similarly lift the generator of each copy of $T_r\bar p_t$ to
$y\in p_tAp_b$. These lifts exist by multiplying homogeneous
preimages by the indicated idempotents. Denote the resulting sets
by $X(a,s)$ and $Y(t,b)$. At rank $r$ use the summands $\bar p_a T_r$ and $T_r\bar p_b$
themselves if nonzero. At smaller ranks the modules vanish.
Thus for $n(a)\le r$ and $n(b)\le r$, respectively, we take
\[
 X(a,s)=
 \begin{cases}\{p_s\},&a=s,\\ \varnothing,&a\ne s,\end{cases}
 \qquad
 Y(t,b)=
 \begin{cases}\{p_t\},&b=t,\\ \varnothing,&b\ne t.\end{cases}
\]
For $s,t\in\mathcal S_r$ let $H(s,t)\subseteq p_sAp_t$ consist
of homogeneous lifts of a homogeneous basis of $\bar p_s T_r\bar p_t$.
Set $H(s,t)=\varnothing$ when $\partial(s)\ne\partial(t)$.

Apply $p_a$ and $p_b$ to \eqref{C:eq:rank-layer-multiplication}.
Up to the two shifts, each pair of summands contributes
\[
 \bar p_sT_r\otimes_{T_r}T_r\bar p_t
 \xrightarrow{\ \sim\ }\bar p_sT_r\bar p_t,\qquad u\otimes v\mapsto uv.
\]
For $(x,h,y)\in X(a,s)\times H(s,t)\times Y(t,b)$ the inverse
of multiplication on the rank-$r$ layer gives
\[
 [xhy]=\left[\GrankProduct\right]
   \longmapsto \bar x\otimes\bar h\bar y
        =\bar x\bar h\otimes\bar y .
\]
Thus the products $xhy$ for $s,t\in\mathcal S_r$ give a basis
of $p_aF_{\le r}p_b$ modulo $p_aF_{<r}p_b$. Taking all layers
of the finite filtration of $p_aAp_b$ proves (A1).

Our choices give (A2). For distinct $s,t\in\mathcal S$,
nonempty $X(s,t)$, $H(s,t)$ or $Y(s,t)$ require, respectively,
$\partial(s)>\partial(t)$, $\partial(s)=\partial(t)$ or
$\partial(s)<\partial(t)$, proving (A3). For $a\notin\mathcal S$,
both $X(a,s)$ and $Y(s,a)$ are empty unless $\partial(s)<n(a)$.
Finiteness of the fibers gives (A4).

Finally, each $p_a$ of rank $r$ with $a\notin\mathcal S_r$
belongs to $F_{<r}$. Induction on $r$ gives
\[
 F_{<r}=\sum_{\partial(s)<r}Ap_sA,\qquad
 \sum_{s\in\mathcal S_r}\bar p_s=\overline{1_r}.
\]
Thus the algebra of the $r$th stratum in \cite{Brundan-GTB}
is precisely $T_r$.
\end{proof}

Together with Lemma~\ref{C:lem:rank-layer-multiplication},
this proves Theorem~\ref{U:thm:graded-triangular}.

\begin{example}[The choice of idempotents in Theorem~\ref{U:thm:graded-triangular}]
\label{C:ex:primitive-rank}
\upshape
Let $\delta=0$ and $\uu=(0,1)$. Write $p_i=1_{M_{(i)}}$ for
$i=0,1$. Then $T_1=\C p_0\oplus\C p_1$ is concentrated in degree
zero. By parity, $1_3A^{(1)}1_1=1_3A1_1$. We compute the
polynomials
\[
 P_i(q)=\operatorname{grdim}1_3Ap_i,\qquad
 D_{it}(q)=\operatorname{grdim}\Hom^\bullet_{\Q}(M_{(i,t)},X_2).
\]
Put $\nu_i=\kappa-[\alpha_i]$. For a morphism
$M_{(i)}\to M_{(a,b,-t)}$ with equal target weights,
$\lambda^{(3)}((a,b,-t))=\nu_i-[\alpha_t]$.
Applying adjunction to the last strand of color $-t$ changes the degree by
$g(t;\nu_i-[\alpha_t])=-g(-t;\nu_i)$.
Thus Corollary~\ref{C:cor:adjunction} gives
\[
 P_i(q)=\sum_{t\in I} q^{g(-t;\nu_i)}D_{it}(q).
\]
The two morphism spaces vanish together for unequal weights.
Sequences that do not occur in up--down tableaux give zero objects.
By Corollary~\ref{C:cor:morphisms}, the nonzero terms are as follows.
\[
\begin{array}{ccc@{\quad}c|ccc@{\quad}c}
 i&t&D_{it}(q)&g(-t;\nu_i)&i&t&D_{it}(q)&g(-t;\nu_i)\\ \hline
 0& 0&2&0&1&-1&2&0\\
 0& 1&1+q+q^2&0&1&0&1+q+q^2&0\\
 0&-1&1&2&1&2&1&0
\end{array}
\]
Both tableaux ending at $\varnothing$ have degree zero.
For $(0,1)$ the two-box row in the first component contributes
$q^2$ and the shape with one box in each component contributes
$1+q$. For $(1,0)$ the two-box column in the second component
contributes $1$ and the shape with one box in each component
contributes $q+q^2$. Each of $(0,-1)$ and $(1,2)$ occurs in just
one tableau, of degree zero. Hence
\[
 P_0(q)=3+q+2q^2,\qquad P_1(q)=4+q+q^2.
\]

Although $P_0(1)=P_1(1)=6$, we have $P_0\ne P_1$.
If the rank idempotents alone were both distinguished and special,
with $\partial(1_r)=r$, parity would force the basis of $1_3A1_1$
to consist of $xh$ with $x\in X(3,1)$ and $h$ in the basis
$H(1,1)$ of $T_1$. Thus $1_3A1_1$ would be graded free over $T_1$,
forcing $P_0=P_1$. The idempotents in
Corollary~\ref{C:cor:graded-triangular} allow different shifts for
$p_0T_1$ and $p_1T_1$.
\end{example}

\subsection{Modules over the category algebra}\label{gtb:sec:layers}
Let $\cC=\cC(\uu)$ be the full subcategory of $\Q$ on the
objects $M_\ii$ of~\eqref{MnXnQn} for all finite sequences $\ii$.
Adjoining a strand can give a zero object. Write $e_\ii=1_{M_\ii}$,
so $e_\ii=0$ for $\ii\in I^r\setminus S_r(\uu)$, and put $E_r=1_r=\sum_{\ii\in S_r(\uu)}e_\ii$. Thus
\[
 e_\ii A e_\jj=\grHom_{\cC}(M_\jj,M_\ii),\qquad
 B_r=E_rAE_r=Q_r .
\]
We write $\ii$ for $M_\ii$ in morphism spaces. The boundary weight
alone does not determine the cyclotomic quotient. For instance,
if $i,j$ are distinct positive integers, the multicharges $(i,-i)$
and $(j,-j)$ both give $\kappa=0$ but have different rank-one
supports.
We take unitary graded left modules $M=\bigoplus_\ii e_\ii M$ with
degree-zero morphisms. We write $A\text{-}\lfd$ for the full subcategory
of modules satisfying $\dim_\C e_\ii M<\infty$ for every $\ii$.
Our conventions for shifts, graded duals and graded dimensions are
\begin{equation}\label{eq:shift}
 (M\shift d)_n=M_{n-d},\qquad
 (V^\vee)_d=\Hom_\C(V_{-d},\C),\qquad
 \dim_qV=\sum_d(\dim V_d)q^d.
\end{equation}
The shift in \eqref{eq:shift} is opposite to that in the published
version of \cite[Section~2, footnote~2]{Brundan-GTB}.

We identify the stratum with the cyclotomic quiver Hecke algebra by
Corollary~\ref{C:cor:graded-triangular}. In particular
\begin{equation}\label{eq:rank}
 F_{<r}=\sum_{s<r}AE_sA,\quad A^{(r)}=A/F_{<r},\qquad
 \theta_r=\pi_r\colon R_r^\Lambda=H_r\xrightarrow{\sim}
             T_r=E_rA^{(r)}E_r .
\end{equation}
When working with modules we also denote the stratum $T_r$ by $H_r$
via $\theta_r$. The symbol $e_\ii$ denotes the image of the
residue idempotent $\ee_\ii$. In Sections~\ref{sec:duality}--\ref{sec:idempotent} we use the dot
notation $y_k$ for $\widehat y_k$ in~\eqref{S:eq:gauge} and $x_k$
for the corresponding dot on a Brauer strand. Thus
\begin{equation}\label{gauge}
 \theta_r(e_\ii)=e_\ii,\qquad
 \theta_r(y_ke_\ii)=x_ke_\ii,\qquad
 \theta_r(\widehat\psi_ke_\ii)=\eta(i_k,i_{k+1})\psi_ke_\ii .
\end{equation}
Here and below images in the stratum are understood.
\begin{proposition}[Graded rank layers]\label{gtb:prop:rank-layer}
For $r\ge0$, let $p\in(e_\ii Ae_\ii)_0$ and $q\in(e_\jj Ae_\jj)_0$
be idempotents. Multiplication induces a graded isomorphism
\begin{equation}\label{eq:layer}
 pA^{(r)}E_r\otimes_{H_r}E_rA^{(r)}q
   \xrightarrow{\sim}p(F_{\le r}/F_{<r})q .
\end{equation}
The two factors are finite-dimensional graded projective right and
left $H_r$-modules, respectively.
\end{proposition}
\begin{proof}
Apply Lemma~\ref{C:lem:rank-layer-multiplication} to the rank identities $E_{|\ii|}$ and
$E_{|\jj|}$. Multiplying by $p$ on the left and $q$ on the right
restricts the isomorphism to the indicated direct summands. Both factors are finite-dimensional since $S_r(\uu)$ is finite and
each $e_\ii A e_\jj$ is finite-dimensional.
\end{proof}

\subsection{Standard and proper standard modules}

For a graded left $H_r$-module $M$, define
\begin{equation}\label{eq:standardization}
 \begin{aligned}
 j_!^rM&=A^{(r)}E_r\otimes_{H_r}M,\\
 e_\ii j_*^rM&=\grHom_{H_r}(E_rA^{(r)}e_\ii,M).
 \end{aligned}
\end{equation}
For a simple $H_r$-module $D$ we also write
$\overline\Delta_r(D)=j_!^rD$.
Here $j_*^rM=\bigoplus_{\ii} e_\ii j_*^rM$. For
$a\in e_\jj A^{(r)}e_\ii$ and $f\in e_\ii j_*^rM$, the action is
$(af)(x)=f(xa)$ for $x\in E_rA^{(r)}e_\jj$.
Both modules are inflated along $A\twoheadrightarrow A^{(r)}$.
For an $A^{(r)}$-module $N$, put $j^rN=E_rN$.

\begin{lemma}\label{lem:standardization}
On unitary graded left modules, $j_!^r$ and $j_*^r$ are exact,
fully faithful functors from $H_r$-modules to $A^{(r)}$-modules, with
\[
 j_!^r\dashv j^r\dashv j_*^r,\qquad
 j^rj_!^r\cong\id\cong j^rj_*^r.
\]
They send finite-dimensional $H_r$-modules to locally finite-dimensional
$A^{(r)}$-modules. For graded $H_r$-modules $M,N$,
\[
 \grHom_A(j_!^rM,j_!^rN)\cong\grHom_{H_r}(M,N).
\]
\end{lemma}
\begin{proof}
At the component \(e_\ii\), the first functor tensors with
the finite graded projective right module
\(e_\ii A^{(r)}E_r\). The second takes Hom from the finite
graded projective left module \(E_rA^{(r)}e_\ii\).
Proposition~\ref{gtb:prop:rank-layer} therefore gives exactness.
If $M$ is finite-dimensional, each component is finite-dimensional.
The tensor--Hom adjunctions
give the stated left and right adjoints.
Since \(E_rA^{(r)}E_r=H_r\), truncating either induced module
returns \(M\). The displayed Hom isomorphism follows by the
left adjunction, and its right-adjoint analogue proves full
faithfulness of \(j_*^r\).
\end{proof}

For $b\in\mathbf B_r$, write $P_r(b)$ and $I_r(b)$ for the graded
projective cover and injective hull of the self-dual simple $H_r$-module
$S_b$, with degree-zero maps $P_r(b)\twoheadrightarrow S_b\hookrightarrow I_r(b)$.
For $\ii\in I^r$, put $\operatorname{cont}(\ii)=\sum_{k=1}^r\alpha_{i_k}$
in $Q_+=\bigoplus_{i\in I}\Nat\alpha_i$. The content $\alpha_b$ of $S_b$
is $\operatorname{cont}(\ii)$ for any $\ii$ with $e_\ii S_b\ne0$.
Thus $\rht(\alpha_b)=r$, where $\rht(\sum_i c_i\alpha_i)=\sum_i c_i$.

\begin{definition}\label{def:standards}
For \(b\in\mathbf B_r\), put
\begin{equation}\label{eq:four}
 \begin{aligned}
 \Delta_b&=j_!^rP_r(b),&
 \bar\Delta_b&=j_!^rS_b,\\
 \nabla_b&=j_*^rI_r(b),&
 \bar\nabla_b&=j_*^rS_b.
 \end{aligned}
\end{equation}
These are the standard, proper standard, costandard, and proper
costandard modules, respectively.
\end{definition}

A finite standard flag is a finite filtration with sections
$\Delta_a\shift d$. For a finite filtration of $M$ with sections of the form $T_a\shift d$,
we write $(M:T_a)_q=\sum_d n_{a,d}q^d$, where $n_{a,d}$ counts these
sections in the given filtration. For a finite-length graded module $N$,
$[N:S]_q$ counts the shifts of the simple module $S$ in a graded
composition series with the same convention.

The module $\Delta_b$ is a summand of a finite sum of shifts of
$A^{(r)}E_r$. Hence $\Delta_b$ and its quotient $\bar\Delta_b$ are
finitely generated. Applying $j_!^r$ to a composition series of $P_r(b)$
gives a finite proper standard filtration of $\Delta_b$ with multiplicities
\begin{equation}\label{eq:pure-cartan}
 (\Delta_b:\bar\Delta_a)_q=[P_r(b):S_a]_q
       \quad(a\in\mathbf B_r).
\end{equation}
All sections have rank $r$. Applying $j_*^r$ to a composition series
of $I_r(b)$ gives the corresponding filtration of $\nabla_b$.

\subsection{Simple modules and projective covers}

\begin{lemma}\label{lem:induction}
Let $B$ be a locally unital graded algebra and $f\in B$ a degree-zero
idempotent. For each simple graded $fBf$-module $S$, the induced
module has a unique simple head. On graded isomorphism classes,
\[
 S\longmapsto\operatorname{hd}(Bf\otimes_{fBf}S),
 \qquad L\longmapsto fL
\]
are inverse bijections between the simple graded $fBf$-modules and
the simple unitary graded $B$-modules $L$ with $fL\ne0$.
\end{lemma}
\begin{proof}
Write \(U=Bf\otimes S\). Since \(fU=S\) and \(U=BfU\),
a proper submodule \(N\subset U\) has \(fN=0\): otherwise
\(fN=S\), which generates \(U\). The sum of all such submodules
still has zero \(f\)-component, so is proper and is the unique
maximal submodule. Its quotient is simple with \(f\)-component
\(S\). For a simple \(L\) with \(fL\ne0\), any nonzero
\(fBf\)-submodule \(T\subset fL\) generates \(L\), and hence
\(fBT=T\) implies \(T=fL\). Thus \(fL\) is simple, and
the evaluation map \(Bf\otimes fL\to L\) is onto.
\end{proof}

\begin{proposition}\label{prop:simples}
For $b\in\mathbf B_r$, $\bar\Delta_b$ and $\Delta_b$ have the same
unique simple head $L_b$, and
\[
 E_rL_b\cong S_b,\qquad E_sL_b=0\quad(s<r).
\]
The modules $L_b$ are locally finite-dimensional. Up to grading shift
they form a complete set of pairwise nonisomorphic simple unitary graded
$A$-modules.
\end{proposition}
\begin{proof}
Apply Lemma~\ref{lem:induction} to \(B=A^{(r)}\) and \(f=E_r\).
Every simple \(L\) has a lowest rank
\(r=\min\{s:E_sL\ne0\}\), since it is unitary. The ideal
\(F_{<r}\) annihilates \(L\), so the converse part of that lemma
applies. The rank $r$ and $E_rL$ determine the label and shift.
Every graded simple is a quotient of a shift of $Ae_\ii$ for some $\ii$.
Since $\dim e_\jj A e_\ii<\infty$ for all $\jj$, it is locally finite-dimensional.

Every simple quotient of \(\Delta_b\) is annihilated by
\(F_{<r}\) and generated at rank \(r\). By the adjunction in
Lemma~\ref{lem:standardization}, maps onto such quotients correspond
to maps from \(P_r(b)\) onto their simple components at this rank.
More explicitly, a proper submodule
has rank-\(r\) part contained in \(\operatorname{rad}P_r(b)\),
because $P_r(b)\twoheadrightarrow S_b$ has a superfluous kernel.
The sum of all proper submodules still has this property, and
is proper. Hence \(\Delta_b\) has a unique simple head, necessarily
the quotient \(L_b\) of \(\bar\Delta_b\).
\end{proof}

\begin{lemma}\label{lem:covers}
Each $L_b$ admits a degree-zero graded projective cover $P_b\twoheadrightarrow L_b$.
Up to isomorphism and shift, the $P_b$ form a complete set of indecomposables
in $A\text{-}\proj$. Each $P_b$ is a
direct summand of $Ae_\ii\shift d$ for some $\ii\in S_{r(b)}(\uu)$ and $d\in\Z$.
\end{lemma}
\begin{proof}
Finite sums of shifts of $Ae_\ii$ have finite-dimensional degree-zero
endomorphism algebras. Their direct summands form a Krull--Schmidt
category. Choose $0\ne v\in(e_\ii L_b)_d$ with $|\ii|=r(b)$.
The map $Ae_\ii\shift d\to L_b$, $ae_\ii\mapsto av$, is a
degree-zero epimorphism, so one indecomposable summand $P$ maps onto $L_b$.

This epimorphism \(f:P\to L_b\) is a cover. If
\(N\subset P\) still maps onto \(L_b\), projectivity gives
\(h\in\End_A^0(P)\) with \(fh=f\) and \(\im h\subset N\).
The endomorphism ring is local. If \(h\) were not invertible,
\(1-h\) would be invertible, contradicting \(f(1-h)=0\).
Thus \(N=P\). Finally every nonzero finitely generated module
has a maximal graded submodule, by the union-of-chains argument
and finite generation. Applying the same reasoning to a simple
quotient of an indecomposable projective proves the classification.
\end{proof}

\subsection{Finite standard flags and their leading section}

\begin{proposition}\label{prop:finite-flags}
Every finitely generated graded projective has a finite standard flag.
For $b\in\mathbf B_r$, the degree-zero quotient maps
\begin{equation}\label{eq:leading-standard}
 P_b\twoheadrightarrow P_b/F_{<r}P_b\cong\Delta_b\twoheadrightarrow L_b
\end{equation}
factor the projective cover. The kernel of $P_b\twoheadrightarrow\Delta_b$
is $F_{<r}P_b$ and has a finite standard flag with sections of rank below $r$.
\end{proposition}
\begin{proof}
For \(|\ii|=N\), filter \(Ae_\ii\) by \(F_{\le s}e_\ii\),
\(0\le s\le N\). The last term is all of \(Ae_\ii\),
since \(e_\ii\in F_{\le N}\). By \eqref{eq:layer}, its
rank-\(s\) section is
\begin{equation}\label{eq:representable-layer}
 (F_{\le s}/F_{<s})e_\ii
   \cong j_!^s(E_sA^{(s)}e_\ii).
\end{equation}
The $H_s$-module $E_sA^{(s)}e_\ii$ is finite-dimensional and
projective. Decompose it into shifted indecomposable projectives and use
\eqref{eq:four}. This proves the assertion for $Ae_\ii$ and
finite direct sums of its shifts as $\ii$ varies.

For a projective summand, write
\(Q=P\oplus P'\) for such a sum, with projection \(f\) onto
\(P\). Every \(A\)-linear map preserves the rank-ideal
filtration, and
\(F_{\le s}Q=F_{\le s}P\oplus F_{\le s}P'\).
The induced idempotent on a section \(j_!^sV_s\) is, by full
faithfulness in Lemma~\ref{lem:standardization}, the image of
an idempotent on the finite projective \(V_s\). Consequently
\[
 F_{\le s}P/F_{<s}P\cong j_!^sW_s
\]
for a finite projective direct summand \(W_s\subset V_s\).
There are finitely many sections, each a finite direct sum of
shifts of standard modules.

By Lemma~\ref{lem:covers}, $P_b$ is a summand of $Ae_\ii\shift d$ with
$|\ii|=r=r(b)$. Its last filtration quotient is
\(Q_b=P_b/F_{<r}P_b=j_!^rW_r\), and it maps onto \(L_b\).
In particular, it is nonzero. To see that
\(\End_A^0(P_b)\to\End_A^0(Q_b)\) is onto, compose an endomorphism
of \(Q_b\) with \(P_b\to Q_b\) and lift the composite through
this epimorphism by projectivity. Hence
\(\End_A^0(Q_b)\) is local. Full faithfulness makes \(W_r\)
indecomposable, and its degree-zero epimorphism onto \(S_b\)
identifies it with \(P_r(b)\). This proves
\eqref{eq:leading-standard}; the preceding filtration gives
the assertion about the kernel.
\end{proof}

\subsection{Dual objects, orthogonality, and BGG reciprocity}

Write $\sigma$ for the diagram reflection of Theorem~\ref{thm:duality}.
The restricted graded dual twisted by $\sigma$ is denoted by $D$ on
$A\text{-}\lfd$ and by $D_r$ on finite-dimensional graded $H_r$-modules,
using the induced reflection on $H_r$. The theorem gives $DL_b\cong L_b$
in degree zero.
For a finite-dimensional graded $H_r$-module $M$, tensor--Hom
adjunction and reflection give natural isomorphisms
\begin{equation}\label{eq:D-standardization}
 D j_!^rM\cong j_*^rD_rM,
 \quad D\Delta_b\cong\nabla_b,
 \quad D\bar\Delta_b\cong\bar\nabla_b.
\end{equation}
For the first isomorphism, take the graded dual of
$e_\ii A^{(r)}E_r\otimes_{H_r}M$ and use the reflection $\sigma$ to
identify it with $\grHom_{H_r}(E_rA^{(r)}e_\ii,D_rM)$.
All these components are finite-dimensional, and the identifications
commute with the $A$-action. Since $D_rP_r(b)\cong I_r(b)$, the other
two isomorphisms follow.

It follows that \(\bar\nabla_b\) has simple essential socle
\(L_b\). Further, \(I_b=DP_b\) is an injective hull of \(L_b\)
in the locally finite-dimensional category. Indeed \(D\) is
an exact contravariant equivalence, and the dual of the cover
property is the essential-extension property. There are degree-zero maps
\begin{equation}\label{eq:chain}
 P_b\twoheadrightarrow\Delta_b\twoheadrightarrow\bar\Delta_b
 \twoheadrightarrow L_b\hookrightarrow\bar\nabla_b
 \hookrightarrow\nabla_b\hookrightarrow I_b.
\end{equation}
Dualizing Proposition~\ref{prop:finite-flags} gives a finite
costandard flag of \(I_b\).

\begin{proposition}\label{prop:orthogonality}
For all labels \(a,b\),
\begin{equation}\label{eq:orthogonality}
 \grHom_A(\Delta_a,\bar\nabla_b)\cong
 \grHom_A(\bar\Delta_a,\nabla_b)\cong
 \begin{cases}\C& a=b,\\0&a\ne b,\end{cases}
\end{equation}
where $\C$ is in degree zero. In the category of all unitary graded
$A$-modules with degree-zero maps, for $n>0$ and $d\in\Z$,
\[
 \Ext_A^n(\Delta_a,\bar\nabla_b\shift d)
 =\Ext_A^n(\bar\Delta_a,\nabla_b\shift d)=0.
\]
\end{proposition}
\begin{proof}
If the lowest rank of the source is smaller than that of the target,
the source is generated in a rank where the target vanishes. If the
lowest rank of the source is larger, right adjunction for the target
reduces the calculation to the component of the source at the lowest
rank of the target. This component vanishes. At equal rank the
adjunction reduces
\eqref{eq:orthogonality} to
\(\grHom_{H_r}(P_r(a),S_b)\), or to
\(\grHom_{H_r}(S_a,I_r(b))\), which has the asserted value.

For higher Ext we apply the graded-triangular-basis orthogonality
theorem \cite[Theorem~7.5]{Brundan-GTB} to the basis of
Corollary~\ref{C:cor:graded-triangular}. The strata are the ranks in $\Nat$ with
their usual order. The morphism spaces between primitive summands
are direct summands of the finite-dimensional spaces $e_\ii A e_\jj$,
so their gradings are bounded below.
The proof of Corollary~\ref{C:cor:graded-triangular} identifies the ideals generated by
the distinguished idempotents with the rank ideals in \eqref{eq:rank}.
The stratum at $r$ therefore has algebra $H_r$ and the exact
functors in \eqref{eq:standardization}.
For \(n=1\), the extension
groups agree with those in the locally finite-dimensional
subcategory, since every extension of two such modules is
again locally finite-dimensional. This is the vanishing used
in the flag and BGG arguments below.
\end{proof}

For a locally finite-dimensional \(M\), define its multiplicity
polynomial by
\begin{equation}\label{eq:composition-polynomial}
 [M:L_b]_q=\dim_q\grHom_A(P_b,M).
\end{equation}
This belongs to $\Nat[q,q^{-1}]$ by Lemma~\ref{lem:covers} and local
finite-dimensionality of $M$. It is additive on short exact sequences
by projectivity of $P_b$. For $M$ of finite length it is the graded
Jordan--H\"older multiplicity.

For a module $M$ with a finite standard flag, orthogonality gives
\begin{equation}\label{eq:flag-Hom}
 \dim_q\grHom_A(M,\bar\nabla_a)
       =\overline{(M:\Delta_a)_q}.
\end{equation}
Here $\overline{f(q)}=f(q^{-1})$, since a shift of the source changes
the Hom degree by the opposite shift. Thus the multiplicities are
independent of the flag.

\begin{corollary}[Graded BGG reciprocity]\label{cor:BGG}
For all \(a,b\),
\begin{equation}\label{eq:BGG}
 (P_b:\Delta_a)_q
  =\overline{[\bar\nabla_a:L_b]_q}
  =[\bar\Delta_a:L_b]_q.
\end{equation}
In particular $(P_b:\Delta_b)_q=1$, and
$(P_b:\Delta_a)_q=0$ if $a\ne b$ and $r(a)\ge r(b)$.
\end{corollary}
\begin{proof}
The first equality is \eqref{eq:flag-Hom} for \(M=P_b\).
For the second use \eqref{eq:D-standardization}, \(DL_b\cong L_b\),
and \(P_b^\#\cong P_b\) from Theorem~\ref{thm:duality} below.
The Hom pairing in Lemma~\ref{pairing} gives
\(\dim_q\grHom_A(P_b,DN)=
\overline{\dim_q\grHom_A(P_b,N)}\).
Apply it to \(N=\bar\Delta_a\). The remaining assertions
follow from Proposition~\ref{prop:finite-flags}.
\end{proof}

The proof of Theorem~\ref{thm:duality} uses the duality on
simple $H_r$-modules and the covers in Lemma~\ref{lem:covers};
it does not use BGG reciprocity.

\subsection{Standard coordinates in the projective Grothendieck group}

Let \(\mathcal F(\Delta)\) be the exact category of modules
with a finite standard flag, with the inherited short exact
sequences. It is extension-closed, and \(\grHom(-,\bar\nabla_a)\)
is exact on it by Proposition~\ref{prop:orthogonality}.
Thus \eqref{eq:flag-Hom} gives additive multiplicity functions.
Its Grothendieck group is free over \(\cA\) on the standard
classes: flags give generation, and these functions give
linear independence.

For $a,b\in\mathbf B$, write
\[
 p_b=[P_b]\in K_{\cA},\qquad
 \delta_b=[\Delta_b]\in K_0(\mathcal F(\Delta)),\qquad
 D_{ba}(q)=(P_b:\Delta_a)_q .
\]

\begin{proposition}\label{prop:Kgroups}
Inclusion induces an isomorphism
\begin{equation}\label{eq:K-identification}
 K_0^{\rm split}(A\text{-}\proj)
       \xrightarrow{\sim}K_0(\mathcal F(\Delta)).
\end{equation}
Under this identification, for each $b\in\mathbf B$,
\begin{equation}\label{eq:flag}
 p_b=\delta_b+\sum_{r(a)<r(b)}D_{ba}(q)\delta_a,
 \qquad D_{ba}(q)\in\Nat[q,q^{-1}].
\end{equation}
The sum is finite, and both $\{p_b\}$ and $\{\delta_b\}$ are $\cA$-bases.
\end{proposition}
\begin{proof}
Krull--Schmidt and Lemma~\ref{lem:covers} show that the classes
$p_b$ form an $\cA$-basis of $K_{\cA}$. Their images in
$K_0(\mathcal F(\Delta))$ have the expansions \eqref{eq:flag}
by Proposition~\ref{prop:finite-flags}. The transition
matrix is unitriangular in rank, with finitely many entries in each row.
To invert it on $p_b$, substitute lower-rank expansions successively.
There are at most $r(b)$ substitutions along any decreasing sequence
of ranks and finitely many choices at each substitution. The inverse
therefore has finite rows. Short exact sequences of projectives split,
so inclusion induces the indicated map.
\end{proof}

Section~\ref{sec:recognition} gives a strict degree bound for the
off-diagonal coefficients $D_{ba}(q)$.

\subsection{Forgetting the grading}
\label{sec:forget}

For an $\cA$-module $M$, put $M(1)=M/(q-1)M$ and write a subscript
$1$ for specialization of an $\cA$-linear map at $q=1$.
Let \(A_{\rm un}\) be the same locally unital algebra with its
grading forgotten. We regard \(A_{\rm un}\text{-}\operatorname{proj}\)
as the full subcategory of locally finite-dimensional unitary
left modules consisting of finitely generated projectives.
Write $\mathcal F_{\rm un}(\Delta)$ for the category of ungraded modules
with finite standard filtrations. Inclusion induces
\[
 \iota_\Delta:K_0^{\rm split}(A_{\rm un}\text{-}\operatorname{proj})
        \longrightarrow K_0(\mathcal F_{\rm un}(\Delta)).
\]

\begin{lemma}\label{lem:graded-primitive}
For a finite-dimensional $\Z$-graded complex algebra $B$, forgetting
the grading gives a bijection from the shift orbits of indecomposable
graded projectives to the isomorphism classes of indecomposable
ungraded projectives.
\end{lemma}
\begin{proof}
By Lemma~\ref{gtb:lem:primitive}, primitive idempotents of $B_0$ are
primitive in $B$, and $B/\rad B$ is a sum of graded matrix algebras.
Write $J=\rad B$. Every primitive idempotent of $B/J$ is conjugate
to a projector onto a homogeneous line in one of these blocks.
Idempotents lift in $B_0$ through $J\cap B_0$, units lift through $J$,
and idempotents with the same image modulo $J$ are conjugate. Thus
every indecomposable ungraded projective has a graded lift.
The graded simples of each matrix block are the shifts of its
graded natural module. Uniqueness of their graded projective
covers gives uniqueness of the lift up to shift.
\end{proof}

\begin{proposition}\label{prop:forget}
Forgetting the grading induces a bijection from the shift orbits of
indecomposables in $A\text{-}\proj$ to the isomorphism classes of
indecomposables in $A_{\rm un}\text{-}\operatorname{proj}$, and an isomorphism
\begin{equation}\label{eq:forget}
 \mathrm{For}_1\colon K_{\cA}/(q-1)K_{\cA}
    \xrightarrow{\sim}
 K_0^{\rm split}(A_{\rm un}\text{-}\operatorname{proj}).
\end{equation}
It commutes with color functors, rank quotients, and
standardization after forgetting their shifts.
\end{proposition}
\begin{proof}
Let $W$ be a finite sum of graded shifts of modules $Ae_\ii$.
By graded Yoneda, $\End_A^\bullet(W)$ is a finite direct sum of
shifts of the finite-dimensional spaces $e_\ii A e_\jj$. After forgetting grading,
every endomorphism is the sum of its homogeneous components, so this
is the full endomorphism algebra of $W^{\rm un}$.
Lemma~\ref{gtb:lem:primitive} shows that every indecomposable
graded summand remains indecomposable. Conversely, every ungraded
indecomposable projective is a summand of such a $W^{\rm un}$,
and Lemma~\ref{lem:graded-primitive} lifts its idempotent up to conjugacy.

If two indecomposable graded projectives become isomorphic, write an
ungraded isomorphism and its inverse as $\sum_d f_d$ and $\sum_d g_d$
in homogeneous components. In degree zero their composite gives
$\sum_d g_{-d}f_d=1$. The degree-zero endomorphism ring of the
source is local, so some $g_{-d}f_d$ is invertible. Then $f_d$
is a split injection after shifting the source by $d$. The target
is indecomposable, so $f_d$ is an isomorphism with that shift.
This gives the bijection. The two split Grothendieck groups are free
on the indecomposable classes, with shifts recorded by $q$ on the
graded side. Specializing at $q=1$ yields \eqref{eq:forget}.
All remaining compatibilities are induced by the same homogeneous
rank ideals and tensor bimodules. Their underlying evaluation
maps are unchanged when the grading is forgotten.
\end{proof}

Under \eqref{eq:forget}, the action at $q=1$ agrees with that of
\cite[Theorem~6.5]{GRS-tri} for $\ell>1$ and
\cite[Theorem~4.3]{RSBrauer} for $\ell=1$
(Proposition~\ref{prop:ungraded-interface}).
Section~\ref{sec:recognition} identifies $[P_b]$ with the corresponding
$\imath$-canonical basis vector.

\section{Homogeneous relations and their categorical realization}
\label{M:sec:graded-algebra}
We now give a presentation of $Q_n$. Blue diagrams represent paths
at a fixed rank. Red diagrams represent morphisms in $\Q$.
In $\Q$ a cup or a cap changes the rank by two. In the path
algebra a blue cup--cap is a single arrow.

\subsection{Path algebras}\label{D:sec:free}

\begin{definition} Let $R_n=\bigoplus_{\ii\in S_n(\uu)}\C \ee_{\ii}$ with
 multiplication
$
\ee_{\ii}\ee_{\jj}=\delta_{\ii,\jj}\ee_{\ii}$ for all
$\ii,\jj\in S_n(\uu)$. Set $\ee_{\jj}=0$ for
$\jj\in I^n\setminus S_n(\uu)$.
\end{definition}

The identity of $R_n$ is $
1_n:=\sum_{\ii\in S_n(\uu)}\ee_{\ii}$.
For $n\geq1$, the diagram of $\ee_\ii$ consists of $n$ vertical strands,
\[
 \ee_{\ii}=\GnineSequenceIdempotent{GnineAlgebra}.
\]
The empty diagram represents $\ee_\emptyset$ at rank zero.

\begin{definition} Let $V_n$ be the $R_n$-bimodule with the following $\mathbb C$-basis:
$$\scalebox{0.95}{$
     \{y_s \ee_{\mathbf i}\mid
  1\le s\le n,\ \mathbf i\in S_n(\mathbf u)\}\cup \{\psi_r \ee_{\mathbf i}
 \mid
  1\le r<n,\ \mathbf i,s_r\mathbf i\in S_n(\mathbf u)\}
   \cup  \{ \varepsilon_r(\mathbf j,\mathbf i)
  \mid
1\le r<n,\ \mathbf i,\mathbf j\in S_n(\mathbf u),\
     \mathbf j\overset{r}{\sim}\mathbf i\}.$} $$
The $R_n$-bimodule structure is determined by
$y_s\ee_\ii\in \ee_\ii V_n \ee_\ii$, $
 \psi_r\ee_\ii\in \ee_{s_r\ii} V_n \ee_\ii$ and $ \varepsilon_r(\jj,\ii)\in \ee_\jj V_n \ee_\ii$.
\end{definition}
For indices in the indicated ranges, a local symbol that fails
the corresponding residue conditions is read as zero.
We draw the dot, crossing and cup--cap, respectively, as
\[
 \GblueArrows.
\]
We omit the unchanged vertical strands.

\begin{definition}\label{F-alg}
Let $
 \F_n=T_{R_n}(V_n)
 =R_n\oplus V_n\oplus(V_n\otimes_{R_n}V_n)\oplus\cdots$, where $R_0=\C \ee_{\emptyset}$, $V_0=0$ and $\F_0\cong\C$.\end{definition}
Thus $\F_n$ is the path algebra on these vertices and arrows.
{We draw a path by stacking its arrows with the rightmost factor
at the bottom. In $\F_n$ the order of the arrows is part of the path,
even for arrows on disjoint strands.}
{Define
\[
\begin{aligned}
y_s&:=\sum_{\ii\in S_n(\uu)}y_s\ee_\ii
    &&(1\le s\le n),\\
\psi_r&:=\sum_{\ii\in S_n(\uu)}\psi_r\ee_\ii,\qquad
\eps_r:=\sum_{\substack{\ii,\jj\in S_n(\uu)\\\jj\overset r\sim\ii}}
                    \eps_r(\jj,\ii)
    &&(1\le r<n).
\end{aligned}
\]}
The sums are finite, with
$\psi_r\ee_{\ii}=0$ when $s_r\ii\notin S_n(\uu)$.   Thus,
\[
 \ee_{\ii}y_s\ee_{\ii}=y_s\ee_{\ii},\qquad
 \ee_{s_r\ii}\psi_r\ee_{\ii}=\psi_r\ee_{\ii},\qquad
 \ee_{\jj}\eps_r\ee_{\ii}=\eps_r(\jj,\ii)
 \quad \text{whenever} \ \jj\overset r\sim\ii.
\]
All other idempotent projections vanish. Thus the idempotents $\ee_\ii$ and the other elements $y_s$, $\psi_r$ and $\eps_r$ generate $\F_n$.

\begin{definition}\label{S:def:free-paths}
For $n\geq1$,
set
\(
\widetilde{\F}_n=T_{\widetilde R_n}(\widetilde V_n)
=\widetilde R_n\oplus\widetilde V_n
\oplus(\widetilde V_n\otimes_{\widetilde R_n}
\widetilde V_n)\oplus\cdots
\),
where
\begin{itemize}\item [(1)]
$	\widetilde R_n=\bigoplus_{\ii\in I^n}\C \ee_\ii$, where  $	\ee_\ii \ee_\jj=\delta_{\ii,\jj}\ee_\ii$,
\item [(2)] 	$\widetilde V_n
	=\bigoplus_{\substack{\ii\in I^n\\1\leq s\leq n}}
	\C y_s \ee_\ii
	\oplus
	\bigoplus_{\substack{\ii\in I^n\\1\leq r<n}}
	\C\psi_r \ee_\ii
	\oplus
	\bigoplus_{\substack{\ii,\jj\in I^n\\
			1\leq r<n,\ \jj\overset r\sim\ii}}
	\C\eps_r(\jj,\ii)$
\end{itemize}
The $\widetilde R_n$-bimodule structure on
$\widetilde V_n$ is determined by the sources and targets
in \textup{(R3)} for all $\ii,\jj\in I^n$.
\end{definition}

For $\ii_0,\ldots,\ii_d\in I^n$, a \emph{free path} of
length $d\geq1$ from $\ii_0$ to $\ii_d$ is a product
\[
a_d\cdots a_1\in \ee_{\ii_d}\widetilde{\F}_n \ee_{\ii_0},
\qquad
\ii_0\xrightarrow{a_1}\ii_1\xrightarrow{a_2}
\cdots\xrightarrow{a_d}\ii_d,
\]
where each $a_k$ is a basis element of
$\ee_{\ii_k}\widetilde V_n \ee_{\ii_{k-1}}$ as specified above.
The path of length zero at $\ii\in I^n$ is $\ee_\ii$.
The free paths form a $\C$-basis of $\widetilde{\F}_n$.
Finite sums of distinct $\ee_\ii$ are local units.

Projecting away paths through vertices outside $S_n(\uu)$ gives
$\widetilde{\F}_n\twoheadrightarrow\F_n$. On either algebra
we evaluate the ordered polynomials of~\eqref{D:eq:pi-beta}
using the local dots. In a product we suppress a vertex only
when it is determined by the endpoints and the adjacent arrows.

\subsection{Defining relations}\label{D:sec:relations}

Unless otherwise stated, $\ii,\jj,\kk\in S_n(\uu)$.
A path through a vertex outside $S_n(\uu)$ contributes zero
to the relation. We use the ordered dot polynomials
of~\eqref{D:eq:pi-beta}.

We omit unchanged vertical strands. Each strand retains its color
at dots and crossings. The two legs of a cup or cap have colors $a$
and $-a$ for $a\in I$. A label at a dot gives its multiplicity.

\begingroup
\raggedbottom
\postdisplaypenalty=9800\relax
\interdisplaylinepenalty=10000\relax
\begin{definition}\label{D:def:algebra}
Set $\A_0^\delta(\uu)=\C$. For $n\geq1$, define
\[
 \A_n^\delta(\uu)=\F_n/I_n,
\]
where $I_n$ is the two-sided ideal of $\F_n$ generated by
\textup{(R2)} and \textup{(R4)--(R15)} below.
Relations \textup{(R1)} and \textup{(R3)} hold in $\F_n$
by construction.

\Needspace{6.7\baselineskip}
\begin{enumerate}[label=\textup{(R\arabic*)},ref=R\arabic*,
 leftmargin=*,itemsep=.45\baselineskip]
\item \textbf{Orthogonal idempotents.}
\[
 \ee_\ii \ee_\jj=\delta_{\ii,\jj}\ee_\ii,\qquad
 1_n=\sum_{\ii\in S_n(\uu)}\ee_\ii.
\]
\[
 \GnineRelIdempotentI\circ\GnineRelIdempotentJ
  =\delta_{\ii,\jj}\GnineRelIdempotentI,\qquad
 1_n=\sum_{\ii\in S_n(\uu)}\GnineRelIdempotentI.
\]

\item \textbf{Cyclotomic relation.}
$y_1^{m_{i_1}}\ee_\ii=0$.
\[
 \GnineRelTwo=0.
\]

\Needspace{13\baselineskip}
\item \textbf{Sources and targets.}
The local arrows, when defined, are
\[
 y_s \ee_\ii:\ii\longrightarrow\ii,\qquad
 \psi_r \ee_\ii:\ii\longrightarrow s_r\ii,\qquad
 \eps_r(\jj,\ii):\ii\longrightarrow\jj
 \quad(\jj\overset r\sim\ii).
\]
For $\ii,\jj\in I^n$,
\[
 \ee_\jj y_s \ee_\ii=\delta_{\jj,\ii}y_s \ee_\ii,\qquad
 \ee_\jj\psi_r \ee_\ii=\delta_{\jj,s_r\ii}\psi_r \ee_\ii,\qquad
 \ee_\jj\eps_r \ee_\ii=
 \begin{cases}
  \eps_r(\jj,\ii)&\text{if }\jj\overset r\sim\ii,\\
  0&\text{otherwise}.
 \end{cases}
\]
\[
 \GnineRelIdempotentJ\circ\GnineRelThreeDot
   =\delta_{\jj,\ii}\GnineRelThreeDot,\qquad
 \GnineRelIdempotentJ\circ\GnineRelThreeCross
   =\delta_{\jj,s_r\ii}\GnineRelThreeCross,\qquad
 \GnineRelThreeCup=
 \begin{cases}
   \GnineCapCup{GnineAlgebra}{i_r}{j_r}&\text{if }\jj\overset r\sim\ii,\\[1pt]
   0&\text{otherwise}.
 \end{cases}
\]

\item \textbf{Dots and nonincident generators.}
\[
\begin{aligned}
 \textup{(a)}\quad y_s y_t \ee_\ii&=y_t y_s \ee_\ii
       &&(1\leq s<t\leq n),\\
 \textup{(b)}\quad y_s\psi_r \ee_\ii&=\psi_r y_s \ee_\ii
       &&(s\notin\{r,r+1\}),\\
 \textup{(c)}\quad(y_s \ee_\jj)\eps_r(\jj,\ii)
       &=\eps_r(\jj,\ii)(y_s \ee_\ii)
       &&(s\notin\{r,r+1\},\ \jj\overset r\sim\ii).
\end{aligned}
\]
The diagrams in (b) and (c) show the case $s>r+1$.
\[
 \textup{(a)}\;\GnineRelFourAa=\GnineRelFourAb,\quad
 \textup{(b)}\;\GnineRelFourBa=\GnineRelFourBb,\quad
 \textup{(c)}\;\GnineRelFourCa=\GnineRelFourCb.
\]
\item \textbf{Distant commutation.}
For $|r-s|>1$, $u_r\in\{\psi_r,\eps_r\}$ and
$v_s\in\{\psi_s,\eps_s\}$,
\[
 \ee_\jj u_r v_s \ee_\ii=\ee_\jj v_s u_r \ee_\ii .
\]
The diagrams show the case $r<s$.
\[
\begin{array}{c@{\qquad\qquad}c}
 \RfiveInterchange{crossing}{crossing}{%
   \RfiveRow{north}{0}{i_{s+1}}{i_s}{i_{r+1}}{i_r}
   \RfiveRow{south}{2.72}{i_s}{i_{s+1}}{i_r}{i_{r+1}}} &
 \RfiveInterchange{cupcap}{crossing}{%
   \RfiveRow{north}{0}{-i_s}{i_s}{i_{r+1}}{i_r}
   \RfiveRow{south}{2.72}{-j_s}{j_s}{i_r}{i_{r+1}}}\\\noalign{\vskip 7pt}
 \RfiveInterchange{crossing}{cupcap}{%
   \RfiveRow{north}{0}{i_{s+1}}{i_s}{-i_r}{i_r}
   \RfiveRow{south}{2.72}{i_s}{i_{s+1}}{-j_r}{j_r}} &
 \RfiveInterchange{cupcap}{cupcap}{%
   \RfiveRow{north}{0}{-i_s}{i_s}{-i_r}{i_r}
   \RfiveRow{south}{2.72}{-j_s}{j_s}{-j_r}{j_r}}.
\end{array}
\]

\item \textbf{Dot--crossing relations.}
Let $(a,b)=(i_r,i_{r+1})$.
\[
\begin{aligned}
 (\psi_r y_{r+1}-y_r\psi_r)\ee_\ii
  &=\delta_{a,b}\ee_\ii-\delta_{a,-b}\eps_r(s_r\ii,\ii),\\
 (y_{r+1}\psi_r-\psi_r y_r)\ee_\ii
  &=\delta_{a,b}\ee_\ii-\delta_{a,-b}\eps_r(s_r\ii,\ii).
\end{aligned}
\]
\[
 \GnineRelSixA-\GnineRelSixB
 =\GnineRelSixC-\GnineRelSixD
 =\delta_{a,b}\GnineRelSixId-\delta_{a,-b}\GnineRelSixCup.
\]
\Needspace{9.4\baselineskip}
\item \textbf{Dot slides and dotted cup--cap products.}
\begin{itemize}[leftmargin=2em,itemsep=.3\baselineskip]
\item[(a)]\label{D:eq:R7a}
For $\jj\overset r\sim\ii$,
\[
 (y_r \ee_\jj)\eps_r(\jj,\ii)=-(y_{r+1}\ee_\jj)\eps_r(\jj,\ii),\qquad
 \eps_r(\jj,\ii)(y_r \ee_\ii)=-\eps_r(\jj,\ii)(y_{r+1}\ee_\ii).
\]
\[
 \GnineRelSevenAa=-\GnineRelSevenAb,\qquad
 \GnineRelSevenAc=-\GnineRelSevenAd.
\]
\item[(b)]\label{D:eq:R7b}
For each $d\geq0$ and each $\jj\in I^n$ with
$\ii\overset r\sim\jj\overset r\sim\kk$,
\[
 \ee_\kk\eps_r \ee_\jj y_{r+1}^d \ee_\jj\eps_r \ee_\ii
   =(-1)^d\eps_r(\kk,\ii)\,\beta_{j_r,r}^{(d)}(\ii).
\]
In $\A_n^\delta(\uu)$, if $\jj\notin S_n(\uu)$ this gives
$\eps_r(\kk,\ii)\beta_{j_r,r}^{(d)}(\ii)=0$.
For $\jj\in S_n(\uu)$, put $(a,b,c)=(i_r,j_r,k_r)$.
The first equality below uses (R7a).
\[
 \GblueComposite{0}
 =(-1)^d\,\GblueComposite{1}
 =(-1)^d\,\GnineCapCup{GnineAlgebra}{a}{c}\,
           \beta_{b,r}^{(d)}(\ii).
\]
\end{itemize}
\item \textbf{Pitchfork relations.}
In (R8) and (R9), take $2\leq r<n$.
\[
\begin{aligned}
 \textup{(a)}\quad \ee_\jj\eps_r\eps_{r-1}\psi_r \ee_\ii
    &=\ee_\jj\eps_r\psi_{r-1}\ee_\ii,\\
 \textup{(b)}\quad \ee_\jj\psi_r\eps_{r-1}\eps_r \ee_\ii
    &=\ee_\jj\psi_{r-1}\eps_r \ee_\ii,\\
 \textup{(c)}\quad \ee_\jj\eps_{r-1}\eps_r\psi_{r-1}\ee_\ii
    &=\ee_\jj\eps_{r-1}\psi_r \ee_\ii,\\
 \textup{(d)}\quad \ee_\jj\psi_{r-1}\eps_r\eps_{r-1}\ee_\ii
    &=\ee_\jj\psi_r\eps_{r-1}\ee_\ii.
\end{aligned}
\]
\[
 \textup{(a)}\,\GnineRelEightAa=\GnineRelEightAb,\quad
 \textup{(b)}\,\GnineRelEightBa=\GnineRelEightBb,\quad
 \textup{(c)}\,\GnineRelEightCa=\GnineRelEightCb,\quad
 \textup{(d)}\,\GnineRelEightDa=\GnineRelEightDb.
\]

\item \textbf{Temperley--Lieb relations.}
\[
\begin{aligned}
 \textup{(a)}\quad \ee_\jj\eps_r\eps_{r-1}\eps_r \ee_\ii
    &=\ee_\jj\eps_r \ee_\ii,\\
 \textup{(b)}\quad \ee_\jj\eps_{r-1}\eps_r\eps_{r-1}\ee_\ii
    &=\ee_\jj\eps_{r-1}\ee_\ii.
\end{aligned}
\]
\[
 \textup{(a)}\quad\GnineRelNineAa=\GnineRelNineAb,\qquad\qquad
 \textup{(b)}\quad\GnineRelNineBa=\GnineRelNineBb.
\]

\Needspace{11.8\baselineskip}
\item \textbf{Crossings and cup--caps.}
Let $\jj\overset r\sim\ii$ and $(a,b)=(i_r,j_r)$.
\[
\begin{aligned}
 \textup{(a)}\quad \ee_\jj\eps_r \ee_{s_r\ii}\psi_r \ee_\ii
   &=\sum_{t\geq0}\eps_r(\jj,\ii)(y_{r+1}^t \ee_\ii)
                           \pi_{-a,r}^{(t)}(\ii),\\
 \textup{(b)}\quad \ee_\jj\psi_r \ee_{s_r\jj}\eps_r \ee_\ii
   &=\sum_{t\geq0}(y_{r+1}^t \ee_\jj)\eps_r(\jj,\ii)
                           \pi_{-b,r}^{(t)}(\ii).
\end{aligned}
\]
\[
 \textup{(a)}\quad
 \GnineRelTenAa=\sum_{t\geq0}\;\GnineRelTenAb\,\pi_{-a,r}^{(t)}(\ii),
 \qquad\qquad\textup{(b)}\quad
 \GnineRelTenBa=\sum_{t\geq0}\;\GnineRelTenBb\,\pi_{-b,r}^{(t)}(\ii).
\]

\item \textbf{Crossing square for opposite colors.}
If $(i_r,i_{r+1})=(p,-p)$, then
\[
\begin{aligned}
 \ee_\ii\psi_r \ee_{s_r\ii}\psi_r \ee_\ii
   &=Q^\imath_{-p,p}(y_{r+1},y_r)\ee_\ii\\
   &\quad+\sum_{A,B\geq0}(y_{r+1}^A \ee_\ii)\eps_r(\ii,\ii)
                     (y_{r+1}^B \ee_\ii)\pi_{-p,r}^{(A+B+1)}(\ii).
\end{aligned}
\]
In (R11) and (R12), the two marks joined to a box indicate
the arguments $y_{r+1}$ and $y_r$ from left to right.
\[
 \GnineRelElevenA=\GnineRelElevenH{y}
   +\sum_{A,B\geq0}\;\GnineRelElevenB\,\pi_{-p,r}^{(A+B+1)}(\ii).
\]

\item \label{D:eq:R12}\textbf{Crossing square for other colors.}
If $(i_r,i_{r+1})=(a,b)$ with $b\ne-a$, then
\[
 \ee_\ii\psi_r \ee_{s_r\ii}\psi_r \ee_\ii=Q^\imath_{b,a}(y_{r+1},y_r)\ee_\ii.
\]
\[
 \GnineRelTwelveA=\GnineRelTwelveH{y}.
\]

\item \label{D:eq:R13}\textbf{Braid relation, I.}
In (R13)--(R15), let $1\leq r\leq n-2$,
$(i,j,k)=(i_r,i_{r+1},i_{r+2})$ and set
\[
 \mathcal B_r(\ii)=
 (\psi_{r+1}\psi_r\psi_{r+1}-\psi_r\psi_{r+1}\psi_r)\ee_\ii .
\]
If $i\ne-j$ and $j\ne-k$, then
$\mathcal B_r(\ii)=\delta_{i,k}d(i,j)\ee_\ii$.
\[
 \GnineRelThirteenA-\GnineRelThirteenB
    =\delta_{i,k}d(i,j)\GnineRelThirteenId.
\]

\item \textbf{Braid relation, II.}
Set $\jj=s_rs_{r+1}s_r\ii\in I^n$ and
$\nu_t=i_t$ for $t\notin\{r,r+1,r+2\}$.
\[
\begin{array}{c@{\quad}l@{\quad}c@{\quad}l}
 &\text{Condition}&(\nu_r,\nu_{r+1},\nu_{r+2})&\text{Relation}\\[2pt]
 \textup{(a)}&i=-j,\ j\ne-k&(k,-k,k)&
 \mathcal B_r(\ii)=-d(j,k)\eps_{r+1}(\jj,\nu)\eps_r(\nu,\ii),\\
 \textup{(b)}&j=-k,\ i\ne-j&(i,-i,i)&
 \mathcal B_r(\ii)=-d(j,i)\eps_r(\jj,\nu)\eps_{r+1}(\nu,\ii).
\end{array}
\]
\[
 \textup{(a)}\;\GnineRelFourteenLeftA-\GnineRelFourteenLeftB
   =-d(j,k)\GnineRelFourteenLeftCup,\qquad
 \textup{(b)}\;\GnineRelFourteenRightA-\GnineRelFourteenRightB
   =-d(j,i)\GnineRelFourteenRightCup.
\]

\Needspace{22\baselineskip}
\item \textbf{Braid relation, III.}
Let $(i,j,k)=(p,-p,p)$. For $s=r,r+1,r+2$, set
$X_s=y_s\ee_\ii$ and $X_s^0=\ee_\ii$.
\[
\begin{aligned}
 \mathcal B_r(\ii)
   &=-d(p,-p)(\ee_\ii+\eps_r(\ii,\ii)\eps_{r+1}(\ii,\ii)+\eps_{r+1}(\ii,\ii)\eps_r(\ii,\ii))\\
   &\quad+\sum_{A,B,C\geq0}
       X_{r+2}^{A}\eps_{r+1}(\ii,\ii)\pi_{p,r+1}^{(A+B+C+2)}(\ii)
                   X_{r+2}^{B}X_r^{C}\\
   &\quad-\sum_{A,B,C\geq0}(-1)^A
       X_{r+2}^{A}X_{r+1}^{B}\eps_r(\ii,\ii)\pi_{-p,r}^{(A+B+C+2)}(\ii)
                   X_{r+1}^{C}.
\end{aligned}
\]
With $L=A+B+C$, we use (R4a) to write both dot polynomials
on the right.
\[
\begin{aligned}
 \GnineRelFifteenA-\GnineRelFifteenB
   &=-d(p,-p)\left(
   \GnineRelFifteenId+\GnineRelFifteenLeft+\GnineRelFifteenRight
   \right)\\[4pt]
   &\quad+\sum_{A,B,C\geq0}
      \GnineRelFifteenPlus\,\pi_{p,r+1}^{(L+2)}(\ii)
   -\sum_{A,B,C\geq0}(-1)^A
      \GnineRelFifteenMinus\,\pi_{-p,r}^{(L+2)}(\ii).
\end{aligned}
\]
\end{enumerate}
\end{definition}

\endgroup

\begin{remark}\label{D:rem:R11-specializations}
For either coefficient $P=\pi_{a,r}^{(k)}$ or $\beta_{a,r}^{(d)}$
and $\jj\overset r\sim\ii$, (R4c) gives
$P(\jj)\eps_r(\jj,\ii)=\eps_r(\jj,\ii)P(\ii)$
since the first $r-1$ entries agree.

The sums in (R10), (R11) and (R15) are finite by
Lemma~\ref{D:lem:zero-loop}(1), since
$\pi_{a,s}^{(t)}(\ii)=0$ for $t>b_{a,s}(\ii)$ at each position $s$.
When $i_r=i_{r+1}=0$,  \eqref{U:eq:oppositeH} and    Lemma~\ref{D:lem:zero-loop} give
$Q^\imath_{0,0}=0$ and $\pi_{0,r}^{(t)} (\ii)=0$ for all $t\ge 0$. Thus $(R11)$ reduces to
$\psi_r^2\ee_{\ii}=0$.
\end{remark}

\subsection{Grading and low-rank specializations}
\label{sec:grading-right-boundary}

\begin{definition}
  \label{def:grading-right-boundary}
  For $p\in I$ and $\nu\in X^\imath$, put
  $g(p;\nu)=1+\varsigma_{-p}+\nu_p$.
{For $\ii\in S_n(\uu)$, set $\deg \ee_\ii=0$.
For $1\le s\le n$, set $\deg(y_s \ee_\ii)=2$.
For $1\le r<n$, assign
\[
\begin{aligned}
 \deg(\psi_r \ee_\ii)
   &=-a_{i_r,i_{r+1}}
   &&\text{if }s_r\ii\in S_n(\uu),\\
 \deg(\ee_\jj\eps_r \ee_\ii)
   &=g(j_{r+1};\lambda^{(r)}(\ii))+g(i_{r+1};\lambda^{(r)}(\ii))
   &&\text{if }\jj\in S_n(\uu),\ \jj\overset r\sim\ii .
\end{aligned}
\]
Here $g(p;\lambda^{(r)}(\ii))=b_{-p,r}(\ii)+1$ by~\eqref{D:eq:region}.}
  \end{definition}
  Assign to each path the sum of its arrow degrees, and let
  $(\F_n)_d$ be the span of the paths of degree $d$.
 For $p,q\in I$ and $\nu\in X^\imath$, we have
\begin{equation}\label{D:eq:local-degree-shift}
\begin{aligned}
 g(p;\nu)+g(-p;\nu)&=2-a_{p,-p},\\
 g(p;\nu-[\alpha_q])&=g(p;\nu)-a_{p,q}+a_{-p,q},\\
 g(p;\nu-[\alpha_p])&=-g(-p;\nu).
\end{aligned}
\end{equation}
The first identity follows from $\nu_{-p}=-\nu_p$ and
$\varsigma_p+\varsigma_{-p}=-a_{p,-p}$.
The second follows from the coordinate formula
$(\nu-[\alpha_q])_p=\nu_p-a_{p,q}+a_{-p,q}$ in
Subsection~\ref{D:sec:weights},
and the third from the first two and $a_{p,p}=2$.

\begin{lemma}
\label{D:lem:dot-degrees} Relations (R2) and (R4)--(R7) are homogeneous in each  $\ee_\kk\F_n
\ee_\ii$ with $\ii,\kk\in S_n(\uu)$.
 In (R7b) this holds for every compatible
intermediate sequence $\jj\in I^n$.
\end{lemma}

\begin{proof}
Fix $\ii\in S_n(\uu)$ and put $b=b_{a,r}(\ii)$. By
Lemma~\ref{D:lem:zero-loop}, each monomial in the coefficient of
$w^{b-h}$ in $N_{a,r}(w;\ii)$ contains $h$ dots for $h\geq0$. Thus
\begin{equation}\label{D:eq:bubble-degrees}
 \pi_{a,r}^{(k)}(\ii)\in(\F_n)_{2(b-k)},\qquad
 \beta_{a,r}^{(d)}(\ii)\in(\F_n)_{2(b+d+1)}
 \qquad(k,d\geq0).
\end{equation}
At $a=0$ the extra term $\tfrac12 \ee_{\ii}$ in
$\beta_{0,r}^{(0)}(\ii)$ has degree zero, as $b_{0,r}=-1$.

Relation (R2) has degree $2m_{i_1}$. In (R4) and (R5), a dot
leaves the sequence unchanged. A crossing permutes two adjacent entries,
and a cup--cap replaces one opposite pair by another. Either operation
at positions $s,s+1$ preserves $\lambda^{(r)}(\ii)$ whenever
$\{r,r+1\}\cap\{s,s+1\}=\varnothing$, since
$[\alpha_a]+[\alpha_{-a}]=0$. Thus the degree of the other factor
is unchanged, and both orders have the same degree.

For (R6), write $a=i_r$, $b=i_{r+1}$ and $\nu=\lambda^{(r)}(\ii)$.
The dot--crossing terms have degree $2-a_{a,b}$. The identity occurs
only for $a=b$, when this degree is zero. The cup--cap occurs only for
$b=-a$, and its degree is $g(a;\nu)+g(-a;\nu)=2-a_{a,b}$.
This includes $a=b=0$, when both terms occur.

Both sides of (R7a) have the cup--cap degree plus two. In (R7b), fix
the source $\ii$, the intermediate sequence $\jj$, and the target
$\kk$.
Since the first $r-1$ entries agree, put
\[
 \nu=\lambda^{(r)}(\ii)=\lambda^{(r)}(\jj)=\lambda^{(r)}(\kk).
\] The two cup--caps and the $d$ dots on the left contribute
\[
 g(k_{r+1};\nu)+2g(j_{r+1};\nu)+g(i_{r+1};\nu)+2d.
\]
On the right, \eqref{D:eq:bubble-degrees} places
$\beta_{j_r,r}^{(d)}(\ii)$ in the homogeneous component of degree
$2(b_{j_r,r}(\ii)+d+1)=2g(j_{r+1};\nu)+2d$.
The cup--cap from $\ii$ to $\kk$ has degree
$g(k_{r+1};\nu)+g(i_{r+1};\nu)$. If $\jj\notin S_n(\uu)$,
the left-hand path is zero and the right-hand side still lies
in the stated homogeneous component.
\end{proof}

\begin{lemma}
\label{D:lem:pitchfork-degrees} Relations (R8)--(R12) are homogeneous in each $\ee_\kk\F_n \ee_\ii$ with
$\ii,\kk\in S_n(\uu)$.
\end{lemma}

\begin{proof}
We compute degrees from the labels before discarding zero paths.
For (R8a) and (R8c), a compatible source has triple $(a,b,-a)$
in positions $r-1,r,r+1$. The corresponding target triples are
$(b,c,-c)$ and $(c,-c,b)$, respectively. For (R8) and (R9), put
$\lambda=\lambda^{(r-1)}(\ii)$ and $\mu_b=\lambda-[\alpha_b]$.
By \eqref{D:eq:local-degree-shift} and Cartan symmetry,
\[
 g(-b;\lambda)+g(b;\mu_b)=0,\qquad
 -a_{b,-a}+g(-a;\lambda)=-a_{a,b}+g(-a;\mu_b).
\]
In each longer path the two adjacent cup--caps meet at $(b,-b,b)$,
so the first identity cancels their two contributions at this triple.
Reading from the bottom and using the second identity gives
\[
 \begin{aligned}
 \mathrm{(R8a)}\quad
 \deg\left(\GnineRelEightAa\right)
   &=-a_{b,-a}+g(-a;\lambda)+g(-c;\mu_b)
      =\deg\left(\GnineRelEightAb\right),\\[2pt]
 \mathrm{(R8c)}\quad
 \deg\left(\GnineRelEightCa\right)
   &=-a_{a,b}+g(-a;\mu_b)+g(-c;\lambda)
      =\deg\left(\GnineRelEightCb\right).
 \end{aligned}
\]
Reversing a path preserves its degree, giving
(R8b) and (R8d). In (R9), let $t$ be the color of the through strand.
Both intermediate triples are $(t,-t,t)$, so the degree difference is
$2\bigl(g(-t;\lambda)+g(t;\lambda-[\alpha_t])\bigr)=0$.

For
(R10)--(R12), put $\nu=\lambda^{(r)}(\ii)$ and write $g(p)=g(p;\nu)$ and
$b_p=\varsigma_p-\nu_p$, so that $b_{-p}=g(p)-1$. By
\eqref{D:eq:bubble-degrees}, the nonzero summands on the right
of (R10a) and (R10b) have respective degrees
\begin{align*}
 2t+g(-a)+g(-b)+2(b_{-a}-t)&=g(a)+g(-b)-a_{a,-a},\\
 2t+g(-a)+g(-b)+2(b_{-b}-t)&=g(-a)+g(b)-a_{b,-b}.
\end{align*}
These are the degrees of the crossing followed by the cup--cap in
(R10a) and of the cup--cap followed by the crossing in (R10b).

For (R11), take $(i_r,i_{r+1})=(p,-p)$ and put $h=A+B$.
Each nonzero correction term has degree
\[
 2h+2g(-p)+2(b_{-p}-h-1)
 =2\bigl(g(-p)+g(p)\bigr)-4=-2a_{p,-p},
\]
the degree of the crossing square. At $p=0$ the right-hand side
of (R11) vanishes by Remark~\ref{D:rem:R11-specializations}.
For $a,b\in I$ and $\deg u=\deg v=2$, every nonzero monomial in
$Q^\imath_{a,b}(u,v)$ has degree $-2a_{a,b}$ by~\eqref{D:eq:QH}.
This treats the polynomial term in (R11) and proves (R12).
\end{proof}

\begin{lemma}
\label{D:lem:braid-degrees}
For $(i,j,k)=(i_r,i_{r+1},i_{r+2})$, relations (R13)--(R15)
are homogeneous of degree $D=-a_{i,j}-a_{i,k}-a_{j,k}$.
\end{lemma}

\begin{proof}
Each three-crossing path crosses each pair of strands once and hence
has degree $D$. In (R13) a nonzero correction requires $i=k$ and
$a_{i,j}=-1$, giving $D=0$.

Put $\lambda=\lambda^{(r)}(\ii)$ and $\mu_x=\lambda-[\alpha_x]$.
In (R14a) and (R14b) the intermediate triples are $(k,-k,k)$
and $(i,-i,i)$, respectively. By~\eqref{D:eq:local-degree-shift},
\[
 \begin{aligned}
 \deg\left(\GnineRelFourteenLeftCup\right)
   &=g(j;\lambda)+\underbrace{g(-k;\lambda)+g(k;\mu_k)}_{0}
       +g(i;\mu_k)=D+2+2a_{j,k},\\[2pt]
 \deg\left(\GnineRelFourteenRightCup\right)
   &=g(k;\mu_i)+\underbrace{g(i;\mu_i)+g(-i;\lambda)}_{0}
       +g(j;\lambda)=D+2+2a_{i,j}.
 \end{aligned}
\]
The first coefficient is nonzero only if $a_{j,k}=-1$, and the
second only if $a_{i,j}=-1$. In either case the degree is $D$.

In (R15), $(i,j,k)=(p,-p,p)$, so $D=-2a_{p,-p}-2$.
Put $L=A+B+C$. The
dot polynomials in the first and second sums
are $\pi_{p,r+1}^{(L+2)}(\ii)$ and $\pi_{-p,r}^{(L+2)}(\ii)$.
Take $(v,\nu)=(p,\mu_p)$ in the first sum and
$(v,\nu)=(-p,\lambda)$ in the second. The cup--cap has degree
$2g(v;\nu)$ in each case. By \eqref{D:eq:bubble-degrees}, every
nonzero summand has degree
\[
 2L+2g(v;\nu)+2\bigl(g(-v;\nu)-L-3\bigr)
 =2\bigl(g(v;\nu)+g(-v;\nu)\bigr)-6=D.
\]
The two products of cup--caps have degree
$2g(p;\mu_p)+2g(-p;\lambda)=0$. They and the identity have
coefficient $-d(p,-p)$, which is nonzero only for
$p=\pm\tfrac12$, when $D=0$. At $p=0$ both
sums involving $\pi$ vanish by
Lemma~\ref{D:lem:zero-loop}, and the ordinary braid relation has
degree $-6$.
\end{proof}

\begin{proposition}\label{prop:homogeneity-right-boundary}
The defining ideal of $\A_n^\delta(\uu)$ is homogeneous.
Consequently, $\A_n^\delta(\uu)$ is a $\Z$-graded unital algebra.
\end{proposition}

\begin{proof}
For $n\geq1$, Definition~\ref{D:def:algebra} and
Lemmas~\ref{D:lem:dot-degrees}--\ref{D:lem:braid-degrees}
give homogeneous generators for $I_n$. Hence the grading of
$\F_n$ descends to $\F_n/I_n=\A_n^\delta(\uu)$. At $n=0$,
the algebra is $\C$ in degree zero.
\end{proof}

\begin{example} At rank one, (R2) gives the graded algebra
$
 \A_1^\delta(\uu)\cong
 \bigoplus_{a:m_a>0}\bigl(\C[y]/(y^{m_a})\bigr)\ee_{(a)}$,
with $\deg y=2$. In particular, $\dim_\C\A_1^\delta(\uu)=\sum_a m_a=\ell$.
Even at rank one a
dot polynomial can be nonconstant.
Take $\delta=0$, $\uu=(1,1)$ and $\ii=(1)$. Then
$z_0(\lambda^{(2)}(\ii))=\tfrac12$ and \eqref{faq} gives
\[
 N_{0,2}(w;\ii)
 =w^{-1}(w\ee_\ii-y_1(\ii))^{-1}(w\ee_\ii+y_1(\ii))
 =w^{-1}\ee_\ii+2w^{-2}y_1(\ii)+O(w^{-3}).
\]
Thus $\beta_{0,1}^{(1)}(\ii)=0$ and
$\beta_{0,2}^{(1)}(\ii)=y_1\ee_\ii$ by \eqref{D:eq:P}--\eqref{D:eq:pi-beta}.
The latter is nonzero of degree $2$ in $\C[y]/(y^2)$.

For $n\ge2$ on the integral lattice, suppose $i_r=i_{r+1}=0$ and put $E=\varepsilon_r(\mathbf i,\mathbf i)$.
By (R7b) and Lemma~\ref{D:lem:zero-loop},
$
 E^2=t_0\bigl(\lambda^{(r)}(\ii)\bigr)E$.
This is the cup--cap relation induced by the loop evaluation for the nil-Brauer category with parameter
$t_0(\lambda^{(r)}(\ii))$ \cite[Theorem~3.10]{BWW}.\end{example}

\begin{definition}
	For $n\geq1$, set
	\(
	\widetilde{\A}_n
	=\widetilde{\F}_n/\widetilde I_n\),
		where $\widetilde I_n$ is the two-sided ideal generated by
	\textup{(R2)} and \textup{(R4)--(R15)} for all compatible
	residue sequences in $I^n$, with the intermediate sequence
	fixed in \textup{(R7b)}. No path is set to zero here
	solely because it visits a vertex outside $S_n(\uu)$.
	For $w\in\widetilde{\F}_n$, write
	$[w]=w+\widetilde I_n$.
	Set $\widetilde{\F}_0=\widetilde{\A}_0=\C$ and
	$\widetilde I_0=0$.
\end{definition}

The degrees in Definition~\ref{def:grading-right-boundary}
extend to all $\ii\in I^n$.
Lemma~\ref{D:lem:zero-loop} and
Lemmas~\ref{D:lem:dot-degrees}--\ref{D:lem:braid-degrees}
remain valid.
The cup--cap $\eps_k(\jj,\ii)$ is one arrow from $\ii$ to $\jj$.
We omit vertex idempotents whenever they are uniquely
determined by the other labels.
Until Corollary~\ref{S:cor:finite},
$y_s$, $\psi_r$ and $\eps_r$ denote local generators
with specified sources and targets.

\Needspace{10\baselineskip}
Let $v:\nu\to\omega$ be a free path with $\nu,\omega\in I^r$,
let $J=(j_1,\ldots,j_t)\in I^t$ and let $p\in I$.
To form $\Theta_J(v)$, replace each vertex $\eta$ of $v$ by
$(\eta,J)$ and leave the arrow indices unchanged.
To form $\sh_2^{(p,-p)}(v)$, replace $\eta$ by $(p,-p,\eta)$ and
increase each arrow index by two. Reflection $*$ across a
horizontal line reverses products, fixes dots and interchanges
source and target.
\[
 \Theta_J(v)=\fourAppended,\qquad
 \sh_2^{(p,-p)}(v)=\fourPrepended,\qquad
 v^*=\fourReflection .
\]
In particular, with $\nu\vee a=(\nu,a)$, we have
\[
 \theta_a(v):=\Theta_{(a)}(v)\colon\nu\vee a\longrightarrow\omega\vee a,
 \qquad
 \Theta_J=\theta_{j_t}\circ\cdots\circ\theta_{j_1},\qquad
 \Theta_\emptyset=\mathrm{id}.
\]

\begin{lemma}
	For $r\geq0$ and $a\in I$, the map
	\(
	\theta_a\colon\widetilde{\A}_r
	\longrightarrow\widetilde{\A}_{r+1}\) sending
	$[v]$ to  $[\Theta_{(a)}(v)]
	$
	is a graded algebra homomorphism which need not
	preserve the identity.
\end{lemma}

\begin{proof}
	The linear extension of $\theta_a$ preserves products
	and degrees, since the new strand lies on the far left.
	Appending $a$ to every residue sequence in a defining
	relation, including the intermediate sequence in
	\textup{(R7b)}, gives the corresponding relation at
	rank $r+1$. Hence
	$\theta_a(\widetilde I_r)\subseteq\widetilde I_{r+1}$.
\end{proof}

Let $K_n$ be the ideal of $\widetilde{\F}_n$ generated by
$\ee_\ii$ for $\ii\notin S_n(\uu)$. The paths through these
vertices span $K_n$, so $\widetilde{\F}_n/K_n=\F_n$.
The image of $\widetilde I_n$ is $I_n$. In particular (R7b)
is imposed for each intermediate sequence, including those
outside $S_n(\uu)$. Thus
\begin{equation}\label{G:eq:rho}
 \rho_n:\widetilde{\A}_n\twoheadrightarrow\A_n^\delta(\uu)
  \cong \widetilde{\A}_n/
   \langle\ee_\ii\mid\ii\notin S_n(\uu)\rangle .
\end{equation}
We write $\A_n=\A_n^\delta(\uu)$.

\subsection{The Hecke quotient}
Let $J_n$ denote the cup--cap ideal of $\A_n$ and
$\widetilde J_n$ that of $\widetilde{\A}_n$.
\begin{lemma}\label{S:lem:puremap}
The substitution in~\eqref{S:eq:gauge}, now using blue diagrams,
induces a graded isomorphism
$H_n\xrightarrow{\sim}\widetilde{\A}_n/\widetilde J_n$.
\end{lemma}
\begin{proof}
Modulo $\widetilde J_n$ relations (R6) and (R11)--(R15) give
exactly the three through-strand relations in the proof of
Lemma~\ref{G:lem:hecke}. Thus the same sign calculation defines
the map. Conversely, fix the vertex idempotents and, at source $\ii$, set
\[
 \GnineDot{GnineAlgebra}{i_s}\longmapsto\widehat y_s\ee_\ii,\qquad
 \GnineCross{GnineAlgebra}{i_{s+1}}{i_s}
    \longmapsto\eta(i_s,i_{s+1})^{-1}\widehat\psi_s\ee_\ii,\qquad
 \GnineCapCup{GnineAlgebra}{i_s}{j_s}\longmapsto0 .
\]
Relations (R7)--(R10) vanish and the remaining relations hold
by the same calculation. The maps are inverse on generators.
\end{proof}

\subsection{The realization homomorphism}
\label{C:sec:realization}

Dots, crossings and cup--caps preserve the target weight of
$M_\ii$, since $[\alpha_a]+[\alpha_{-a}]=0$ for every $a\in I$.
By the support assertion of Theorem~\ref{U:thm:spanning} we may write
\[
 Q_n=\bigoplus_{\ii,\jj\in S_n(\uu)}
        \Hom^\bullet_{\Q}(M_\ii,M_\jj).
\]
We regard a map with either endpoint outside $S_n(\uu)$ as zero.

A shaded circle with left label $-q$ in a region of weight $\nu$
denotes $P_q(w;\nu)$, as in \cite[(3.26)]{BWW}. Write
$\pi_q^{(t)}(\nu)=\cf{P_q(w;\nu)}{t}$ for $t\geq0$.
With $s-1$ strands to the right, this coefficient gives
$\pi_{q,s}^{(t)}(\ii)$ by Lemma~\ref{C:lem:transport}.
In the coefficient calculations below, $P_q$ is multiplied by
a series in strictly negative powers of $w$. Thus only its
nonnegative powers contribute to the coefficient of $w^{-1}$.
\Needspace{23\baselineskip}
\begin{theorem}[Realization]\label{C:thm:realization}
For $n\geq0$ there is a unital graded algebra homomorphism
\[
 \Phi_n:\A_n\longrightarrow Q_n,
 \qquad \Phi_0(c)=c1_{1_\kappa}.
\]
For $n\geq1$ the following table gives its values on local
generators. Unchanged strands are omitted.
\[
 \begin{array}{r@{\;=\;}c@{\qquad}c@{\qquad}c}
 \multicolumn{2}{c}{\text{\upshape Algebra generator}}&&
 \text{\upshape Categorical image}\\[5pt]
 \ee_{\ii}&\GnineSequenceIdempotent{GnineAlgebra}&\mapsto&
       \GnineSequenceIdempotent{GnineCategory}=1_{M_{\ii}}\\[8pt]
 y_s \ee_{\ii}&\GnineDot{GnineAlgebra}{i_s}&\mapsto&
       \GnineDot{GnineCategory}{i_s}\\[8pt]
 \psi_r \ee_{\ii}&\GnineCross{GnineAlgebra}{i_{r+1}}{i_r}&\mapsto&
       \GnineCross{GnineCategory}{i_{r+1}}{i_r}\\[8pt]
 \eps_r(\jj,\ii)&\GnineCapCup{GnineAlgebra}{i_r}{j_r}&\mapsto&
       \GnineCapCup{GnineCategory}{i_r}{j_r}.
 \end{array}
\]

\end{theorem}

\begin{proof}
The assertion at $n=0$ is immediate. For $n\geq1$, first use the
table on the path algebra $\widetilde{\F}_n$ on \emph{all} of $I^n$.
In the last row put $a=i_r$ and $b=j_r$. Removing the opposite
pair gives a common sequence $\nu$ of length $n-2$. The single
arrow $\eps_r(\jj,\ii)$ has image
\[
 M_\ii\xrightarrow{\,C_a\,}M_\nu\xrightarrow{\,U_b\,}M_\jj .
\]
In $\Q$ the two maps compose through $M_\nu$ since
$[\alpha_a]+[\alpha_{-a}]=[\alpha_b]+[\alpha_{-b}]=0$.

The intermediate sequence $\nu$ is not a vertex at rank $n$.
The blue diagram is the single arrow in the last row.

\emph{Relations (R1)--(R5).}
The matrix entries give orthogonal vertex idempotents and the
endpoints in (R3). We check the sum in (R1) at the end.
Definition~\ref{C:def:quotient} gives (R2). For (R4) and (R5),
either order of two disjoint operations gives the same composite
by interchange. The operation on the right preserves the weight
at the operation on the left. In (R4c) the dot acts on $M_\ii$ before the cup--cap
and on $M_\jj$ after it. In (R5) the intermediate sequence
agrees with the target on the first pair changed and with
the source elsewhere.

\emph{Relations (R6) and (R7).}
For the residue pair $(a,b)$, take the bottom colors $(b,a)$ in
\cite[(3.36)]{BWW}. This gives (R6),
\[
 \Gcatpic{\GnineRelSixA}-\Gcatpic{\GnineRelSixB}
 =\Gcatpic{\GnineRelSixC}-\Gcatpic{\GnineRelSixD}
 =\delta_{a,b}\Gcatpic{\GnineRelSixId}-\delta_{a,-b}\Gcatpic{\GnineRelSixCup}.
\]
For $b=-a$ the cup--cap is $U_{-a}C_a$. Both terms occur when
$a=b=0$. Moving a dot across a cup or cap gives (R7a) by
\cite[(3.34)]{BWW}.
For (R7b), take the notation following
Lemma~\ref{C:lem:bubble-leg}. For each compatible $\jj\in I^n$,
\[
  (U_c C_b)x_{r+1}^d(U_b C_a)
   =U_c(C_b x_{r+1}^d U_b)C_a
   =(-1)^d U_c C_a\,\beta_{b,r}^{(d)}(\ii).
\]
There is no sum over $\jj$. If $M_\jj$ is zero, the left side
factors through the zero object and the right side vanishes as well.

\emph{Relations (R8) and (R9).}
Read the three positions as $r+1,r,r-1$ from left to right.
For (R8a) the successive triples are
\[
 (-a,b,a)\longrightarrow(b,-a,a)\longrightarrow(b,-b,b)
 \longrightarrow(-c,c,b).
\]
Apply the triangle identity \cite[(3.33)]{BWW} to the strand of
color $b$, then the cap identity in \cite[(3.35)]{BWW}.
Since $r_{ij}=1$ by Lemma~\ref{U:lem:parameters}, this gives
\[
 \Gcatpic{\GnineRelEightAa}
 \overset{\mathrm{(3.33)}}{=}\GpitchMiddle
 \overset{\mathrm{(3.35)}}{=}\Gcatpic{\GnineRelEightAb}.
\]
In (R8c) the first crossing gives $(-a,a,b)$ and the cap identity
applies in the reverse direction. In (R8b) and (R8d) use the cup
identity with top colors $(-c,a,c)$ and $(-c,b,c)$, respectively.
The first cup--cap gives $(a,-a,a)$ in (R8b) and $(b,-b,b)$ in
(R8c) and (R8d). Applying (3.33) and (3.35) gives
\[
 \textup{(b)}\;\Gcatpic{\GnineRelEightBa}=\Gcatpic{\GnineRelEightBb},
 \qquad\textup{(c)}\;\Gcatpic{\GnineRelEightCa}=\Gcatpic{\GnineRelEightCb},
 \qquad\textup{(d)}\;\Gcatpic{\GnineRelEightDa}=\Gcatpic{\GnineRelEightDb}.
\]
In (R9a) both intermediate triples must be $(a,-a,a)$, and in
(R9b) both must be $(b,-b,b)$. The two triangle identities give
\[
 \textup{(a)}\;\Gcatpic{\GnineRelNineAa}=\Gcatpic{\GnineRelNineAb},
 \qquad\qquad
 \textup{(b)}\;\Gcatpic{\GnineRelNineBa}=\Gcatpic{\GnineRelNineBb}.
\]
In each identity the opposite colors on the legs of a cup or
cap force the indicated intermediate colors. All other endpoint
choices give zero on both sides.

\emph{Relation (R10).}
For the dot $x$ on a strand we use the following notation
from \cite[(3.25)]{BWW}.
\[
 \GnineProofPin=(w-x)^{-1}=\sum_{t\geq0}x^t w^{-t-1},
 \qquad
 \GnineProofBarPin=(w+x)^{-1}=\sum_{t\geq0}(-1)^t x^t w^{-t-1}.
\]
Put $\lambda=\lambda^{(r)}(\ii)$ and $\mu_q=\lambda+[\alpha_q]$.
Let $H_q$ denote the left-hand diagram below, an endomorphism
of $B_q1_{\mu_q}$ in $\U$. The region on its left has weight
$\lambda$. Write $1_q$ for the identity on the $q$-strand.
Taking the coefficient of $w^{-1}$ in \cite[(3.45)]{BWW} gives
\begin{equation}\label{C:eq:curl-residue}
 \scalebox{.84}{$\GnineProofCurl$}
 =\cf{\scalebox{.84}{$\GnineProofCurlPin$}}{-1}
 =\sum_{t\geq0}\bigl(\pi_q^{(t)}(\lambda)\ast1_q\bigr)\circ x^t .
\end{equation}
On the left the $w^{-1}$ term of the marked series on the loop
has no dot, leaving $H_q$.
On the right, $z_q(\lambda)\mathcal N_q=P_q+D_q$. Neither
$D_q\ast(w-x)^{-1}$ nor the correction
$-\delta_{q,0}(2w)^{-1}(w+x)^{-1}$ contains a $w^{-1}$ term.
It remains to take this coefficient in $P_q(w;\lambda)\ast(w-x)^{-1}$.

Write $X_{a,b}$ for the crossing with bottom colors $a,b$ from
left to right, and $C_q,U_q$ for the cap and cup on $(-q,q)$
in $\U$. Attach a cup on the right below $C_qX_{q,-q}$, or a
cap on the right above $X_{-q,q}U_q$. The cup and cap identities
in \cite[(3.35)]{BWW} give
\[
 \scalebox{.82}{$\GnineProofAdjunctionCap$}
  =\scalebox{.82}{$\GnineProofCurl$}
  =\scalebox{.82}{$\GnineProofAdjunctionCup$}.
\]
Apply the triangle identities \cite[(3.33)]{BWW} to recover
\[
 C_qX_{q,-q}=C_{-q}(H_q\ast1_{-q}),\qquad
 X_{-q,q}U_q=(H_q\ast1_{-q})U_{-q}.
\]
Here the strand of color $-q$ on the right changes the weight
from $\lambda$ to $\lambda-[\alpha_{-q}]=\mu_q$.
Thus $x$ in \eqref{C:eq:curl-residue} is the dot at position
$r+1$. The series on its left is at weight $\lambda$.

For $a=i_r$, $b=j_r$, take $q=-a$ in the first identity and
postcompose with $U_b$. Take $q=-b$ in the second and precompose
with $C_a$. After attaching the exterior strands,
Lemma~\ref{C:lem:transport} gives
\[
 \Gcatpic{\GnineRelTenAa}
  =\sum_{t\geq0}\;\Gcatpic{\GnineRelTenAb}\,\pi_{-a,r}^{(t)}(\ii),
 \qquad
 \Gcatpic{\GnineRelTenBa}
  =\sum_{t\geq0}\;\Gcatpic{\GnineRelTenBb}\,\pi_{-b,r}^{(t)}(\ii).
\]
In (R10b) we used
$\pi_{-b,r}^{(t)}(\jj)U_b C_a=U_b C_a\pi_{-b,r}^{(t)}(\ii)$.
Only the first $r-1$ strands occur in the coefficient and these
are unchanged.

\emph{Relations (R11) and (R12).}
For the residue pair $(p,-p)$, the bottom colors in
\cite[(3.38)]{BWW} are $(-p,p)$, so the polynomial is
$Q^\imath_{-p,p}(x_{r+1},x_r)$. Both marks $w$ are on the left
leg of color $-p$. The circle has left label $p$, hence index
$-p$, and $r-1$ strands to its right. Thus
\[
 \Gcatpic{\GnineRelElevenA}-\Gcatpic{\GnineRelElevenH{x}}
   =\cf{\scalebox{.82}{$\GnineProofSquarePins$}}{-1}
   =\sum_{A,B\geq0}\;\Gcatpic{\GnineRelElevenB}\,
       \pi_{-p,r}^{(A+B+1)}(\ii).
\]
The two dot powers contribute $w^{-A-B-2}$, giving (R11).
At $p=0$ both $Q^\imath_{0,0}$ and every
$\pi_{0,r}^{(t)}$ vanish. For $(a,b)=(i_r,i_{r+1})$ with $b\ne-a$, the square
has only the polynomial term. Thus (R12) reads
\[
 \Gcatpic{\GnineRelTwelveA}=\Gcatpic{\GnineRelTwelveH{x}}.
\]

\emph{Relations (R13)--(R15).}
For $(i,j,k)=(i_r,i_{r+1},i_{r+2})$ use the bottom colors
$(k,j,i)$ in \cite[(3.39)]{BWW}. The first diagram starts with
$\psi_{r+1}$ and the second with $\psi_r$. Their difference
therefore represents $\mathcal B_r(\ii)$. By \eqref{D:eq:QH},
\[
 \frac{Q^\imath_{ab}(x,y)-Q^\imath_{ab}(z,y)}{x-z}
 =\widetilde d(a,b).
\]
The coefficient of the identity is
$\delta_{i,k}\widetilde d(k,j)$. If $i\ne-j$ and $j\ne-k$,
all other terms vanish. We obtain (R13),
\[
 \Gcatpic{\GnineRelThirteenA}-\Gcatpic{\GnineRelThirteenB}
 =\delta_{i,k}d(i,j)\Gcatpic{\GnineRelThirteenId}.
\]

Insert the triangle identity \cite[(3.33)]{BWW} on the through
strand in each of the last two terms of \cite[(3.39)]{BWW}.
For $i=-j$, the intermediate triple has the form $(v,-v,k)$,
and the second cap requires $v=k$. For $j=-k$ it has the form
$(i,-v,v)$ with $v=i$. In residue order the two terms are
\[
 \begin{array}{c@{\qquad}c@{\qquad}c@{\qquad}c}
 \text{polynomial in (3.39)}&\text{condition}&\text{intermediate triple}&\text{image}\\[3pt]
 Q^\imath_{jk}&i=-j &(k,-k,k)&-\widetilde d(j,k)\,\Gcatpic{\GnineRelFourteenLeftCup}\\\noalign{\vskip 5pt}
 Q^\imath_{ji}&j=-k &(i,-i,i)&-\widetilde d(j,i)\,\Gcatpic{\GnineRelFourteenRightCup}.
 \end{array}
\]
If exactly one condition holds, $i\ne k$ and $\widetilde d=d$
in the corresponding row. This proves (R14).

If both hold, $(i,j,k)=(p,-p,p)$. Both intermediate sequences
are $\ii$. Write $E_s=U_{i_s}C_{i_s}$ for the image of
$\eps_s(\ii,\ii)$ at positions $s,s+1$, for $s=r,r+1$.
Since $\widetilde d(p,-p)=-d(p,-p)$ and
$\widetilde d(-p,p)=d(p,-p)$, the three terms above give
\[
 -d(p,-p)\bigl(1_{M_\ii}+E_{r+1}E_r+E_r E_{r+1}\bigr).
\]
The remaining contribution in \cite[(3.39)]{BWW} is $T_1-T_2$.
Put $\lambda=\lambda^{(r)}(\ii)$ and
$\lambda'=\lambda^{(r+1)}(\ii)=\lambda-[\alpha_p]$.
With exterior strands understood, we have
\[
 T_1=\cf{\scalebox{.79}{$\GnineProofBraidOne$}}{-1},
 \qquad
 T_2=\cf{\scalebox{.79}{$\GnineProofBraidTwoRaw$}}{-1}.
\]
In $T_1$ the circle has left label $-p$ and $r$ strands to its
right. Its series is $P_p(w;\lambda')$.
In $T_2$ the circle has left label $p$. The pair on its right is
$Y=B_{-p}B_p1_\lambda$, an endomorphism of $\lambda$.
For each coefficient $\gamma$ of $P_{-p}(w;\lambda)$,
interchange in $\U$ gives
\[
 (\gamma\ast1_Y)U_p C_p=U_p\gamma C_p
                       =U_p C_p(1_Y\ast\gamma).
\]
This also holds with dots on the cup and cap. Hence the circle
can be placed to the right of the pair, with $r-1$ strands to its right. Apply \cite[(3.40)]{BWW} to the cup
and then to the cap.
\[
 \scalebox{.79}{$\GnineProofBraidTwoRaw$}
  \overset{\mathrm{interchange,\ cup}}{=}
 \scalebox{.79}{$\GnineProofBraidTwoMiddle$}
  \overset{\mathrm{cap}}{=}
 \scalebox{.79}{$\GnineProofBraidTwoFinal$}.
\]
Now apply Lemma~\ref{C:lem:transport}. Writing $x_s$ for the dot
on strand $s$ of $M_\ii$, we obtain
\begin{align*}
 T_1&=\cf{(w-x_{r+2})^{-1}E_{r+1}P_{p,r+1}(w;\ii)
               (w-x_{r+2})^{-1}(w-x_r)^{-1}}{-1},\\
 T_2&=\cf{(w+x_{r+2})^{-1}(w-x_{r+1})^{-1}E_r
               P_{-p,r}(w;\ii)(w-x_{r+1})^{-1}}{-1}.
\end{align*}
For $L=A+B+C$, the three marked series contribute $w^{-L-3}$.
The coefficient of $w^{-1}$ therefore uses the power $w^{L+2}$
of the shaded series. The only remaining mark $\bar w$ is on
strand $r+2$ in $T_2$. Its $A$ dots give $(-1)^A$. Hence
\[
 T_1-T_2=\sum_{A,B,C\geq0}
   \Gcatpic{\GnineRelFifteenPlus}\,\pi_{p,r+1}^{(L+2)}(\ii)
    -\sum_{A,B,C\geq0}(-1)^A
   \Gcatpic{\GnineRelFifteenMinus}\,\pi_{-p,r}^{(L+2)}(\ii).
\]
The minus sign before the second sum comes from \cite[(3.39)]{BWW}.
We used interchange, as in (R4a), to move the coefficients past
the dots at the source. All sums are finite since
$\pi_{a,s}^{(t)}(\ii)=0$ for $t>b_{a,s}(\ii)$.
For $p=0$ both shaded series equal $-1_{1_\lambda}/(2w)$ since
$\lambda'=\lambda$, so both sums vanish. This proves (R15).

\emph{Grading and the unit.}
The degrees of the dots and crossings agree with
Definition~\ref{def:grading-right-boundary}. The degree of
$U_b C_a$ at weight $\lambda=\lambda^{(r)}(\ii)$ is
\[
 (1+\varsigma_a-\lambda_a)+(1+\varsigma_b-\lambda_b)
 =g(-i_r;\lambda)+g(-j_r;\lambda)
\]
by \cite[Table~3]{BWW}, with $a=i_r$ and $b=j_r$. Thus we have a
graded homomorphism
$\widetilde\Phi_n:\widetilde{\A}_n\to Q_n$.

For $\ii\notin S_n(\uu)$ the image of $\ee_\ii$ is zero by
the support assertion of Theorem~\ref{U:thm:spanning}. Thus $\widetilde\Phi_n$ factors
through~\eqref{G:eq:rho} as $\Phi_n\rho_n$. The sum in (R1)
maps to the identity of $X_n$.
\end{proof}

\section{Completeness of the presentation and graded cellularity}\label{M:sec:spanning}
We compare the ideal of maps factoring through objects of smaller
rank in the category with the cup--cap ideal in the presented algebra.
We describe the first ideal as a tensor product. The second is
spanned by products in which a cup--cap acting in the last two
positions lies between two elements from the preceding rank.

\subsection{Maps factoring through objects of smaller rank}
\begin{proposition}\label{G:prop:tensor}
For $n\ge2$, multiplication gives a graded isomorphism
\begin{equation}\label{G:eq:tensor}
 1_nA1_{n-2}\otimes_{Q_{n-2}}1_{n-2}A1_n
 \xrightarrow{\ \sim\ } 1_n F_{<n}1_n .
\end{equation}
\end{proposition}
\begin{proof}
Put $e=\sum_{s=0}^{n-2}1_s$, $f=1_{n-2}$, $R=eAe$,
$M=1_nAe$ and $N=eA1_n$. By parity $MN=1_nF_{<n}1_n$.
First consider $Z=M\otimes_R N$. Let $Z_{\le r}$ be spanned by
tensors with intermediate rank at most $r$ and put
$Z_{<r}=Z_{\le r-1}$, with $Z_{<0}=0$. Inserting
$e=\sum_{s=0}^{n-2}1_s$ between the factors gives $Z_{\le n-2}=Z$.
For $0\le r\le n-2$ we have
surjections
\[
 U_{n,r}\otimes_{T_r}V_{r,n}
 \longrightarrow Z_{\le r}/Z_{<r}
 \longrightarrow 1_n(F_{\le r}/F_{<r})1_n .
\]
The first map is defined by choosing representatives. If the first
factor is a composite $u v$ factoring through $X_s$ with $s<r$, then
$uv\otimes w=u\otimes vw$ belongs to $Z_{<r}$ since $v\in R$.
The same argument applies to the
second factor and gives balancing over $T_r$. The second map is
multiplication. The composite is the isomorphism
\eqref{C:eq:rank-layer-multiplication}, so both maps are isomorphisms.
It follows by induction on $r$ that $Z\to MN$ is an isomorphism.

It remains to restrict the intermediate rank to $n-2$.
We have $M=MfR$ and $N=RfN$. Indeed, for $u:X_s\to X_n$
with $s<n-2$ and $s\equiv n\pmod2$, set
$u^\flat=\epsilon_{X_{n-1}}\Bfun(u):X_{s+1}\to X_{n-1}$.
The triangle identity gives
\[
 \Bfun(u^\flat)\eta_{X_s}
 =\GundoCap{0}{0}=\GundoCap{0}{1}=u .
\]
Thus $u$ factors through $X_{s+2}$. Repeat the argument with
$\Bfun(u^\flat)$ and apply reflection to obtain the assertion
for $N$. No closed loop is evaluated.

Let $K$ be the kernel of $Mf\otimes_{fRf}fR\twoheadrightarrow M$.
Multiplication $Mf\otimes_{fRf}fRf\to Mf$ is an isomorphism,
so $Kf=0$. Since $N=RfN$, we have $K\otimes_R N=0$, as each
tensor $k\otimes afv=kaf\otimes v$ is zero.
Right exactness of tensor product now gives
\[
 Mf\otimes_{fRf}fN
 \cong (Mf\otimes_{fRf}fR)\otimes_R N
 \xrightarrow{\ \sim\ } M\otimes_R N .
\]
Here $fRf=Q_{n-2}$. All the multiplication maps are graded, proving
\eqref{G:eq:tensor}.
\end{proof}

\begin{corollary}\label{G:cor:adjunction-basic-construction}
Put $E^{\rm cat}=\eta_{X_{n-2}}\epsilon_{X_{n-2}}\in Q_n$.
After forgetting degrees there is an isomorphism
\begin{equation}\label{G:eq:adjunction-basic-construction}
 Q_{n-1}\otimes_{Q_{n-2}}Q_{n-1}
 \xrightarrow{\ \sim\ }1_nF_{<n}1_n,\qquad
 b\otimes c\longmapsto\Bfun(b)E^{\rm cat}\Bfun(c),
\end{equation}
where both actions of $Q_{n-2}$ are via $\Bfun$.
\end{corollary}
\begin{proof}
Adjunction identifies the two tensor factors with $1_nA1_{n-2}$
and $1_{n-2}A1_n$, respectively. Under these identifications,
\[
 b\otimes c\longmapsto
 \underbrace{\GproofAdjunction{0}{b}{X_{n-2}}{X_{n-1}}}_{\Bfun(b)\eta_{X_{n-2}}}
 \ \otimes\
 \underbrace{\GproofAdjunction{1}{c}{X_{n-2}}{X_{n-1}}}_{\epsilon_{X_{n-2}}\Bfun(c)}
 \longmapsto\Bfun(b)E^{\rm cat}\Bfun(c).
\]
Naturality of the unit and counit gives right and left
$Q_{n-2}$-linearity, respectively. The second map is multiplication,
an isomorphism by Proposition~\ref{G:prop:tensor}.
\end{proof}

\subsection{Reduction to a cup--cap in the last two positions}\label{G:sec:local}
In this subsection only, $A,B$ denote the following two
subalgebras of the presented algebra.

Fix $n\geq2$. Using the strand-extension maps of Section~\ref{M:sec:graded-algebra}, put
\[
 B=\sum_{c\in I}\theta_c(\widetilde{\A}_{n-1}),\qquad
 A=\sum_{c,d\in I}\theta_d\theta_c(\widetilde{\A}_{n-2})
       \quad\text{in }\widetilde{\A}_n .
\]
Each element is a finite sum. The summands for different final
colors can be chosen independently. Write
\[
 r=n-1,\qquad E=\eps_r,\quad F=\eps_{r-1},\quad
 s=\psi_r,\quad t=\psi_{r-1},\quad z=y_r,\quad x=y_n.
\]
Until Corollary~\ref{S:cor:finite}, each generator denotes a local
generator with fixed source and target. For example, $\Span(BEA)$
is spanned by the products $b\eps_r(\jj,\ii)a$ with $b\in B$, $a\in A$
and compatible vertices. We use $F$ and $t$ only for $n\geq3$.

\begin{lemma}\label{S:lem:decorated}
For $1\le j\le n-2$, put
\[
 E'=\eps_j,\qquad F'=\eps_{j+1},\qquad
 (V,Z,X)=(y_j,y_{j+1},y_{j+2}).
\]
For $a,b,c,d,e,f\ge0$, set $N=a+b+c+d+e+f$. For all compatible
strand colors,
\begin{equation}\label{S:eq:decorated}
 \begin{aligned}
 E'V^aZ^bX^cF'V^dZ^eX^fE'&=(-1)^{b+e}X^N E',\\
 F'X^aZ^bV^cE'X^dZ^eV^fF'&=(-1)^{b+e}V^N F'.
 \end{aligned}
\end{equation}
\end{lemma}
\begin{proof}
In the first identity the source and target triples are
$(p,-p,h)$ and $(q,-q,h)$. Both intermediate triples are
$(h,-h,h)$ since the two colors of each cup or cap are opposite.
Put $\ell_2=d+e+f$. From left to right the dots are $X,Z,V$.
Slide the lower dots to $V$ and the upper dots to $X$ by
(R4) and (R7a), then apply (R9b).
\[
 \GnineProofDecoratedA
   =(-1)^e\GnineProofDecoratedB
   =(-1)^{b+e}\GnineProofDecoratedC
   =(-1)^{b+e}\GnineProofDecoratedD.
\]
Moving $X^f$ and then $Z^{e+f}$ gives $(-1)^f(-1)^{e+f}=(-1)^e$.
Above $F'$, use $E'V=-E'Z$ and $ZF'=-XF'$. The sign is
$(-1)^{a+\ell_2}(-1)^{a+\ell_2+b}=(-1)^b$.
For the second identity interchange $E'$ with $F'$ and $V$ with $X$,
and use (R9a). The calculation includes color zero.
\end{proof}

In the next four lemmas take $X=y_n=x$ and $Z=y_{n-1}=z$.
For $n\ge3$ take $V=y_{n-2}$ and fix the first $n-3$ residues
$\omega$. Thus at $j=n-2$ we have $(E',F')=(F,E)$ with the
same $V,Z,X$ as in \eqref{S:eq:decorated}. Write
\[
 E(a,b\mid d):(\omega,d,-b,b)\longrightarrow(\omega,d,-a,a),\qquad
 F(a,b\mid d):(\omega,-b,b,d)\longrightarrow(\omega,-a,a,d).
\]
For $n=2$ use only $E$, omit $\omega,d,V$ and interpret $(\omega,d)$ as the
empty sequence. Put $\eta=(\omega,d)$ and $\nu=(\eta,-b,b)$.
Let $\mathbf W$ denote the dots on $\omega$. Write
$\Pi_{a\mid d}^{(j)}(V,\mathbf W)$ and
$\mathsf B_{a\mid d}^{(j)}(V,\mathbf W)$ for
$\pi_{a,n-1}^{(j)}(\nu)$ and $\beta_{a,n-1}^{(j)}(\nu)$ with
the vertex idempotent suppressed. Both polynomials belong to
$\ee_\nu A \ee_\nu$ and are scalar multiples of $\ee_\nu$ for $n=2$.
Their coefficients depend only on $\eta$, with
$\lambda^{(n-1)}(\nu)=\lambda^{(n-1)}(\eta)$.
By (R4c) we can move them past $E$ by changing the idempotent
as in Remark~\ref{D:rem:R11-specializations}. We keep $V$ on
its indicated side of $F$, which acts in positions $n-2,n-1$.

\begin{lemma}\label{S:lem:last-dots}
For $n\geq2$ and $k\geq0$, each compatible $sz^kE$ belongs to
$\Span(BEA)$, each $Ez^ks$ to $\Span(AEB)$, and each $Ez^kE$
belongs to both spans.
\end{lemma}
\begin{proof}
Put $\ii_t=(\omega,d,-t,t)$ for $t=p,q,b$.
For the intermediate sequence $\nu=\ii_q$, (R7a), (R7b) and (R4c) give
\begin{equation}\label{S:eq:Asandwich}
\begin{aligned}
 E(b,q\mid d)Z^kE(q,p\mid d)
   &=(-1)^k E(b,q\mid d)X^kE(q,p\mid d)\\
   &=E(b,p\mid d)\,\beta_{-q,n-1}^{(k)}(\ii_p)\\
   &=\beta_{-q,n-1}^{(k)}(\ii_b)\,E(b,p\mid d)\\
   &=\mathsf B_{-q\mid d}^{(k)}(V,\mathbf W)\,E(b,p\mid d).
\end{aligned}
\end{equation}
The right leg of the loop has color $-q$. The signs from
(R7a) and (R7b) cancel, as the following calculation shows
(omit the $d$-strand for $n=2$).
\[
 \GnineProofASandwichRight
 \overset{\mathrm{(R7a)}}{=}(-1)^k\GnineProofASandwichLeft
 \overset{\mathrm{(R7b)}}{=}
 \GnineProofATriangleB\,\beta_{-q,n-1}^{(k)}(\ii_p).
\]
The coefficient acts at the source $\ii_p$ in the second line
and at the target $\ii_b$ in the third. The two sequences have
the same prefix $(\omega,d)$.

Put $U=E(-q,q\mid d)$. At $\nu$,
(R6) reads $(sZ-Xs)\ee_\nu=-\delta_{q0}\ee_\nu+U$. Iteration gives
\begin{equation}\label{S:eq:Aiterate}
\begin{split}
 sZ^kE(q,p\mid d)
 ={}&X^ksE(q,p\mid d)
 -\delta_{q0}\sum_{h=0}^{k-1}X^hZ^{k-1-h}E(0,p\mid d)\\
 &+\sum_{h=0}^{k-1}X^hU Z^{k-1-h}E(q,p\mid d).
\end{split}
\end{equation}
Applying (R10b) to the first term and \eqref{S:eq:Asandwich} to
the last sum gives
\begin{equation}\label{S:eq:Aleftdot}
\begin{split}
 sZ^kE(q,p\mid d)
 ={}&\sum_{j\geq0}X^{k+j}E(-q,p\mid d)\Pi_{-q\mid d}^{(j)}-\delta_{q0}\sum_{h=0}^{k-1}X^hZ^{k-1-h}E(0,p\mid d)\\
 &+\sum_{h=0}^{k-1}
 X^hE(-q,p\mid d)\mathsf B_{-q\mid d}^{(k-1-h)}.
\end{split}
\end{equation}
The target-side slide $X^hE=(-1)^hZ^hE$ puts these terms in
$\Span(BEA)$.

On the other side use $(Zs-sX)\ee_\nu=-\delta_{q0}\ee_\nu+U$
and (R10a). With intermediate pair $(q,-q)$ this gives
\begin{equation}\label{S:eq:Arightdot}
\begin{split}
 E(b,-q\mid d)Z^ks
 ={}&\sum_{j\geq0}E(b,q\mid d)\Pi_{q\mid d}^{(j)}X^{k+j}-\delta_{q0}\sum_{h=0}^{k-1}
                    E(b,0\mid d)Z^hX^{k-1-h}\\ & +\sum_{h=0}^{k-1}
          E(b,q\mid d)\mathsf B_{q\mid d}^{(h)}X^{k-1-h}.
\end{split}
\end{equation}
Move each coefficient to the left of $E$ by (R4c), changing its
idempotent as in \eqref{S:eq:Asandwich}. Now $EX^h=(-1)^hEZ^h$
puts all terms in $\Span(AEB)$.
For $q=0$ both $\Pi$-sums vanish. At $k=1$, \eqref{S:eq:Aiterate}
specializes to
\begin{equation}\label{S:eq:zerowindow}
 sZE(0,p\mid d)=-E(0,p\mid d)+E(0,0\mid d)E(0,p\mid d).
\end{equation}
By Lemma~\ref{D:lem:zero-loop} the right side is
$(t_0(\lambda^{(n-1)}(\eta))-1)E(0,p\mid d)$. The source-side formula has
the same scalar.
\end{proof}

In the next two lemmas assume $n\geq3$. Matching colors at
the three cup--caps gives the successive triples
\[
 (d,-p,p)\xrightarrow{E(d,p\mid d)}(d,-d,d)
 \xrightarrow{F(-d,-d\mid d)}(d,-d,d)
 \xrightarrow{E(b,d\mid d)}(d,-b,b).
\]
Relation (R9a) gives
\begin{equation}\label{S:eq:Atriangle}
 E(b,d\mid d)F(-d,-d\mid d)E(d,p\mid d)=E(b,p\mid d).
\end{equation}
With $E_L=E(b,d\mid d)$, $F=F(-d,-d\mid d)$ and
$E_R=E(d,p\mid d)$, the second identity in \eqref{S:eq:decorated}
at $j=n-2$ gives
\begin{equation}\label{S:eq:Adecorated}
 E_LX^{a_1}Z^{a_2}V^{a_3}F
       X^{b_1}Z^{b_2}V^{b_3}E_R
 =(-1)^{a_2+b_2}V^{\sum a_h+\sum b_h}E(b,p\mid d).
\end{equation}
Only the two powers of $Z$ contribute signs. To apply this
identity to a dot polynomial, expand it in $V,\mathbf W$ and
commute the dots on $\omega$ past all three cup--caps.

\begin{lemma}[Crossings next to cup--caps]\label{S:lem:last-pitchfork}
For any compatible labels, $sFE$ and $stE$ lie in $\Span(BEA)$,
and $EFs$ and $Ets$ lie in $\Span(AEB)$.
\end{lemma}
\begin{proof}
For $sFE$ the successive triples are
\[
 (d,-p,p)\longrightarrow(d,-d,d)
 \longrightarrow(-q,q,d)\longrightarrow(-q,d,q).
\]
Relation (R8b) gives the first identity below. Multiplying it on
the left by $s$ gives the second, with the square at $(\omega,-q,q,d)$.
\begin{equation}\label{S:eq:Apitchleft}
\begin{aligned}
 sF(q,-d\mid d)E(d,p\mid d)&=tE(q,p\mid d),\\
 stE(q,p\mid d)&=s^2F(q,-d\mid d)E(d,p\mid d).
\end{aligned}
\end{equation}
For the reverse path, (R8a) and right multiplication by $s$ give
\begin{equation}\label{S:eq:Asquareright}
\begin{aligned}
 E(p,d\mid d)F(-d,q\mid d)s&=E(p,q\mid d)t,\\
 E(p,q\mid d)ts&=E(p,d\mid d)F(-d,q\mid d)s^2.
\end{aligned}
\end{equation}
The first identity in each pair reduces $sFE$ or $EFs$ to the
stated span, since the other crossing lies in $B$.

Write ${Q^\imath_{d,q}}(X,Z)=\sum_{a,b}h_{ab}^{d,q}X^aZ^b$.
By (R4c) and (R7a),
\[
  \GnineProofAXFEA = -\GnineProofAXFEB = \GnineProofAXFEC .
\]
Thus $XFE=FEV$ and, reading the same slides in reverse on the
reflected diagrams, $EFX=VEF$. Iteration gives
$X^aFE=FEV^a$ and $EFX^a=V^aEF$.

The correction in (R11) occurs only for $q=-d$. Its coefficient
$\Pi_{d\mid d}^{(A+B+1)}$ at $(\omega,d)$ commutes with $X$ by
(R4a), but may involve $V$. For each monomial, omit the dots on
$\omega$ and write $V^c$ for the remaining factor. Then
\[
 \GsquareDots{0}
 \ \overset{\mathrm{(R7a)}}{=}\ (-1)^A\quad\GsquareDots{1}
 \ \overset{\eqref{S:eq:Adecorated}}{=}\ (-1)^A\;\GsquareDots{2}.
\]
Summing over the monomials gives
\begin{equation}\label{S:eq:Asquaretermleft}
\begin{split}
 &X^AE(d,d\mid d)\Pi_{d\mid d}^{(A+B+1)}
       X^BF(-d,-d\mid d)E(d,p\mid d)=(-1)^AZ^AV^B\Pi_{d\mid d}^{(A+B+1)}E(d,p\mid d).
\end{split}
\end{equation}
On the reflected paths, interchange $A,B$ and repeat the slides to obtain
\begin{equation}\label{S:eq:Asquaretermright}
\begin{split}
 &E(p,d\mid d)F(-d,-d\mid d)X^AE(d,d\mid d)
                         \Pi_{d\mid d}^{(A+B+1)}X^B=(-1)^BV^AE(p,d\mid d)
                         \Pi_{d\mid d}^{(A+B+1)}Z^B.
\end{split}
\end{equation}
In neither calculation do we move the coefficient past $F$.
Substituting in the second identity of~\eqref{S:eq:Apitchleft} gives
\begin{equation}\label{S:eq:Aleftsquare}
\begin{split}
 stE(q,p\mid d)
 ={}&\sum_{a,b}h_{ab}^{d,q}
 Z^bF(q,-d\mid d)E(d,p\mid d)V^a+\delta_{q,-d}\sum_{A,B\geq0}(-1)^A
 Z^AV^B\Pi_{d\mid d}^{(A+B+1)}E(d,p\mid d).
\end{split}
\end{equation}
The corresponding substitution in \eqref{S:eq:Asquareright} gives
\begin{equation}\label{S:eq:Arightsquare}
\begin{split}
 E(p,q\mid d)ts
 ={}&\sum_{a,b}h_{ab}^{d,q}
                 V^aE(p,d\mid d)F(-d,q\mid d)Z^b+\delta_{q,-d}\sum_{A,B\geq0}(-1)^B
            V^AE(p,d\mid d)\Pi_{d\mid d}^{(A+B+1)}Z^B.
\end{split}
\end{equation}
The terms in \eqref{S:eq:Aleftsquare} lie in $\Span(BEA)$ and
those in \eqref{S:eq:Arightsquare} lie in $\Span(AEB)$. The sums
are finite since $\Pi_{a\mid d}^{(j)}=0$ for
$j>b_{a,n-1}((\omega,d))$ by Lemma~\ref{D:lem:zero-loop}(1).
At $d=q=0$, we have $Q^\imath_{0,0}=0$ and all the displayed
$\Pi_{0\mid 0}^{(j)}$ vanish. At the central edge use
${Q^\imath_{1/2,-1/2}}=X-Z$ and ${Q^\imath_{-1/2,1/2}}=Z-X$.
\end{proof}

\begin{lemma}\label{S:lem:last-middle-crossing}
For every compatible choice of labels,
$
 EtE\in\Span(BEA)\cap\Span(AEB)$.
\end{lemma}
\begin{proof}
Its successive triples are
\[
 (d,-p,p)\longrightarrow(d,d,-d)
 \xrightarrow{t}(d,d,-d)\longrightarrow(d,-b,b).
\]
Relations (R8b) and (R8a) give two expressions for $EtE$.
\[
 \GnineProofAEtEB
  \overset{\mathrm{(R8b)}}{=}\GnineProofAEtEA
  \overset{\mathrm{(R8a)}}{=}\GnineProofAEtERight.
\]
Apply \eqref{S:eq:Apitchleft}, then (R10a) with first source
color $-d$, then \eqref{S:eq:Adecorated}. This gives
\begin{equation}\label{S:eq:AEtEleft}
\begin{aligned}
 E(b,-d\mid d)tE(-d,p\mid d)
   &= E(b,-d\mid d)sF(-d,-d\mid d)E(d,p\mid d)\\
   &= \sum_{j\geq0}E(b,d\mid d)\Pi_{d\mid d}^{(j)}X^j
                         F(-d,-d\mid d)E(d,p\mid d)\\
   &= \sum_{j\geq0}V^j\Pi_{d\mid d}^{(j)}E(b,p\mid d).
\end{aligned}
\end{equation}
On the source side, the first identity in~\eqref{S:eq:Asquareright}
and (R10b) give
\begin{equation}\label{S:eq:AEtEright}
\begin{aligned}
 E(b,-d\mid d)tE(-d,p\mid d)
   &= E(b,d\mid d)F(-d,-d\mid d)sE(-d,p\mid d)\\
   &= \sum_{j\geq0}E(b,d\mid d)F(-d,-d\mid d)
                        X^jE(d,p\mid d)\Pi_{d\mid d}^{(j)}\\
   &= \sum_{j\geq0}V^jE(b,p\mid d)\Pi_{d\mid d}^{(j)}.
\end{aligned}
\end{equation}
Expand each coefficient before applying Lemma~\ref{S:lem:decorated}.
The two expressions vanish at $d=0$.
\end{proof}

\begin{lemma}[Local reductions for the cup--cap ideal]\label{S:lem:cup-reductions}
Fix all source, intermediate and target residues and let $k\geq0$.
The following products belong to $\Span(BEA)$ whenever defined.
\[
 sz^kE,\quad stE,\quad sFE,\quad Ez^kE,\quad EtE,\quad EFE.
\]
Reversing the order of the factors and the direction of the arrows
gives products in $\Span(AEB)$. We use $F,t$ only for $n\geq3$.
\end{lemma}
\begin{proof}
Lemma~\ref{S:lem:last-dots} gives the two dotted products and
their reversals, including at rank two.
Lemma~\ref{S:lem:last-pitchfork} gives $stE,sFE,Ets,EFs$,
and Lemma~\ref{S:lem:last-middle-crossing} gives $EtE$ on both
sides.
Equation~\eqref{S:eq:Atriangle} gives $EFE=E$ on each compatible component.
\end{proof}

\begin{lemma}[Spanning modulo the cup--cap ideal]\label{S:lem:tower-pure}
For $n\geq2$,
\[
 \widetilde{\A}_n=\sum_{k\geq0}By_n^k+\Span(B\psi_{n-1}B)+\widetilde J_n .
\]
\end{lemma}
\begin{proof}
Work in $H_n$ via Lemma~\ref{S:lem:puremap}. Move all dots
to the left. The correction terms have fewer crossings. By the
Coxeter relations, braid moves and commutations transform any
nonreduced expression into one with two consecutive occurrences
of the same simple reflection. They also connect any two reduced
expressions for the same permutation. In $H_n$ both the braid
correction and the quadratic relation reduce the number of
crossings. Induction gives a spanning set of dot monomials times
the chosen reduced products at the specified vertices.

A permutation fixing $n$ permutes only the first $n-1$ positions.
Otherwise move $n$ to the last position in one-line notation.
Each adjacent interchange removes one inversion, and only the
last uses $s_{n-1}$.
Reversing these swaps gives a length-additive factorization $u s_{n-1}v$ with
$u,v\in S_{n-1}$. Choose reduced expressions of this form for
these products. The substitution in \eqref{S:eq:gauge} gives
representatives in $\sum_k By_n^k+\sum_k By_n^k\psi_{n-1}B$.
For $(a,b)=(i_{n-1},i_n)$ and $k\ge1$, iteration of (R6) gives
\[
 y_n^k\psi_{n-1}\ee_\ii
  =\GlastCross{0}
  \equiv\GlastCross{1}
   +\delta_{a,b}\sum_{t=0}^{k-1} y_n^t y_{n-1}^{k-1-t}\ee_\ii
   \pmod{\widetilde J_n}.
\]
The first term on the right is $\psi_{n-1}y_{n-1}^k\ee_\ii$.
The others stay in $\sum_t By_n^t$ after multiplication by $B$
on either side, since $(y_n^t\ee_\jj)v=v(y_n^t\ee_\ii)$
for $v\in\ee_\jj B\ee_\ii$ by (R4).
\end{proof}

\begin{proposition}[Basic construction]\label{S:prop:BC}
For $n\geq2$, $\widetilde J_n=\Span(BEB)$. Its spanning products at fixed
source and target are
\begin{equation}\label{S:eq:BCcomponent}
 \theta_{-q}(b)\eps_{q,p;\nu}^{\mathrm{last}}\theta_{-p}(c),
 \qquad
 b:(\nu,q)\to\alpha,\quad c:\beta\to(\nu,p),
 \quad b,c\in\widetilde{\A}_{n-1},
\end{equation}
where $\eps_{q,p;\nu}^{\mathrm{last}}:(\nu,p,-p)\to(\nu,q,-q)$.
Consequently,
\begin{equation}\label{S:eq:tower}
 \widetilde{\A}_n=\sum_{k\geq0}By_n^k+\Span(B\psi_{n-1}B)+\Span(BEB).
\end{equation}
\end{proposition}
\begin{proof}
At rank one, (R2) gives the spanning elements $y_1^a \ee_{(i)}$ with $i\in I$ and $0\leq a<m_i$. Assume the proposition at rank $n-1$ if $n>2$. Then
$B$ is spanned by products of the forms
\[
 az^k,\qquad ata',\qquad aFa',\qquad a,a'\in A.
\]
At $n=2$ only the first form occurs. Put $\mathcal C=\Span(BEB)$.
For a free path $h:\nu\to\omega$ of rank $n-2$, put
$h_{(a,b)}=[\Theta_{(a,b)}(h)]\in\widetilde{\A}_n$.
Write $s_{\nu;a,b}$ for the crossing at $(\nu,a,b)$ in the
last two positions. Relations (R4)--(R5) give
\[
  s_{\omega;a,b}h_{(a,b)}=h_{(b,a)}s_{\nu;a,b},\qquad
  \eps^{\mathrm{last}}_{q,p;\omega}h_{(p,-p)}
       =h_{(q,-q)}\eps^{\mathrm{last}}_{q,p;\nu} .
\]
Since $A\subseteq B$, we can move the indicated factors of $A$
past $s$ or $E$ and multiply them into the adjacent $B$-factor.
Thus $sBE$ and $EBE$ reduce to the six products in
Lemma~\ref{S:lem:cup-reductions}, and $EBs$ reduces to their
reversals. Hence $\mathcal C$ is stable under $s$ and $E$ on both
sides. It is a $B$-bimodule by definition. In~\eqref{S:eq:BCcomponent}
put $\bar b=\theta_{-q}(b)$, $E=\eps_{q,p;\nu}^{\mathrm{last}}$,
$\ii=(\nu,q,-q)$ and $\jj=(\alpha,-q)$. Slide the last dot as follows.
\[
 \begin{array}{c@{\quad}c@{\quad}c@{\quad}c@{\quad}c}
  \GlastSlide{0} & \overset{\mathrm{(R4)}}{=}
  & \GlastSlide{1} & \overset{\mathrm{(R7a)}}{=}
  & -\GlastSlide{2}\\[2pt]
  (y_n\ee_\jj)\bar b E &=& \bar b(y_n\ee_\ii)E
       &=& -\bar b(y_r\ee_\ii)E .
 \end{array}
\]
Below $E$, put $\bar c=\theta_{-p}(c)$, $\ii'=(\nu,p,-p)$ and
$\jj'=(\beta,-p)$. The same slides give
\[
 E\bar c(y_n\ee_{\jj'})=E(y_n\ee_{\ii'})\bar c
       =-E(y_r\ee_{\ii'})\bar c .
\]
Here $y_r\ee_\ii=\theta_{-q}(y_r\ee_{(\nu,q)})\in B$ and similarly
$y_r\ee_{\ii'}\in B$. Hence $\mathcal C$ is stable under multiplication
by the last dot on either side and is a two-sided ideal.

For $1\le j\le n-2$ and $\jj\overset j\sim\ii$, write
$(a,-a,b)$ and $(c,-c,b)$ for the triples at $j,j+1,j+2$ in
$\ii$ and $\jj$, respectively. Replace this triple in $\ii$ by
$(b,-b,b)$ to obtain $\xi$. Then
\[
 \eps_j(\jj,\ii)=\GnineRelNineBb
   \overset{\mathrm{(R9b)}}{=}\GnineRelNineBa
   =\eps_j(\jj,\xi)\eps_{j+1}(\xi,\xi)\eps_j(\xi,\ii).
\]
Each cup--cap in the last two positions belongs to $\mathcal C$
since both endpoint idempotents lie in $B$. Descending induction
on $j$ now gives
$\widetilde J_n\subseteq\mathcal C$. The reverse inclusion is immediate,
and Lemma~\ref{S:lem:tower-pure} gives \eqref{S:eq:tower}.
{The last entry is $-p$ at the source of $\eps^{\mathrm{last}}_{q,p;\nu}$
and $-q$ at its target.} Fixing the remaining residues $\nu$ gives
\eqref{S:eq:BCcomponent}, including the case of the empty sequence
at $n=2$.
\end{proof}

\subsection{Comparison of the two ideals}
\begin{corollary}\label{S:cor:finite}
The algebra $\widetilde{\A}_n$ is finite dimensional and unital.
\end{corollary}
\begin{proof}
The assertion holds at ranks zero and one. By~\eqref{S:eq:BCcomponent}
an ordered pair of basis elements at rank $n-1$ with specified
endpoints determines at most one spanning product, since the
prefixes $\nu$ must agree and $p,q$ are the two adjacent endpoint
colors.
Thus $\dim\widetilde J_n\le(\dim\widetilde{\A}_{n-1})^2$.
The quotient is finite dimensional by Lemma~\ref{S:lem:puremap}.
Only finitely many orthogonal vertex idempotents can be nonzero,
and their sum is the identity.
\end{proof}

Write $\eps_{n-1}$ for the sum of all cup--caps in the last two
positions in $\widetilde{\A}_n$. Summing the maps $\theta_a$ gives
\[
 \vartheta_d:\widetilde{\A}_d\longrightarrow\widetilde{\A}_{d+1},
 \qquad b\longmapsto\sum_{a\in I}\theta_a(b).
\]
Only finitely many terms can be nonzero. Distinct final colors
give orthogonal summands, and extending a zero vertex idempotent
gives zero. Hence $\vartheta_d$ is a unital graded homomorphism.
In particular
$\widetilde\Phi_{d+1}\vartheta_d=\Bfun\widetilde\Phi_d$.
We suppress the index $d$ when it is clear.

\begin{lemma}\label{G:lem:BConto}
There is a well-defined surjection
\[
 \gamma_n:\widetilde{\A}_{n-1}\otimes_{\widetilde{\A}_{n-2}}
           \widetilde{\A}_{n-1}\twoheadrightarrow\widetilde J_n,
 \qquad b\otimes c\longmapsto\vartheta(b)\eps_{n-1}\vartheta(c).
\]
\end{lemma}
\begin{proof}
For $h:\nu\to\omega$ at rank $n-2$, relations (R4c) and (R5) give
\[
 \eps_{q,p;\omega}^{\mathrm{last}}\theta_{-p}\theta_p(h)
   =\GlastBalance{0}=\GlastBalance{1}
   =\theta_{-q}\theta_q(h)\eps_{q,p;\nu}^{\mathrm{last}} .
\]
Summing over $p,q$ gives $\eps_{n-1}\vartheta^2(h)
=\vartheta^2(h)\eps_{n-1}$, proving balancing. For $b,c$ with
the endpoints in~\eqref{S:eq:BCcomponent}, the only possible
appended colors are $-q,-p$, respectively. Hence $\gamma_n(b\otimes c)$
is exactly that product. Apply Proposition~\ref{S:prop:BC}.
\end{proof}

\begin{theorem}\label{C:thm:comparison}
For every $n$, $\widetilde\Phi_n=\Phi_n\rho_n$ is a graded
isomorphism. For $n\ge2$, $\gamma_n$ is an isomorphism of vector
spaces and $\widetilde\Phi_n(\widetilde J_n)=1_nF_{<n}1_n$.
\end{theorem}
\begin{proof}
Each cup--cap maps to a composite through $X_{n-2}$, so
$\widetilde\Phi_n(\widetilde J_n)\subseteq 1_nF_{<n}1_n$.
The composite
\[
 H_n\xrightarrow{\ \sim\ }\widetilde{\A}_n/\widetilde J_n
 \longrightarrow T_n
\]
of the map in Lemma~\ref{S:lem:puremap} and the induced map is
$\pi_n$. Thus the induced map is an isomorphism by
Lemma~\ref{C:lem:rank-layer-multiplication}. At $n=0,1$ the two
ideals are zero by parity and the absence of cup--caps.
For $n\ge2$ assume the result at $n-2$ and $n-1$.
Consider the square
\[
\begin{array}{ccc}
 \widetilde{\A}_{n-1}\otimes_{\widetilde{\A}_{n-2}}\widetilde{\A}_{n-1}
 &\xrightarrow{\ \gamma_n\ }&\widetilde J_n\\
 \big\downarrow{\scriptstyle\widetilde\Phi_{n-1}\otimes\widetilde\Phi_{n-1}}
 &&\big\downarrow{\scriptstyle\widetilde\Phi_n}\\
 Q_{n-1}\otimes_{Q_{n-2}}Q_{n-1}
 &\xrightarrow{\ \sim\ }&1_nF_{<n}1_n .
\end{array}
\]
For the endpoints in~\eqref{S:eq:BCcomponent}, put
$b'=\widetilde\Phi_{n-1}(b)$ and $c'=\widetilde\Phi_{n-1}(c)$. Then
\[
 \gamma_n(b\otimes c)=\GlastSlide{3}
   \ \xmapsto{\ \widetilde\Phi_n\ }\ \Gcatpic{\GlastSlide[']{3}}
   =\Bfun(b')E^{\rm cat}\Bfun(c').
\]
Indeed the cap and cup are the $p$- and $q$-components of
$\epsilon_{X_{n-2}}$ and $\eta_{X_{n-2}}$, respectively.
If the first $n-2$ entries of the source of $b$ and the target
of $c$ differ, both products vanish. Thus the square commutes.
The left arrow is an isomorphism by
induction and compatibility with $\vartheta$. The lower arrow is
\eqref{G:eq:adjunction-basic-construction}. Since $\gamma_n$ is onto, both remaining
arrows are isomorphisms. The isomorphisms on the ideal and the
quotient give the assertion at rank $n$.
\end{proof}

\begin{corollary}\label{S:prop:unrestricted-identification}
The maps $\rho_n$ and $\Phi_n$ are graded isomorphisms, and
$\A_n/J_n\cong H_n$. Together with the grading transported in
Theorem~\ref{G:thm:evaluation}, this proves the presentation and
quotient assertions of Theorem~\ref{U:thm:spanning}.
\end{corollary}
\begin{proof}
Since $\rho_n$ is surjective and $\Phi_n\rho_n$ is invertible,
both are invertible. In particular the ideal in~\eqref{G:eq:rho}
is zero. Apply Lemma~\ref{S:lem:puremap}.
\end{proof}

\subsection{Tableau basis elements in terms of the generators}
Corollary~\ref{S:prop:unrestricted-identification} identifies the two
algebras. We now give a path representing each basis element at a
fixed rank. In a free path, $P_T,P_\alpha,D_\alpha,m_\lambda$ denote
the expressions of Section~\ref{S:sec:paths} in the blue generators,
with factors in the displayed order. Appending $a$ to each vertex
of the path corresponds to applying $B_a$. A star denotes horizontal
reflection.

Fix $\s,\ft\in\Td_n(\lambda)$ and set $f=(n-|\lambda|)/2$.

	\begin{definition}\label{S:def:first-removals}
		Suppose $f>0$. Let
		\[
		i=\min\{r:\s_r\subsetneq\s_{r-1}\},\qquad
		j=\min\{r:\ft_r\subsetneq\ft_{r-1}\}.
		\]
		Write
		\begin{equation}\label{S:eq:first-removal-data}
			\begin{aligned}
				T&=\s_{\leq i-1}, & \s_i&=\s_{i-1}-\gamma,
				& c&=\res\gamma,
				& \xi&=(\s_{i+1},\ldots,\s_n),\\
				U&=\ft_{\leq j-1},& \ft_j&=\ft_{j-1}-\zeta,
				& z&=\res\zeta,
				& \upsilon&=(\ft_{j+1},\ldots,\ft_n).
			\end{aligned}
		\end{equation}
		Define
		\[
		\widehat\s=(\mathfrak t^{\s_i},\xi),\qquad
		\widehat\ft=(\mathfrak t^{\ft_j},\upsilon).
		\]
	\end{definition}

	Since $i$ and $j$ are the first removal steps,
	$T$ and $U$ are standard tableaux and
	$|\s_i|=i-2$, $|\ft_j|=j-2$. Hence
	$\widehat\s,\widehat\ft\in\Td_{n-2}(\lambda)$, each with
	$f-1$ removals, and
	\[
	\ii^{\widehat\s}=(\ii^{\s_i},\ii^\xi),\qquad
	\ii^{\widehat\ft}=(\ii^{\ft_j},\ii^\upsilon).
	\]

	\begin{definition}\label{S:def:connecting-paths}
		For $n\geq2$, $p,q\in I$ and $v\in I^{n-2}$, set
		\[
		\eps_{q,p;v}=\eps_1\bigl((q,-q,v),(p,-p,v)\bigr).
		\]
		Suppose $f>0$. Write
		\[
		(a_1,\ldots,a_{j-1})=(\ii^{\ft_j},z),\qquad
		(b_1,\ldots,b_{i-1})=(\ii^{\s_i},c),\qquad
		p=a_1,\quad q=b_1.
		\]
		Define the free paths $R_j,L_i\in\widetilde{\F}_n$ by
		\[
		\begin{aligned}
			R_j&=\eps_2\cdots\eps_{j-1}
			\colon(\ii^{\ft_j},z,-z,\ii^\upsilon)
			\longrightarrow(p,-p,\ii^{\widehat\ft}),\\
			L_i&=\eps_{i-1}\cdots\eps_2
			\colon(q,-q,\ii^{\widehat\s})
			\longrightarrow(\ii^{\s_i},c,-c,\ii^\xi).
		\end{aligned}
		\]
		In positions $h,h+1,h+2$, the successive arrows are
		\[
		\begin{aligned}
			R_j\colon\quad
			(a_h,a_{h+1},-a_{h+1})
			&\xrightarrow{\eps_{h+1}}(a_h,-a_h,a_h)
			&&(h=j-2,\ldots,1),\\
			L_i\colon\quad
			(b_h,-b_h,b_h)
			&\xrightarrow{\eps_{h+1}}(b_h,b_{h+1},-b_{h+1})
			&&(h=1,\ldots,i-2).
		\end{aligned}
		\]
		All other entries are unchanged. An empty product is the
		identity at the indicated vertex.

		Write $\eps_{q,p}=\eps_{q,p;\ii^{\widehat\s}}$.
	\end{definition}

	The first two diagrams illustrate $R_4$ and $L_4$ for
	$n=i=j=4$ and $\ii^\lambda=(a,b)$.
	The third illustrates $\eps_{q,p;v}$ for arbitrary $n\geq2$.
	\[
	\begin{array}{c@{\qquad\qquad}c@{\qquad\qquad}c}
		\fourRoute{0}{z}&\fourRoute{1}{c}&\fourBoundaryPair\\
		\noalign{\vskip 3pt}
		R_4=\eps_2\eps_3 & L_4=\eps_3\eps_2 & \eps_{q,p;v}
	\end{array}
	\]

	\begin{definition}\label{S:def:psi}
		Define the free path $W^\lambda_{\s,\ft}$ recursively by
		\begin{equation}\label{S:eq:tableau-recursion}
			W^\lambda_{\s,\ft}=
			\begin{cases}
				P_\s^*m_\lambda P_\ft,& f=0,\\[2pt]
				\Theta_{(-c,\ii^\xi)}(P_T^*D_\gamma)\,
				L_i\eps_{q,p}\sh_2^{(p,-p)}(w)R_j\,
				\Theta_{(-z,\ii^\upsilon)}(D_\zeta^*P_U),& f>0,
			\end{cases}
		\end{equation}
		where $w=W^\lambda_{\widehat\s,\widehat\ft}$ for $f>0$.
		The corresponding tableau element is
		\[
		\psi^\lambda_{\s,\ft}:=[W^\lambda_{\s,\ft}]
		\in\ee_{\ii^\s}\widetilde{\A}_n\ee_{\ii^\ft}.
		\]
	\end{definition}

	For $f>0$, we first form
	\[
	P_T^*D_\gamma\in\widetilde{\F}_{i-1},\qquad
	D_\zeta^*P_U\in\widetilde{\F}_{j-1},\qquad
	w\in\widetilde{\F}_{n-2}.
	\]
	After adding the indicated strands, the six factors in
	\eqref{S:eq:tableau-recursion} are free paths of rank $n$.
	Their sources and targets are
	\begin{equation}\label{S:eq:chain}
		\begin{aligned}
			\ii^\ft
			&\xrightarrow{\ \Theta_{(-z,\ii^\upsilon)}(D_\zeta^*P_U)\ }
			(\ii^{\ft_j},z,-z,\ii^\upsilon)
			\xrightarrow{\ R_j\ }(p,-p,\ii^{\widehat\ft})
			\xrightarrow{\ \sh_2^{(p,-p)}(w)\ }(p,-p,\ii^{\widehat\s})\\
			&\xrightarrow{\ \eps_{q,p}\ }(q,-q,\ii^{\widehat\s})
			\xrightarrow{\ L_i\ }(\ii^{\s_i},c,-c,\ii^\xi)
			\xrightarrow{\ \Theta_{(-c,\ii^\xi)}(P_T^*D_\gamma)\ }\ii^\s .
		\end{aligned}
	\end{equation}

In particular $\sh_2^{(p,-p)}$ is applied only to the specified
free path $w$. No map on quotients is needed for this operation.
\Needspace{14\baselineskip}
\begin{lemma}\label{S:lem:closing}
For $\s,\ft\in\Td_n(\lambda)$,
\begin{equation}\label{C:eq:tableau-image}
 \widetilde\Phi_n(\psi^\lambda_{\s,\ft})
 =\widetilde\Phi_n([W^\lambda_{\s,\ft}])
 =C_\s^*m_\lambda C_\ft=b^\lambda_{\s,\ft}.
\end{equation}
\end{lemma}
\begin{proof}
We induct on $f$. For $f=0$ use $C_\s=P_\s$ and $C_\ft=P_\ft$.
For $f>0$ put $\nu=\ii^{\widehat\ft}$, $\omega=\ii^{\widehat\s}$
and evaluate the free paths in $\U$ at $\kappa$. Let $C^a_{k,\eta}$
be the cap deleting $(a,-a)$ in positions $k,k+1$ and leaving $\eta$,
and $U^a_{k,\eta}$ its reflection. Put $\check w=\operatorname{ev}(w)$
and $Y_p=B_{-p}B_p1_\kappa\colon\kappa\to\kappa$. By interchange in $\U$,
\[
 C^p_{1,\omega}(\check w\ast1_{Y_p})
 =\GcapInterchange{0}=\GcapInterchange{1}
 =\check w C^p_{1,\nu}.
\]
Compose this cap successively with the factors of $R_j$. At step $h=1,\ldots,j-2$, put
$(u,v)=(a_h,a_{h+1})$. The cap and the cup of $\eps_{h+1}$ share
exactly one endpoint. The triangle identity \cite[(3.33)]{BWW} gives
\[
 \GclosingStep{0}\ =\ \GclosingStep{1}
 \qquad\qquad
 C^u_{h,\nu}\operatorname{ev}(\eps_{h+1})=C^v_{h+1,\nu}.
\]
No loop forms, even for $u=0$. Iterating $j-2$ times below $\check w$
and $i-2$ times above it by reflection gives
\[
 \operatorname{ev}\bigl(L_i\eps_{q,p}\sh_2^{(p,-p)}(w)R_j\bigr)
 =\underbrace{\operatorname{ev}(L_i)U^q_{1,\omega}}_{U^c_{i-1,\omega}}
 \,\check w\,
 \underbrace{C^p_{1,\nu}\operatorname{ev}(R_j)}_{C^z_{j-1,\nu}} .
\]
In $\Q$ the image of $\check w$ is $C_{\widehat\s}^*m_\lambda C_{\widehat\ft}$
by induction. The blue diagram represents $[W^\lambda_{\s,\ft}]$ for $i=j=4$.
\[
 \fourFreePath
 \ \xmapsto{\ \widetilde\Phi_n\ }\
 {\GcatTableau\fourFirstRemoval}
 \ \ =\ \ {\GcatTableau\GclosingTableau}.
\]
The first $j-2$ steps of $\widehat\ft$ give the identity on $M_{\ii^{\ft_j}}$.
By~\eqref{S:eq:Cplus}, replacing this prefix by
$C_{\ft_{\le j}}=c_z B_{-z}(D_\zeta^*P_U)$ and retaining the suffix
$\upsilon$ gives $C_\ft$ below $m_\lambda$. Reflection gives $C_\s^*$ above it.
\end{proof}

Under $\widetilde\Phi_n$ the tableau elements $\psi^\lambda_{\s,\ft}$ thus
map to the homogeneous basis of $Q_n$ constructed in
Section~\ref{S:sec:paths}. By
Corollary~\ref{S:prop:unrestricted-identification} they form a
homogeneous basis of $\widetilde{\A}_n$, and their images under
$\rho_n$ form the basis of $\A_n$ in Theorem~\ref{U:thm:spanning}.

\begin{remark}\label{S:rem:li-reduction}
		Consider the level-one tableaux
		\[
		\ft=(\varnothing,(1),(2),(1),\varnothing),\qquad
		\s=(\varnothing,(1),\varnothing,(1),\varnothing).
		\]
		The only nontrivial removable pair of $\ft$ consists of
		the addition and removal of $(1,2)$ at steps $2$ and $3$.
		Thus \cite[Definition~4.3]{Li} gives $\s\to\ft$.
		Counting initial repetitions of
		$\varnothing\to(1)\to\varnothing$ gives
		\[
		f=2,\qquad h=\operatorname{head}(\ft)=0,\qquad
		\operatorname{head}(\s)=2.
		\]
		The head increases by two, and the reduction ends after
		one step. Thus the identities
		$\operatorname{head}(\s)=h+1$ and $m=f-h$ in
		\cite[Lemmas~4.5 and~4.7]{Li}, where $m$ is the number of
		steps, fail in this example. For a final removal, the proof
		of \cite[Lemma~5.15]{Li} uses
		$\operatorname{head}(\ft^{(f-h-1)})=f-1$.
		Here $\ft^{(f-h-1)}=\s$ has head $2$, whereas $f-1=1$.
	\end{remark}

\subsection{Graded cellularity of the up--down tableau basis}
\label{C:sec:tableau-cellularity}

We refine each rank layer by the dominance ideals of $H_r$. The
rank layers determine the multiplication coefficients. Whether
the anti-involution interchanges the two tableaux exactly depends
on the choice of lifts.

\smallskip\noindent\emph{Graded weak cellularity.}
We use the graded version of \cite[Definition~6.1]{Goodman},
with the right module convention of \cite[Definition~2.1]{HM}.
Let $B$ be a finite-dimensional
graded $\C$-algebra. We call a basis
$\{c^\lambda_{s,t}\mid \lambda\in P,\ s,t\in T(\lambda)\}$
\emph{graded weakly cellular} if $P$ is a finite poset, the sets
$T(\lambda)$ are finite, and the following conditions hold.
Write $B^{\succ\lambda}$ for the span of the elements of shapes
strictly greater than $\lambda$. There are functions
$d_\lambda:T(\lambda)\to\Z$ such that each $c^\lambda_{s,t}$
is homogeneous of degree $d_\lambda(s)+d_\lambda(t)$.
For $a\in B$ there are scalars $r_{t,v}(a)$ independent of $s$ such that
\[
 c^\lambda_{s,t}a\equiv
 \sum_{v\in T(\lambda)}r_{t,v}(a)c^\lambda_{s,v}
 \pmod{B^{\succ\lambda}}.
\]
Finally, $B$ has a degree-preserving $\C$-linear anti-involution
$*$ such that
\[
 (c^\lambda_{s,t})^*\equiv c^\lambda_{t,s}
                   \pmod{B^{\succ\lambda}}.
\]
An algebra admitting such a basis is called \emph{graded weakly
cellular}. The spans of upper sets are $*$-stable right ideals
and hence two-sided ideals. For a \emph{graded cellular basis}
in the sense of Hu and Mathas, the last congruence is required
to be an equality in $B$.

Over $\C$ a graded weakly cellular basis gives a graded cellular
basis by replacing $c^\lambda_{s,t}$ with
$\tfrac12(c^\lambda_{s,t}+(c^\lambda_{t,s})^*)$.
The change is homogeneous and unitriangular in any linear extension
of the order. It preserves every upper-set span and induces the
identity on the quotient for each shape. Thus the cell actions,
forms and graded decomposition numbers are unchanged.

\smallskip\noindent\emph{The classical lifts.}
For the particular representatives $M_{\s,\ft}$ of
\cite[Definition~7.8]{AMR}, the standard anti-involution
interchanges the indices modulo the ideal for one additional
cup--cap pair. If $n-2f\ge2$, the images of $M_{\s,\ft}^*$
and $M_{\ft,\s}$ agree in the Hecke quotient on the first
$n-2f$ strands \cite[Proposition~7.2]{AMR}.
Multiplying their difference by $E^f$ puts it in
$W^{f+1}_{\ell,n}$ by \cite[Lemmas~7.4 and~7.9]{AMR}.
For $n-2f\le1$ the difference is zero. Thus, with
$W^{\lfloor n/2\rfloor+1}_{\ell,n}=0$,
\[
 (E^f M_{\s,\ft})^*\equiv E^f M_{\ft,\s}
                         \pmod{W^{f+1}_{\ell,n}} .
\]
The outer factors in \cite[Theorem~7.17]{AMR} are interchanged
exactly. This gives the required interchange in
$W^f_{\ell,n}/W^{f+1}_{\ell,n}$ for \cite[Proposition~7.16]{AMR}.
Here the strict upper ideal for $(f,\lambda)$ is the sum of
$W^{f+1}_{\ell,n}$ and the spans of the basis elements at level
$f$ whose shapes strictly dominate $\lambda$. In particular it
contains $W^{f+1}_{\ell,n}$ even when no shape at this level strictly
dominates the given shape.
For example, take $\ell=n=2$, $f=0$ and
$\lambda=((2),\varnothing)$. The lift in \cite[Definition~7.8]{AMR}
is $M=(X_1-u_2)(X_2-u_2)(1+S_1)$. Since $S_1$ commutes with
$X_1+X_2$, the skein and antisymmetry relations give
\[
 M^*-M=[S_1,X_1X_2]=E_1X_2-X_2E_1
       =-E_1X_1-X_2E_1\in W^1_{2,2}.
\]
For $\uu$-admissible parameters this is nonzero, since $E_1X_1$
and $X_2E_1$ are distinct $2$-regular monomials
\cite[Definition~2.9 and Theorem~5.5]{AMR}. Thus exact interchange
can fail for these particular lifts.

\smallskip\noindent\emph{The up--down tableau basis.}
Put $B_n=\A_n^\delta(\uu)$. Under the identification
$B_n\cong1_nA1_n$ of Corollary~\ref{S:prop:unrestricted-identification},
Lemma~\ref{S:lem:closing} gives
\[
 b^\lambda_{\s,\ft}=\rho_n(\psi^\lambda_{\s,\ft})
 \quad\longleftrightarrow\quad C_\s^*m_\lambda C_\ft .
\]
For $\lambda,\mu\in\Lambda_{\ell,n}$ put
\[
 \mu\succ\lambda
 \quad\Longleftrightarrow\quad
 |\mu|<|\lambda|\quad\text{or}\quad
 \bigl(|\mu|=|\lambda|\ \text{and}\ \mu\triangleright\lambda\bigr).
\]
Write $B_n^{\succ\lambda}$ and $B_n^{\succeq\lambda}$ for the spans
of the basis elements with $\mu\succ\lambda$ and $\mu\succeq\lambda$,
respectively. For $\ft\in\Td_n(\lambda)$ put
$d_\lambda(\ft)=a_\lambda+\deg C_\ft$, where
$a_\lambda=\frac12\deg m_\lambda$.

\begin{theorem}\label{C:thm:tableau-cellularity}
For every $n\geq0$ the elements $b^\lambda_{\s,\ft}$ form a graded
cellular basis of $B_n$ with order $\succ$, index sets $\Td_n(\lambda)$
and degree function $d_\lambda$. Path reversal defines a graded
anti-involution of $B_n$ satisfying
\[
 (b^\lambda_{\s,\ft})^*=b^\lambda_{\ft,\s}.
\]
Arbitrary homogeneous lifts of the classes of $b^\lambda_{\s,\ft}$
in $1_n(F_{\le r}/F_{<r})1_n$, $r=|\lambda|$, form a graded
weakly cellular basis with the same graded cell modules.
\end{theorem}

\begin{proof}
Under $\Phi_n$, horizontal reflection in $\Q$ interchanges the
endpoints of a crossing and those of a cup--cap, and fixes all dots
and vertex idempotents. Thus it induces path reversal on $B_n$.
By Lemma~\ref{G:lem:reflection} this is a graded anti-involution.
Dots commute, so $m_\lambda^*=m_\lambda$. Formula~\eqref{G:eq:pair}
now gives exact interchange and
$\deg b^\lambda_{\s,\ft}=d_\lambda(\s)+d_\lambda(\ft)$.

For $r=|\lambda|$ use the two dominance ideals
$H_r^{\unrhd\lambda}\supset H_r^{\triangleright\lambda}$, with
$H_r^{\unrhd\lambda}$ spanned by the shapes dominating or equal to
$\lambda$. By Theorem~\ref{C:cor:rectangular}, their images in the
rank-$r$ layer, with outer factors $U_{n,r}$ and $V_{r,n}$, are
exactly the corresponding spans of tableau classes. Their preimages
in $1_nF_{\le r}1_n$ include all smaller ranks. They are therefore
$B_n^{\succeq\lambda}$ and $B_n^{\succ\lambda}$, respectively.
Both are ideals, since $B_n$ acts on the two outer factors. By
\eqref{G:eq:cellsection} their quotient has basis
$w_\s^L\otimes w_\ft^R$ up to the common shift. For $a\in B_n$, write
\[
 w_\ft^R a=\sum_{\mathfrak v}r_{\ft,\mathfrak v}(a)w_{\mathfrak v}^R.
\]
Tensor on the left with $w_\s^L$. Extending each $C_\ft$ by zero
on the other summands of $X_n$, we obtain
\[
 b^\lambda_{\s,\ft}a
 =\GcellProduct{\ft}{1}
 \equiv\sum_{\mathfrak v}r_{\ft,\mathfrak v}(a)
     \GcellProduct{\mathfrak v}{0}
 =\sum_{\mathfrak v}r_{\ft,\mathfrak v}(a)b^\lambda_{\s,\mathfrak v}
 \pmod{B_n^{\succ\lambda}} .
\]
The coefficients are independent of $\s$. This proves
the cellularity assertion of Theorem~\ref{U:thm:spanning}.

\smallskip\noindent\emph{Other lifts.}
The ideal $1_nF_{<r}1_n$ is $*$-stable by exact interchange.
For any homogeneous lifts of the same rank-$r$ classes,
\[
 \widetilde b^\lambda_{\s,\ft}-b^\lambda_{\s,\ft}
 \in 1_nF_{<r}1_n\subseteq B_n^{\succ\lambda},
 \qquad
 (\widetilde b^\lambda_{\s,\ft})^*
 \equiv\widetilde b^\lambda_{\ft,\s}\pmod{1_nF_{<r}1_n}.
\]
This unitriangular change preserves the upper-set spans, the
degrees and the multiplication coefficients, proving graded weak cellularity.
\end{proof}

\begin{corollary}\label{C:cor:tableau-cell-modules}
Let $\lambda\in\Lambda_{\ell,n}$, $r=|\lambda|$, and let
$S_\lambda^R,S_\lambda^L$ be the right and left Hu--Mathas cell
modules transported to $T_r$, with initial vector of degree
$a_\lambda$. The graded cell modules of $B_n$ satisfy
\[
 \mathrm{Cell}_n^R(\lambda)\cong S_\lambda^R\otimes_{T_r} V_{r,n},
 \qquad
 \mathrm{Cell}_n^L(\lambda)\cong U_{n,r}\otimes_{T_r}S_\lambda^L .
\]
A graded composition series of $S_\lambda^L$ induces a filtration of
the left cell module $\mathrm{Cell}_n^L(\lambda)$ in which a factor
$D\langle j\rangle$ contributes $1_n\overline\Delta_r(D)\langle j\rangle$.
In particular, for any graded simple left $B_n$-module $L$,
\[
 [\mathrm{Cell}_n^L(\lambda):L]_q
 =\sum_D [S_\lambda^L:D]_q\,[1_n\overline\Delta_r(D):L]_q,
\]
where $D$ runs over graded simple left $T_r$-modules up to shift and
$[M:L]_q=\sum_j[M:L\langle j\rangle]q^j$.
\end{corollary}
\begin{proof}

The preceding proof identifies the right and left cell modules
with $W_n^R(\lambda)\langle-a_\lambda\rangle$ and
$W_n^L(\lambda)\langle-a_\lambda\rangle$, respectively. Indeed the
left coefficients follow by applying $*$ to the right multiplication
formula, and $\deg w_\ft^R=\deg w_\ft^L=a_\lambda+d_\lambda(\ft)$.
The corresponding Hu--Mathas modules are
$\Delta_\lambda^R\langle-a_\lambda\rangle$ and
$\Delta_\lambda^L\langle-a_\lambda\rangle$.
This gives both isomorphisms by the definitions of $W_n^R,W_n^L$.
The functor $U_{n,r}\otimes_{T_r}-$ is exact by
Lemma~\ref{C:lem:rank-layer-multiplication} and sends $D$ to
$1_n\overline\Delta_r(D)$. Apply it to a graded composition series
and use additivity.
\end{proof}

\section{Duality and the graded categorical action}
\label{sec:duality}
\label{sec:action}

The two outer terms in the exact sequence of
Corollary~\ref{G:cor:short} correspond to adding and removing a
node. We study these operations on the standard modules of the
category algebra. For each color, adjunction determines the grading
shift of the restriction term. Horizontal reflection gives the
duality used to normalize the projective covers.
For $i\in I$, let $T_i$ be left composition by the $1$-morphism $B_i$,
so $T_iM_\ii=M_{(\ii,i)}$. For a sequence object $X$, write $e_X=1_X$
and $M(X)=e_XM$ for a left $A$-module $M$. The induced color functor
$\mathsf B_i$ is given by the graded coend
\[
 (\mathsf B_iM)(X)=
 \int^{Y\in\cC}\grHom_{\cC}(T_iY,X)\otimes_\C M(Y).
\]
Here $fT_i(a)\otimes m=f\otimes M(a)m$ for $a:Y\to Y'$,
$f:T_iY'\to X$ and $m\in M(Y)$.

For a degree-preserving anti-involution $\sigma$ of $A$ and a graded right $A$-module $N$,
write \({}^{\sigma}N\) for the left module with action $a\cdot v=v\sigma(a)$.

\begin{theorem}\label{thm:duality}
Diagrammatic reflection induces a degree-preserving anti-involution $\sigma$ of
$A$ fixing every $e_\ii$. It induces the exact restricted duality $D$ on
$A\text{-}\lfd$ and the duality $P^\#={}^{\sigma}\grHom_A(P,A)$ on
$A\text{-}\proj$. For $P\in A\text{-}\proj$, $d\in\Z$ and $i\in I$,
there are natural isomorphisms
\[
 P^{\#\#}\cong P,\qquad (P\shift d)^\#\cong P^\#\shift{-d},\qquad
 (\mathsf B_iP)^\#\cong\mathsf B_i(P^\#).
\]
Each shift orbit of graded simple $A$-modules contains a unique
$D$-self-dual representative $L_b$ up to isomorphism. Its graded
projective cover $P_b\twoheadrightarrow L_b$ of degree zero satisfies
\begin{equation}\label{Pself}
 P_b^\#\cong P_b.
\end{equation}
Every indecomposable in $A\text{-}\proj$ is isomorphic to $P_b\shift d$
for a unique $(b,d)\in\mathbf B\times\Z$, and
\[
 (P_b\shift d)^\#\cong P_b\shift d\quad\Longleftrightarrow\quad d=0.
\]
All isomorphisms have degree zero.
\end{theorem}

\subsection{Reflection on the category algebra}\label{sec:reflection}

Write $\Psi^\imath$ for the horizontal reflection of
Lemma~\ref{G:lem:reflection}, induced by
\cite[(3.51)]{BWW}. On a direct sum of sequence objects it also
transposes the summand indices.
\begin{lemma}\label{descent}
The symmetry $\Psi^\imath$ descends to $\cC$ and induces the
anti-involution $\sigma$ of Theorem~\ref{thm:duality}. We have
$\sigma(F_{<r})=F_{<r}$, $\sigma(E_r)=E_r$ for $r\ge0$, and
$\sigma(T_i f)=T_i\sigma(f)$ for every $i\in I$ and every morphism $f$ in $\cC$.
\end{lemma}
\begin{proof}
By Lemma~\ref{G:lem:reflection}, $\Psi^\imath$ acts on the morphism
spaces of the quotient, reverses composition, preserves degrees and
squares to the identity. It fixes the identities of the sequence
objects, so it restricts to $\cC$ and defines $\sigma$ on $A$. Each
$E_r$ is a sum of such identities. Hence $AE_rA$ and $F_{<r}$
are stable under $\sigma$. Finally, horizontal reflection preserves
horizontal composition, giving $\sigma(T_i f)=T_i\sigma(f)$.
\end{proof}

Let $s_k$ interchange entries $k$ and $k+1$, and let $\varepsilon_k$
denote the cup--cap at these positions. On the fixed-rank generators
of Definition~\ref{D:def:algebra}, reflection gives
\begin{equation}\label{local-reflection}
 \begin{aligned}
 \sigma(x_ke_\ii)&=x_ke_\ii,\\
 \sigma(\psi_ke_\ii)&=\psi_ke_{s_k\ii},\\
 \sigma(e_\jj\varepsilon_ke_\ii)&=e_\ii\varepsilon_ke_\jj.
 \end{aligned}
\end{equation}
By Corollary~\ref{S:prop:unrestricted-identification}, these components and the
idempotents generate $B_n$. Thus $\sigma|_{B_n}$ is precisely the
path reversal of Theorem~\ref{C:thm:tableau-cellularity}. In particular, for the
specified up--down tableau basis we have the equality in $B_n$
\[
 \sigma(b^\lambda_{\mathfrak s,\mathfrak t})
    =b^\lambda_{\mathfrak t,\mathfrak s}.
\]
For a cup--cap from $\ii$ to $\jj$, the two sequences have the same
prefix before position $k$. Put $\lambda=\nu^{(k)}(\ii)=\nu^{(k)}(\jj)$.
In the notation of Corollary~\ref{C:cor:adjunction}, its degree is
\[
 h(-j_{k+1},\lambda)+h(-i_{k+1},\lambda)
\]
since $g(p;\lambda)=h(-p,\lambda)$ in Subsection~\ref{gtb:sec:iterated-adjunction}.
This sum is symmetric in source and target. Reflection also preserves
the crossing degree $-a_{i_k,i_{k+1}}$ since $a_{ij}=a_{ji}$. In the integral case,
\(\Psi^\imath\) fixes the folded weight in \(X^\imath\),
including its torsion coordinate. In particular, it preserves the
parity at the fixed vertex. The calculation requires neither division
by a bubble scalar at the fixed vertex nor inversion of a crossing
at the central edge.

\subsection{Duality and self-dual simple modules in the KLR quotient}\label{sec:middle}

Let \(*\) be the standard degree-zero anti-involution on
\(R_r^\Lambda\) fixing dots and reflecting crossings, with
\(e_\ii^*=e_\ii\). Define
\[
 G(\ii)=(-1)^{\,\#\{a<b:i_a<0,\ i_b=-i_a\}},\qquad
 g_r=\sum_{\ii}G(\ii)e_\ii\in R_r^\Lambda .
\]
The sum runs over the nonzero residue idempotents of $R_r^\Lambda$.
Thus \(g_r^2=1\), \(g_r^*=g_r\), and \(\deg g_r=0\).

\begin{lemma}\label{inner-gauge}
Write $\sigma_{H_r}$ for the anti-involution induced by $\sigma$ on $H_r$.
On $R_r^\Lambda$ its transport through $\theta_r$ is
\begin{equation}\label{middle-star}
 \sigma_r=\theta_r^{-1}\sigma_{H_r}\theta_r=\Ad(g_r)\circ *.
\end{equation}
\end{lemma}
\begin{proof}
The two anti-involutions agree on dots and idempotents. For an adjacent interchange,
\[
 \frac{G(s_k\ii)}{G(\ii)}
 =\frac{\eta(i_k,i_{k+1})}{\eta(i_{k+1},i_k)}.
\]
Indeed the count changes modulo two exactly when the interchanged
colors are distinct and opposite. Counts involving any third
position are unchanged in total. Applying \(\sigma\) to the crossing
in \eqref{gauge} therefore gives precisely \eqref{middle-star}.
The ratio is $1$ at $(0,0)$ and $-1$ for either order of
$\tfrac12,-\tfrac12$.
\end{proof}

Under $\theta_r$, the duality $D_r$ of Section~\ref{sec:standards}
corresponds to the graded dual twisted by $\sigma_r$ on $R_r^\Lambda$-modules.
Hu and Mathas give a graded cellular structure on \(R_r^\Lambda\).
The nonzero quotients of their cell modules by the radicals of the
cell forms give all graded simples up to shift. They carry
nondegenerate symmetric contravariant forms of degree zero
by \cite[Theorems 2.10 and 5.8, Proposition 2.18]{HM}.
We use left modules, converting their right-module convention by
\(*\) where necessary.

To keep the multipartition labels fixed, we use the conventions of
Subsection~\ref{S:sec:reductions}. Translate the colors and
charges by $-\delta$ and send
\[
 e_\ii\longmapsto e^{\rm HM}_{\ii-\delta},\qquad
 y_k\longmapsto-y_k^{\rm HM},\qquad
 \widehat\psi_k\longmapsto-\psi_k^{\rm HM},
\]
where $\ii-\delta$ denotes componentwise translation. In
\cite[Definition~3.1]{HM} the square at $(i,i+1)$ is
$y_{k+1}^{\rm HM}-y_k^{\rm HM}$, the image of $y_k-y_{k+1}$
in \eqref{D:eq:QH}. The two signs cancel in the mixed dot--crossing
relations, and the cubic sign accounts for the opposite braid
correction. This graded isomorphism commutes with $*$ and takes
the residue $u_c+j-i$ of a node $(i,j,c)$ to
$(u_c-\delta)+j-i$. Thus the same tableaux index the cell modules.
We use this change of conventions only for the type-$A$ algebras.

\begin{lemma}\label{middle-simple}
Each shift orbit of graded simple $H_r$-modules has a unique
representative $S_b$ up to degree-zero isomorphism with $D_rS_b\cong S_b$.
\end{lemma}
\begin{proof}
Let $S$ be such a simple quotient, regarded as a left module,
with a $*$-contravariant form $B$ of degree zero.
For the transported involution \(\sigma_r\) define
\[
 B_\sigma(v,w)=B(v,g_rw).
\]
This form is nondegenerate and of degree zero. Moreover
\[
 B_\sigma(av,w)=B(v,a^*g_rw)
              =B_\sigma(v,\sigma_r(a)w).
\]
It is symmetric because \(g_r^*=g_r\) and \(B\) is symmetric.
Transport $S$ and $B_\sigma$ to $H_r$ along $\theta_r$.
The resulting simple module $S_b$ has a nondegenerate
$\sigma_{H_r}$-contravariant form of degree zero, hence $S_b\cong D_rS_b$.
If \(S_b\shift d\) is self-dual as well, then
\(S_b\shift d\cong S_b\shift{-d}\). Nonzero finite-dimensional graded
vector spaces have no nonzero grading period, so \(d=0\).
\end{proof}

\subsection{Restricted duality and the simple modules}

Define, for \(M\in A\text{-}\lfd\),
\begin{equation}\label{D}
 DM=\bigoplus_\ii(e_\ii M)^\vee,\qquad
 (a f)(v)=f(\sigma(a)v).
\end{equation}
Since $\dim_\C e_\ii M<\infty$ for every $\ii$, $D$ is exact and
evaluation gives
\[
 M\xrightarrow{\sim}D^2M,\quad m\mapsto(f\mapsto f(m)),
 \qquad D(M\shift d)\cong(DM)\shift{-d}.
\]
Taking the direct sum in \eqref{D} ensures that $DM$ is unitary.

For $b\in\mathbf B_r$, the normalization in Lemma~\ref{middle-simple}
and the head description in Proposition~\ref{prop:simples} give
\begin{equation}\label{Lb}
 L_b\cong\operatorname{hd}(\bar\Delta_b),\qquad E_rL_b\cong S_b.
\end{equation}

\begin{proposition}\label{simple-self}
For $L_b$ as in \eqref{Lb}, $DL_b\cong L_b$ in degree zero.
\end{proposition}
\begin{proof}
The functor \(D\) preserves simplicity. Because \(\sigma\) fixes
each $e_\ii$, \(DL_b\) has the same lowest rank as
\(L_b\). The ideal \(F_{<r}\) is \(\sigma\)-stable, and
\[
 E_r(DL_b)\cong D_r(E_rL_b)\cong D_rS_b\cong S_b
\]
as graded \(H_r\)-modules. The uniqueness in
Lemma~\ref{lem:induction} now gives \(DL_b\cong L_b\), with no shift.
\end{proof}

\subsection{Projective duality and projective covers}\label{sec:projectives}

For \(P\in A\text{-}\proj\) put \(P^*=\grHom_A(P,A)\), a graded
right module, and define
\begin{equation}\label{sharp}
 P^\#={}^{\sigma}P^*,\qquad
 (a\cdot f)(p)=f(p)\sigma(a).
\end{equation}
For $f\in P^*$, the images of a finite generating set of $P$ have a
common right local identity. Hence $P^*$ is unitary.

For each residue idempotent $e_\ii$, evaluation gives
\[
 (Ae_\ii)^*=e_\ii A,\qquad
 (Ae_\ii)^\#\xrightarrow{\sim}Ae_\ii,\quad
 f\longmapsto\sigma(f(e_\ii)).
\]
Thus $\#$ preserves finite sums and summands of shifts of the $Ae_\ii$. These are locally finite-dimensional.
It reverses maps by precomposition, reverses grading shifts, and has
the natural biduality isomorphism
\[
 P\xrightarrow{\sim}P^{\#\#},\qquad
 p\longmapsto\bigl(f\longmapsto\sigma(f(p))\bigr).
\]
The isomorphism can be checked on \(Ae_\ii\), then on shifts, sums,
and summands. This proves the duality assertion in
Theorem~\ref{thm:duality}.

\begin{lemma}[The Hom pairing]\label{pairing}
For $P\in A\text{-}\proj$ and $M\in A\text{-}\lfd$ there is a natural
isomorphism of finite-dimensional graded vector spaces
\begin{equation}\label{hom-dual}
 \grHom_A(P^\#,DM)
 \cong \bigl(\grHom_A(P,M)\bigr)^\vee .
\end{equation}
\end{lemma}
\begin{proof}
Evaluation gives
\[
 P^*\otimes_A M\xrightarrow{\sim}\grHom_A(P,M),\qquad
 f\otimes m\longmapsto\bigl(p\longmapsto f(p)m\bigr).
\]
This is an isomorphism for \(P=Ae_\ii\), and hence for all finite sums, shifts and summands. A map
\(\phi:{}^\sigma P^*\to DM\) corresponds to the functional
\[
 f\otimes m\longmapsto \phi(f)(m).
\]
This functional is balanced since
\(\phi(fa)(m)=\phi(f)(am)\). If $\phi$ has degree $t$, then $\phi(f)(m)$ vanishes on homogeneous
$f,m$ unless $\deg f+\deg m=-t$. This gives the grading in
\eqref{hom-dual}. Conversely, such a functional defines a map into
the restricted dual since each \(f\) has finite right support and
its image therefore has only finitely many nonzero components.
Finally, \(\grHom_A(Ae_\ii,M)\cong e_\ii M\), so finiteness follows
by taking finite sums, shifts and summands.
\end{proof}

We use the projective covers constructed in Lemma~\ref{lem:covers}.

\begin{proof}[Proof of \eqref{Pself} and uniqueness of its shift]
Since \(\#\) is a duality, \(P_b^\#\) is indecomposable projective.
Proposition~\ref{simple-self} and Lemma~\ref{pairing} yield
\[
 \Hom_A^0(P_b^\#,L_b)
 \cong \Hom_A^0(P_b^\#,DL_b)
 \cong \Hom_A^0(P_b,L_b)^\vee\ne0.
\]
Choose a nonzero map \(h:P_b^\#\to L_b\). It is surjective.
By projectivity, it lifts through the cover
\(p:P_b\twoheadrightarrow L_b\) to a degree-zero map
\(t:P_b^\#\to P_b\) with \(pt=h\).
Since $\im t+\ker p=P_b$, the cover property gives \(\im t=P_b\).
The surjection \(t\) splits since \(P_b\) is projective. As \(P_b^\#\)
is indecomposable and \(P_b\ne0\), its kernel is zero. Thus \(t\)
is the required degree-zero isomorphism.

If \(P_b\shift d\) were also self-dual, then
\(P_b\shift d\cong P_b\shift{-d}\). Taking their simple heads and then
their components at rank $r(b)$ gives
\(S_b\shift d\cong S_b\shift{-d}\). Finite-dimensionality implies \(d=0\).
\end{proof}

\begin{remark}
For the two dualities on $P_b$, one has $DP_b\cong I_b$ and
$P_b^\#\cong P_b$. The pairing \eqref{hom-dual} is the analogue for $A$
of the Cartan pairing and its duality identity in
\cite[(2.14) and Lemma~2.5]{BK-klra}.
\end{remark}

\subsection{The bar on the projective Grothendieck group}\label{sec:bar}

On $K_{\cA}$ from \eqref{eq:intrinsic}, projective duality induces the
semilinear involution $\beta$. Writing $\overline{x}=\beta(x)$, we have
\begin{equation}\label{bar}
 \overline{[P]}=[P^\#],\qquad
 \overline{f(q)[P]}=f(q^{-1})[P^\#],
 \quad f(q)\in\Z[q,q^{-1}].
\end{equation}
The classes \([P_b]\) form a \(\Z[q,q^{-1}]\)-basis and are fixed
by this involution. Its extension to $\C(q)$ fixes constant scalars.
Since \(\sigma\) fixes the residue idempotents and their folded
weights, this involution preserves each \(X^\imath\)-weight
summand, including its torsion coordinate.

On representable modules, the co-Yoneda isomorphism gives
\[
 \mathsf B_i(Ae_\ii)\cong Ae_{(\ii,i)}.
\]
Under $\grHom_A(Ae_\ii,Ae_\jj)\cong e_\ii A e_\jj
=\grHom_{\cC}(M_\jj,M_\ii)$, its action on morphisms is $T_i$.
This determines its restriction to graded projectives by shifts, finite
sums and direct summands.

\begin{proposition}\label{bar-compatible}
For each $i\in I$ there is a natural degree-zero isomorphism
$(\mathsf B_i P)^\#\cong\mathsf B_i(P^\#)$ for $P\in A\text{-}\proj$.
On $K_{\cA}$ we have
\[
 \beta[\mathsf B_i]=[\mathsf B_i]\beta,\qquad
 \beta([Ae_\varnothing])=[Ae_\varnothing].
\]
\end{proposition}
\begin{proof}
On diagrams Lemma~\ref{descent} says
\(\sigma(T_i f)=T_i\sigma(f)\). Via the displayed identification of
morphism spaces this is exactly the assertion on representables
and their maps. It extends to finite sums, grading shifts, and
idempotent summands. Reflection fixes the rank-zero identity.
\end{proof}

Suppose that an intertwining isomorphism from
\(K_{\cA}\otimes_{\cA}\C(q)\) to a cyclic \(\imath\)-quantum group
module sends the rank-zero projective class to a bar-invariant
cyclic vector. Then it identifies \eqref{bar} with the bar
fixing this vector and commuting with the \(B_i\). This bar inverts
\(q\), and cyclicity gives uniqueness. Lemma~\ref{lem:cyclic}
establishes cyclicity for the module used below.

\subsection{Induction and restriction for the KLR algebras}

For $\alpha\in Q_+$ of height $r$, let $H_\alpha$ be the summand of $H_r$
with identity $\sum_{\operatorname{cont}(\ii)=\alpha}e_\ii$.
The isomorphism $\theta_r$ in \eqref{gauge} restricts to
$\theta_\alpha:R^\Lambda(\alpha)\xrightarrow{\sim}H_\alpha$.
Write $j_!^\alpha$ for $j_!^r$ on $H_\alpha$-modules. For $i\in I$, put
\[
 e_{\alpha,i}=\sum_{\operatorname{cont}(\ii)=\alpha}
                 e_{(\ii,i)}\in H_{\alpha+\alpha_i}.
\]
Adjoining a strand of the specified color gives a degree-zero homomorphism
\[
 \iota_{\alpha,i}:H_\alpha\longrightarrow
 e_{\alpha,i}H_{\alpha+\alpha_i}e_{\alpha,i}.
\]
This homomorphism need not be injective. The induced right action on
\(H_{\alpha+\alpha_i}e_{\alpha,i}\) and left action on
\(e_{\alpha,i}H_{\alpha+\alpha_i}\) define
the following functors without grading shifts
\begin{equation}\label{eq:pure-functors}
 \begin{aligned}
 \mathsf I_i:H_\alpha\text{-gmod}&\longrightarrow
                   H_{\alpha+\alpha_i}\text{-gmod},&
 M&\longmapsto H_{\alpha+\alpha_i}e_{\alpha,i}
                      \otimes_{H_\alpha}M,\\
 \mathsf R_i:H_{\alpha+\alpha_i}\text{-gmod}&\longrightarrow
                   H_\alpha\text{-gmod},&
 N&\longmapsto e_{\alpha,i}N.
 \end{aligned}
\end{equation}
Here gmod denotes finite-dimensional graded modules. On an \(H_\alpha\)-module the same
notation \(\mathsf R_i\) means
\(e_{\alpha-\alpha_i,i}N\), with value zero if
\(\alpha-\alpha_i\notin Q_+\). Restriction is exact, and induction
preserves graded projectives since it sends $H_\alpha$ to the graded
left ideal $H_{\alpha+\alpha_i}e_{\alpha,i}$, a direct summand of the
regular module. Restriction preserves finitely generated graded
projectives and induction is exact by
\cite[Theorem~4.5 and Corollary~4.6]{KK}.
To apply the finite-rank result, take a finite interval containing
$i$ and the supports of $\Lambda$ and $\alpha$. The KLR algebras on
these contents and the strand-extension maps are the same on this interval.

By Lemma~\ref{G:lem:hecke}, the isomorphisms $\theta_\alpha$ commute
with strand extension. If
\(\iota^{\mathrm{KLR}}_{\alpha,i}\) is the usual diagrammatic
KLR strand-extension map, then
\[
 \theta_{\alpha+\alpha_i}\circ\iota^{\mathrm{KLR}}_{\alpha,i}
     =\iota_{\alpha,i}\circ\theta_\alpha.
\]
Indeed the sign multiplying a crossing depends only on the two crossed
colors and is unchanged by adjoining a strand on the left.
Hence $\theta_\alpha$ identifies the respective induction and restriction functors.

\subsection{Graded branching for standard modules}

For $\alpha\in Q_+$ let $\nu=\Lambda-\alpha\in X$. The folded weight
of a standard module of content $\alpha$ is
$\bar\nu=[\nu+e\chi]=\kappa-[\alpha]\in X^\imath$.
Using the folded coordinates of Subsection~\ref{D:sec:weights}, put
\[
 \nu_i=h_i(\nu),\qquad
 \bar\nu_i=\nu_i-\nu_{-i}+e[\chi]_i,\qquad
 d_i(\nu)=-h(i,\bar\nu)=\bar\nu_i-\varsigma_i-1.
\]
Here $[\chi]_i=(h_i-h_{-i})(\chi)$. On the integral lattice,
$\bar\nu_0=0$ and $\varsigma_0=-1$, so $d_0(\nu)=0$.
We take idempotents and restrictions of negative rank to be zero.

\begin{theorem}[Graded cyclotomic standard branching]
\label{thm:cyclotomic-standard-branching}
For $i\in I$ and $P\in H_\alpha\text{-}\proj$, there is a short exact
sequence of graded $A$-modules, natural in $P$, with degree-zero maps
\begin{equation}\label{eq:cyclotomic-standard-branching}
\begin{split}
0\longrightarrow
 \bigl(j_!^{\alpha-\alpha_{-i}}\mathsf R_{-i}P\bigr)\shift{d_i(\nu)}
 \longrightarrow\mathsf B_i j_!^\alpha P
 \longrightarrow j_!^{\alpha+\alpha_i}\mathsf I_iP
 \longrightarrow0.
\end{split}
\end{equation}
The first term is zero if $\alpha-\alpha_{-i}\notin Q_+$.
The exact sequence also holds for $i=0$ in the integral case and
for $i=\pm\tfrac12$ in the half-integral case.
\end{theorem}

\begin{lemma}[Precomposition by a strand of color $-i$]
\label{lem:branching-adjunction}
Let $M$ be a graded $A$-module supported at $\lambda\in X^\imath$.
For $i\in I$ and each object $X$ of weight $\lambda-[\alpha_i]$ there
is a natural graded isomorphism
\begin{equation}\label{eq:branching-precomposition}
 (\mathsf B_iM)(X)\cong M(B_{-i}X)\shift{-h(i,\lambda)} .
\end{equation}
In particular, $\mathsf B_i$ is exact.
\end{lemma}
\begin{proof}
The unit
$\eta_Y:Y\to B_{-i}B_iY$ at weight $\lambda$ has degree
$h=h(i,\lambda)$ by Lemma~\ref{C:lem:strand-adjunction}.
Under adjunction a map $f:B_iY\to X$ of degree $d$ goes to
$(B_{-i}f)\eta_Y$ of degree $d+h$, giving the shift $-h$.
For $\lambda=\bar\nu$ this is $d_i(\nu)$.
On the coend the map is $f\otimes m\mapsto M((B_{-i}f)\eta_Y)m$.
Naturality of the unit gives the balancing relation, and the counit
gives the inverse.
Exactness follows since precomposition and grading shifts
preserve objectwise exact sequences.
\end{proof}

For the proof of Theorem~\ref{thm:cyclotomic-standard-branching}, put
\[
 r=\rht(\alpha),\qquad N=\mathsf B_i j_!^\alpha P,\qquad
 N_{\mathrm{low}}=AE_{r-1}N .
\]

\begin{lemma}[The submodule generated in rank $r-1$]
\label{lem:branching-lower-submodule}
Standardization induces a degree-zero isomorphism
\[
 \jmath:\bigl(j_!^{\alpha-\alpha_{-i}}\mathsf R_{-i}P\bigr)
           \shift{d_i(\nu)}\xrightarrow{\sim}N_{\mathrm{low}}.
\]
There is a natural degree-zero isomorphism
$N/N_{\mathrm{low}}\cong j_!^{\alpha+\alpha_i}\mathsf I_iP$.
\end{lemma}
\begin{proof}
By \eqref{eq:branching-precomposition}, $E_sN=0$ for $s<r-1$.
If $\alpha-\alpha_{-i}\in Q_+$, then
$E_{r-1}N\cong(\mathsf R_{-i}P)\shift{d_i(\nu)}$ as graded
$H_{\alpha-\alpha_{-i}}$-modules. Otherwise both sides vanish.
The evaluation map
\[
 \jmath:j_!^{\alpha-\alpha_{-i}} E_{r-1}N\longrightarrow N,\qquad
 \jmath_X(f\otimes v)=N(f)v
\]
has image $N_{\mathrm{low}}$, has degree zero and restricts to the
identity on $E_{r-1}N$.

We next construct a natural surjection
$\pi:N\to j_!^{\alpha+\alpha_i}\mathsf I_iP$.
Write $[\,\cdot\,]_s$ for passage to $A^{(s)}=A/F_{<s}$.
At an object $X$ the target of this map is
$e_XA^{(r+1)}e_{\alpha,i}\otimes_{H_\alpha}P$ by tensor
associativity. On the coend defining $N(X)$ set
\[
 \pi_X\bigl(f\otimes([g]_r\otimes p)\bigr)
      =[\,f\,T_i(g)\,]_{r+1}\otimes p ,
 \qquad g:Z\longrightarrow Y,\quad f:T_iY\longrightarrow X ,
\]
where $Z$ has content $\alpha$ and $p\in e_ZP$. If $g$ factors
through an object of rank less than $r$, then $T_i(g)$ factors
through an object of rank less than $r+1$. Thus the formula is
independent of the lift of $[g]_r$. Composition with $T_i$
gives the coend balancing in $Y$ and the strand-extension map
gives the tensor balancing over $H_\alpha$. Each $\pi_X$ is
homogeneous of degree zero and natural in $X$ and $P$.
Every tensor $[h]_{r+1}\otimes p$ with $h:T_iZ\to X$ is the
image of $h\otimes([1_Z]_r\otimes p)$.

The target vanishes in rank $r-1$, so $\pi$ annihilates $N_{\mathrm{low}}$.
To prove that $\jmath$ is injective and that $\ker\pi=N_{\mathrm{low}}$,
it suffices to take $P=H_\alpha$. Indeed, both maps are natural
in $P$ and commute with shifts and finite direct sums, and every
$P$ in the statement is a direct summand of such a sum of shifts
of $H_\alpha$.

Let $p$ and $p_i$ be the sums in $A$ of $e_\ii$ and $e_{(\ii,i)}$,
respectively, over the rank-$r$ sequences $\ii$ of content $\alpha$.
The image of $p_i$ in $H_{r+1}$ is $e_{\alpha,i}$. Put
\[
 W=Ap,\qquad J=F_{<r}W,\qquad U=\mathsf B_iW,\qquad V=\mathsf B_iJ .
\]
Since $j_!^\alpha H_\alpha=W/J$, exactness gives $N=U/V$.
By co-Yoneda, $U\cong Ap_i$. Under this identification the
composite of $U\twoheadrightarrow N$ with $\pi$ is the quotient
map $Ap_i\to A^{(r+1)}p_i$, by the formula for $\pi_X$.
For $r=0$ we have $J=0$ and $E_0U=0$ by parity, so $\pi$ is an
isomorphism and both lower terms vanish.

Suppose $r>0$. By parity, $J$ is generated in ranks at most $r-2$.
The components in these ranks are finite-dimensional, so $J$ is
a quotient of a finite sum of shifted representables in those
ranks. Applying $\mathsf B_i$ shows that $V$ is generated in ranks
at most $r-1$. Since $E_sN=0$ for $s<r-1$, we obtain
\[
 F_{<r-1}U\subseteq V\subseteq F_{\le r-1}U .
\]
Write $U'$ and $V'$ for the quotients of $U$ and $V$ by $F_{<r-1}U$.
As $U$ is a sum of representables, multiplication gives an
isomorphism
\[
 j_!^{r-1}E_{r-1}U'\xrightarrow{\sim}F_{\le r-1}U'
\]
by Proposition~\ref{gtb:prop:rank-layer}. Its restriction to
$j_!^{r-1}E_{r-1}V'$ is injective by exactness of $j_!^{r-1}$.
The image is $V'$ because $V'$ is generated in rank $r-1$.
Passing to the quotient gives precisely the evaluation map
$\jmath:j_!^{r-1}E_{r-1}N\xrightarrow{\sim}N_{\mathrm{low}}$.
Finally $E_rU=0$ by parity, so $F_{<r+1}U=F_{\le r-1}U$.
Thus $\ker\pi=F_{\le r-1}U/V=N_{\mathrm{low}}$, as claimed.
\end{proof}

\begin{proof}[Proof of Theorem~\ref{thm:cyclotomic-standard-branching}]
The maps $\jmath$ and $\pi$ in the proof of
Lemma~\ref{lem:branching-lower-submodule} give the natural
short exact sequence \eqref{eq:cyclotomic-standard-branching}.

The maps are built from rank traces, composition and the fixed graded
adjunctions, and are preserved by functors intertwining these data.
As observed after \eqref{eq:pure-functors}, both $\mathsf R_i$
and $\mathsf I_i$ preserve graded projectives.
Both end terms consequently have finite standard flags,
so the exact functor $\mathsf B_i$ preserves $\mathcal F(\Delta)$.
\end{proof}

The exponent agrees with the universal standard-branching
formula of \cite[Theorem~6.12]{BWW}. The preceding proof establishes
exactness after imposing the cyclotomic relations. For $i=0$,
$d_0(\nu)=0$, so the restriction functor in the first term is
unshifted. Under KLR categorification, however, its action is
$[\mathsf R_0]|_\nu=q^{\nu_0+1}E_0$, as computed below.

\begin{lemma}\label{lem:content-support}
Put $C=\sum_{i\in I}\Nat(\alpha_i+\alpha_{-i})$. For distinct
$a,b\in\mathbf B$,
\[
 D_{ba}\ne0\quad\Longrightarrow\quad\alpha_b-\alpha_a\in C\setminus\{0\}.
\]
If $0\in I$ and $D_{ba}\ne0$, the coefficient of $\alpha_0$ in
$\alpha_b-\alpha_a$ is even.
\end{lemma}
\begin{proof}
We first show that $\operatorname{cont}(\ii)-\alpha_a\in C$ whenever a standard
filtration of $Ae_\ii$ contains $\Delta_a\shift d$. The multiplicities
are independent of the filtration. At rank zero,
$Ae_\varnothing=j_!^0\C=\Delta_\varnothing$ since $H_0=\C$ and $F_{<0}=0$.
For the induction step the co-Yoneda isomorphism gives
\[
 \mathsf B_i(Ae_\jj)\cong Ae_{(\jj,i)}
\]
in degree zero.
Apply the exact functor \(\mathsf B_i\) to a standard
flag of \(Ae_\jj\), and refine using
Theorem~\ref{thm:cyclotomic-standard-branching}.
For a section of content $\alpha$ in this filtration,
the induction term has content \(\alpha+\alpha_i\)
and the restriction term, if nonzero, has content
\(\alpha-\alpha_{-i}\). The induction and restriction functors preserve projectives, so
each indecomposable summand, up to shift, belongs to the respective
content algebra. The differences from $\operatorname{cont}(\jj)+\alpha_i$ are
\[
 \operatorname{cont}(\jj)-\alpha,\qquad
 \operatorname{cont}(\jj)-\alpha+\alpha_i+\alpha_{-i}.
\]
Both differences belong to $C$ by induction.

Choose a residue sequence $\ii$ with $e_\ii S_b\ne0$, where
$S_b=E_{r(b)}L_b$. Then $|\ii|=r(b)$ and $\operatorname{cont}(\ii)=\alpha_b$.
A nonzero homogeneous vector of $e_\ii S_b$ gives a surjection
from a shift of $Ae_\ii$ onto $L_b$, so that shift contains $P_b$
as a direct summand. Standard multiplicities are additive
on such summands and have nonnegative coefficients, by
the finite-flag and BGG results of Section~\ref{sec:standards}.
More explicitly, if \(Ae_\ii\shift d=P_b\oplus P'\), then
\[
 (Ae_\ii\shift d:\Delta_a)_q
   =(P_b:\Delta_a)_q+(P':\Delta_a)_q,
\]
and both summands belong to \(\Nat[q,q^{-1}]\).
Hence $D_{ba}\ne0$ implies $\alpha_b-\alpha_a\in C$.
If \(a\ne b\), equation~\eqref{eq:flag} gives
\(r(a)<r(b)\). Since \(\rht(\alpha_a)=r(a)\), the difference
is nonzero. The parity assertion at the fixed vertex follows
directly from the two contents in the branching sequence.
\end{proof}

\subsection{The action on locally finite-dimensional modules}
\label{sec:module-action}

For $\lambda\in X^\imath$ let $\mathscr M_\lambda$ be the full
subcategory on the modules
\[
 M\in A\text{-}\lfd,\qquad
 e_\ii M\ne0\ \Longrightarrow\ 
 \kappa-\sum_a[\alpha_{i_a}]=\lambda.
\]
Each $\mathscr M_\lambda$ is abelian. Since all morphisms preserve
folded weights, every module is the direct sum of its weight
submodules. This sum may have infinitely many nonzero summands.

\begin{proposition}\label{prop:module-two-action}
The categories $\mathscr M_\lambda$ carry a graded categorical
action of the BWW $\imath$-Kac--Moody $2$-category by grading shifts
and the exact functors
\[
 \mathsf B_i:\mathscr M_\lambda\longrightarrow
          \mathscr M_{\lambda-[\alpha_i]}.
\]
The action restricts to the full subcategories of finitely generated
graded projectives.
\end{proposition}
\begin{proof}
The cyclotomic ideal is stable under left horizontal composition.
On a fixed weight, \eqref{eq:branching-precomposition} expresses
$\mathsf B_i$ as a grading shift of precomposition with $B_{-i}$.
It is therefore exact and preserves locally finite-dimensional
modules. Since $\mathsf B_i(Ae_\ii)\cong Ae_{(\ii,i)}$ by co-Yoneda,
it also preserves finite sums and summands of shifts of representables.

The contravariance of left representables accounts for the reflection
$\sigma$ of Subsection~\ref{sec:reflection}. For a homogeneous
diagrammatic transformation $a:F\Rightarrow G$, precomposition with
$\sigma(a)_Y:GY\to FY$ gives
\[
 \Hom^\bullet(FY,X)\otimes M(Y)
 \longrightarrow \Hom^\bullet(GY,X)\otimes M(Y),
 \qquad f\otimes m\longmapsto f\sigma(a)_Y\otimes m.
\]
This descends to the coend by naturality. Reflection reverses
vertical composition, and precomposition reverses it once
more. Horizontal composition is respected by the coend
composition isomorphism. Hence every defining relation
between BWW diagrams is a relation between these natural
transformations. Reflection descends through the full
cyclotomic ideal by Lemma~\ref{descent}, so these transformations are
defined in the quotient.

Reflection preserves the parameters since $r_{ij}=1$. It reverses
object shifts in the graded additive completion. Since
$\grHom_{\cC}(Y\shift d,X)\cong\grHom_{\cC}(Y,X)\shift{-d}$,
passage to left representables reverses the shift again. The resulting
module shift is the one in \eqref{eq:shift}.
\end{proof}

\section{The coideal action in standard coordinates}\label{sec:pure-coordinates}

We compute the action of the color functors on the standard
classes. The quasi-$K$-matrix intertwines this action with the
one on the restricted highest weight module. We then construct
a bar-invariant basis and prove in the next three sections that
its elements are the classes of the self-dual projective covers.

\subsection{The action on standard classes}

We use cyclotomic KLR categorification
\cite[Section~6, Theorem~6.2]{KK}, with $F_i$ represented by
induction without a grading shift. In these conventions we have
\[
 [\mathsf I_i]=F_i,\qquad
 [\mathsf R_i]|_\nu=q^{\nu_i+1}E_i,
 \qquad [P_{r(b)}(b)]\longleftrightarrow b.
\]
The exponent uses the \emph{source} weight of restriction.
In \cite[Section~6]{KK}, restriction from content
\(\beta+\alpha_i\) to \(\beta\) is normalized by
\(q^{1-\langle h_i,\Lambda-\beta\rangle}\). With source
weight \(\nu=\Lambda-\beta-\alpha_i\), this is
\(q^{-\nu_i-1}\), giving the displayed formula.
Here $b$ is the ordinary canonical basis vector of $V(\Lambda)$
indexed by the projective $H_{r(b)}$-module $P_{r(b)}(b)$.
For the last identification we use \cite[Theorem~5.14 and
Lemma~3.12]{BK-klra} in characteristic zero. To compare the grading
conventions at lowering content $\alpha$, use the pairing
$(\mu,\alpha_i)=h_i(\mu)$ for $\mu\in X$ and put
$d(\alpha)=(\Lambda,\alpha)-(\alpha,\alpha)/2$.
In the notation of that reference, $P_{r(b)}(b)$ corresponds
to $Y_b$, and $q^{-d(\alpha)}Y_b$ is an ordinary canonical vector.
Rescale its Grothendieck-group identification on this weight space
by $q^{-d(\alpha)}$. Since
$d(\alpha+\alpha_i)-d(\alpha)=\langle h_i,\Lambda-\alpha\rangle-1$,
this converts the shifted induction in \cite[(4.14)]{BK-klra}
to induction without a shift and gives the displayed operators.
Using the standard classes, define
\[
 \Theta:K_{\cA}\xrightarrow{\sim}V_{\cA}(\Lambda),
 \qquad\delta_b\longmapsto b.
\]
This is an isomorphism by Proposition~\ref{prop:Kgroups}.
Write $v_\Lambda$ for the highest-weight vector, normalized by
$\Theta([Ae_\varnothing])=v_\Lambda$. Under $\Theta$, the operator
induced by $\mathsf B_i$ is
\begin{equation}\label{eq:tilde}
 \widetilde B_i=F_i+q^{-s_i}E_{-i}K_i,\qquad
 s_i=\varsigma_i-e[\chi]_i.
\end{equation}
In particular
\[
\begin{array}{c|c}
 \text{case}&\text{nonzero or central parameters }s\\ \hline
 \delta=0&s_0=-1\\
 \delta=\frac12,\ \ell\ \text{even}&(s_{1/2},s_{-1/2})=(1,0)\\
 \delta=\frac12,\ \ell\ \text{odd}&(s_{1/2},s_{-1/2})=(0,1).
\end{array}
\]
Here \(F_i,E_i,K_i\) use the type-\(A\) weight convention
\(K_i|_{V_\nu}=q^{\nu_i}\). On $V(\Lambda)_\nu$ the restriction term in the
branching sequence contributes
\[
 q^{\bar\nu_i-\varsigma_i-1}q^{\nu_{-i}+1}E_{-i}
   =q^{\nu_i-\varsigma_i+e[\chi]_i}E_{-i}
   =q^{-s_i}E_{-i}K_i.
\]

We use the parameters of \cite[Definition~3.1]{BW21}.
On each finite symmetric interval the Satake datum has no black
nodes and $\theta=-\tau$. Bao--Wang's multiplicative parameters
are $\varsigma_i^{\rm BW}=q^{s_i}$ and their additive parameters
are $\kappa_i^{\rm BW}=0$. The latter are distinct from our
boundary class $\kappa$ in \eqref{D:eq:torsion}.
Conditions (3.3)--(3.7) of that reference reduce here to
\begin{equation}\label{eq:BW-parameters}
 s_i+s_{-i}=-a_{i,-i},\qquad
 q^{s_{-i}}=q^{-a_{i,-i}}\overline{q^{s_i}},\qquad
 s_i=s_{-i}\quad\text{if }a_{i,-i}=0.
\end{equation}
The parameter at the fixed vertex is $q^{-1}$, the pair of parameters
at the central edge is $(q,1)$ or $(1,q)$, and all other parameters
are $1$.
The zero additive parameters and the empty black-node set also
satisfy (3.4)--(3.5) and the standing assumption (3.11).

Let $\psi$ be the ordinary bar on $V(\Lambda)$. It fixes the ordinary
canonical basis and sends $q$ to $q^{-1}$. For the standard embedding
$B_i=F_i+q^{s_i}E_{-i}K_i^{-1}$ we have $\psi B_i\psi=\widetilde B_i$,
since the ordinary quantum-group bar fixes $E_i,F_i$ and inverts $K_i$.
The coideal bar fixes $B_i$, so these operators give the coideal action
on $K_{\cA}\otimes_{\cA}\Rat(q)$.
At ordinary weight $\nu$, the categorical weight is $\bar\nu=[\nu+e\chi]$
and the standard embedding uses $[\nu]$. The comparison translates weights by
$-e[\chi]$ and parameters from $\varsigma_i$ to
$s_i=\varsigma_i-e[\chi]_i$. This is the translation of modified
algebras in \cite[Lemma~3.2]{BWW}, with $\pi=-e[\chi]$.
Indeed
\[
 \varsigma_i-(\nu_i-\nu_{-i}+e[\chi]_i)
       =s_i-(\nu_i-\nu_{-i}).
\]
Thus the weight-dependent exponents agree. This translation
is nontrivial only for odd $\ell$ on the half-integral lattice.
In the integral case it leaves the torsion coordinate at the fixed
vertex unchanged.

The action preserves the integral form. To check this, fix a
source weight and a color $i$. Choose a finite symmetric interval
$J$ containing $i$ and the support of a lift of the source weight.
Use the weight and coweight lattices on
$K=J\cup\{\min J-1,\max J+1\}$, with simple roots indexed by $J$,
as in Section~\ref{M:sec:data}. All coordinates of the
roots in $J$ are retained. The parameters restrict compatibly and,
at the fixed vertex, the parity $t_0$ is unchanged.

On this finite datum use the two realizations of the divided
powers in \cite[(6.6)]{BWW}.
Proposition~\ref{prop:module-two-action} takes the divided-power
idempotents to summands of iterated strand functors on graded
projectives. The reflection of an idempotent reverses its
normalizing shift, and passage to left representables reverses
the shift again. Thus, after extending scalars to $\Rat(q)$, the
resulting operator is the divided-power polynomial of
\cite[Lemma~6.1, (6.9)]{BWW} in $\widetilde B_i$, with the indicated source
parity at the fixed vertex. The operator preserves $K_{\cA}$ since
the idempotent splits on graded projectives. The polynomial is unchanged on enlarging
$J$. The rational action above satisfies the defining relations,
and $K_{\cA}$ is free over $\cA$. Hence the integral divided-power
form acts on $K_{\cA}$.

For $\ell>1$, write $\phi^\sharp$ for the isomorphism of
\cite[Theorem~6.5]{GRS-tri} on $K_0(\mathcal F_{\rm un}(\Delta))_\C$
and $E_j^{\rm GRS}$ for the generalized $j$-eigenspace functor
there. For $\ell=1$, use the same notation for the isomorphism
and functor of \cite[Theorem~4.3 and Lemma~3.9]{RSBrauer},
with loop parameter $2u_1+1$ and the highest vector normalized
as above.

\begin{proposition}\label{prop:ungraded-interface}
On $K_{\cA}(1)_\C$ we have
\[
 \Theta_1=\phi^\sharp\circ\iota_\Delta\circ\mathrm{For}_1,\qquad
 \mathrm{For}_1\circ[\mathsf B_i]_{q=1}
 =[E^{\rm GRS}_{-i}]\circ\mathrm{For}_1 \quad(i\in I).
\]
\end{proposition}
\begin{proof}
We verify the functor identity first. Under the evaluation of
Theorem~\ref{G:thm:evaluation}, adjoining a strand of color $j$
to a morphism $f:M_\ii\to M_\jj$ gives
$e_{(\jj,j)}(1\otimes\mathrm{ev}(f))e_{(\ii,j)}$.
The left--right reflection of Lemma~\ref{lem:tilting-mirror}
applies equally to $\uu$ in place of $\uu'$. It moves the new
strand to the right and preserves its dot. In this convention
$z_{n+1}(j)=\sum_{|\kk|=n}e_{(\kk,j)}$ is the generalized
$j$-eigenspace projection for the last dot. The sum is over the
nonzero summands. By \eqref{eq:branching-precomposition},
\[
 E_n(\mathsf B_i M)^{\rm un}
 \cong\bigoplus_{|\kk|=n} e_{(\kk,-i)}M^{\rm un}
 =z_{n+1}(-i)E_{n+1}M^{\rm un}.
\]
For a Brauer morphism $f:n\to m$ the action on the right is
$z_{m+1}(-i)(f\otimes1)z_{n+1}(-i)$, so this identification is
natural. The sign comes from the adjoint strand in
\eqref{eq:branching-precomposition}. This gives $E_{-i}^{\rm GRS}$,
also at level one, where the loop parameter $\delta_0=2u_1+1$
gives the dot shift $(\delta_0-1)/2=u_1$
by \cite[Lemma~3.7]{RSBrauer}.

By \cite[Theorems~5.14 and~6.5]{GRS-tri} for $\ell>1$ and
\cite[Lemma~3.9(2) and Theorem~4.3]{RSBrauer} for $\ell=1$,
$E_{-i}^{\rm GRS}$ acts by $E_{-i}+F_i$. Thus both coordinate maps
in the first identity send the rank-zero projective class to $v_\Lambda$ and
intertwine strand extension with $F_i+E_{-i}$ at $q=1$.
They agree on all representables. Lemmas~\ref{lem:cyclic}
and~\ref{lem:representable-spanning} below, whose proofs use only the
graded coordinates, show that these classes span after extension
of scalars to $\C$.
\end{proof}

\begin{lemma}[Cyclicity]\label{lem:cyclic}
For each $r\ge0$, over $\Rat(q)$ one has
\[
 \sum_{\substack{0\le t\le r\\i_1,\ldots,i_t\in I}}
 \Rat(q)\,\widetilde B_{i_t}\cdots\widetilde B_{i_1}v_\Lambda
 =\bigoplus_{\substack{\alpha\in Q_+\\\rht(\alpha)\le r}}
 V(\Lambda)_{\Lambda-\alpha}.
\]
The same equality holds over $\Rat$ after specialization at $q=1$.
\end{lemma}
\begin{proof}
The height-\(r\) component of
\(\widetilde B_{i_r}\cdots\widetilde B_{i_1}v_\Lambda\) is
\(F_{i_r}\cdots F_{i_1}v_\Lambda\), since choosing any \(E\)-term
in \eqref{eq:tilde} lowers the resulting height by two.
The products of the $F_i$ applied to $v_\Lambda$ span each weight
space over $\Rat(q)$, so induction
on height gives the first assertion. The same induction applies
over \(\Rat\) at \(q=1\), where \(F_i^{(m)}=F_i^m/m!\).
\end{proof}

For $R\in\Nat$, set
\[
 \mathcal P_{\le R}(\uu)=\operatorname{add}\{Ae_\ii\shift d:|\ii|\le R,\ d\in\Z\},
 \qquad K_R=\bigoplus_{r(b)\le R}\cA p_b.
\]
Here $\operatorname{add}$ denotes closure under finite direct sums and direct
summands, and $K_R(1)_\Rat=\Rat\otimes_\Z(K_R/(q-1)K_R)$.

\begin{lemma}[Spanning by representable projectives]\label{lem:representable-spanning}
For each $R\in\Nat$,
\[
 \begin{aligned}
 K_R\otimes_{\cA}\Rat(q)&=\sum_{|\ii|\le R}\Rat(q)[Ae_\ii],\\
 K_R(1)_\Rat&=\sum_{|\ii|\le R}\Rat[Ae_\ii](1).
 \end{aligned}
\]
\end{lemma}
\begin{proof}
By the unitriangular expansion \eqref{eq:flag}, $\Theta(K_R)$ is the
$\cA$-span of the ordinary canonical vectors of lowering height at most $R$.
For $\ii=(i_1,\ldots,i_t)$, successive strand extension from
$Ae_\varnothing$ gives $\Theta([Ae_\ii])=
\widetilde B_{i_t}\cdots\widetilde B_{i_1}v_\Lambda$.
Apply Lemma~\ref{lem:cyclic} over $\Rat(q)$ and at $q=1$.
\end{proof}

\subsection{The bar and the Bao--Wang \texorpdfstring{$\imath$}{i}-canonical basis}

We compare the projective bar $\beta$ of \eqref{bar} with the ordinary
bar $\psi$ on $V(\Lambda)$.

\begin{lemma}[Triangularity of the bar on standard classes]
\label{lem:standard-bar}
For every label \(b\) there is a finite expansion
\begin{equation}\label{eq:standard-bar}
 \beta(\delta_b)=\delta_b+
       \sum_{r(a)<r(b)}h_{ba}(q)\delta_a,
 \qquad h_{ba}(q)\in\Z[q,q^{-1}].
\end{equation}
Thus \(\beta\) preserves the rank filtration and induces
the ordinary coefficient bar on each associated graded layer.
\end{lemma}
\begin{proof}
By \eqref{eq:flag},
\(p_b=\delta_b+\sum_{r(a)<r(b)}D_{ba}\delta_a\).
Theorem~\ref{thm:duality} gives \(\beta(p_b)=p_b\).
Consequently
\[
 \beta(\delta_b)=\delta_b+
 \sum_{r(a)<r(b)}D_{ba}\delta_a-
 \sum_{r(c)<r(b)}\overline{D_{bc}}\,\beta(\delta_c).
\]
Induction on \(r(b)\) proves \eqref{eq:standard-bar},
starting with rank zero. More explicitly, its coefficients obey
\[
 h_{ba}=D_{ba}-\overline{D_{ba}}
   -\sum_{r(a)<r(c)<r(b)}\overline{D_{bc}}\,h_{ca}.
\]
The sums are finite because each standard filtration is finite
and ranks strictly decrease. This also proves Laurent integrality and the
assertion about the associated graded layers.
\end{proof}

Here $\delta_b$ is the inverse image of $[\Delta_b]$ under
\eqref{eq:K-identification}, so $\beta(\delta_b)$ is defined even
when $\Delta_b$ is not projective.
We next construct the unique $\beta$-invariant vector
$c_b\in\delta_b+\sum_{r(a)<r(b)}q\Z[q]\delta_a$ for each $b$
and identify its image in $V_{\cA}(\Lambda)$.
The equality $p_b=c_b$ is proved in Section~\ref{sec:recognition}.

For $t\in\Z[q,q^{-1}]$, write $t_{>0}$ for its strictly positive-degree part.

\begin{lemma}[Triangular bar correction]\label{lem:bar-correction}
Fix $b\in\mathbf B$. Suppose $\beta(c_a)=c_a$ and
$c_a\in\delta_a+\sum_{r(d)<r(a)}q\Z[q]\delta_d$ for all $r(a)<r(b)$.
Write
\[
 \beta(\delta_b)-\delta_b=\sum_{r(a)<r(b)} h'_{ba}c_a .
\]
The unique $\beta$-invariant element in
$\delta_b+\sum_{r(a)<r(b)}q\Z[q]\delta_a$ is
\[
 c_b=\delta_b+\sum_{r(a)<r(b)}(h'_{ba})_{>0}\,c_a .
\]
\end{lemma}
\begin{proof}
The lower-rank change of basis has a row-finite inverse by descending
rank. Thus Lemma~\ref{lem:standard-bar} gives the finite expansion
displayed above. Since $\beta^2=1$, we have
$\overline{h'_{ba}}=-h'_{ba}$. Hence $u=(h'_{ba})_{>0}$ satisfies
$u-\bar u=h'_{ba}$, which gives $\beta(c_b)=c_b$.
By substitution, the coefficients of the lower-rank standard
classes in $c_b$ lie in $q\Z[q]$. If two such vectors differ,
each coefficient of maximal rank in their difference belongs
to $q\Z[q]$ and is bar invariant by
Lemma~\ref{lem:standard-bar}. Since $q\Z[q]\cap q^{-1}\Z[q^{-1}]=0$,
the difference vanishes.
\end{proof}

\smallskip
\noindent\emph{The quasi-$K$-matrix on the infinite chain.}
For each finite symmetric interval $J$ let $\Upsilon_s^J$ be the
positive quasi-$K$-matrix of \cite[Theorem~3.8 and Proposition~6.5]{BW21}
for the embedding $B_i=F_i+q^{s_i}E_{-i}K_i^{-1}$, $i\in J$.
If $J\subseteq J'$ are two such intervals, then
\[
 \Upsilon_s^J=\sum_{\operatorname{supp}\mu\subseteq J}
                    \Upsilon^{J'}_{s,\mu}.
\]
Indeed, for $i\in J$ both terms of $B_i$ and of $\widetilde B_i$
have root degree zero outside $J$. Taking the part of the
intertwining identity for $J'$ of degree zero outside $J$ therefore
gives the required identity for the sum on the right. Each retained
degree satisfies $\tau\mu=\mu$ by \cite[Theorem~3.8]{BW21}.
For a toral generator indexed by $y$ with $\tau y=-y$, we have
$\langle y,\mu\rangle=\langle\tau y,\tau\mu\rangle
=-\langle y,\mu\rangle=0$. Thus the toral identities hold as well.
The constant term is $1$, so uniqueness proves the equality.

Define $\Upsilon_{s,\mu}\in U^+_\mu$ using any such $J$ containing
the support of $\mu$. On a vector of lowering content $\alpha$
only terms with $0\le\mu\le\alpha$ can act nontrivially.
Consequently $\Upsilon_s=\sum_{\mu\in Q_+}\Upsilon_{s,\mu}$ acts
locally finitely, and the finite-interval identities give
\[
 B_i\Upsilon_s=\Upsilon_s\widetilde B_i,\qquad
 \Upsilon_s\overline{\Upsilon_s}=1.
\]
The semilinear operator \(\psi\Upsilon_s\) fixes \(v_\Lambda\)
and commutes with every \(\widetilde B_i\).
By Lemma~\ref{lem:cyclic} it equals
\(\Theta\beta\Theta^{-1}\). Write $\beta_{\rm BW}=\Upsilon_s\psi$ and
let $b^\imath_{\rm BW}$ be the Bao--Wang vector with leading ordinary
canonical term $b$ and off-diagonal coefficients in $q^{-1}\Z[q^{-1}]$.

\begin{proposition}\label{prop:canonical-candidates}
There is a unique $\cA$-basis $\{c_b:b\in\mathbf B\}$ of $K_{\cA}$
with finite expansions
\begin{equation}\label{eq:candidate}
 c_b=\delta_b+
       \sum_{r(a)<r(b)}C_{ba}(q)\delta_a,\qquad
 C_{ba}(q)\in q\Z[q],\qquad \beta(c_b)=c_b.
\end{equation}
For each $b$, $\Theta(c_b)=\psi(b^{\imath}_{\rm BW})$. If $C_{ba}\ne0$,
then $\alpha_b-\alpha_a\in C\setminus\{0\}$ for the monoid $C$ of
Lemma~\ref{lem:content-support}.
\end{proposition}
\begin{proof}
Starting at rank zero, apply Lemma~\ref{lem:bar-correction} successively
to construct the unique $c_b$ satisfying \eqref{eq:candidate}.
All expansions are finite, and descending rank gives a row-finite
inverse, so the $c_b$ form an $\cA$-basis. By
Lemma~\ref{lem:content-support}, the nonzero $D_{ba}$ have
$\alpha_b-\alpha_a\in C$. The recursion for
\eqref{eq:standard-bar}, triangular inversion and the correction in
Lemma~\ref{lem:bar-correction} only add such content differences.
Thus $C_{ba}\ne0$ implies $\alpha_b-\alpha_a\in C\setminus\{0\}$,
with even $\alpha_0$-coefficient when $0\in I$.

We now compare $c_b$ with the basis in \cite[Theorem~6.12]{BW21}. For any fixed $b$, choose a finite symmetric
interval $J$ containing the support of $\Lambda$ and $\alpha_b$.
Let $U_J$ denote the quantum group on $J$.
The based $U_J$-submodule $U_Jv_\Lambda$ is a finite-dimensional
highest-weight module. The quasi-$K$-matrix preserves its
$\cA$-lattice by \cite[Corollary~6.7]{BW21}, and its weights are
bounded above. The parameters satisfy \eqref{eq:BW-parameters},
so \cite[Theorem~6.12]{BW21} applies on this module.
The construction of $\Upsilon_s$ above identifies its action on
$U_Jv_\Lambda$ with that of $\Upsilon_s^J$.

The two bars satisfy
\[
 \Theta\beta\Theta^{-1}
       =\psi\Upsilon_s=\psi\beta_{\rm BW}\psi.
\]
Since the ordinary bar fixes $b$, the vector
$\psi(b^{\imath}_{\rm BW})$ is fixed by
$\Theta\beta\Theta^{-1}$ and has off-diagonal coefficients in
$q\Z[q]$. Its other terms have smaller lowering height.
Triangular uniqueness therefore gives
$\Theta(c_b)=\psi(b^{\imath}_{\rm BW})$.
Enlarging $J$ preserves this equality by the same component
restriction and uniqueness. This proves the assertion for both
spectral lattices and every level. The tensor convention used
for tilting characters is checked separately in
Subsection~\ref{sec:fock-conventions}.
\end{proof}

The comparison with the standard embedding is the $\cA$-linear map
\begin{equation}\label{eq:integral-BW-map}
 \Gamma=\Upsilon_s\Theta:
 K_{\cA}\xrightarrow{\sim}V_{\cA}(\Lambda).
\end{equation}
To prove that $\Gamma$ is an $\cA$-module isomorphism,
work on the finite highest-weight submodule used in the preceding
proof. Both $\Upsilon_s$ and its inverse
$\overline{\Upsilon_s}=\psi\Upsilon_s\psi$ preserve its
$\cA$-lattice, by \cite[Corollary~6.7]{BW21} and stability under
$\psi$. These maps agree on overlapping finite intervals and thus
give inverse maps over $\cA$ on $V_{\cA}(\Lambda)$. The intertwining
identity and $\Upsilon_s\psi\Upsilon_s=\psi$ give
\[
 \Gamma\mathsf B_i=B_i\Gamma,\qquad
 \Gamma\beta=\beta_{\rm BW}\Gamma,\qquad
 \Gamma(c_b)=b^{\imath}_{\rm BW}.
\]
Each nonzero component of $\Upsilon_s$ has $\tau$-invariant
root degree $\mu$. Each pair of distinct vertices contributes
a multiple of $\alpha_i+\alpha_{-i}$, whose class in $X^\imath$
is zero. At the fixed vertex,
$\alpha_0=(1+\tau)(\Lambda_0-\Lambda_1)$ has zero class as well.
Thus $\Upsilon_s$ preserves the full folded weight, including
$t_0$ when $0\in I$. With the translation after
\eqref{eq:BW-parameters}, $\Gamma$ intertwines the weight
idempotents as well as the generators $B_i$.
At $q=1$, $\psi$ acts as the identity on the specialized ordinary
canonical basis, and $\beta_{\rm BW}$ acts as the identity on the
specialized Bao--Wang basis. Both are bases of the same specialized lattice. From $\beta_{\rm BW}=\Upsilon_s\psi$ we obtain
$\Upsilon_s(1)=1$ on this lattice. Hence $\Gamma_1=\Theta_1$ is
the comparison of Proposition~\ref{prop:ungraded-interface}.
It remains to prove $p_b=c_b$ for the projective covers fixed in
Section~\ref{sec:setup}.

\section{Changes of level and comparison up to rank \texorpdfstring{$R$}{R}}
\label{sec:remote}

We use the adjunction sequences for the rank layers to compare the
graded categories up to a fixed rank. Adding a sufficiently large
charge changes the category even at rank one. We restrict to the
full subcategory on the original residue sequences. When the parity
of the level changes, we also reflect the colors. These comparisons
allow us to use a type-$D$ realization at even level and deduce
the result at odd level.
\subsection{Projectives of bounded rank}

For $R\in\Nat$, the indecomposables of $\mathcal P_{\le R}(\uu)$,
up to degree-zero isomorphism, are
\[
 \{P_b\shift d:r(b)\le R,\ d\in\Z\}.
\]
Indeed, $r(b)$ is the least length at which $P_b$ occurs, up to shift,
as a summand of a representable. Lemma~\ref{lem:covers} gives such a
summand at length $r(b)$, and any occurrence in $Ae_\ii$ implies
$e_\ii L_b\ne0$, hence $r(b)\le|\ii|$. By graded Yoneda, a functor on the full diagram subcategory
induces a functor on these projectives by passing to opposites and
then extending to shifts, finite sums and direct summands.

For a finite interval $J\subset I$, let $U_J$ be its quantum group and put
\[
 V_J=U_Jv_\Lambda,\qquad V_{J,\cA}=V_J\cap V_{\cA}(\Lambda).
\]

\begin{lemma}[Localization at finite height]\label{lem:finite-height}
Suppose $J$ contains all colors within distance $R$ of $\{i:m_i\ne0\}$.
Then $V_J$ is the simple based $U_J$-module of highest weight $\Lambda|_J$, and
\[
 V(\Lambda)_{\Lambda-\alpha}\subset V_J
 \quad(\alpha\in Q_+,\ \rht(\alpha)\le R),\qquad
 \Theta(K_R)\subset V_{J,\cA}.
\]
If $J=-J$, the bar $\psi\Upsilon_s$ restricts to the coideal bar
on $V_J$ in the convention of Proposition~\ref{prop:canonical-candidates}.
Its $q\Z[q]$-triangular $\imath$-canonical basis is a subset of
the corresponding basis of $V(\Lambda)$.
\end{lemma}
\begin{proof}
Suppose $F_{i_t}\cdots F_{i_1}v_\Lambda\ne0$. At its first occurrence,
each index $i$ either has $m_i\ne0$ or is adjacent to an earlier index.
Otherwise $E_i$ commutes with all preceding factors and annihilates
the vector obtained so far, whose $i$-weight is zero. By rank-one
integrability $F_i$ also annihilates it. Thus each $i_s$ lies within
distance $t-1$ of $\{i:m_i\ne0\}$. Such products span the weight spaces
of lowering height $t$, which proves the inclusion for $t\le R$.

Integrability and finite-type highest-weight theory give
$U_Jv_\Lambda\cong V_J(\Lambda|_J)$. For content supported in $J$,
the cyclotomic KLR presentation and duality agree with those for the
Cartan datum restricted to $J$. KLR categorification therefore identifies
the ordinary canonical basis of $U_Jv_\Lambda$ with the canonical
vectors in $V(\Lambda)$ of lowering content supported in $J$.
The assertion about $K_R$ follows from \eqref{eq:flag}.

On a vector of lowering content $\alpha$, a positive
quasi-$K$ component of degree $\mu$ vanishes unless
$\alpha-\mu\in Q_+$. If $\alpha$ is supported in the symmetric
interval $J$, only components supported there can act nontrivially.
By the construction of $\Upsilon_s$ preceding
Proposition~\ref{prop:canonical-candidates}, these are precisely
the components of the quasi-$K$-matrix for $J$.
Hence the bars agree, and triangular uniqueness gives the
assertion about the $\imath$-canonical bases.
\end{proof}

\subsection{Normalization characters}

For \(\widehat\lambda=\sum_jv_j\Lambda_j\), the characters of
Section~\ref{M:sec:data} are
\[
 f_i(\widehat\lambda)=
 \begin{cases}
 \displaystyle\sum_{j\le i-2,\ j-i\in2\Z}v_j&i\ge0,\\
 \displaystyle\sum_{j\ge i,\ j-i\in2\Z}v_j&i<0,
 \end{cases}\qquad c_i(\widehat\lambda)=(-1)^{f_i(\widehat\lambda)}.
\]
The character
\[
 \gamma_i([\widehat\lambda])
 =(-1)^{h_{-i}(\widehat\lambda)}
       c_i(\widehat\lambda)/c_{-i}(\widehat\lambda)
\]
is independent of the lift and satisfies
\(\gamma_i(\lambda)\gamma_{-i}(\lambda)=(-1)^{\lambda_i}\).
For $0\in I$ one has $\gamma_0(\lambda)=(-1)^{t_0(\lambda)}$.
Write \(z_i(\lambda)=\zeta_i\gamma_i(\lambda)\), where
\[
 \zeta_i=1\ (i>0),\quad \zeta_0=-\tfrac12,
 \quad\zeta_{-1/2}=2,\quad
 \zeta_i=-1\ (i<0,\ i\ne-\tfrac12).
\]
The characters \(\gamma_i\) and the scalars \(\zeta_i\) are
independent of the multicharge. The boundary value \(z_i(\kappa)\)
depends on the multicharge through \(\kappa\).

\begin{lemma}[Translation and reflection]\label{lem:sym}
Fix the characters $c_i$ and the polynomials $Q_{ij}$ above.
\begin{enumerate}[(a)]
\item The reflection of \cite[(3.50)]{BWW} acts by
\[
 \lambda\mapsto-\lambda,\quad B_i\mapsto B_{-i},\quad x_i\mapsto-x_{-i},
 \qquad
 \varsigma'_i=\varsigma_{-i},\quad
 \zeta'_i=(-1)^{\varsigma_{-i}+1}\zeta_{-i}.
\]
\item Let $(\varsigma',\zeta')$ and $(\varsigma^\dagger,\zeta^\dagger)$
be any two admissible parameter sets for these $Q_{ij}$ and $c_i$.
Suppose $\pi\in X^\imath$ satisfies
\[
 \pi_i=\varsigma_i^\dagger-\varsigma_i'\quad(i\in I),
 \qquad
 \zeta'_0=\zeta^\dagger_0(-1)^{t_0(\pi)}\quad(0\in I).
\]
Translation from $(\varsigma',\zeta')$ to $(\varsigma^\dagger,\zeta^\dagger)$
sends $\lambda$ to $\lambda+\pi$, fixes the strand labels, dots and crossings,
and rescales the corresponding cups and caps by $k_i\in\C^\times$ with
\[
 \zeta_i'=k_i^2\zeta_i^\dagger\gamma_i(\pi),
 \qquad k_i k_{-i}=1.
\]
\end{enumerate}
Both maps preserve the grading and carry the ideal generated by the
coefficients $n_{a,s}$ ($s>0$) in \eqref{eq:boundary-series} to the
corresponding ideal at the image of the boundary weight.
\end{lemma}
\begin{proof}
Part (a) is \cite[(3.50)]{BWW}. Each crossing acquires
a factor \(-1\) since \(r_{ij}=1\).
For (b), let \(i\ne-i\). Condition (3.19) of \cite{BWW}
for the two parameter choices gives
\[
 \frac{\zeta'_i\zeta'_{-i}}{\zeta_i^\dagger\zeta_{-i}^\dagger}
 =(-1)^{\varsigma_i'-\varsigma_i^\dagger}
 =(-1)^{\pi_i}=\gamma_i(\pi)\gamma_{-i}(\pi).
\]
Choose \(k_i\) with \(k_i^2=\zeta_i'/(\zeta_i^\dagger\gamma_i(\pi))\)
for one vertex in the pair and set \(k_{-i}=k_i^{-1}\).
At the fixed vertex, the hypothesis on $\zeta'_0$ permits $k_0=1$.
These choices satisfy \cite[Lemma~3.7]{BWW}.

Under (b), both an actual bubble and its fake correction are
multiplied by \(k_i^2\), while
\(z_i'(\lambda)=k_i^2z_i^\dagger(\lambda+\pi)\).
The normalized series is unchanged. At the fixed vertex, the
correction term \(-1/(2w)\) is preserved since \(k_0^2=1\). Under (a) the
series is reflected in color, evaluated at \(-w\), and
multiplied by the sign in BWW (3.50). Its leading coefficient
remains one. Thus the coefficients below the leading power generate the
corresponding augmentation ideal. First-dot powers acquire the scalar
\((-1)^{m_i}\) and the reflected color. This proves descent
for the displayed boundary generators.
\end{proof}

For a residue sequence $\ii$ and $1\le r\le |\ii|$, put
$\lambda=\nu^{(r)}(\ii)$ as in Subsection~\ref{gtb:sec:iterated-adjunction}.
The normalized bubble series on $e_\ii$ in this region is
\begin{equation}\label{eq:prefix-bubble}
 N_{a,r}(w)=w^{\varsigma_a-\kappa_a}
 \prod_{p<r}(w-x_p)^{a_{a,i_p}}(w+x_p)^{-a_{-a,i_p}}.
\end{equation}
Expand negative powers at infinity. The leading exponent is
$b_{a,r}=\varsigma_a-\lambda_a$.

\subsection{Comparison of cyclotomic quotients up to rank $R$}

Fix $R\in\Nat$, put $J=\{i\in I:|i|\le\max_j|u_j|+2R+2\}$, and choose
$v,w\in I$ greater than $\max J+2R+2$. For a multicharge $\uu'$ and
$\rho:J\to J$, let $\cC_{\le R}(\uu)$ and $\cC_{\le R}^{\rho}(\uu')$
be the full subcategories of $\cC(\uu)$ and $\cC(\uu')$ on the objects
$M_\ii$ and $M_{\rho(\ii)}$, respectively, where $\ii\in S_n(\uu)$,
$0\le n\le R$, and $\rho$ acts entrywise. Use primes for the data
associated to $\uu'$.

\begin{proposition}[Comparisons after adding distant charges]\label{prop:remote}
In each of the following cases there is a graded equivalence
\[
 \cC_{\le R}(\uu)\xrightarrow{\ \sim\ }\cC_{\le R}^{\rho}(\uu'),
 \qquad M_\ii\longmapsto M_{\rho(\ii)}.
\]
\begin{enumerate}[(a)]
\item $\uu'=(\uu,\underbrace{v,\ldots,v}_{2s})$ with $s\in\Nat$,
and $\rho(i)=i$.
\item $\uu'=(-\uu,w)$ and $\rho(i)=-i$. Each dot maps to the negative
of the corresponding dot.
\end{enumerate}
On projectives these equivalences induce a fully faithful graded functor
\[
 \Phi_R:\mathcal P_{\le R}(\uu)\longrightarrow\mathcal P_{\le R}(\uu'),
 \qquad Ae_\ii\longmapsto A'e'_{\rho(\ii)} .
\]
Its essential image is
\[
 \operatorname{add}\{A'e'_{\rho(\ii)}\shift d:
                  |\ii|\le R,\ e_\ii\ne0\text{ in }A,\ d\in\Z\}.
\]
For $R\ge1$ and $i\in J$,
$\Phi_R\mathsf B_i\cong\mathsf B'_{\rho(i)}\Phi_R$
on $\mathcal P_{\le R-1}(\uu)$.
\end{proposition}

For either choice of $(\uu',\rho)$ in Proposition~\ref{prop:remote} and $0\le n\le 2R$, put
\[
 A_n=E_nAE_n,\qquad A'_n=E'_nA'E'_n,\qquad
 p_n=\sum_{\ii\in S_n(\uu)}e'_{\rho(\ii)}.
\]
All colors reachable from $\uu$ in $2R$ steps lie in the interior of $J$.

\begin{lemma}[Boundary weights and supported sequences]\label{lem:remote-boundary}
Before taking the cyclotomic quotients, the BWW presentations restricted to colors in $J$
for the two parameter sets are related by a graded isomorphism $S$.
It sends $i$ to $\rho(i)$ and $\kappa$ to $\kappa'$.
On region weights it acts by
\[
 \lambda\longmapsto
 \begin{cases}
   \lambda+2s[\Lambda_v]&\text{in \textup{(a)}},\\
   -\lambda+\pi,\quad \pi=[\Lambda_w+\chi]&\text{in \textup{(b)}}.
 \end{cases}
\]
The cyclotomic first-dot exponents satisfy $m_i=m^\prime_{\rho(i)}$ for $i\in J$. For
$n\le2R$ we have $S_n(\uu')\cap J^n=\rho(S_n(\uu))$.
\end{lemma}

\begin{proof}
Use $J$ as the set of simple vertices and take the weight and
coweight lattices on a larger finite symmetric interval containing
$J+\{-1,0,1\}$, the added charges and their negatives. This retains
the boundary weights and every coordinate of $\alpha_i$ for $i\in J$.
The translation conditions on the diagram parameters are needed
only at the simple vertices in $J$.
In \textup{(a)}, the translation $2s[\Lambda_v]$ has zero coordinates on
$J$ and zero torsion coordinate when $0\in I$. Each sign character
$\gamma_i$ takes the value one on this translation.
Lemma~\ref{lem:sym}(b) thus applies with $k_i=1$ on $J$.

In \textup{(b)}, compose the reflection of Lemma~\ref{lem:sym}(a) with
translation by $\pi$. For $i\in J$ we have
$\pi_i=\varsigma_i-\varsigma_{-i}$, and
\[
 -[\Lambda+e\chi]+[\Lambda_w+\chi]
       =[\tau\Lambda+\Lambda_w+(1-e)\chi]
\]
is the boundary for $(-\uu,w)$. If $0\in I$, then $\chi=0$, $w\ne0$,
$t_0(\pi)=0$ and $\zeta'_0=\zeta^\dagger_0=-\tfrac12$.
Thus Lemma~\ref{lem:sym}(b) applies on $J$ with its cup and cap scalars
$k_i$, by the calculation on generators in \cite[Lemma~3.7]{BWW}.
All added charges lie outside $J$, so the first-dot exponents agree after
applying $\rho$ in both cases.

A tableau for $\uu'$ with residue sequence in $J^n$ has empty added
components, since the first box in such a component would have residue
outside $J$. Delete these components in \textup{(a)}. In \textup{(b)},
also transpose each remaining partition at every step. The addition
residue $u+c-r$ becomes $-u+r-c$, and removal residues also change sign.
These bijections give the support identity by
Corollary~\ref{C:cor:morphisms}.
\end{proof}

We next compare the quotient for a finite symmetric interval of
colors with the full quotient. The interval need not contain the
charges, and the lengths of the two sequences are arbitrary.

\begin{lemma}[Restriction to an interval]\label{lem:interval-restriction}
Let $J=-J\subset I$ be a nonempty finite interval. Use simple
vertices $J$ and the weight and coweight lattices on a finite
symmetric interval $K$ containing $J+\{-1,0,1\}$ and all charges.
Let $\mathcal D_J(\uu)$ be the category of sequence objects in the
principal quotient of Definition~\ref{C:def:quotient} for this datum,
using the same boundary weight $\kappa$ and imposing the first-dot
and bubble relations for colors in $J$. Evaluation of diagrams
defines a fully faithful graded functor
\[
  \mathcal D_J(\uu)\longrightarrow\cC(\uu),\qquad
  M_\ii\longmapsto M_\ii .
\]
Its image is the full subcategory on sequences in $J$.
\end{lemma}

\begin{proof}
The inclusion of the weight lattices is split by the
$\tau$-equivariant coordinate projection, so it induces an
inclusion of the folded weight lattices. The roots and all
diagram parameters for colors in $J$ agree under this inclusion.
The generators of the boundary ideal therefore map to zero in
the full quotient.

Forget the grading and allow finite direct sums. Put
$X_r^J=\bigoplus_{\kk\in J^r}M_\kk$ in $\mathcal D_J(\uu)$.
For a sequence $\ii$ in $J$, let $V_r^J(\ii)$ be the space of
maps $M_\ii\to X_r^J$ modulo maps factoring through sums of objects
of ranks less than $r$. Define $V_r(\ii)$ similarly using $X_r$ in
$\cC(\uu)$, so $V_r(\ii)=V_{r,|\ii|}e_\ii$.

Both spaces are left $H_r$-modules. Indeed, for $V_r^J(\ii)$ use
Lemma~\ref{G:lem:hecke} on $J$ and send idempotents of sequences
involving a color outside $J$ to zero. This amounts to projecting
$H_r$ onto the direct sum of its content summands supported in $J$.
Evaluation followed by the inclusion of the evaluated $X_r^J$ into
$X_r$ induces a map
\[
  \theta_{r,\ii}:V_r^J(\ii)\longrightarrow V_r(\ii).
\]
It is $H_r$-linear by \eqref{S:eq:gauge}, since the KLR generators
preserve content and the same diagrams represent them on $J$.

For $r\ge1$ let $e_{r,a}\in H_r$ be the sum of the residue
idempotents ending in $a$. It commutes with the image of $H_{r-1}$.
Let $p_r^J$ be the central idempotent of $H_r$ for the contents
supported in $J$. For $a\in J$ we have
\[
 e_{r,a}\iota_{r-1}(p_{r-1}^J)=p_r^J e_{r,a},
\]
since the last residue already lies in $J$. Thus only
$p_r^J H_re_{r,a}$ contributes to the tensor product below.
For $a\in J$, the argument of Proposition~\ref{G:prop:right}
gives an exact sequence
\[
 H_r e_{r,a}\otimes_{H_{r-1}}V_{r-1}^J(\ii)
 \xrightarrow{\alpha_a}V_r^J(\ii,a)
 \xrightarrow{\beta_a}e_{r+1,-a}V_{r+1}^J(\ii)
 \longrightarrow0 ,
\]
with first term zero for $r=0$. The maps are
\[
 \alpha_a(h\otimes[f])=[\widetilde h\,B_a(f)],\qquad
 \beta_a([u])=[B_{-a}(u)\eta_{a,M_\ii}],
\]
where $\eta_a$ is the unit for $B_a\dashv B_{-a}$ and
$\widetilde h:B_a X_{r-1}^J\to X_r^J$ represents the image
of $p_r^Jh$ in the rank quotient.
Adjoining a strand raises the intermediate rank of a factorization
by one, so the maps descend. Compatibility in
Lemma~\ref{G:lem:hecke} gives balancing and linearity.
Adjunction gives surjectivity of $\beta_a$ and naturality of the
unit gives $\beta_a\alpha_a=0$.

If $\beta_a([u])=0$, the image of $u$ under adjunction factors
through a direct sum of objects of ranks $s<r+1$. By parity,
$s\le r-1$. Apply the inverse
adjunction before taking the rank quotient. Terms with $s<r-1$
vanish there. For $s=r-1$ the resulting terms have the form
$g B_a(f)$ with $f:M_\ii\to X_{r-1}^J$ and
$g:B_aX_{r-1}^J\to X_r^J$. By Lemma~\ref{G:lem:hecke} the class
of $g$ lifts to $H_re_{r,a}$, proving exactness.

The same sequence for $V_r(\ii,a)$ is short exact. Indeed,
decompose the first row of \eqref{G:eq:short} according to the
source sequence $(\ii,a)$. In $\alpha$ the component $B_a(f)$
selects $e_{r,a}$ on the right of $H_r$. In $\beta$ the component
$\eta_a$ selects $e_{r+1,-a}$ on the left of $V_{r+1}(\ii)$.
The maps $\theta$ commute with these rows since evaluation
preserves the diagrams defining both arrows.

Induct on $|\ii|$ simultaneously for all $r$. For $\ii=\varnothing$
both spaces vanish when $r>0$. At $r=0$ the identity spans the
source by \cite[Lemma~5.9]{BWW} and the boundary augmentation.
It spans the target and is nonzero there by
Theorem~\ref{G:thm:evaluation}. In the induction step the
comparisons of the two outer terms are isomorphisms. Injectivity
of the first arrow in the full row then forces injectivity of
$\alpha_a$. The two short exact rows give the middle isomorphism.

Taking $r=0$ proves the assertion for maps to $M_\varnothing$.
For an arbitrary target, apply the adjunction of
Lemma~\ref{C:lem:strand-adjunction} once for each of its strands to reduce
to this case. The new colors belong to $J$, and evaluation commutes
with each adjunction. The resulting
bijections on morphism spaces are graded since evaluation has
degree zero.
\end{proof}

\begin{proof}[Proof of Proposition~\ref{prop:remote}]
Use the same enlarged weight and coweight lattices for both
multicharges. By Lemmas~\ref{lem:sym} and~\ref{lem:remote-boundary},
$S$ identifies the two boundary ideals on $J$. Indeed, it carries
the bubble augmentation ideal to its counterpart, and the first-dot
exponents agree under $\rho$. Hence $S$ induces a graded isomorphism
$\mathcal D_J(\uu)\to\mathcal D_J(\uu')$ sending $M_\ii$ to
$M_{\rho(\ii)}$. By Lemma~\ref{lem:interval-restriction} on both
sides this gives an equivalence of the full subcategories on
sequences in $J$, compatible with adjoining a strand of color
$i\in J$ and of color $\rho(i)$, respectively.

Restricting to the sequences of length at most $R$ gives the
claimed equivalence by Lemma~\ref{lem:remote-boundary}. On
endomorphisms of the sums of the retained objects we obtain
graded isomorphisms
\[
 \phi_n:A_n\xrightarrow{\sim}p_nA'_np_n\qquad(0\le n\le 2R).
\]
Passing to opposites and extending to shifts, finite sums and
direct summands gives $\Phi_R$ with the stated image. Compatibility
with adjoining a strand on sequences of length at most $R-1$
gives the asserted intertwining on projectives.
\end{proof}

The reflection in Proposition~\ref{prop:remote}(b) cannot in general
be omitted. For example, take $R=2$, $i=\tfrac12$ and
$\uu=(i,i,i,-i)$. By Corollary~\ref{C:cor:adjunction},
\[
 \dim_q\Hom^\bullet_{\cC}(M_\varnothing,M_{(i,-i)})
 =q^{h(i,\kappa)}(1+q^2+q^4).
\]
Indeed, $h(-i,\kappa-[\alpha_i])=-h(i,\kappa)$ and
$\End^\bullet(M_{(i)})\cong\C[x]/(x^3)$ with $\deg x=2$.
Here $h(i,\kappa)=0$. Appending a sufficiently large charge $w$ to $\uu$
changes $h(i,\kappa)$ to $-1$ by \eqref{D:eq:torsion}.
For $(-\uu,w)$ the corresponding color is $-i$, and
$h(-i,\kappa')=0$ as required.

\begin{corollary}[Duality and projective labels]\label{rem:remote-pure}
The KLR isomorphisms on contents supported in $J$ carry the ordinary
canonical label $b$ to its color relabeling $\rho(b)$. With $\#'$ denoting
projective duality in the target, there are degree-zero isomorphisms
\[
 \begin{aligned}
 \Phi_R(P^\#)&\cong\Phi_R(P)^{\#'} &&(P\in\mathcal P_{\le R}(\uu)),\\
 \Phi_R(P_b\shift d)&\cong P'_{\rho(b)}\shift d &&(r(b)\le R,\ d\in\Z).
 \end{aligned}
\]
The map $b\mapsto\rho(b)$ is a rank-preserving bijection from the labels
of rank at most $R$ to the target labels $c$ with $r(c)\le R$ and
$\operatorname{supp}(\alpha'_c)\subseteq J$.
\end{corollary}

\begin{proof}
The diagram maps commute with horizontal reflection $\sigma$ since
$r_{ij}=1$. Each dot or crossing acquires the same scalar in either
order, as do a cup and its reflected cap. This gives the first isomorphism.

In \textup{(a)} the KLR presentations on contents supported in $J$
are identical. In \textup{(b)}, for such a content $\alpha$, the added
charge $w$ does not occur in $\tau\alpha$, so
\[
 R^{\tau\Lambda+\Lambda_w}(\tau\alpha)=R^{\tau\Lambda}(\tau\alpha).
\]
The isomorphism to this algebra from $R^\Lambda(\alpha)$ sends
\[
 e_{(i_1,\ldots,i_r)}\mapsto e_{(-i_1,\ldots,-i_r)},\qquad
 y_k\mapsto-y_k,\qquad\widehat\psi_k\mapsto-\widehat\psi_k.
\]
Indeed $Q_{-i,-j}(-x,-y)=Q_{ij}(x,y)$. The two signs cancel in the
dot--crossing relations, and the cubic sign is the sign of the divided
difference in the braid relation. Each cyclotomic relation changes
by a nonzero scalar. The same formulas give the inverse.
These isomorphisms commute with the KLR anti-involution and with
appending a strand. They therefore preserve self-dual simples and
their degree-zero projective covers, identifying the ordinary canonical
labels under $\rho$. In \textup{(b)}, the map induced by $\phi_r$ on the
KLR quotient has, by \eqref{gauge}, the additional crossing factor
$\eta(a,b)/\eta(-a,-b)$. It is $-1$ exactly when $a=-b\ne0$.
By Lemma~\ref{inner-gauge} the two maps differ by conjugation
by $g'_r$, which has degree zero and preserves the labels.

Let $r=r(b)\le R$. Choose a degree-zero primitive idempotent
$p\in e_\ii A_r e_\ii$ with $|\ii|=r$ and $Ap\shift t\cong P_b$
by Lemma~\ref{lem:covers}. By \eqref{eq:leading-standard},
$H_r\bar p\shift t\cong P_r(b)$ in the Hecke quotient.
The equivalence preserves the lengths of sequences. Thus $\phi_r$
sends every map factoring through objects of rank less than $r$
to a map with the same property and induces a map on the Hecke
quotients. By \eqref{gauge} this is the KLR isomorphism above, up
to the indicated inner automorphism.
Let $\bar p_r$ denote the image of $p_r$ in $H'_r$. By
Lemma~\ref{lem:remote-boundary}, the sequences occurring in $p_r$
are precisely the supported target sequences in $J^r$. Hence
\[
 \bar p_r=\sum_{\substack{\rht(\alpha)=r\\
                  \operatorname{supp}(\alpha)\subseteq J}}1'_\alpha ,
 \qquad 1'_\alpha=\sum_{\operatorname{cont}(\jj)=\alpha}e'_\jj
                  \quad\text{in }H'_r .
\]
Each $1'_\alpha$ is the identity of the summand $H'_\alpha$, so
$\bar p_r$ is central. In particular, for $z=\overline{\phi_r(p)}$
we have $H'_rz=(\bar p_rH'_r\bar p_r)z$.
For $Q=\Phi_R(P_b)\cong A'\phi_r(p)\shift t$ we obtain
\[
 E'_r(Q/F'_{<r}Q)\cong H'_r\overline{\phi_r(p)}\shift t
                        \cong P'_r(\rho(b)).
\]
Full faithfulness gives $Q\cong P'_c\shift k$ for some $r(c)\le r$.
If $r(c)<r$, then $F'_{<r}Q=Q$ by Lemma~\ref{lem:covers},
contrary to the displayed isomorphism. Thus $r(c)=r$ and its head
gives $c=\rho(b)$. Self-duality and Theorem~\ref{thm:duality} give
$k=0$. The functor commutes with shifts, and the KLR isomorphisms
cover every content supported in $J$, giving the asserted image.
\end{proof}

The following comparison applies to any second multicharge $\uu'$,
color map $\rho$, and shift-preserving graded additive functor
$\Phi_R:\mathcal P_{\le R}(\uu)\to A'\text{-}\proj$ with
$\Phi_R(Ae_\ii)\cong A'e'_{\rho(\ii)}$ in degree zero for each supported
$\ii$ of length at most $R$. Let $j:L\to V_{\cA}(\Lambda')$ be
$\cA$-linear with $\Theta(K_R)\subseteq L\subseteq V_{\cA}(\Lambda)$.
Suppose $j_1(v_\Lambda(1))=v_{\Lambda'}(1)$ and
$j_1\widetilde B_i(1)=\widetilde B'_{\rho(i)}(1)j_1$ on the vector
obtained from each proper prefix of $\ii$, where $i$ is the next color.
Then the induced map on specialized projective classes satisfies
\begin{equation}\label{eq:comparison-on-representables}
 \Theta'_1(\Phi_R)_{*,1}=j_1\Theta_1\qquad\text{on }K_R(1)_\Rat.
\end{equation}
Both sides send $[Ae_{(i_1,\ldots,i_t)}](1)$ to
$\widetilde B'_{\rho(i_t)}(1)\cdots\widetilde B'_{\rho(i_1)}(1)v_{\Lambda'}(1)$.
Lemma~\ref{lem:representable-spanning} gives the equality.

\section{Parabolic tilting modules of type \texorpdfstring{$D$}{D} and based embeddings}
\label{sec:even-model}
\label{sec:fock}

We append $\ell$ copies of a sufficiently large charge and choose a
parabolic subalgebra for which the intervals of Harish--Chandra
coordinates are nested. The nesting gives simplicity of the initial
parabolic Verma module. The common lower endpoint of the intervals
allows us to identify a based submodule of the tensor product of
exterior powers. We keep the bound $R$ of Section~\ref{sec:remote}
throughout this section.
\subsection{An ungraded type-$D$ realization at even level}

Assume $\ell$ is even. Fix $R$ and order the charges so that
$u_1\le\cdots\le u_\ell$ for the type-$D$ construction.
This ordering leaves the cyclotomic quotient and $\Lambda$ unchanged.
We retain the original order in the cell data of
Theorem~\ref{thm:main-cells}. Choose $v\in I$ as in
Proposition~\ref{prop:remote}, large enough that
\[
 q_j=u_j+v\in\Z_{>0},\qquad q_j\geq\max\{2R,2\},\qquad
 d=\sum_jq_j,\qquad Q_0=0,\quad Q_j=\sum_{a=1}^j q_a.
\]
Let $\mathfrak g=\mathfrak{so}_{2d}$, let $V$ be its natural
$2d$-dimensional module, and let $\mathfrak p$ be the standard
parabolic with Levi subalgebra
$\mathfrak{gl}_{q_1}\oplus\cdots\oplus\mathfrak{gl}_{q_\ell}$.
Its positive Levi roots are $\varepsilon_a-\varepsilon_b$ with
$Q_{j-1}<a<b\le Q_j$ for some $j$.
Let $\lambda$ be the weight with coordinate
\[
 c_j=u_j+Q_{j-1}-d+\tfrac12
\]
on block $j$. It defines a one-dimensional Levi module.
Let $M=M^{\mathfrak p}(\lambda)$ be the induced parabolic Verma
module. The Harish--Chandra coordinates in block $j$ form the set
\begin{equation}\label{eq:intervals}
 I_j=[L,u_j-\tfrac12]\cap(\delta-\tfrac12+\Z),
 \qquad L=-v+\tfrac12.
\end{equation}
Indeed, the type-$D$ convention $\rho_a=d-a$ gives, for
$Q_{j-1}<a\le Q_j$,
\[
 (\lambda+\rho)_a
   =u_j+Q_{j-1}-a+\tfrac12.
\]
The largest and smallest coordinates in the block are $u_j-\tfrac12$
and $L$, respectively. Increase $v$ if necessary so that
$L\le-\max_j(u_j-\tfrac12)$.

\begin{lemma}\label{lem:j}
The module \(M\) is simple and tilting, for both values of
\(\delta\).
\end{lemma}
\begin{proof}
By Jantzen's criterion \cite[Proposition~3.2 and Theorem~3.3]{XZ}, it
suffices to show that $s_\beta(\lambda+\rho)$ is Levi-singular for all
positive non-Levi roots $\beta$ with
$\langle\lambda+\rho,\beta^\vee\rangle\in\Z_{>0}$.
For a difference root between blocks \(j<k\), let its
coordinates be \(x\in I_j,y\in I_k\), with \(x>y\).
Since \(I_j\subseteq I_k\), swapping the coordinates
duplicates \(x\) in block \(k\).

For a sum root with \(x+y>0\), we may assume that \(x>0\).
Then \(-y<x\), and taking \(v\) large ensures \(L\leq-y\).
Thus \(-y\) already occurs in the block containing \(x\).
Unless \(y=0\) lies in that same block, this earlier occurrence
is unaffected by the reflection, so the reflected block has a
repeated coordinate.
In the remaining case, \(-x\) already occurs in that block
and is distinct from \(x,0\). The reflected pair is
\(0,-x\), so \(-x\) is duplicated.
This last case is necessary when the coordinates are integers.

Each Levi-alternating character in Jantzen's sum vanishes.
Thus \(M\) is simple. The usual contravariant duality fixes
this simple highest-weight module, so the standard module
is also costandard, hence tilting.
\end{proof}

Put
\[
 \uu'=(u_1,\ldots,u_\ell,\underbrace{v,\ldots,v}_{\ell\text{ copies}}).
\]
Write $\mathcal{AB}_{\rm present}$ for the uncolored affine Brauer
category of \cite[Definitions~2.1 and~2.5]{GRS} and
$\mathcal{AB}_{\rm RS}^{\rm rev}$ for Rui--Song's affine Brauer category
with the order of tensor factors reversed. Denote the affine dot
of $\mathcal{AB}_{\rm present}$ by $x_{\rm aff}$.

\begin{lemma}[Reflection and the cyclotomic ideal]\label{lem:tilting-mirror}
Left--right reflection induces a monoidal isomorphism
\[
 \mathsf m:\mathcal{AB}_{\rm present}\xrightarrow{\sim}\mathcal{AB}_{\rm RS}^{\rm rev}.
\]
It sends $x_{\rm aff}$ to the Rui--Song dot $X$ and carries the
left tensor ideal of \cite[Definition~8.2]{GRS} to the right
tensor ideal of \cite[Definition~1.7]{RS-cyc}, both with parameters $\uu'$.
\end{lemma}
\begin{proof}
On dots, crossings, cups and caps the map sends each generator to the
identically named generator, with
\[
 \mathsf m(fg)=\mathsf m(f)\mathsf m(g),\qquad
 \mathsf m(f\otimes g)=\mathsf m(g)\otimes_{\rm RS}\mathsf m(f).
\]
In ordinary tensor notation the present relation
\((x_{\rm aff}\otimes1)s-s(1\otimes x_{\rm aff})=1-e\) is sent to
\((1\otimes X)S-S(X\otimes1)=1-e\).
This follows by conjugating Rui--Song's
\((X\otimes1)S-S(1\otimes X)=e-1\) by \(S\) and
negating, using \(S^2=1\) and \(Se=eS=e\).
Reflection exchanges the triangle identities and the paired dot-slide
relations, and preserves the braid, symmetry and cup--cap relations.
Reflection twice is the identity. It carries the boundary dot polynomial
to the same polynomial and the bubble with $r$ dots on its right leg
to $\Delta_r=A(X\otimes1)^rU$ in \cite[(1.24)]{RS-cyc}. The corresponding
bubble relation is $\Delta_r-\omega'_r$, with $\omega'_r$ given by
\eqref{eq:admissible-boundary} for $\uu'$. In particular,
$\omega'_0=2\sum_j(u_j+v)=2d=\dim V$. This proves the assertion about
the cyclotomic ideals.
\end{proof}

Write $(M\otimes V^{\otimes r})_\ii$ for the joint generalized
eigenspace of the affine dots $X_1,\ldots,X_r$ with eigenvalues
$\ii=(i_1,\ldots,i_r)$.

\begin{lemma}[Evaluation on joint eigenspaces]\label{lem:tilting-evaluation}
The Rui--Song action induces a fully faithful functor
\begin{equation}\label{eq:F}
 F_R^{\rm diag}:\cC_{\le R}(\uu)^{\rm un}\longrightarrow\mathcal O^{\mathfrak p},
 \qquad M_\ii\longmapsto (M\otimes V^{\otimes r})_\ii
 \quad(\ii\in S_r(\uu),\ r\le R).
\end{equation}
On this summand $x_ke_\ii$ acts as $X_k-i_k$.
\end{lemma}
\begin{proof}
Here the Levi is a product of general linear Lie algebras
($i=1$ in \cite[Theorem~5.4]{RS-cyc}). The ambient Lie algebra is
$\mathfrak{so}_{2d}$, the inducing parabolic Verma module is
tilting by Lemma~\ref{lem:j}, and $2r\le\min_j q_j$ for $r\le R$.
Thus the theorem applies at every rank used below.
The two cyclotomic parameters associated to
block \(j\) in \cite[(4.9)]{RS-cyc} are
\[
 c_j-Q_{j-1}+d-\tfrac12=u_j,\qquad
 -c_j+Q_j-d+\tfrac12=q_j-u_j=v.
\]
Thus the action has cyclotomic parameters $\uu'$. By
Lemma~\ref{lem:tilting-mirror}, left--right reflection identifies
the uncolored dots. If we number the strands from the cyclotomic
boundary, reflection sends the $k$th affine dot to the $k$th
Rui--Song dot. It therefore preserves the order of the eigenvalues
in the joint spectral projector for $(i_1,\ldots,i_r)$.
Ungraded evaluation at $\uu'$ identifies $M_\ii$ with its joint
spectral summand by Theorem~\ref{G:thm:evaluation}.
Since $\ell$ is even, composition with the equivalence of
Proposition~\ref{prop:remote}(a) gives \eqref{eq:F}. On this summand
the homogeneous dot $x_ke_\ii$ acts as the nilpotent part $X_k-i_k$.

Let $\pi_\ii$ be the joint spectral projector onto
$(M\otimes V^{\otimes |\ii|})_\ii$. For $i\in J$ and
$f:M_\ii\to M_\jj$ with $|\ii|,|\jj|<R$, strand extension gives
\[
 F_R^{\rm diag}(T_i f)
  =\pi_{(\jj,i)}\bigl(F_R^{\rm diag}(f)\otimes 1_V\bigr)\pi_{(\ii,i)}
\]
by \cite[(4.11)]{RS-cyc} and Theorem~\ref{G:thm:evaluation}. Here we extend
maps between spectral summands by zero on the complementary
summands. We take the summand to be zero if the sequence does
not occur in an up--down tableau.

To prove full faithfulness, let $m,n\le R$ be the source and target
ranks. Suppose first that $m+n=2r$. For $m>0$, the adjunctions of
\cite[Lemma~5.2]{RS-cyc} identify the comparison on uncolored morphisms
at $(m,n)$ with that at $(0,2r)$. For $m=0$ we are already
at $(0,2r)$. If $r>0$, apply the same lemma at $(r,r)$.
The comparison at $(r,r)$ is an isomorphism by
\cite[Theorem~5.4]{RS-cyc}, since $r\le R$. For $r=0$ both endomorphism
spaces are spanned by the identity. The comparison intertwines
left and right multiplication by the joint spectral idempotents,
which are polynomials in the commuting dots. Restricting to their
images gives the isomorphism for each pair of spectral summands.
For odd \(m+n\), the two tensor powers lie in different
cosets of the type-$D$ root lattice.
Indeed every weight of $M$ differs from $\lambda$ by an
integer vector with even coordinate sum, while tensoring with
$V$ reverses that parity. The two tensor powers consequently
have disjoint weight sets, so their Hom space is zero.
There are no Brauer morphisms in odd total rank either. This proves
full faithfulness.
\end{proof}

Let $\mathcal P_{\le R}(\uu)^{\rm un}$ be the full subcategory of
$A_{\rm un}\text{-}\operatorname{proj}$ generated by the $A_{\rm un}e_\ii$,
$|\ii|\le R$, under finite sums and direct summands.
For a graded projective $P$, write $P^{\rm un}$ for its underlying
ungraded module.

In $\mathcal O^{\mathfrak p}$ put
\[
 \mathcal T_R=\operatorname{add}
   \{(M\otimes V^{\otimes r})_\ii:0\le r\le R,\ \ii\in S_r(\uu)\}.
\]
For $N\in\mathcal T_R$, write $(N\otimes V)_i$ for the generalized
$i$-eigenspace of the affine dot on the added tensor factor.

\begin{proposition}\label{prop:tilting-functor}
There is an equivalence
\[
 F_R:\mathcal P_{\le R}(\uu)^{\rm un}\xrightarrow{\ \sim\ }\mathcal T_R,
 \qquad A_{\rm un}e_\ii\longmapsto(M\otimes V^{\otimes r})_\ii .
\]
Its image consists of tilting modules, and $F_R(A_{\rm un}e_\varnothing)=M$.
For $R\ge1$, $i\in J$ and $P\in\mathcal P_{\le R-1}(\uu)$, there is a
natural isomorphism
\[
 F_R((\mathsf B_iP)^{\rm un})\cong(F_R(P^{\rm un})\otimes V)_i .
\]
\end{proposition}
\begin{proof}
By Lemma~\ref{lem:tilting-evaluation}, $F_R^{\rm diag}(M_\varnothing)=M$
and appending $i$ gives translation onto the generalized $i$-eigenspace
of the next dot when $r+1\le R$. Tensoring with $V$ preserves standard
and costandard flags, and taking a generalized eigenspace is an exact
direct-summand functor. Since $M$ is tilting by Lemma~\ref{lem:j},
every object of $\mathcal T_R$ is tilting.

For objects $X,Y$ of $\cC_{\le R}(\uu)$, Yoneda gives
\[
 \Hom_{A_{\rm un}}(A_{\rm un}e_X,A_{\rm un}e_Y)
 \cong e_XA_{\rm un}e_Y=\Hom_{\cC^{\rm un}}(Y,X).
\]
A map represented by $a:Y\to X$ is sent to
$F_R^{\rm diag}(\sigma(a)):F_R^{\rm diag}(X)\to F_R^{\rm diag}(Y)$.
Since $\sigma$ reverses composition, this defines a covariant
fully faithful functor on the representables. Extending to finite
sums and direct summands gives the equivalence $F_R$ onto
$\mathcal T_R$. Since $\sigma$ commutes with strand extension by
Lemma~\ref{descent}, the translation isomorphism on representables is
natural and extends to their direct summands. In particular, $F_R$
preserves indecomposability.
By Proposition~\ref{prop:forget}, each graded indecomposable projective
remains indecomposable on forgetting the grading.
\end{proof}

\begin{remark}[The image of $F_R$]
\label{rem:categorification-uniqueness}
By full faithfulness, the idempotents on a finite sum of the
eigenspaces lift uniquely to endomorphisms in
$\mathcal P_{\le R}(\uu)^{\rm un}$. The indecomposable objects of
$\mathcal T_R$ are therefore the $F_R(P_b^{\rm un})$, one for each
$b$ with $r(b)\le R$. All shifts of $P_b$ have this same image after
forgetting the grading.
\end{remark}

The three index lattices in this construction are
\[
\begin{array}{c|c|c}
 \text{Brauer colors and charges}&\text{Harish--Chandra coordinates}
     &\text{quantum-group indices}\\ \hline
 \Z&\Z+\tfrac12&\Z\\
 \Z+\tfrac12&\Z&\Z+\tfrac12.
\end{array}
\]
A Harish--Chandra coordinate can vanish only for half-integral
charges, as in the case $y=0$ of Lemma~\ref{lem:j}. For integral
charges we retain the torsion coordinate $t_0$.

\subsection{Tilting characters and the Fock model}

Apply the tilting-character formula \cite[Theorem~4.15(1)]{Bao} to
$\mathfrak{so}_{2d}$ with Bao's sequence $(0,\ldots,0)$ of length
$d$. Since $\ell\ge2$ and $q_j\ge2$, we have $d\ge4$ and the first
two entries are zero, as required. By the convention following
Bao's (4.3), the theorem includes both $X_{\rm ev}(d|0)$ and
$X_{\rm odd}(d|0)$, and thus both lattices in the table. We use
his basis $T_f$ with off-diagonal coefficients in $q\Z[q]$.
Put $D_\delta=\delta-\tfrac12+\Z$. Let $\mathbb V$ be the natural
type-$A$ quantum group module with basis $\{v_x:x\in D_\delta\}$.
For finite $S\subset D_\delta$, let $v_S$ denote the corresponding
monomial in $\bigwedge^{|S|}\mathbb V$. Let
$\mathcal O^{\mathfrak p}_\delta$ be the sum of the blocks in
which the Harish--Chandra coordinates lie in $D_\delta$.
Signed permutations preserve $D_\delta^d$, and adding a weight
$\pm\varepsilon_a$ of $V$ preserves it as well.
By \eqref{eq:intervals}, $M$ and all summands in the image of
$F_R$ belong to $\mathcal O^{\mathfrak p}_\delta$. For the parabolic
form of the character formula, see \cite[Remark~4.16]{Bao}.

Use Bao's untwisted conventions for the following two formulas.
Let $W_L=S_{q_1}\times\cdots\times S_{q_\ell}$ act on highest weights by
$w\cdot\eta=w(\eta+\rho)-\rho$. Write $w_L$ for its longest element
and $\operatorname{len}$ for Coxeter length. Set $\varpi(a)=d+1-a$.
In Bao's coordinates $f_\eta(a)=-(\eta+\rho,\varepsilon_{\varpi(a)})$
(see Subsection~\ref{sec:fock-conventions}), the Levi blocks have sizes
$q_\ell,\ldots,q_1$. For $w\in W_L$ put $\iota(w)=\varpi w\varpi^{-1}$.
On tuples we write $(g\cdot w)(a)=g(\iota(w)(a))$, so that
$f_{w\cdot\eta}=f_\eta\cdot w^{-1}$. In the tensor space $H_w$ denotes
the Hecke element indexed by $\iota(w)$.

\begin{lemma}[Coefficients in the exterior powers]\label{lem:tilting-wedge-coefficients}
Let $t^{\rm full}_{g,f}$ and $t^{\mathfrak p}_{g,f}$ be the coefficients
of the monomial indexed by $g$ in the $\imath$-canonical vector indexed
by $f$ in the full tensor space and in the product of exterior powers,
respectively. For $f,g\in D_\delta^d$ strictly dominant in each Levi block,
\begin{equation}\label{eq:parabolic-canonical}
 t^{\mathfrak p}_{g,f}(q)
 =\sum_{w\in W_L}(-q)^{\operatorname{len}(ww_L)}
             t^{\mathrm{full}}_{g\cdot w,f\cdot w_L}(q).
\end{equation}
\end{lemma}
\begin{proof}
With Hecke generators satisfying $(H_t-q^{-1})(H_t+q)=0$, put
\[
 a_L=\sum_{w\in W_L}
       (-q)^{\operatorname{len}(w)-\operatorname{len}(w_L)}H_w .
\]
This is the product of the commuting block antisymmetrizers of
\cite[Section~8.3]{BWtypeB}. Thus $\overline{a_L}=a_L$ and
$H_ta_L=-q a_L$ for each Levi simple reflection $t$. The right
Hecke action commutes with the coideal action. The compatibility
of the bars gives $\psi^\imath(Mh)=\psi^\imath(M)\overline h$
for the type-$A$ Hecke elements used here. Indeed, the ordinary
tensor bar has this property and the quasi-$K$-matrix commutes
with the Hecke action.

We check that the bar on the image of right multiplication by
$a_L$ is the tensor bar on the product of exterior powers.
Within a single block the ordinary bar fixes each tensor with
strictly increasing entries. Indeed, in separating off the last
entry, a nonconstant term of the quasi-$R$-matrix would have to
increase this entry and decrease an earlier entry across the
same color, which is impossible. Since the block
antisymmetrizer is bar invariant, its images of these tensors
are fixed. These are the exterior monomials. The block
embeddings therefore preserve the ordinary bars. By naturality
of the quasi-$R$-matrix they also preserve the ordinary tensor
bar on the product of the blocks. The same embeddings intertwine
the action of the quasi-$K$-matrix, giving the assertion for
the coideal bar.

For $g$ strictly dominant in each block, the entries of
$g\cdot w_L$ are increasing within each block. Put
$M_g^{\mathfrak p}=M_{g\cdot w_L}a_L$. Along a reduced expression
for $w_Lw$ each step interchanges two increasing entries, so that
\[
 M_{g\cdot w}a_L=M_{g\cdot w_L}H_{w_Lw}a_L
    =(-q)^{\operatorname{len}(ww_L)}M_g^{\mathfrak p}.
\]
Here $\operatorname{len}(w_Lw)=\operatorname{len}(ww_L)$.
If an entry is repeated in a block, first sort the block in
weakly increasing order. A simple reflection at two equal entries
acts on the sorted monomial by $q^{-1}$, so $a_L$ annihilates this
monomial. The same holds for any rearrangement by the preceding calculation
with a minimal sorting permutation.

Work on a finite symmetric interval containing all entries of
$f$ and $g$ among its natural-module positions. Let
$\mathcal L_{\rm full}$ and $\mathcal L_{\mathfrak p}$ be the
$\Z[q]$-spans of the full and exterior monomials on this interval,
respectively. The calculation gives
$\mathcal L_{\rm full}a_L=\mathcal L_{\mathfrak p}$, with
$M_{g\cdot w}a_L\in q\mathcal L_{\mathfrak p}$ for $w\ne w_L$.
For instance, in a block of size two the antisymmetrizer is
$H_t-q^{-1}$ and the two nonzero coefficients in the exterior
monomial basis are $1$ and $-q$. Thus
$T^{\rm full}_{f\cdot w_L}a_L$ is bar invariant and congruent to
$M_f^{\mathfrak p}$ modulo $q\mathcal L_{\mathfrak p}$.
The finite-interval uniqueness and the agreement with the
completed tensor space proved in Subsection~\ref{sec:fock-conventions}
below identify this vector with $T_f^{\mathfrak p}$. Taking its $M_g^{\mathfrak p}$-coefficient
gives \eqref{eq:parabolic-canonical}, as in the one-block
calculation of \cite[Proposition~10.2]{BWtypeB}.
\end{proof}

\begin{lemma}[Parabolic tilting multiplicities]\label{lem:tilting-levi-sum}
Put $c_{\mu,\eta}=(T(\eta):M(\mu))$ and
$d_{\nu,\lambda}=(T^{\mathfrak p}(\lambda):M^{\mathfrak p}(\nu))$.
For Levi-dominant highest weights $\nu,\lambda$ in
$\mathcal O^{\mathfrak p}_\delta$, including those in singular blocks,
\begin{equation}\label{eq:parabolic-tilting}
 d_{\nu,\lambda}
 =\sum_{w\in W_L}(-1)^{\operatorname{len}(ww_L)}
                c_{w\cdot\nu,w_L\cdot\lambda}.
\end{equation}
\end{lemma}
\begin{proof}
Let $\rho_L$ be half the sum of positive Levi roots and put
\[
 \mathsf d(\eta)=-\eta-2\rho,\qquad
 \mathsf d_L(\eta)=-w_L(\eta+\rho)-\rho
          =-w_L\eta-2\rho+2\rho_L .
\]
Algebraic tilting reciprocity \cite[Theorem~6.4, (6.5)]{BrTilting} gives
\[
 c_{\mu,\eta}=[M(\mathsf d\mu):L(\mathsf d\eta)],\qquad
 d_{\nu,\lambda}=[M^{\mathfrak p}(\mathsf d_L\nu):L(\mathsf d_L\lambda)].
\]
For the second identity, grade $\mathfrak{so}_{2d}$ by assigning degree
zero to the Levi simple roots and degree one to the remaining simple
roots. This grading is induced by a Cartan element, and its degree-zero
part is the Levi. In \cite[Section~2]{BrTilting} we take the weight
group to be the full dual of the Cartan subalgebra. The admissible
Levi modules are then the locally finite weight modules. Each is a
direct sum of finite-dimensional simple modules, since the Levi
algebra is reductive and its center acts diagonally.
Finitely generated objects of $\mathcal O^{\mathfrak p}$ have finite
length, and each block has enough projectives. Write $\mathfrak d_k$ for the
degree-$k$ part of $\mathfrak{so}_{2d}$. The Chevalley generators
have degrees $0,\pm1$. On the Levi $\mathfrak d_0$, the character
$\gamma(H)=\operatorname{tr}_{\oplus_{k>0}\mathfrak d_k}(\operatorname{ad}H)$
restricts on the Cartan to $2\rho-2\rho_L$. To check
\cite[(5.2)]{BrTilting}, set $A=\operatorname{ad}X$ and
$B=\operatorname{ad}Y$ for $X\in\mathfrak d_1$ and
$Y\in\mathfrak d_{-1}$. Since
$\operatorname{tr}_{\mathfrak d_k}(AB)
=\operatorname{tr}_{\mathfrak d_{k-1}}(BA)$, summing over $k>0$
gives $\gamma([X,Y])=\operatorname{tr}_{\mathfrak d_0}(BA)$.
This equals $\operatorname{tr}_{\mathfrak d_0}(AB)$ because the
adjoint action of $[X,Y]$ on the reductive Levi has trace zero.
Levi duality sends the highest weight $\eta$ to $-w_L\eta$.
The twist by $-\gamma$ thus gives $\mathsf d_L$.
Standard and costandard modules have the same composition
multiplicities under the usual contravariant duality.

Applying exact parabolic induction to the Levi BGG resolution gives
\[
 [M^{\mathfrak p}(\xi)]
 =\sum_{w\in W_L}(-1)^{\operatorname{len}(w)}[M(w\cdot\xi)].
\]
Since $\mathsf d(w\cdot \mathsf d_L\nu)=ww_L\cdot\nu$ and
$\mathsf d(\mathsf d_L\lambda)=w_L\cdot\lambda$, substitution gives \eqref{eq:parabolic-tilting}, the
product-Levi form of \cite[Proposition~11.6]{BWtypeB}. The resolution
requires only Levi dominance, and tilting reciprocity applies in singular
blocks as well.
\end{proof}

For each Levi-dominant highest weight $\xi$ in $\mathcal O^{\mathfrak p}_\delta$, put
\[
 S_j(\xi)=\{(\xi+\rho,\varepsilon_a):Q_{j-1}<a\le Q_j\},\qquad
 m_\xi=\bigotimes_{j=1}^{\ell}v_{S_j(\xi)} .
\]
Write $m_\xi^\imath$ for the $\imath$-canonical vector indexed by $m_\xi$ in
the conventions of Subsection~\ref{sec:fock-conventions}. The Fock character
$\operatorname{ch}_{\rm Fock}$ is additive on parabolic Verma flags and sends $[M^{\mathfrak p}(\xi)]$ to
$m_\xi(1)$.

\begin{lemma}[Parabolic tilting characters]\label{lem:parabolic-characters}
For every such $\xi$, including those with singular ambient central character,
\[
 \operatorname{ch}_{\rm Fock}[T^{\mathfrak p}(\xi)]=m_\xi^\imath(1).
\]
\end{lemma}
\begin{proof}
Bao's tilting-character formula
\cite[Theorem~4.15(1)]{Bao} identifies the full-category multiplicities
$c_{\mu,\eta}$ with $t^{\rm full}_{f_\mu,f_\eta}(1)$.
Take $g=f_\nu$ and $f=f_\lambda$ in \eqref{eq:parabolic-canonical}.
Since $w_L=w_L^{-1}$ and
$\operatorname{len}(w^{-1}w_L)=\operatorname{len}(ww_L)$,
reindexing by $w\mapsto w^{-1}$ at $q=1$ gives
$t^{\mathfrak p}_{f_\nu,f_\lambda}(1)=d_{\nu,\lambda}$
by \eqref{eq:parabolic-tilting}. In the tensor conventions of
Subsection~\ref{sec:fock-conventions}, this is the coefficient of
$m_\nu(1)$ in $m_\lambda^\imath(1)$, as required.
\end{proof}

Bao identifies translation on full tensor space with the specialized
coideal action \cite[Proposition~4.14]{Bao}. To compare the colors
of our affine dot with this action, we put the character map in the
conventions of \eqref{eq:tilde}.

\subsection{Tensor conventions}
\label{sec:fock-conventions}

We compare the bar on Bao's tensor space with the bar used in
Proposition~\ref{prop:canonical-candidates}. We first work on a
finite symmetric interval of colors. All the comparisons below
are made before specializing $q$ to $1$.

\smallskip\noindent\emph{The ordinary tensor bar.}
We use the coproduct of \cite[(1.2)]{Bao},
\[
 \begin{aligned}
 \Delta(E_i)&=1\otimes E_i+E_i\otimes K_i^{-1},\\
 \Delta(F_i)&=F_i\otimes1+K_i\otimes F_i,\\
 \Delta(K_i)&=K_i\otimes K_i.
 \end{aligned}
\]
Write $\psi$ for the ordinary bar, both on the quantum group and
on a based module. For two based modules the tensor bar is
$\mathcal R(\psi\otimes\psi)$, where $\mathcal R$ is the
quasi-$R$-matrix for this coproduct. Its component of degree zero
is $1$ and its other components belong to
$U^+_\mu\otimes U^-_{-\mu}$ for $\mu\in Q_+\setminus\{0\}$.
On the two-dimensional rank-one module, where
$Kv_+=qv_+$ and $Fv_+=v_-$, we have
\begin{equation}\label{app:tensor-example}
 F(v_+\otimes v_+)=v_-\otimes v_++qv_+\otimes v_-.
\end{equation}
Put $x=v_-\otimes v_+$ and $y=v_+\otimes v_-$.
The support of $\mathcal R$ gives $\psi(y)=y$.
Since the vector in \eqref{app:tensor-example} is fixed by $\psi$,
we obtain $\psi(x)=x+(q-q^{-1})y$. Both $x+qy$ and $x-q^{-1}y$
are bar invariant. The condition that the correction lie in
$q\Z[q]y$ selects $x+qy$. At $q=1$ the two vectors still differ.

\smallskip\noindent\emph{Reversing tensor factors.}
Let $\varphi=\omega\tau$ be the $\Rat(q)$-linear isomorphism from
Bao's copy of the quantum group to ours, given by
\[
 E_i^{\rm Bao}\longmapsto F_{-i},\qquad
 F_i^{\rm Bao}\longmapsto E_{-i},\qquad
 K_i^{\rm Bao}\longmapsto K_{-i}^{-1}.
\]
It commutes with the ordinary bar on the quantum group. If $P$
interchanges two factors, the coproduct formulas give
\[
 \Delta(\varphi(u))=P(\varphi\otimes\varphi)\Delta(u).
\]
For example, $1\otimes E_i^{\rm Bao}+E_i^{\rm Bao}\otimes
(K_i^{\rm Bao})^{-1}$ goes to $F_{-i}\otimes1+K_{-i}\otimes F_{-i}$.
The map $P(\varphi\otimes\varphi)$ preserves the
$U^+\otimes U^-$ support of the quasi-$R$-matrix. Applying it to
\[
 \Delta(u)\mathcal R
    =\mathcal R(\psi\otimes\psi)\Delta(\psi(u))
\]
gives the same identity for $\varphi(u)$ and the transported
matrix. Its constant term is $1$, so uniqueness identifies the
two quasi-$R$-matrices.
It follows by iteration that reversing the order of the twisted
factors intertwines the ordinary tensor bars.

On an exterior factor use the map $v_S^{\rm Bao}\mapsto v_{-S}$,
where $-S=\{-x:x\in S\}$. Indeed, the move from $i+\tfrac12$ to
$i-\tfrac12$ becomes the move from $-i-\tfrac12$ to $-i+\tfrac12$.
Both have coefficient one when the new position is vacant, and
both are zero otherwise. The reverse moves and the Cartan
eigenvalues agree as well. Each map preserves the bar on the
factor. The resulting map on tensor products is
\[
 v_{S_\ell}^{\rm Bao}\otimes\cdots\otimes v_{S_1}^{\rm Bao}
   \longmapsto v_{-S_1}\otimes\cdots\otimes v_{-S_\ell}.
\]
It carries the monomial $\Z[q]$-lattice and its residues modulo
$q$ to the corresponding lattice and residues. Hence it also
identifies the ordinary tensor canonical bases
\cite[Lemma~2.1]{BaoPos}. There is no scalar from permuting
entries within an exterior factor.

\smallskip\noindent\emph{The coideal bar.}
In Bao's convention the generators for $j>0$ are
$e_j=E_j+F_{-j}K_j^{-1}$ and
$f_j=K_{-j}^{-1}F_j+E_{-j}$, with
$t=E_0+qF_0K_0^{-1}$ when $0\in I$
\cite[Propositions~2.3 and~2.8]{Bao}.
Their images are
\[
 \begin{aligned}
 \varphi(e_j)&=F_{-j}+E_jK_{-j}=\widetilde B_{-j},\\
 \varphi(f_j)&=F_j+K_jE_{-j}
              =F_j+q^{a_{j,-j}}E_{-j}K_j=\widetilde B_j,\\
 \varphi(t)&=F_0+qE_0K_0=\widetilde B_0 .
 \end{aligned}
\]
These are precisely the even-level parameters in \eqref{eq:tilde}.
In particular, $a_{1/2,-1/2}=-1$ gives the coefficient $q^{-1}$.

This also explains the parameters in \cite[Definition~3.7]{BaoPos}.
At the central edge, the generator indexed by
$-\tfrac12$ is
\[
 E_{-1/2}+q^{-1}F_{1/2}K_{-1/2}^{-1}
     =E_{-1/2}+K_{-1/2}^{-1}F_{1/2}=f_{1/2}.
\]
For the other choice of central parameters in \eqref{eq:tilde},
one interchanges $i$ and $-i$ by the diagram automorphism.

Let $\mathcal K$ be the image under $\varphi$ of the negative
quasi-$K$-matrix of \cite[Proposition~2.11]{Bao}. Its constant
term is $1$, and every other nonzero component lies in $U^+_\mu$
with $\mu\in Q_+\setminus\{0\}$ and $\tau\mu=\mu$.
The intertwining identity for Bao's generators and its ordinary
bar conjugate give
\[
 \widetilde B_i\mathcal K=\mathcal K B_i,\qquad
 B_i\overline{\mathcal K}=\overline{\mathcal K}\,\widetilde B_i .
\]
The toral relations hold since the degrees are $\tau$-invariant.
By uniqueness in \cite[Theorem~3.8]{BW21}, $\overline{\mathcal K}=\Upsilon_s$
on this finite datum. Thus the transported coideal bar is
\[
 \beta_{\rm tens}=\mathcal K\psi=\overline{\Upsilon_s}\,\psi
           =\psi\Upsilon_s=\psi\beta_{\rm BW}\psi ,
 \qquad \beta_{\rm BW}=\Upsilon_s\psi .
\]
Both $\varphi$ and reversal of the tensor factors fix $q$.
The semilinear map $\psi$ in the last equality interchanges $q$
and $q^{-1}$. Since $\psi$ fixes the ordinary
canonical basis, the coefficient of $a$ in $\psi(b^\imath_{\rm BW})$
is $t_{ba}(q^{-1})$. This is the transition coefficient in Bao's
convention.

\smallskip\noindent\emph{Weights and colors.}
For the Borel convention, send the standard coordinate
\(\varepsilon_a\) to \(-\varepsilon_{d+1-a}\) in Bao's
notation. This sends $\rho=(d-1,d-2,\ldots,0)$ to
$(0,-1,\ldots,1-d)$, so Bao's shifted coordinates
\cite[(4.8)--(4.9)]{Bao} are our Harish--Chandra coordinates in
reverse order and with opposite sign. Negating the natural
module labels under \(\omega\tau\), then reversing tensor
factors, gives in the present notation
\[
 T=\bigotimes_{j=1}^{\ell}\bigwedge^{q_j}\mathbb V,\qquad
 \mathbf v=\bigotimes_{j=1}^{\ell}v_{I_j}.
\]
For a Levi-dominant $\xi$, write $L_{\mathfrak l}(\xi)$ for
the inducing Levi module. The tensor identity identifies
$M^{\mathfrak p}(\xi)\otimes V$ with the parabolic induction of
$L_{\mathfrak l}(\xi)\otimes V|_{\mathfrak p}$. The parabolic
grading filters $V$ with Levi factors the natural module and its
dual for each $\mathfrak{gl}_{q_j}$, each occurring once.
The Pieri rule and its dual give one parabolic Verma section
for each $\xi+\varepsilon_a$ or $\xi-\varepsilon_a$ that remains
Levi dominant. In shifted coordinates these are precisely the moves
by one to a position unoccupied in the same exterior factor.

To identify the color of a move, write
\(c(\xi)=(\xi,\xi+2\rho)\) for the Casimir eigenvalue.
In type \(D\) the affine dot acts by
\(\tfrac12(\Delta(C)-C\otimes1)\), where \(C\) is the quadratic
Casimir \cite[(3.12), (3.14)]{RS-cyc}. Since $C$ acts on
$M^{\mathfrak p}(\xi)$ by $c(\xi)$, the dot preserves each step
of the flag. On the section of highest weight $\xi\pm\varepsilon_a$
it acts by
\[
 \tfrac12\bigl(c(\xi\pm\varepsilon_a)-c(\xi)\bigr)
   =\pm(\xi+\rho,\varepsilon_a)+\tfrac12 .
\]
Thus increasing a shifted coordinate \(x\) by one has color
\(x+\tfrac12\), and decreasing it by one has color
\(-x+\tfrac12\). For fixed \(i\), these moves give the actions of
\(F_i\) and \(E_{-i}\), respectively, on exterior monomials at \(q=1\).
The generalized $i$-eigenspace consequently has one section for
each move of color $i$, including both signs when $x=0$ and both
moves are allowed. For a module with a parabolic Verma flag,
naturality of the dot preserves the filtration obtained by tensoring
the flag with $V$. Taking generalized eigenspaces is exact on this
filtration. Thus color-$i$ translation acts on its character by
$F_i+E_{-i}$.

\smallskip\noindent\emph{Invariant lifts on a finite interval.}
For any nonempty finite color interval $K\subset I$, put
\[
 D(K)=D_\delta\cap[\min K-\tfrac12,\max K+\tfrac12],\qquad
 \mathbb V_K=\operatorname{span}_{\Rat(q)}\{v_x:x\in D(K)\}.
\]
For $K=-K$, put
\begin{equation}\label{eq:finite-fock-window}
 T_K=\bigotimes_{j=1}^{\ell}\bigwedge^{q_j}\mathbb V_K
       \subset T.
\end{equation}
Take $K$ sufficiently large that $D(K)$ contains all exterior
positions under consideration. Write $\mathcal L_K$ for the $\Z[q]$-span of the
exterior monomials in $T_K$. Each exterior factor is a
finite-dimensional simple based $U_K$-module. In particular, a
factor of highest weight $\xi$ can be written in Bao's notation as
\({}^\omega L(-w_0\xi)\), where $w_0$ is the longest Weyl group
element for $K$. The ordinary tensor canonical basis
$\mathcal B_K$ is unitriangular over $q\Z[q]$
with respect to these monomials. In particular,
\[
 \mathcal L_K=\bigoplus_{b\in\mathcal B_K}\Z[q]b,\qquad
 \psi(\mathcal L_K)=\bigoplus_{b\in\mathcal B_K}\Z[q^{-1}]b .
\]

Apply \cite[Theorem~2.15 and Corollary~2.16]{Bao} to the finite
tensor product in Bao's convention. Transporting its basis by the
$\Rat(q)$-linear map above gives a $\Z[q]$-basis
$\{T_b:b\in\mathcal B_K\}$ of $\mathcal L_K$ satisfying
\[
 \beta_{\rm tens}(T_b)=T_b,\qquad T_b-b\in q\mathcal L_K .
\]
These two conditions determine $T_b$. Indeed, the difference of
two such lifts has an expansion $\sum_c a_cT_c$ with
$a_c\in q\Z[q]$. Invariance gives
$a_c=\overline{a_c}\in q^{-1}\Z[q^{-1}]$, whence $a_c=0$.
The same argument applies if $b$ is replaced in the congruence
by its leading exterior monomial.

Applying $\psi$ gives
\[
 \beta_{\rm BW}(\psi T_b)=\psi T_b,\qquad
 \psi T_b-b\in q^{-1}\psi(\mathcal L_K).
\]
Thus the change from the $q\Z[q]$ condition to the
$q^{-1}\Z[q^{-1}]$ condition is made in the ordinary canonical
basis. In particular, on a simple highest-weight module the two
lifts are related by $T_b=\psi(b^\imath_{\rm BW})$, as in
Proposition~\ref{prop:canonical-candidates}. The same relation
holds on its image under any based embedding intertwining the
coideal bars, by the uniqueness just proved.

\smallskip\noindent\emph{Restriction of the bars.}
Let $J_0\subset K$ be a smaller color interval. Suppose that at each
position in $D(K)\setminus D(J_0)$ all exterior factors are occupied
or all are empty. A homogeneous term of the quasi-$R$-matrix has degrees
$(\nu,-\nu)$ on two groups of consecutive tensor factors, with
$\nu=\sum_i c_i\alpha_i\in Q_+$. It preserves total weight, hence
the total occupancy at every position, since the total exterior
degree is fixed. An exterior position of total occupancy zero or
maximal therefore keeps its occupancy in each factor.

For a color $i$, count the occupied positions $x<i$ in the first
group, with multiplicity over its factors. The action of $E_i$
increases this count by one, and $E_j$ for $j\ne i$ leaves it
unchanged. Thus the $U^+_\nu$ part changes the count by $c_i$.
If $i<\min J_0$, every position $x<i$ has fixed occupancy.
If $i>\max J_0$, every position $x>i$ has fixed occupancy, and
each factor has fixed exterior degree. In either case a nonzero
term requires $c_i=0$. The components supported on $J_0$ are
those of its quasi-$R$-matrix, by the intertwining identity and
normalization. Applying this at each tensor product gives the
ordinary tensor bar for $U_{J_0}$.

Now enlarge $K$ to a symmetric interval $K'$. Apply the preceding
argument to $K\subset K'$, with all positions outside $D(K)$
empty on $T_K$. It gives the restriction of the ordinary bar.
If the support of a quasi-$K$ component extends beyond $K$, it
contains a color to the right of the interval by $\tau$-invariance.
In a product of raising operators of this degree, consider the
first $E_i$ to act with $i>\max K$. All preceding operators move
occupied positions to the left, so $i+\tfrac12$ is still unoccupied
in every factor.
Hence the product vanishes. By the finite-interval identity proved
before Proposition~\ref{prop:canonical-candidates}, the sum of
the retained components is the quasi-$K$-matrix for $K$.
Thus the coideal bar also restricts. Since
$\mathcal L_{K'}\cap T_K=\mathcal L_K$, the invariant lifts on
$T_K$ remain the lifts of the same monomials in $T_{K'}$.

\smallskip\noindent\emph{Comparison with the completed tensor space.}
The argument also applies to the $d$ natural-module factors of
the full tensor space. Return to Bao's coordinates, in which a
tuple $(x_1,\ldots,x_d)$ has label $(-x_d,\ldots,-x_1)$.
Since $D(K)=-D(K)$, this change preserves the finite interval.
The bar on the completion is defined by the ordinary tensor bar
and the quasi-$K$-matrix. The support calculation above shows
that its value on any monomial in the interval is already the
finite bar. Its triangular expansion in Bao's order
\cite[the paragraph preceding Theorem~4.7]{Bao} therefore involves only monomials
in this interval. Triangular recursion there gives an invariant
lift with the prescribed leading monomial and lower coefficients
in $q\Z[q]$. It satisfies the defining conditions in the
completion, so uniqueness in \cite[Theorem~4.7]{Bao} identifies
it with Bao's vector. In particular, $T^{\rm full}_{f\cdot w_L}$
lies in the finite tensor space whenever $D(K)$ contains the
entries of $f$.

Right multiplication by $a_L$ involves only permutations within
the Levi blocks. By the monomial calculation in the proof of
Lemma~\ref{lem:tilting-wedge-coefficients}, it maps the finite
full tensor lattice to the exterior lattice and sends
$T^{\rm full}_{f\cdot w_L}$ to an invariant lift of
$M_f^{\mathfrak p}$ modulo $q$. Uniqueness on the finite exterior
space identifies this lift with $T_f^{\mathfrak p}$. This proves
the identification used in \eqref{eq:parabolic-canonical} before
specialization.

\subsection{Finite exterior powers with fixed positions}

Let $J=-J$ be a finite interval containing $u_1,\ldots,u_\ell$ and
all colors occurring in supported residue sequences for $\uu$ of
length at most $R$. Choose $v$ so that $L<\min D(J)$. By
\eqref{eq:intervals}, each $I_j\setminus D(J)$ consists of the
positions $x\in D_\delta$ with $L\le x<\min D(J)$. We call this
finite set of positions to the left of the interval, occupied in
every factor, the common tail. Put
\[
 W=\operatorname{span}_{\Rat(q)}\left\{\bigotimes_{j=1}^{\ell}v_{S_j}\in T:
             S_j\setminus D(J)= I_j\setminus D(J)\ \text{for all }j\right\}.
\]

\begin{lemma}[Restriction to a finite interval]\label{lem:window}
\begin{enumerate}[(i)]
\item Deleting the common tail gives an isomorphism of based $U_J$-modules
\[
 W\cong\bigotimes_{j=1}^\ell\bigwedge^{|I_j\cap D(J)|}\mathbb V_J .
\]
\item The assignment $v_\Lambda\mapsto\mathbf v$ defines a based
embedding $j:V_J\hookrightarrow W$ with image $U_J\mathbf v$.
\item The coideal bar $\psi\Upsilon_s$ restricts to $W$ and $j(V_J)$.
Their $\imath$-canonical bases are subsets of the ambient $\imath$-canonical
basis. At $q=1$, $j_1$ is injective and its image is spanned by the
specializations of the basis vectors in $j(V_J)$.
\end{enumerate}
\end{lemma}

\begin{proof}
For \textup{(i)}, choose $K\supset J$ in \eqref{eq:finite-fock-window} so that $D(K)$
also contains the common tail. Then $W\subset T_K$. By
\eqref{eq:intervals}, each position in $D(K)\setminus D(J)$ is occupied
in every factor or empty in every factor. The total weight and total
exterior degree determine the total occupancy at each position.
Hence $W$ is a sum of weight spaces of $T_K$ and inherits their
ordinary canonical basis. Counting at each color as in
Subsection~\ref{sec:fock-conventions}, applied with $J_0=J$,
identifies the restricted ordinary bar with the tensor bar for
the finite exterior powers. Omitting the fixed positions preserves
the monomial lattice and its residues modulo $q$. Hence it
identifies their ordinary canonical bases.

For \textup{(ii)}, the positions of $\mathbf v$ occupied in $D(J)$ form an initial
segment in each factor. Hence $\mathbf v$ is a highest-weight
vector, of weight \(\sum_j\Lambda_{u_j}|_J\).
The highest-vector embedding of a simple highest-weight module
into the tensor product of its highest-weight factors sends
each canonical basis vector to a single tensor canonical basis
vector, by \cite[Proposition~2.11]{BWtensor}. We use the
\(q\Z[q]\) form of that theorem. Its Lusztig parameter \(v\)
and Cartan generator are transported by \(v=q^{-1}\) and
\(K^{\mathrm{Lu}}=K^{-1}\). Under this substitution the coproducts
of $E_i$ and $F_i$ in Lusztig's convention become
\[
 E_i\otimes1+K_i^{-1}\otimes E_i,\qquad
 F_i\otimes K_i+1\otimes F_i ,
\]
respectively. Reversing the order of the tensor factors gives
the coproduct of Subsection~\ref{sec:fock-conventions}, and
$v^{-1}\Z[v^{-1}]$ becomes $q\Z[q]$. We start with the factors
in reverse order in the cited theorem. This change of parameter
is separate from the $\Rat(q)$-linear map $\varphi$ there.
The resulting based embedding sends the highest vector of weight
$\Lambda|_J$ to $\mathbf v$. Hence its image $U_J\mathbf v$ is based
with its induced integral lattice \cite[Chapter~27]{Lu}.

For \textup{(iii)}, a nonzero positive quasi-\(K\)
component has \(\tau\)-invariant degree.
If the support of its degree extends beyond the symmetric interval
\(J\), it contains a color to the right of the interval.
Every position to the right of $D(J)$ is empty, and $E_i$ moves
an occupied position one step to the left. Thus every product of
raising operators containing an $E_i$ with $i>\max J$ annihilates
$W$. Projecting the intertwining identity to
degrees supported in $J$ as in Subsection~\ref{sec:fock-conventions}
identifies the remaining components with those for $J$.
Thus the coideal bar
restricts to $W$ and preserves the based $U_J$-submodule $j(V_J)$.

Finally, a based inclusion that intertwines the coideal
bar carries the triangular \(\imath\)-canonical basis
to the ambient one by uniqueness on $T_K$.
Write $T_{K,\cA}$ for the $\cA$-span of the ordinary canonical basis
of $T_K$. If \(\mathcal B_{T_K}^\imath\) is the ambient
basis and \(\mathcal B_J^\imath\) the subset obtained above,
then
\[
 j(V_{J,\cA})=\bigoplus_{c\in\mathcal B_J^\imath}\cA c,
 \qquad
 T_{K,\cA}=\bigoplus_{c\in\mathcal B_{T_K}^\imath}\cA c.
\]
Thus $j$ splits as a map of $\cA$-modules. At $q=1$ it remains
injective, with image spanned by the specializations of the same
basis vectors.
\end{proof}

\begin{remark}
Since the common tail is finite, there are empty positions to its
left. An $E_i$ with $i<\min J$ can therefore act nontrivially on
$W$. The vanishing in the proof uses the $\tau$-invariance of the
support of each nonzero component of the quasi-$K$-matrix. If this
support is not contained in $J$, it must contain a color to the
right of the interval.
\end{remark}

\section{Projective classes and the \texorpdfstring{$\imath$}{i}-canonical basis}
\label{sec:recognition}

Write $p_b=[P_b]$ as in Proposition~\ref{prop:Kgroups}, and let $c_b$
be the bar-invariant vector of Proposition~\ref{prop:canonical-candidates}.
At even level, parabolic tilting characters determine $p_b(1)$.
Bar invariance and the standard filtration then determine $p_b$.
The functor of Proposition~\ref{prop:remote} gives the graded
identity at odd level.

\subsection{Specialization rigidity}\label{sec:rigidity}

The following lemma uses the coefficient argument in the
proof of \cite[Theorem~5.14]{BK-klra}, following (5.9) there. We use the rank
filtration in place of the lexicographic order.

Take a free $\cA$-module
$K=\bigoplus_{b\in\mathbf B}\cA\delta_b$, a rank function
$r:\mathbf B\to\Nat$ and an involution $\beta$ of $K$ semilinear
for $q\mapsto q^{-1}$.

\begin{lemma}[Specialization rigidity]\label{lem:rigidity}
Suppose the $\beta$-invariant elements $p_b,c_b$ have finite expansions
\[
 \begin{aligned}
 p_b&=\delta_b+\sum_{r(a)<r(b)}D_{ba}(q)\delta_a,
   &D_{ba}(q)&\in\Nat[q,q^{-1}],\\
 c_b&=\delta_b+\sum_{r(a)<r(b)}C_{ba}(q)\delta_a,
   &C_{ba}(q)&\in q\Z[q].
 \end{aligned}
\]
For each $b$, the equality $p_b(1)=c_b(1)$ implies
$p_b=c_b$ and $D_{ba}(q)\in q\Nat[q]$ for all $a$ with $r(a)<r(b)$.
\end{lemma}

\begin{proof}
The $c_a$ form an $\cA$-basis by unitriangularity and induction on
rank. Fix $b$ with $p_b(1)=c_b(1)$ and write
\[
 p_b-c_b=\sum_{r(a)<r(b)}u_a(q)c_a .
\]
The sum is finite. Bar invariance gives $u_a(q)=u_a(q^{-1})$,
and $u_a(1)=0$ since the $c_a(1)$ form a basis of $K(1)$.
If some $u_a\ne0$, choose such an $a$ of maximal rank.
The coefficient of $\delta_a$ in the difference is then
$u_a=D_{ba}-C_{ba}$. In nonpositive degrees the coefficients of
this polynomial are those of $D_{ba}$, hence nonnegative.
Symmetry gives the same
in positive degrees, so $u_a(1)>0$, a contradiction.
Thus $p_b=c_b$, and $D_{ba}=C_{ba}$ belongs to
$\Nat[q,q^{-1}]\cap q\Z[q]=q\Nat[q]$.
\end{proof}

\begin{remark}\label{rem:what-not-enough}
The polynomial $q+q^{-1}-2$ is bar invariant and vanishes at $q=1$.
In the application of Lemma~\ref{lem:rigidity}, nonnegativity in
degrees at most zero comes from the standard filtration in
\eqref{eq:flag}.
\end{remark}

\subsection{Projective classes at even level}

Assume that $\ell$ is even. For $R\in\Nat$ take $J$ as in
Proposition~\ref{prop:remote}. Choose $v$ to satisfy the hypotheses of Proposition~\ref{prop:tilting-functor} and Lemma~\ref{lem:window}.
For $r(a)\le R$ put $T_a^R=F_R(P_a^{\rm un})$. These are indecomposable
tilting modules by Remark~\ref{rem:categorification-uniqueness}.
For the based embedding $j:V_J\hookrightarrow W\subset T_K$ of
Lemma~\ref{lem:window}, enlarge $K=-K$ so that $D(K)$ also contains all
positions occurring in the parabolic Verma flags of these finitely many $T_a^R$.

For $P\in\mathcal P_{\le R}(\uu)$, set
$\operatorname{Ch}_R([P](1))=\operatorname{ch}_{\rm Fock}F_R(P^{\rm un})$.

\begin{lemma}[Fock characters at $q=1$]\label{lem:even-fock-character}
The induced map $\operatorname{Ch}_R:K_R(1)_\Rat\to\Rat\otimes_\Z T_{K,\cA}(1)$
equals $j_1\Theta_1$. In particular, for $r(b)\le R$,
\begin{equation}\label{eq:all-character}
 \operatorname{ch}_{\rm Fock} T_b^R=j_1\Theta_1(p_b(1)).
\end{equation}
\end{lemma}
\begin{proof}
The map is well defined by \eqref{eq:forget} and
Lemma~\ref{lem:parabolic-characters}.
By Lemma~\ref{lem:finite-height}, $\Theta(K_R)\subset V_{J,\cA}$.
Both $\operatorname{Ch}_R$ and $j_1\Theta_1$ send the rank-zero class
to $\mathbf v(1)$. For a supported sequence $\ii=(i_1,\ldots,i_t)$
with $t\le R$, Proposition~\ref{prop:tilting-functor} identifies
appending $i_k$ with the translation whose action on characters is
$F_{i_k}+E_{-i_k}=\widetilde B_{i_k}(1)$. Since all $i_k$ lie in $J$,
\begin{equation}\label{eq:representable-character}
 \operatorname{Ch}_R([Ae_\ii](1))
 =\widetilde B_{i_t}(1)\cdots\widetilde B_{i_1}(1)\mathbf v(1)
 =j_1\Theta_1([Ae_\ii](1)).
\end{equation}
These classes span $K_R(1)_\Rat$ by Lemma~\ref{lem:representable-spanning}.
\end{proof}

\begin{proposition}\label{prop:recognition}
For either spectral lattice and even $\ell$, we have
$p_b=c_b$ for all $b\in\mathbf B$.
\end{proposition}
\begin{proof}
Fix $b$ and take $R\ge r(b)$ in Lemma~\ref{lem:even-fock-character}.
By Lemma~\ref{lem:parabolic-characters} and
Subsection~\ref{sec:fock-conventions}, the tilting character on the
left of \eqref{eq:all-character} is a single specialized
$\imath$-canonical vector of $T_K$ in the $\psi\Upsilon_s$, $q\Z[q]$
convention. By Lemmas~\ref{lem:finite-height} and~\ref{lem:window},
the vectors $j_1\Theta_1(c_a(1))$ with
$\operatorname{supp}(\alpha_a)\subseteq J$ form a subset of this
specialized basis and span the image of $j_1$. The tilting
character belongs to this image, so linear independence identifies
it with $j_1\Theta_1(c_a(1))$ for a unique such $a$.
Since $j_1$ is injective and $\Theta_1$ is an isomorphism,
$p_b(1)=c_a(1)$ over $\Rat$. The leading terms in \eqref{eq:flag}
and \eqref{eq:candidate} are $\delta_b(1)$ and $\delta_a(1)$,
respectively. All other terms have smaller rank, so $a=b$.
The equality holds over $\Z$ since $K_{\cA}(1)$ is free.
The expansions \eqref{eq:flag} and \eqref{eq:candidate}, together with
$\beta(p_b)=p_b$ by Theorem~\ref{thm:duality}, now give
$p_b=c_b$ by Lemma~\ref{lem:rigidity}.
\end{proof}

\subsection{Odd levels}

\begin{proposition}\label{prop:odd}
For either spectral lattice and odd $\ell$, we have
$p_b=c_b$ for all $b\in\mathbf B$.
\end{proposition}
\begin{proof}
Fix $R\ge r(b)$ and use primes for the even-level multicharge
$\uu'=(-\uu,w)$ of Proposition~\ref{prop:remote}(b).
Put $\Lambda'=\tau\Lambda+\Lambda_w$ and write $\rho(i)=-i$ on $J$.
The KLR isomorphisms of Corollary~\ref{rem:remote-pure} give
a based embedding $j:V_{J,\cA}\hookrightarrow V_{\cA}(\Lambda')$
with $j(v_\Lambda)=v_{\Lambda'}$ and $j(a)=\rho(a)$ for each ordinary
canonical vector $a$ of $V_J$. Since $w\notin J$, the highest
weights on $J$ agree under $\rho$. The strand-extension maps and
the degree shifts for restriction therefore agree under this
relabeling. Thus $j$ intertwines $F_i,E_i,K_i$ with
$F'_{-i},E'_{-i},K'_{-i}$, respectively. By \eqref{eq:tilde},
\begin{equation}\label{eq:odd-parameters}
 s_i=s'_{-i},\qquad j\widetilde B_i=\widetilde B'_{-i}j
 \qquad (i\in J).
\end{equation}

Let $\Phi_{R,*}:K_R\to K'_R$ be the map induced by $\Phi_R$. Lemma~\ref{lem:finite-height}
places $\Theta(K_R)$ in the domain of $j$. We claim that
\begin{equation}\label{eq:odd-square}
 \Theta'\Phi_{R,*}=j\Theta\qquad\text{on }K_R .
\end{equation}
On $[Ae_{(i_1,\ldots,i_t)}]$ for each supported sequence of
length $t\le R$, both sides give
$\widetilde B'_{-i_t}\cdots\widetilde B'_{-i_1}v_{\Lambda'}$
by Proposition~\ref{prop:remote} and \eqref{eq:odd-parameters}.
By Lemma~\ref{lem:representable-spanning}, these classes span
$K_R\otimes_{\cA}\Rat(q)$.
Since $V_{\cA}(\Lambda')$ is free over $\cA$, \eqref{eq:odd-square}
holds over $\cA$. In particular,
$\Phi_{R,*}\delta_a=\delta'_{\rho(a)}$ whenever $r(a)\le R$.

Corollary~\ref{rem:remote-pure} gives $\Phi_{R,*}p_a=p'_{\rho(a)}$
and $r(\rho(a))=r(a)$ for $r(a)\le R$. It also gives
$\Phi_{R,*}\beta=\beta'\Phi_{R,*}$. Thus $\Phi_{R,*}c_b$ is bar invariant and has leading term
$\delta'_{\rho(b)}$ with lower coefficients in $q\Z[q]$.
Uniqueness in Proposition~\ref{prop:canonical-candidates} gives
$\Phi_{R,*}c_b=c'_{\rho(b)}$. Proposition~\ref{prop:recognition} at even level gives
\[
 \Phi_{R,*}p_b=p'_{\rho(b)}=c'_{\rho(b)}=\Phi_{R,*}c_b .
\]
The $p_a$ with $r(a)\le R$ map to distinct target basis vectors,
so $\Phi_{R,*}$ is injective and $p_b=c_b$.
\end{proof}

\subsection{Strict degree triangularity}

Recall the expansion
$b^\imath_{\rm BW}=\sum_{a\in\mathbf B}t_{ba}(q)a$
in the ordinary canonical basis. Its off-diagonal coefficients
belong to $q^{-1}\Z[q^{-1}]$.
We use $\Gamma=\Upsilon_s\Theta$ from \eqref{eq:integral-BW-map}
and the convention $[P_b\shift d]=q^d[P_b]$.

\begin{theorem}\label{thm:consequence}
Let $\ell\ge1$, $\delta\in\{0,\tfrac12\}$ and $b\in\mathbf B$.
For the degree-zero cover $P_b\twoheadrightarrow L_b$ with
$DL_b\cong L_b$, we have
\begin{equation}\label{eq:main-expansion}
 p_b=[P_b]=\delta_b+\sum_{r(a)<r(b)}D_{ba}(q)\delta_a,
 \qquad D_{ba}(q)=t_{ba}(q^{-1})\in q\Nat[q]\quad(r(a)<r(b)).
\end{equation}
The map $\Gamma$ intertwines the projective bar with $\beta_{\rm BW}=\Upsilon_s\psi$,
and
\begin{equation}\label{eq:PIM-BW-identification}
 \Theta([P_b])=\psi(b^{\imath}_{\rm BW}),\qquad
 \Gamma([P_b])=b^{\imath}_{\rm BW}.
\end{equation}
\end{theorem}
\begin{proof}
Propositions~\ref{prop:recognition} and~\ref{prop:odd} give $p_b=c_b$.
By Proposition~\ref{prop:canonical-candidates} and
\eqref{eq:integral-BW-map}, we have
$\Theta(c_b)=\psi(b^\imath_{\rm BW})$ and
$\Gamma(c_b)=b^\imath_{\rm BW}$. Since $\Theta(\delta_a)=a$ and
$\psi$ fixes the ordinary canonical basis, the coefficient of $a$ in
$\Theta(p_b)$ is $t_{ba}(q^{-1})$. In lower rank this coefficient
lies in $\Nat[q,q^{-1}]$ by \eqref{eq:flag} and in $q\Z[q]$ by
\eqref{eq:candidate}, proving \eqref{eq:main-expansion}.
\end{proof}

For each residue sequence $\ii$ we obtain
\begin{equation}\label{eq:projective-residue-character}
 \dim_q e_\ii P_b
   =\sum_{a\in\mathbf B}t_{ba}(q^{-1})\,\dim_q e_\ii\Delta_a.
\end{equation}
This follows by applying the exact functor $e_\ii(-)$ to a finite
standard filtration of $P_b$ and using \eqref{eq:main-expansion}.

At the fixed vertex, take $\uu=(0,\ldots,0)$ of length $2k$, $k\ge1$,
and put $v=v_{2k\Lambda_0}$ and $b=F_0^{(2)}v$. Write
$[d]=(q^d-q^{-d})/(q-q^{-1})$. By \eqref{eq:tilde},
$\widetilde B_0=F_0+qE_0K_0$. Since $E_0F_0v=[2k]v$ and
$K_0F_0v=q^{2k-2}F_0v$, we obtain
\begin{equation}\label{eq:zero-charge-projective}
 \frac{\widetilde B_0^2v}{[2]}
 = b+q^{2k-1}\frac{[2k]}{[2]}v
 = b+\left(\sum_{j=0}^{k-1}q^{4j+1}\right)v .
\end{equation}
The bar $\Theta\beta\Theta^{-1}$ fixes the left side, and the
coefficient of $v$ lies in $q\Z[q]$. By
Proposition~\ref{prop:canonical-candidates} and
Theorem~\ref{thm:consequence}, this is $\Theta([P_b])$.
The coefficient of $v$ also follows from the rank-one formulas
of Berman and Wang in the form given by Bodish, Brundan and Elias
\cite[Theorem~2.15 and Corollary~2.16]{BBE}. For level $2k$
their coefficient is $q^{1-2k}[k]_{q^2}$, where $[k]_{q^2}$
denotes the quantum integer with parameter $q^2$.
Replacing $q$ by $q^{-1}$ gives \eqref{eq:zero-charge-projective}.

\begin{corollary}\label{cor:proper-positive}
For $a,b\in\mathbf B$,
\[
 [\bar\Delta_a:L_b]_q=t_{ba}(q^{-1}),\qquad
 [\bar\nabla_a:L_b]_q=t_{ba}(q).
\]
Both multiplicities are $1$ if $a=b$ and vanish if $a\ne b$ and $r(b)\le r(a)$.
For $r(a)<r(b)$ they belong to $q\Nat[q]$ and $q^{-1}\Nat[q^{-1}]$, respectively.
\end{corollary}
\begin{proof}
By \eqref{eq:BGG}, $[\bar\Delta_a:L_b]_q=(P_b:\Delta_a)_q$
and $[\bar\nabla_a:L_b]_q=\overline{(P_b:\Delta_a)_q}$.
Apply \eqref{eq:main-expansion} and the rank bound in \eqref{eq:flag}.
These multiplicities are the polynomials defined in
\eqref{eq:composition-polynomial}.
\end{proof}

\begin{proof}[Proof of Theorem~\ref{thm:main}]
Proposition~\ref{prop:module-two-action} gives the categorical action.
The isomorphism $\Gamma$ of \eqref{eq:integral-BW-map} intertwines
the color operators and the bars. By Theorem~\ref{thm:duality}
each $P_b$ is self-dual in degree zero, and
\eqref{eq:PIM-BW-identification} gives $\Gamma([P_b])=b^\imath_{\rm BW}$.
The assertion about simple modules follows from the pairing
in Corollary~\ref{cor:simple-character} below.
\end{proof}

\subsection{Characters of simple modules}\label{sec:simple-characters}

The identification \eqref{eq:PIM-BW-identification} determines the graded dimensions of
the residue spaces of each simple module. Use the standard embedding
of Section~\ref{sec:pure-coordinates} for the coideal generators $B_i$.
For $\ii=(i_1,\ldots,i_n)\in S_n(\uu)$ write
\begin{equation}\label{eq:simple-character}
 B_{i_n}\cdots B_{i_1}v_\Lambda
   =\sum_{b\in\mathbf B}h_{\ii b}(q)\,b^\imath_{\rm BW}.
\end{equation}

Let $\mathcal F_{\rm fl}$ be the category of finite-length objects
of $A\text{-}\lfd$. We use the $\cA$-module structure on
$K_0(\mathcal F_{\rm fl})$ given by the grading shift.
For $b\in\mathbf B$, denote by $(b^\imath_{\rm BW})^*$ the
coordinate functional taking $a^\imath_{\rm BW}$ to $\delta_{ab}$.

\begin{corollary}\label{cor:simple-character}
The pairing
\[
 K_{\cA}\times K_0(\mathcal F_{\rm fl})\longrightarrow\cA,\qquad
 ([P],[M])\longmapsto\dim_q\grHom_A(P^\#,M)
\]
is $\cA$-bilinear. Via $\Gamma$ it identifies
$K_0(\mathcal F_{\rm fl})$ with
$\bigoplus_{b\in\mathbf B}\cA(b^\imath_{\rm BW})^*$,
sending $[L_b]$ to $(b^\imath_{\rm BW})^*$. Moreover,
\[
 h_{\ii b}(q)=\dim_q e_\ii L_b=h_{\ii b}(q^{-1}).
\]
In particular, $h_b^{(n)}(q):=\sum_{\ii\in S_n(\uu)}h_{\ii b}(q)
=\dim_q E_nL_b$.
\end{corollary}
\begin{proof}
The pairing is additive in the first variable. Since $P^\#$ is
projective, $\grHom_A(P^\#,-)$ is exact, so the pairing descends
to $K_0(\mathcal F_{\rm fl})$. Shifting $P$ by $d$ shifts
$P^\#$ by $-d$, so a shift by $d$ in either variable multiplies
the pairing by $q^d$. By \eqref{hom-dual} and $DL_b\cong L_b$,
the functional associated with $L_b$ is
\[
 [P]\longmapsto \dim_q\grHom_A(P^\#,L_b)
             =\dim_{q^{-1}}\grHom_A(P,L_b).
\]
It takes $[P_a]$ to $\delta_{ab}$. By \eqref{eq:PIM-BW-identification}
this gives the asserted coordinate functional. The graded
Jordan--H\"older theorem gives the $\cA$-basis
$\{[L_b]:b\in\mathbf B\}$ of $K_0(\mathcal F_{\rm fl})$, hence
the direct sum in the statement.

We have $\mathsf B_i(Ae_\jj)\cong Ae_{(\jj,i)}$. By the
intertwining identity following \eqref{eq:integral-BW-map},
$\Gamma$ sends $[Ae_\ii]$ to the left side of
\eqref{eq:simple-character}.
Now $(Ae_\ii)^\#\cong Ae_\ii$ and evaluation at $e_\ii$ identifies
$\grHom_A(Ae_\ii,L_b)$ with $e_\ii L_b$. The two expressions for
the functional therefore give the asserted graded dimension and
its invariance under $q\mapsto q^{-1}$.
\end{proof}

\subsection{Comparison with the wedge and finite-type realizations}
At level one let $b_\lambda$ label the simple indexed by the partition
$\lambda$, and put $d=u_1-\tfrac12$. In the wedge realization of
\cite[Theorem~5.1]{RSBrauer}, the standard class maps to
$w_{\lambda',d}$, where $\lambda'$ is the conjugate partition.
Thus the identification $b_\lambda(1)\mapsto w_{\lambda',d}$
sends $(b_\lambda)^\imath_{\rm BW}(1)$ to the quasi-canonical vector
$P_{\lambda'}$ of \cite[Theorem~5.6]{RSBrauer}. Indeed,
$\Gamma_1=\Theta_1$ and both vectors represent the ungraded
projective cover of the simple indexed by $\lambda$.

Suppose $I=\Z+\tfrac12$ and $\ell$ is even. For $b\in\mathbf B$, take $J$ as in
Proposition~\ref{prop:remote} with $R=r(b)$ and put $\lambda=\Lambda|_J$, $2m=|J|$.
For $\ii=(i_1,\ldots,i_t)\in J^t$, write $F_\ii=B_{i_t}\cdots B_{i_1}1_{[\lambda]}$
in the finite type-$A_{2m}$ $2$-category. Evaluation at $M_\varnothing$ sends $F_\ii$ to $M_\ii$.

\begin{lemma}[Evaluation from finite type $A_{2m}$]\label{lem:finite-type-evaluation}
For parallel $F_\ii,F_\jj$, evaluation induces a graded surjection
\[
 \grHom(F_\ii,F_\jj)\xrightarrow{\ \mathrm{ev}\ }\grHom_{\cC}(M_\ii,M_\jj).
\]
For some $\ii\in S_{r(b)}(\uu)$, primitive idempotent $p\in\End^0(F_\ii)$
and $d\in\Z$, we have $P_b\cong(A\,\mathrm{ev}(p))\shift d$.
\end{lemma}
\begin{proof}
The restricted weight of $M_\varnothing$ is $[\lambda]$. On \(J\), the signed generators are those of
\cite[Theorem~3.12]{BWW}, with the change of parameters in
Lemma~\ref{U:lem:globalgauge}. To evaluate finite-type diagrams, use the
parameters of \cite[(3.67)--(3.71)]{BWW} before this change.
Their weight characters depend only on the coordinates at \(i,-i\),
and restriction takes each root of color \(i\in J\) to the finite
root. Thus a relation at a restricted weight holds on each original
weight summand. For two composites with entries in $J$ starting at $M_\varnothing$,
equality of restricted target weights implies equality of the original
target weights. If \(d\) is the difference of their content vectors,
equality on \(J\) gives \(C_J(d-\tau d)=0\), where \(C_J\) is the
Cartan matrix of \(J\). Hence \(d=\tau d\), and its root sum has
zero class in \(X^\imath\).

By \cite[Lemma~5.9]{BWW}, dotted matchings span each morphism
space over the right boundary bubbles. The cyclotomic quotient
evaluates those bubbles at scalars. Every remaining strand has an
endpoint, so its colors belong to \(J=-J\). Each matching therefore lifts to the finite category, proving fullness.

By Lemma~\ref{lem:covers}, a shift of $P_b$ is a summand of $Ae_\ii$ for
some $\ii\in S_{r(b)}(\uu)$. Decompose $F_\ii$ into indecomposable summands.
For each summand $Y$ with idempotent $p$, multiplying the surjection on
endomorphisms by $p$ on both sides gives
$\End^0(Y)\twoheadrightarrow\End^0(\mathrm{ev}(Y))$.
Since $\End^0(Y)$ is local, $\mathrm{ev}(Y)$ and its left representable
$A\,\mathrm{ev}(p)$ are zero or indecomposable. The latter modules sum
to $Ae_\ii$, so Krull--Schmidt gives the assertion.
\end{proof}

\begin{remark}[Comparison with the finite type-$A_{2m}$ categorification]
\label{rem:finite-half-recognition}
Let $Y$ be the summand of $F_\ii$ defined by the idempotent $p$
in Lemma~\ref{lem:finite-type-evaluation}. Under the isomorphism
of \cite[Theorem~3.12]{BWW}, the weight $\mu$ in the presentation
of \cite{BSWW} corresponds to $-\mu$, and the generators $E_i,F_i$
correspond to $B_i,B_{-i}$, respectively. Let $x$ denote the
element of the basis of $\dot U_J^\imath 1_{[\lambda]}$ obtained
from \cite[Theorem~6.5]{BSWW} by this identification and represented
by $Y$ up to shift.

At $q=1$, evaluation followed by passage to left representables
and application of $\Gamma_1$ agrees with the map
$z\mapsto zv_\lambda(1)$ on the specialized source over $\Rat$.
Both maps send the class of $F_\jj$ to
$B_{j_t}(1)\cdots B_{j_1}(1)v_\lambda(1)$ for
$\jj=(j_1,\ldots,j_t)$. These classes span since no color is
fixed by the involution and divided powers specialize to ordinary
powers divided by factorials. Thus Lemma~\ref{lem:finite-type-evaluation}
and Theorem~\ref{thm:consequence} give
\[
 x(1)v_\lambda(1)=\Gamma_1(p_b(1))=b^\imath_{\rm BW}(1).
\]
Here we identify $V_J(\lambda)$ with $U_Jv_\Lambda$ by
Lemma~\ref{lem:finite-height}. Proposition~\ref{prop:canonical-candidates}
identifies the last vector with the specialization of the
corresponding finite-type $\imath$-canonical vector.

By \cite[Theorem~6.2.8 and Remark~6.2.9]{Wat}, the map
$z\mapsto zv_\lambda$ sends each vector of the algebraic
$\imath$-canonical basis of the modified algebra to zero or to
an $\imath$-canonical vector of $V_J(\lambda)$. Indeed, the parameters
at $(\tfrac12,-\tfrac12)$ are $(q,1)$. Taking $-\tfrac12$ as the
central representative makes the parameters at all representatives
equal to $1$, so the auxiliary weight in \cite[Section~6.1]{Wat}
can be taken to be zero. The comparison of the two bases of the
modified algebra in this finite type is discussed in
\cite[pp.~5--6]{BWW}. Given this comparison, the based projection
also explains the specialized identification above. Evaluation
gives a nonzero class by Lemma~\ref{lem:finite-type-evaluation}, and its
leading standard term fixes its label. On the integral lattice
a symmetric interval contains the fixed vertex $0$ and has odd
cardinality, outside the scope of \cite[Theorem~6.5]{BSWW}.
\end{remark}

\subsection{The modified coideal algebra of type \texorpdfstring{$A_{2m+1}$}{A(2m+1)}}
\label{sec:odd-finite}

We apply Theorem~\ref{thm:main} on the integral chain to the
comparison of bases discussed in \cite[pp.~5--6]{BWW}.
Let $J=[-m,m]\cap\Z$ with $m\ge1$, let $\tau(i)=-i$, and let
$P_J$ be the simply connected weight lattice of type $A_{2m+1}$.
Write $P_J^\imath=P_J/(1+\tau)P_J$. We use the quasi-split datum
with zero additive parameters and
\[
 B_i=F_i+q^{-\delta_{i,0}}E_{-i}K_i^{-1}.
\]
For $b\in\mathbf B_J(\infty)$ and $\xi\in P_J^\imath$, write
$x_{b,\xi}$ for the $\imath$orthodox element of
$\dot U_J^\imath 1_\xi$ indexed by the KLR label $b$ in
\cite[Theorems~6.5 and~6.18]{BWW}. Denote the algebraic
$\imath$-canonical element of \cite[Theorem~3.2.7]{Wat} by
$G^\imath_\xi(b)$.

\begin{corollary}\label{cor:odd-finite}
Over $\C$, for the geometric parameters \eqref{D:eq:QH} restricted
to $J$ and $r_{ij}=1$, the $\imath$orthodox basis coincides with
the $\imath$-canonical basis. More precisely,
\[
 x_{b,\xi}=G^\imath_\xi(b)
 \qquad(b\in\mathbf B_J(\infty),\ \xi\in P_J^\imath).
\]
\end{corollary}

\begin{proof}
Fix $\xi$ and let $\lambda$ be any sufficiently large dominant
weight with $[\lambda]=\xi$. Such weights exist since adding
$2N\sum_{i\in J}\Lambda_i$ to a lift preserves its class.
Extend $\lambda$ by zero to a weight $\Lambda$ on $\Z$ and take
$h_i(\lambda)$ charges of color $i$ for each $i\in J$, with
boundary scalars given by \eqref{eq:admissible-boundary}.
The class $\kappa=[\Lambda]$ depends only on $\xi$, since zero
extension commutes with $\tau$.

\smallskip
\noindent\emph{Region labels and parameters.}
Lift a path starting at $\xi$ by following the same colors from
$\kappa$, using the full roots at the endpoints of $J$ as well.
If two paths have the same finite endpoint and $d$ is the
difference of their contents, then $C_J(d-\tau d)=0$ for the
finite Cartan matrix $C_J$. Indeed, the difference of the
corresponding weights belongs to $(1+\tau)P_J$. Thus $d=\tau d$.
On the full chain each $\alpha_i+\alpha_{-i}$ has zero class,
as does $\alpha_0=(1+\tau)(\Lambda_0-\Lambda_1)$. Hence the lift
is well defined. Restriction to $J$ recovers the finite region,
including the parity at $0$.

Fix the finite normalization characters $c_i^J$ with
$c_i^J(\alpha_j)=t_{ij}$, as required by $r_{ij}=1$ in
\eqref{tij-1}. All admissible choices arise as follows.
For $i\ge0$ extend the prescribed character of the root lattice
to $P_J$ using divisibility of $\C^\times$. For $i>0$ set
\[
 c_{-i}^J(\tau\nu)=(-1)^{h_i(\nu)}c_i^J(\nu).
\]
The prescribed root values agree since
$t_{-i,-j}=(-1)^{a_{ij}}t_{ij}$. This gives
\cite[(3.14)--(3.15)]{BWW} for the nonfixed vertices.
The remaining conditions in \cite[Hypothesis~3.3]{BWW} follow from
$Q_{-i,i}=1$ for $i\ne0$ and $Q_{-i,-j}(x,y)=Q_{ij}(-x,-y)$.
Form $\gamma_i^J$ by \eqref{D:eq:zeta}. With the characters fixed,
choose the constants
\[
 \zeta_i^J=z_i(\kappa)/\gamma_i^J(\xi).
\]
This choice works for every $\lambda$ in the given class.
Indeed, at the fixed vertex $\gamma_0^J(\xi)=(-1)^{h_0(\lambda)}$,
and for $i\ne0$ the product $\gamma_i^J(\xi)\gamma_{-i}^J(\xi)$
is $(-1)^{h_i(\lambda)+h_{-i}(\lambda)}$. Thus
$\zeta_0^J=-1/2$ and $\zeta_i^J\zeta_{-i}^J=-1$ for $i\ne0$,
as required by \cite[(3.19)--(3.23)]{BWW}. Translation by
$[\alpha_j]$ multiplies the region scalar on either chain by
\[
 (-1)^{a_{-i,j}}t_{ij}/t_{-i,j}.
\]
Consequently all region scalars agree under the lift.
For the same $c_i^J$ and any initial constants $\zeta_i$,
\cite[Lemma~3.7]{BWW} implements the change to $\zeta_i^J$
with zero translation, $k_0=1$ and
$k_i^2=\zeta_i/\zeta_i^J$, $k_{-i}=k_i^{-1}$ for $i>0$.
It fixes the generating $1$-morphisms, dots and crossings,
hence preserves the KLR labels and the shifts of divided powers.

\smallskip
\noindent\emph{Graded evaluation.}
Evaluate the finite diagram category with source $\xi$ on
$Ae_\varnothing$ by Proposition~\ref{prop:module-two-action}.
For $F=B_{i_n}\cdots B_{i_1}1_\xi$ put $e_F=e_\ii$, where
$\ii=(i_1,\ldots,i_n)$. Its image is $Ae_F$. For two such
composites, \eqref{eq:shift} gives
\[
 \Hom_A^t(Ae_F\shift u,Ae_G\shift v)\cong (e_FAe_G)_{t+u-v},
\]
where the left side consists of maps of degree $t$. The right
side consists of diagrams from the image of $G$ to that of $F$.
Reflection reverses their direction and preserves their degree.
A lift of a reflected diagram, regarded as a morphism
$q^uF\to q^vG$, has degree $(t+u-v)+v-u=t$ by
\cite[Section~4.1]{BWW}. Thus evaluation preserves the shifts.

To prove fullness, first observe that distinct target weights remain
distinct after lifting. Morphism spaces also vanish when the two
lengths have different parities. For equal target weights and lengths of
the same parity, apply \cite[Lemma~5.9]{BWW} on a finite symmetric
interval containing $J$ and all colors in a representative diagram.
After specializing the right boundary
bubbles, only dotted matchings are needed. Each strand has a
boundary endpoint and changes color only by sign, so all its
colors lie in $J=-J$. The region comparison above lifts each
matching to the finite category in the same degree. This proves
fullness on finite sums of shifted composites. Multiplying lifts
on both sides by the defining idempotents gives fullness on
summands. For an indecomposable with nonzero image, the degree-zero
endomorphism ring of the image is therefore a nonzero quotient
of a local ring, hence local.

After composing with $\Gamma$ from \eqref{eq:integral-BW-map},
the induced map on Grothendieck groups over $\Rat(q)$ is
$x\mapsto xv_\lambda$. Indeed,
$\Gamma([Ae_\varnothing])=v_\Lambda$ and the map of Theorem~\ref{thm:main}
intertwines the actions on products of the $B_i$, which span by
\cite[(3.8) and Corollary~6.9]{BWW}. Here we identify
$V_J(\lambda)$ with $U_Jv_\Lambda$ by
Lemma~\ref{lem:finite-height} with $R=0$. By the same lemma and
Proposition~\ref{prop:canonical-candidates}, its basis in the
Bao--Wang convention is a subset of the full basis. Here we use
the ordinary bar to pass between conventions. It follows from
Theorem~\ref{thm:consequence} that $x_{b,\xi}v_\lambda$ is zero
or $q^d$ times one $\imath$-canonical vector of $V_J(\lambda)$.

\smallskip
\noindent\emph{The leading term.}
Write $G(b)$ for the ordinary canonical element of $U_J^-$ and
$h(b)$ for its height. Fix content $\alpha$ of height $h$.
For the selected products $D_a$ of $\imath$-divided powers with
right idempotent $1_\xi$ and content $\alpha$, let $F_a$ be the
corresponding products of ordinary negative divided powers in
the same order. With $b$ ranging over labels of content $\alpha$,
we have
\[
 D_a=\sum_b m_{ab}x_{b,\xi}
       +\sum_{h(c)<h}n_{ac}x_{c,\xi},
 \qquad F_a=\sum_b m_{ab}G(b).
\]
For our geometric parameters nondegeneracy follows from
\cite[Theorem~5.10]{BWW}. In \cite[Lemma~6.6]{BWW} the selected
products give a unitriangular matrix $(m_{ab})$ of graded
multiplicities in the stratum. In the proof of
\cite[Theorem~6.8]{BWW}, exact standardization carries this
decomposition, including the shifts, to standard modules.
Taking their projective covers preserves these multiplicities.
By \cite[Lemma~6.7]{BWW} every additional summand lies in a
stratum $\beta<\alpha$. By \cite[(5.56)]{BWW}, $\alpha-\beta$
is a nonempty sum of pairs $\alpha_i+\alpha_{-i}$, so the
height drops by at least two.

To identify the ordinary labels, consider the KLR algebra of the
stratum in \cite[Lemma~6.3]{BWW}. It has coefficients in the bubble
ring $R^\imath$ and polynomials $Q^\imath$ since $r_{ij}=1$.
The rescaling of mixed crossings in \eqref{S:eq:gauge} is
$R^\imath$-linear and identifies the KLR categories for
$Q^\imath$ and $Q$ before taking cyclotomic quotients. The same
verification of the quadratic and braid relations applies in both
directions since the inverse uses the same signs. It fixes the
equal-color divided powers. On each fixed content block the proof
of Lemma~\ref{inner-gauge} also applies before taking the quotient.
The two reflections differ by conjugation by a diagonal unit of
degree zero, so the self-dual normalizations in \cite[(6.25)]{BWW}
agree. Thus \cite[Remark~6.19]{BWW} identifies the ordinary
projective classes with $G(b)$ in characteristic zero.

In $D_av_\lambda$ no component has lowering height exceeding $h$,
and the component of height $h$ is $F_av_\lambda$. Indeed, for
either parity the leading term of the fixed-vertex divided power
is $B_0^n/[n]!$ by \cite[(3.8)]{BWW}, and each occurrence of an
$E_i$ decreases the net lowering height. Induct on $h$, starting
with the identity at height zero. Subtracting the lower summands
and inverting $(m_{ab})$ on this content gives
\[
 x_{b,\xi}v_\lambda=G(b)v_\lambda+
             \text{terms of lowering height less than }h(b).
\]
Suppose $h_i(\lambda)\ge\max\{1,h(b)\}$ at every vertex.
The ordinary highest weight projection is injective in heights
at most $h(b)$, since its kernel is generated as a left ideal by
the divided powers $F_i^{(h_i(\lambda)+1)}$. By compatibility of the canonical basis
with this projection \cite[Theorem~14.4.11]{Lu}, the leading term is the nonzero
ordinary basis vector $G(\pi_\lambda b)$, where $\pi_\lambda$ is
the projection to the highest weight crystal. Thus
$x_{b,\xi}v_\lambda=q^dG^\imath(c)$ for some $c$. Its unique
ordinary term of maximal lowering height is $q^dG(c)$, so
$c=\pi_\lambda b$ and $d=0$. We have proved
\[
 x_{b,\xi}v_\lambda=G^\imath(\pi_\lambda b)
 \qquad\text{for every sufficiently large }\lambda
             \text{ with }[\lambda]=\xi .
\]
In the notation of \cite[Section~3.1 and (6)]{Wat} the additive
parameters vanish and the multiplicative parameters are $q^{s_i}$
with $s_i=-\delta_{i,0}$. Indeed,
$q^{s_{-i}}=q^{-a_{i,-i}}\overline{q^{s_i}}$ gives $q^{-1}$
at $0$ and $1$ elsewhere. The $q=\infty$ normalization in
\cite[Example~3.2.5]{Wat} agrees with that of $\Gamma([P_b])$
in \eqref{eq:PIM-BW-identification}, with lower coefficients in
$q^{-1}\Z[q^{-1}]$. The uniqueness assertion in
\cite[Theorem~3.2.7]{Wat} now gives the claim.
\end{proof}

\section{Idempotent truncation to a fixed-rank algebra}
\label{sec:idempotent}

Fix $n\ge0$ and put $\varepsilon=E_n$. The graded cyclotomic Brauer
algebra of rank $n$ and the corresponding subcategory of $A\text{-}\proj$ are
\[
 B_n=\varepsilon A\varepsilon,\qquad
 \mathcal P_n=\operatorname{add}\{A\varepsilon\shift d:d\in\Z\}.
\]
The degree-zero idempotent $\varepsilon$ satisfies
$\sigma(\varepsilon)=\varepsilon$. Under ungraded evaluation,
$\bigoplus_{\ii\in S_n(\uu)}M_\ii$ is the Brauer object $n$
by Theorem~\ref{G:thm:evaluation}. Thus
$B_{n,\rm un}=\varepsilon A_{\rm un}\varepsilon$ is its
finite-dimensional endomorphism algebra.

\subsection{The projective equivalence and its labels}

Put $\mathbf B_n^{\mathrm{vis}}=\{b\in\mathbf B:\varepsilon L_b\ne0\}$.
For $M\in A\text{-}\lfd$ and $Q\in B_n\text{-}\proj$, set
\[
 T_n(M)=\varepsilon M,\qquad I_n(Q)=A\varepsilon\otimes_{B_n}Q .
\]
For $b\in\mathbf B_n^{\mathrm{vis}}$ write
$S_b^{(n)}=T_n(L_b)$ and $Q_b^{(n)}=T_n(P_b)$.

\begin{proposition}\label{prop:idempotent-equivalence}
The functor $T_n:A\text{-}\lfd\to B_n\text{-gmod}$ is exact and
restricts to a graded equivalence with quasi-inverse $I_n$,
\begin{equation}\label{eq:idempotent-equivalence}
 T_n:\mathcal P_n\xrightarrow{\sim}B_n\text{-}\proj .
\end{equation}
We have $P_b\in\mathcal P_n$ if and only if $b\in\mathbf B_n^{\mathrm{vis}}$.
The $S_b^{(n)}$ for $b\in\mathbf B_n^{\mathrm{vis}}$ form a complete
set of pairwise nonisomorphic simple graded $B_n$-modules up to shift.
Their projective covers are $Q_b^{(n)}\twoheadrightarrow S_b^{(n)}$.
\end{proposition}
\begin{proof}
The functor $\varepsilon(-)$ takes each exact sequence to its
$\varepsilon$-component, which is exact. For a graded $B_n$-module $Q$,
the unit $Q\to\varepsilon(A\varepsilon\otimes_{B_n}Q)$,
$x\mapsto\varepsilon\otimes x$, is an isomorphism with inverse given by
multiplication. For $P=A\varepsilon$ the counit
$A\varepsilon\otimes_{B_n}\varepsilon P\to P$, $a\varepsilon\otimes p\mapsto ap$,
is also an isomorphism, hence so is the counit for every $P\in\mathcal P_n$.
Since $I_n(B_n)=A\varepsilon$, this proves the equivalence.
For $P\in\mathcal P_n$ and $M\in A\text{-}\lfd$, adjunction gives
\begin{equation}\label{eq:truncation-Hom}
 \grHom_{B_n}(\varepsilon P,\varepsilon M)\cong\grHom_A(P,M).
\end{equation}

Lemma~\ref{lem:induction} applied to $(A,\varepsilon)$ and
Proposition~\ref{prop:simples} give the asserted list of simples up to shift.
By Lemma~\ref{lem:covers}, a shift of $P_b$ occurs in $A\varepsilon$
if and only if $\grHom_A(A\varepsilon,L_b)\cong\varepsilon L_b$ is nonzero.
For each such $b$, the equivalence takes $P_b$ to an indecomposable
projective. Exactness takes $P_b\twoheadrightarrow L_b$ to a degree-zero
surjection onto $S_b^{(n)}$, hence to its projective cover.
\end{proof}

\begin{lemma}[Nonzero truncations of simple modules]
\label{lem:nonzero-truncations}
For $r=r(b)>0$,
\[
 E_nL_b\ne0\quad\Longleftrightarrow\quad n-r\in 2\Z_{\ge0}.
\]
For the rank-zero label $\varnothing$ we have
\[
 E_nL_{\varnothing}\ne0
 \quad\Longleftrightarrow\quad
 n=0\ \text{ or }\ 
 \bigl(n\in 2\Z_{>0}\ \text{and}\ \omega_j\ne0
       \text{ for some }0\le j<\ell\bigr).
\]
\end{lemma}
\begin{proof}
For $r>0$, $L_b$ is generated at its lowest rank $r$, and morphisms
between ranks of opposite parity vanish. At each positive rank $s$,
the triangle identity for a cup and a cap on one strand factors the
identity through rank $s+2$ in the underlying classical category.
Iterating this factorization proves sufficiency.

The cyclotomic relation on the boundary dot expresses each dotted
circle with $j\ge\ell$ dots as a linear combination of those with
fewer than $\ell$ dots. A circle with nonzero value factors
$\omega_j1_0$ through rank two. The preceding argument then gives
a nonzero component at every positive even rank. If all circle
values vanish, $\C$ concentrated at rank zero defines a simple
module over the classical
category, since the dotted circle relations hold when every generator
involving a positive rank acts as zero. Its graded lift
concentrated in degree zero is $L_{\varnothing}$.
\end{proof}

\begin{remark}[A nonprojective truncation]\label{app:truncation-example}
At level one with $u_1=-\tfrac12$, \eqref{eq:admissible-boundary} gives
$\omega_j=0$ for all $j\ge0$. The underlying classical category is the
ordinary Brauer category at loop parameter zero. Its rank-two algebra
has basis $1,s,c$, where $s$ is the crossing and $c$ the cup--cap, with
\[
 s^2=1,\qquad sc=cs=c,\qquad c^2=0,\qquad
 B_{2,\rm un}\cong\C\oplus\C[t]/(t^2).
\]
The projective $Ae_{\varnothing}$ truncates to $E_2Ae_{\varnothing}$,
spanned by the cup. Here $s$ acts as $1$ and $c$ as $0$, so the
truncation is the nonprojective simple in the $\C[t]/(t^2)$ block.
By Lemma~\ref{lem:nonzero-truncations}, the simple head $L_{\varnothing}$
of $Ae_{\varnothing}$ satisfies $E_2L_{\varnothing}=0$.
\end{remark}

\subsection{Duality, canonical classes, and specialization}

Put $\sigma_{B_n}=\sigma|_{B_n}$. For $N\in B_n\text{-gmod}$ and
$Q\in B_n\text{-}\proj$, set
\[
 D_{B_n}N={}^{\sigma_{B_n}}N^\vee,\qquad
 Q^{\#_n}={}^{\sigma_{B_n}}\grHom_{B_n}(Q,B_n).
\]

\begin{proposition}\label{prop:truncation-duality}
There are natural degree-zero isomorphisms
\[
 \varepsilon DM\cong D_{B_n}(\varepsilon M)\quad(M\in A\text{-}\lfd),
 \qquad
 \varepsilon(P^\#)\cong(\varepsilon P)^{\#_n}\quad(P\in\mathcal P_n).
\]
Consequently $D_{B_n}S_b^{(n)}\cong S_b^{(n)}$ and
$(Q_b^{(n)})^{\#_n}\cong Q_b^{(n)}$ in degree zero
for $b\in\mathbf B_n^{\mathrm{vis}}$.
\end{proposition}
\begin{proof}
Since $\sigma(\varepsilon)=\varepsilon$, restricting a functional in
$\varepsilon DM$ to $\varepsilon M$ gives the first isomorphism.
For the second, \eqref{eq:truncation-Hom} with $M=A\varepsilon$ gives
\[
 \grHom_A(P,A)\varepsilon=\grHom_A(P,A\varepsilon)
    \xrightarrow{\ \sim\ }\grHom_{B_n}(\varepsilon P,B_n),
 \qquad f\longmapsto f|_{\varepsilon P}.
\]
This is an isomorphism of graded right $B_n$-modules. Twisting by
$\sigma_{B_n}$ gives the required left-module isomorphism.
Now apply Theorem~\ref{thm:duality} to $L_b$ and $P_b$.
\end{proof}

\begin{theorem}[Fixed-rank $\imath$-canonical-basis correspondence]
\label{thm:truncation-canonical}
For $n\ge0$, $\ell\ge1$ and either spectral lattice, the composite
$B_n\text{-}\proj\xrightarrow{I_n}\mathcal P_n\hookrightarrow A\text{-}\proj$
induces a split injection of $\cA$-modules
\begin{equation}\label{eq:truncation-K}
 \iota_n:K_0^{\rm split}(B_n\text{-}\proj)\hookrightarrow K_{\cA},
 \qquad [Q_b^{(n)}]\longmapsto p_b=c_b
       \quad(b\in\mathbf B_n^{\mathrm{vis}}).
\end{equation}
Its image is $\bigoplus_{b\in\mathbf B_n^{\mathrm{vis}}}\cA c_b$.
It intertwines the bars induced by $\#_n$ and $\#$. Composing with $\Gamma$ of \eqref{eq:integral-BW-map} gives
\begin{equation}\label{eq:truncation-BW}
 \Gamma\bigl(\iota_n([Q_b^{(n)}])\bigr)=b^\imath_{\rm BW}
       \qquad(b\in\mathbf B_n^{\mathrm{vis}}).
\end{equation}
Forgetting the grading induces an isomorphism
\begin{equation}\label{eq:truncation-forget}
 K_0^{\rm split}(B_n\text{-}\proj)(1)
 \xrightarrow{\sim}K_0^{\rm split}(B_{n,\rm un}\text{-}\operatorname{proj}).
\end{equation}
Under \eqref{eq:truncation-forget} and \eqref{eq:forget}, $(\iota_n)_1$ sends
$[(Q_b^{(n)})^{\rm un}]$ to $[P_b^{\rm un}]$ for $b\in\mathbf B_n^{\mathrm{vis}}$.
It is split injective over $\Z$ and after extension of scalars to $\C$.
\end{theorem}
\begin{proof}
By Proposition~\ref{prop:idempotent-equivalence},
$I_n(Q_b^{(n)})\cong P_b$. The $\cA$-linear map sending $p_b$ to
$[Q_b^{(n)}]$ for $b\in\mathbf B_n^{\mathrm{vis}}$ and to zero otherwise
is a retraction of $\iota_n$. Theorem~\ref{thm:consequence} gives
$p_b=c_b$ and \eqref{eq:truncation-BW}, and
Proposition~\ref{prop:truncation-duality} gives bar compatibility.

Lemma~\ref{lem:graded-primitive} applied to $B_n$ gives
\eqref{eq:truncation-forget}. Forgetting the grading commutes with
$A\varepsilon\otimes_{B_n}(-)$, so under \eqref{eq:forget} the
specialized map sends $[(Q_b^{(n)})^{\rm un}]$ to $[P_b^{\rm un}]=c_b(1)$.
The retraction specializes at $q=1$ and extends over $\C$.
\end{proof}

Thus $\im\iota_n$ is a bar-stable direct summand of $K_{\cA}$ as an
$\cA$-module. The color functors inducing the $\imath$-quantum group
action on $K_{\cA}$ can change rank.

\subsection{Decomposition numbers of truncated proper standards}

For $a\in\mathbf B$, put $\bar\Delta_a^{(n)}=\varepsilon\bar\Delta_a$.
This finite-dimensional graded $B_n$-module can be zero.

\begin{corollary}\label{cor:truncation-decomposition}
For $a\in\mathbf B$ and $b\in\mathbf B_n^{\mathrm{vis}}$,
\begin{align}
 [\bar\Delta_a^{(n)}:S_b^{(n)}]_q
   &=[\bar\Delta_a:L_b]_q=(P_b:\Delta_a)_q\label{eq:truncation-decomposition}\\
   &=t_{ba}(q^{-1}).\label{eq:truncation-BW-coefficients}
\end{align}
This coefficient of $\delta_a$ in $c_b$ is $1$ for $a=b$. For $a\ne b$ it lies in
$q\Nat[q]$ and vanishes unless $r(a)<r(b)$. After forgetting the grading,
$[(\bar\Delta_a^{(n)})^{\rm un}:(S_b^{(n)})^{\rm un}]=t_{ba}(1)$.
\end{corollary}
\begin{proof}
For $M\in A\text{-}\lfd$ and $b\in\mathbf B_n^{\mathrm{vis}}$,
\[
 [\varepsilon M:S_b^{(n)}]_q
 =\dim_q\grHom_{B_n}(Q_b^{(n)},\varepsilon M)
 =\dim_q\grHom_A(P_b,M)=[M:L_b]_q.
\]
The first equality follows by applying $\grHom_{B_n}(Q_b^{(n)},-)$
to a graded composition series of $\varepsilon M$, in which each factor
$S_c^{(n)}\shift d$ contributes $\delta_{bc}q^d$. The remaining equalities
are \eqref{eq:truncation-Hom} and \eqref{eq:composition-polynomial}.
Take $M=\bar\Delta_a$ and apply graded BGG reciprocity \eqref{eq:BGG}
and Theorem~\ref{thm:consequence}. Upon forgetting the grading,
the shifts of each $S_b^{(n)}$ give one ungraded simple, and distinct
labels give distinct simples by the graded matrix block description in
Lemma~\ref{lem:graded-primitive}. Summing over the shifts evaluates the
multiplicity at $q=1$.
\end{proof}

For $b\in\mathbf B_n^{\mathrm{vis}}$, truncating a finite standard
filtration of $P_b$ gives a filtration of $Q_b^{(n)}$ by the nonzero
sections $\varepsilon\Delta_a\shift d$.

\subsection{Decomposition numbers of graded cell modules}\label{sec:graded-cells}

Let $U$ be a finite-dimensional graded left $H_r$-module.
For $b\in\mathbf B_n^{\mathrm{vis}}$, exactness of $j_!^r$ and
$\varepsilon(-)$ gives
\begin{equation}\label{eq:fixed-induced-multiplicities}
 [\,\varepsilon j_!^rU:S_b^{(n)}\,]_q
   =\sum_{a\in\mathbf B_r}[U:S_a]_q\,t_{ba}(q^{-1}).
\end{equation}
Indeed, apply $\varepsilon j_!^r$ to a graded composition series of
$U$ and use Corollary~\ref{cor:truncation-decomposition} on the nonzero
sections.

Fix $0\le f\le\lfloor n/2\rfloor$, put $r=n-2f$ and let $\lambda$
be an $\ell$-multipartition of $r$. Write $\Cell_n^L(\lambda)$ for
the left cell module of the graded up--down tableau basis of $B_n$
and $S_\lambda^L$ for the left Hu--Mathas Specht module of $H_r$.
Both use the given order of the multicharge $\uu$. Set
\[
 d^A_{\lambda a}(q)=[S_\lambda^L:S_a]_q\qquad(a\in\mathbf B_r).
\]
Write $D^H_\lambda$ and $D_n(\lambda)$ for the quotients of
$S_\lambda^L$ and $\Cell_n^L(\lambda)$ by the radicals of their
respective cell forms. Either quotient may be zero.

\begin{theorem}[Graded cell decomposition numbers]\label{thm:main-cells}
For $b\in\mathbf B$ with $E_nL_b\ne0$ we have
\[
 [\Cell_n^L(\lambda):E_nL_b]_q
   =\sum_{a\in\mathbf B_r}d^A_{\lambda a}(q)\,t_{ba}(q^{-1}).
\]
If $D^H_\lambda=0$ then $D_n(\lambda)=0$. If $D^H_\lambda\cong S_a$
then $D_n(\lambda)\cong E_nL_a$ in degree zero, including the case
$E_nL_a=0$. At $q=1$ the displayed sum gives the multiplicity of
$(E_nL_b)^{\rm un}$ in the classical left cell module $C(f,\lambda)$
with the labeling of \cite[Remark~6.9]{GRS-tri}.
\end{theorem}

Under the identification of $T_r$ with $H_r$ by \eqref{gauge},
the left cell module of the stratum is the graded Specht module
$S_\lambda^L$ of \cite[Theorem~5.8 and Definition~5.9]{HM} in
the left-module convention of \cite{BKW}. Its row-initial vector
has degree
\[
 a_\lambda=\sum_{(i,j,c)\in\lambda}
      \#\{d:c<d\le\ell,\ u_d=u_c+j-i\}.
\]
The initial column in the Hecke cell layer starts in degree
$2a_\lambda$. The shift by $-a_\lambda$ gives $S_\lambda^L$
and takes the degree of $C_{\mathfrak s}^*m_\lambda$ in the
corresponding column at rank $n$ to $\deg C_{\mathfrak s}+a_\lambda$.
Thus Corollary~\ref{C:cor:tableau-cell-modules} gives
\begin{equation}\label{eq:graded-cell-identification}
 \Cell_n^L(\lambda)
   \cong E_nA^{(r)}E_r\otimes_{H_r}S_\lambda^L
   \cong E_nj_!^rS_\lambda^L .
\end{equation}
Both isomorphisms have degree zero. The inner automorphism in
\eqref{middle-star} is implemented by the degree-zero element $g_r$.
By Lemma~\ref{middle-simple}, every nonzero $D^H_\lambda$ is one
of the $S_a$ with its self-dual grading.

\begin{proof}[Proof of Theorem~\ref{thm:main-cells}]
Apply \eqref{eq:fixed-induced-multiplicities} to $U=S_\lambda^L$
and use \eqref{eq:graded-cell-identification}. To read the formula
degree by degree, let $m_{\lambda a,j}$ be the multiplicity of
$S_a\shift j$ in a graded composition series of $S_\lambda^L$.
By exactness, each such factor gives a section
$E_n\bar\Delta_a\shift j$ in the induced filtration, with zero
sections omitted. By Corollary~\ref{cor:truncation-decomposition},
the multiplicity of $E_nL_b\shift d$ in this section is the
coefficient of $q^{d-j}$ in $t_{ba}(q^{-1})$. Hence
\[
 [\Cell_n^L(\lambda):E_nL_b\shift d]
   =\sum_{a\in\mathbf B_r}\sum_{j\in\Z}
      m_{\lambda a,j}\,[q^{d-j}]\,t_{ba}(q^{-1}),
\]
where $[q^k]$ denotes coefficient extraction. Summing over $d$
with weights $q^d$ gives the stated formula since
$\sum_j m_{\lambda a,j}q^j=d^A_{\lambda a}(q)$.
Only the simple module labeled by $b$ is required to have nonzero
truncation at rank $n$.

\smallskip\noindent\emph{The quotients by the cell forms.}
Put $S=S_\lambda^L$, $X=E_nA^{(r)}E_r$ and $Y=E_rA^{(r)}E_n$.
Let $\mathcal I$ and $\mathcal J$ be the cell ideals spanned by the
shapes greater than or equal to $\lambda$ in $H_r$ and $B_n$,
respectively. In both algebras shapes of size $r$ are ordered by
dominance. In $B_n$ all shapes of size less than $r$ also lie
above $\lambda$ and act by zero on $X\otimes_{H_r}S$.
For any left cell module, the radical of its cell form is the
subspace annihilated by the corresponding ideal of shapes greater
than or equal to its shape. Indeed, higher shapes act by zero and
the basis elements of the given shape act by
$w\mapsto\langle v_t,w\rangle v_s$ in the cell basis $(v_s)$.

Under $B_n\to E_n A^{(r)}E_n$ the image of $\mathcal J$ is
$X\mathcal I Y$. Indeed the shapes of smaller size vanish, and
the second assertion of Theorem~\ref{C:cor:rectangular}, applied
to the dominance upper set of $\lambda$ at rank $r$, identifies
the span of the remaining classes with $X\mathcal I Y$.
Identify $\Cell_n^L(\lambda)$ with $X\otimes_{H_r}S$ by
\eqref{eq:graded-cell-identification}. For $y\in Y$ and
$m=\sum_i x_i\otimes s_i$, write $ym=\sum_i(yx_i)s_i\in S$.
Then
\[
 m\in\cellrad\Cell_n^L(\lambda)
 \quad\Longleftrightarrow\quad
 \mathcal{J}m=0
 \quad\Longleftrightarrow\quad
 Ym\subseteq\cellrad S .
\]
For the last equivalence, $\mathcal{J}m=0$ means $x\otimes h(ym)=0$
for every $x\in X$, $h\in\mathcal I$ and $y\in Y$. After forgetting
the grading, $X$ is free of positive rank as a right $H_r$-module.
Taking $x$ to be a basis vector gives $h(ym)=0$. Thus the condition
is equivalent to $\mathcal{I}(Ym)=0$.

If $D^H_\lambda=0$, the last condition holds for all $m$.
Otherwise write $D^H_\lambda\cong S_a$ and use the degree-zero
surjection
\[
 \pi:j_!^rS\twoheadrightarrow j_!^rS_a=\bar\Delta_a
              \twoheadrightarrow L_a
\]
of Proposition~\ref{prop:simples}. On the rank-$r$ component its
kernel is $\cellrad S$. Thus $Ym\subseteq\cellrad S$ if and only
if $Y\pi(m)=0$. A nonzero homogeneous vector of $E_nL_a$ generates
$L_a$, whose rank-$r$ component is nonzero. Hence $Y\pi(m)=0$
forces $\pi(m)=0$ for homogeneous $m$, and the same holds degree
by degree. We obtain
$\cellrad\Cell_n^L(\lambda)=\ker(E_n\pi)$, as required.

\smallskip\noindent\emph{Specialization.}
Let $U_\lambda$ be the classical left Hecke cell module with the
labeling of \cite[Remark~6.9]{GRS-tri}. We number strands from
the cyclotomic boundary, using the left--right reflection of
Lemma~\ref{lem:tilting-mirror} with $\uu$ in place of $\uu'$.
Under Theorem~\ref{G:thm:evaluation}, $e_\ii$ projects onto the joint
generalized eigenspace labeled by $\ii$. For $\ii\in I^r$ we have
\[
 \dim_\C e_\ii U_\lambda
  =\#\{\mathfrak t\in\operatorname{Std}(\lambda):
            \ii^{\mathfrak t}=\ii\}
  =\dim_\C e_\ii(S_\lambda^L)^{\rm un}.
\]
For $\ell>1$ the first equality follows from \cite[Proposition~5.10,
(5.24) and Section~6.2]{GRS-tri}, since every path to $\lambda$
of length $|\lambda|$ consists entirely of additions. At level one
it follows from the Young seminormal basis, since the commuting
Hecke generators are the Jucys--Murphy elements shifted by $u_1$.
The second equality follows from the homogeneous tableau basis of
the Specht module. Both counts use residue $u_c+j-i$ at $(i,j,c)$.

These equalities determine the ungraded composition multiplicities.
In fact, by \eqref{eq:pure-functors} and
Section~\ref{sec:pure-coordinates}, the classes of
$H_r e_\ii$ at $q=1$ correspond to
$F_{i_r}\cdots F_{i_1}v_\Lambda$. Indeed, applying the successive
induction functors of colors $i_1,\ldots,i_r$ to $H_0$ gives
$H_r e_\ii$. The highest-weight vector generates the specialized
module under the lowering operators, so these vectors span its
height-$r$ part over $\Rat$. By Lemma~\ref{lem:graded-primitive}, the
classes of $(H_r e_\ii)^{\rm un}$ therefore span the rational
projective Grothendieck group of $H_{r,\rm un}$. Pairing with a
module $N$ by $\dim_\C\Hom_{H_{r,\rm un}}(-,N)$ gives
$\dim_\C e_\ii N$ on these classes and the simple multiplicities
on the indecomposable projective covers. Thus $U_\lambda$ and
$(S_\lambda^L)^{\rm un}$ have the same class in the Grothendieck group.

Finally, the exact functor $X^{\rm un}\otimes_{H_{r,\rm un}}-$ takes
$(S_\lambda^L)^{\rm un}$ to $\Cell_n^L(\lambda)^{\rm un}$ by
\eqref{eq:graded-cell-identification}. It takes $U_\lambda$ to
$C(f,\lambda)$ by \cite[(4.13), Proposition~4.3(1) and Remark~6.9]{GRS-tri}
for $\ell>1$. At level one, $X^{\rm un}$ has as a right
$\C\mathfrak S_r$-basis the Brauer diagrams with $f$ cups and
$r$ through strands in order. Tensoring with the Specht module gives
the usual Brauer cell module, since diagrams with fewer through
strands vanish in $A^{(r)}$. Hence
\[
 [C(f,\lambda):(E_nL_b)^{\rm un}]
   = [\Cell_n^L(\lambda)^{\rm un}:(E_nL_b)^{\rm un}]
   = \sum_{a\in\mathbf B_r}d^A_{\lambda a}(1)\,t_{ba}(1).\qedhere
\]
\end{proof}

\subsection{Examples}

For the rank-two algebra with $2k$ zero charges, $k\ge1$, take
$r=0$ and $f=1$. Since $S_\varnothing^L=\C$ in degree zero,
\eqref{eq:graded-cell-identification} gives
$\Cell_2^L(\varnothing)\cong E_2\bar\Delta_\varnothing$.
For $b=F_0^{(2)}v_{2k\Lambda_0}$ we have $r(b)=2$, so $E_2L_b\ne0$.
Theorem~\ref{thm:main-cells} and \eqref{eq:zero-charge-projective} give
\begin{equation}\label{eq:rank-two-empty}
 [\Cell_2^L(\varnothing):E_2L_b]_q=\sum_{j=0}^{k-1}q^{4j+1},
 \qquad
 [C(1,\varnothing):(E_2L_b)^{\rm un}]=k .
\end{equation}
All boundary circle values vanish by \eqref{eq:admissible-boundary},
so $E_2L_\varnothing=0$ by Lemma~\ref{lem:nonzero-truncations}.
Thus $D_2(\varnothing)=0$ although the cell module is nonzero.

One can also check the degrees in \eqref{eq:rank-two-empty}
directly. The cups with $0,\ldots,2k-1$ dots on one leg form a
basis of the cell module, by the cyclotomic dot relation and the
up--down tableau count. They have degrees $0,2,\ldots,4k-2$.
Only the sequence $(0,0)$ occurs. Since the rank-zero simple
vanishes on truncation, the only possible constituent is the
Hecke simple labeled by $b=F_0^{(2)}v_{2k\Lambda_0}$. Its $(0,0)$-space has
graded dimension $[2]$, since the corresponding Hecke projective
represents $F_0^2v_{2k\Lambda_0}=[2]b$. Dividing $1+q^2+\cdots+q^{4k-2}$ by
$[2]$ gives $\sum_{j=0}^{k-1}q^{4j+1}$.

\begin{example}\label{ex:higher-level-cell}
Take $\uu=(0,0,0,0,3,4)$, $n=4$, $f=1$, and
$\lambda=(\varnothing,\varnothing,\varnothing,\varnothing,(1),(1))$.
Here $a_\lambda=0$. The two standard tableaux give a homogeneous
basis $z,\widehat\psi_1z$ of $S_\lambda^L$ with residue sequences
$(3,4),(4,3)$ and degrees $0,1$, respectively
\cite[Theorem~5.8 and Corollary~5.10]{HM}.

Write $v=v_\Lambda$ and $a=F_3F_4v$. In the KLR block of content
$\alpha_3+\alpha_4$, the dots and the crossing have positive degree.
The degree-zero algebra is spanned by $e_{(3,4)}$ and $e_{(4,3)}$.
Thus $e_{(4,3)}$ is primitive. Its projective represents $a$, and its
simple head $S_a$ is one-dimensional in degree zero. Consequently
$d^A_{\lambda a}(q)=q$.

Put $b=F_0^{(2)}a$. Since $0$ is disconnected from $\{3,4\}$,
the highest-weight module generated by $v$ for these three colors
is the outer tensor product for the two components. In particular,
$b$ is an ordinary canonical vector. The bar $\Theta\beta\Theta^{-1}$
fixes $a=\widetilde B_3\widetilde B_4v$. As $E_0a=0$ and $K_0a=q^4a$,
the calculation in \eqref{eq:zero-charge-projective} gives
\[
 \frac{\widetilde B_0^2a}{[2]}=b+(q+q^5)a .
\]
By bar invariance and triangular uniqueness this is $\Theta(p_b)$.
Its only rank-two term is $(q+q^5)a$. Hence
Theorem~\ref{thm:main-cells} gives
\[
 [\Cell_4^L(\lambda):E_4L_b]_q
    =d^A_{\lambda a}(q)\,t_{ba}(q^{-1})
    =q(q+q^5)=q^2+q^6 .
\]
Thus $E_4L_b\shift 2$ and $E_4L_b\shift 6$ each occur once, and no
other shift of $E_4L_b$ occurs. The Specht factor $q$ shifts
both occurrences by one degree.

Keep $\uu$, $n$ and $b$ fixed. Let $\mu$ have a single column
of length two in component six, and let $\nu$ have a single row
of length two in component five, with all other components empty.
All three shapes have residue content $\alpha_3+\alpha_4$.
The unique standard tableaux of $\mu$ and $\nu$ have residue
sequences $(4,3)$ and $(3,4)$, respectively. Their degrees are
$a_\mu=0$ and $a_\nu=1$ by the formula for the row-initial degree
in Section~\ref{sec:graded-cells}. Hence $S_\mu^L\cong S_a$,
whereas $e_{(4,3)}S_\nu^L=0$. Since $a$ is the only label of
height two in $b^\imath_{\rm BW}$, we obtain
\[
\begin{array}{c|ccc}
 \eta & \mu & \lambda & \nu\\ \hline
 d^A_{\eta a}(q) & 1 & q & 0\\
 {\bigl[\Cell_4^L(\eta):E_4L_b\bigr]_q} & q+q^5 & q^2+q^6 & 0
\end{array}
\]
The transition coefficient $t_{ba}(q^{-1})=q+q^5$ is the same
in all three cases. The Specht decomposition numbers determine
whether $E_4L_b$ occurs and, if so, in which degrees.

We can also compute the columns labeled by $b_{43}$ and $b_{34}$
directly from the diagrams.
For $ij=43,34$ put $\epsilon=e_{(i,j,0,0)}$,
$b_{ij}=F_0^{(2)}F_jF_iv$ and let
$X=E_4A^{(2)}E_2$, $Y=E_2A^{(2)}E_4$.
In a matching for $\epsilon X$ the two strands of color zero must
be paired, and the other two are through strands. Thus, for
$\eta=\mu,\lambda,\nu$, the vectors
\[
 x_3^d\iota_0\otimes z,\qquad 0\le d<4,\quad
 z\ \text{in the tableau basis of }e_{(i,j)}S_\eta^L ,
\]
span $\epsilon\Cell_4^L(\eta)$ by \eqref{eq:graded-cell-identification}.
Here $\iota_0$ adds the final cup of color zero. Indeed, the
through strands act on the Specht factor and dots on the cup
can be moved to position three. Crossings of $0$ with $i,j$
are invertible and commute with dots on the corresponding strands,
so $x_3^4\epsilon=0$ by the first-dot relation. Each tableau for
$z$ has exactly four extensions ending in $\eta$, obtained by
adding and then removing a node in one of the four components
of charge zero.
The up--down tableau count therefore gives linear independence.
The cup has degree zero since $h(0,\xi)=0$ at every region weight
$\xi$.

The reflected matchings for $Y\epsilon$ close this cup. The
prefix $(i,j)$ leaves $t_0=0$, and \eqref{eq:prefix-bubble} gives
$N_{0,3}(w)=w^{-1}$. Since $z_0=-\tfrac12$, the correction in
$\beta_{0,3}^{(0)}$ gives $\beta_{0,3}^{(d)}=0$ for all $d\ge0$.
Hence $Y\epsilon X=0$. If $L$ is simple of lowest rank two,
then $\epsilon L=\epsilon X E_2L$ and $E_2A\epsilon L=0$,
so $\epsilon L=0$ by simplicity. There is no matching from
rank zero to $(i,j,0,0)$, and odd ranks are excluded by parity.
In the Hecke quotient the projective for this sequence represents
$F_0^2F_jF_iv=[2]b_{ij}$. Thus the only simple module over the rank-four algebra
on which $\epsilon$ acts nontrivially is $E_4L_{b_{ij}}$. Its
$\epsilon$-component has graded dimension $[2]$. We conclude that
\[
 [\Cell_4^L(\eta):E_4L_{b_{ij}}]_q
   =\frac{1+q^2+q^4+q^6}{[2]}\dim_q e_{(i,j)}S_\eta^L
   =(q+q^5)\dim_q e_{(i,j)}S_\eta^L .
\]

Now keep $\lambda$ and $b=b_{43}$ fixed and replace $\uu$ by
$\uu'=(0,0,0,0,4,3)$. The highest weight, the cyclotomic quotient
and $t_{ba}(q^{-1})$ are unchanged. For $\uu'$ the tableau of
residue sequence $(4,3)$ is row-initial and has degree zero.
The other tableau has residue sequence $(3,4)$. Thus the Specht
multiplicity of $S_a$ is now $1$. Indicating the multicharge on
the cell modules, we obtain
\[
 [\Cell^L_{4,\uu}(\lambda):E_4L_b]_q=q^2+q^6,\qquad
 [\Cell^L_{4,\uu'}(\lambda):E_4L_b]_q=q+q^5 .
\]
Both multiplicities specialize to $2$ at $q=1$.
\end{example}

\begin{example}[Two contributions in the same degree]\label{ex:central-pair-cell}
Write $+$ and $-$ for $\tfrac12$ and $-\tfrac12$, respectively.
For a positive integer $m$, take $n=4$, $f=1$ and
\[
 \uu=(\underbrace{-,\ldots,-}_{m},\underbrace{+,\ldots,+}_{m}),
 \qquad
 \lambda^{(c)}=
 \begin{cases}
 (1) & \text{if }c\in\{m,2m\},\\
 \varnothing & \text{otherwise}.
 \end{cases}
\]
Put $v=v_\Lambda$, $a_{ij}=F_jF_iv$ for $(i,j)=(-,+),(+,-)$, and
$b=F_-F_+^{(2)}F_-v$. We shall show that
\[
 [\Cell_4^L(\lambda):E_4L_b]_q
    =q+2\sum_{j=1}^{m-1}q^{2j+1}.
\]

The two standard tableaux of shape $\lambda$ have residue sequences
$(-,+)$ and $(+,-)$. The boxes lie in the last components with
charges $-$ and $+$, respectively, so the row-initial tableau has
degree zero. Interchanging
the entries adds one to the degree since the colors are adjacent.
Thus both residue idempotents act nontrivially on $S_\lambda^L$.
In the Hecke block
of content $\alpha_-+\alpha_+$ all dots and crossings have positive
degree. As in Example~\ref{ex:higher-level-cell}, the two idempotents
are primitive, their projectives represent $a_{-+}$ and $a_{+-}$,
and their simple heads are one-dimensional in degree zero. Thus
\[
 d^A_{\lambda,a_{-+}}(q)=1,\qquad d^A_{\lambda,a_{+-}}(q)=q .
\]

Since $\Lambda=m(\Lambda_-+\Lambda_+)$, the vector $F_-v$ is a
highest-weight vector of weight $m+1$ for the $+$ copy of
$U_q(\mathfrak{sl}_2)$. Hence
$F_+^{(2)}F_-v\ne0$. Its $h_-$-weight is $m>0$, so $F_-$
is injective on this weight space and $b\ne0$. Since the middle
exponent is the sum of the outer exponents, the type-$A_2$
monomial formula shows that $b$ is an ordinary canonical vector
(see \cite[Chapter~14]{Lu} and \cite[Section~2.4]{Chen}).

Set $X=\widetilde B_-=F_-+E_+K_-$ and
$Y=\widetilde B_+=F_++q^{-1}E_-K_+$ as in \eqref{eq:tilde}.
Put $T=q^{m-1}[m]=\sum_{j=0}^{m-1}q^{2j}$. The rank-one relations give
\[
 YXv=a_{-+}+q^m[m]v,\qquad
 Ya_{-+}=F_+^2F_-v+q^{m-2}[m]F_+v .
\]
Since $q^m+q^{m-2}=[2]q^{m-1}$ and
$E_+F_+^{(2)}F_-v=[m]F_+F_-v$, we obtain
\[
 \begin{aligned}
 Y^2Xv/[2]&=F_+^{(2)}F_-v+TF_+v,\\
 XF_+^{(2)}F_-v&=b+qT a_{-+},&
 XYv&=a_{+-}+q^2T v .
 \end{aligned}
\]
Consequently
\[
 \left(\frac{XY^2X}{[2]}-XY\right)v
   =b+qT a_{-+}+(T-1)a_{+-}+q^2T(T-1)v .
\]
The bar $\psi\Upsilon_s$ fixes $v$ and commutes with $X$ and $Y$.
As $\overline{[2]}=[2]$, it fixes the left-hand side. All lower
coefficients lie in $q\Nat[q]$ since $T-1\in q^2\Nat[q^2]$.
By triangular uniqueness
in Proposition~\ref{prop:canonical-candidates} and
Theorem~\ref{thm:consequence}, this vector is $\Theta([P_b])$.

Since $r(b)=4$, Theorem~\ref{thm:main-cells} now gives
\[
 [\Cell_4^L(\lambda):E_4L_b]_q
 =1\cdot qT+q\cdot(T-1)
 =q+2\sum_{j=1}^{m-1}q^{2j+1}.
\]
Only the section indexed by $a_{-+}$ contributes in degree one. In each degree
$2j+1$ with $1\le j<m$, both sections contribute one copy of
$E_4L_b\shift{2j+1}$. The ungraded multiplicity is $2m-1$.
For $m=1$ the contribution from $a_{+-}$ vanishes. For $m=2$ we obtain
$(q+q^3)+q\cdot q^2=q+2q^3$.

We can also check the two contributions directly from the local
relations. Put $\ii=(-,+,+,-)$ and $D_{ij}=D_{b,a_{ij}}(q)$.
Let $M_{ij}$ be the graded multiplicity of $P_{a_{ij}}$ as a
direct summand of $Ae_\ii$. By \eqref{eq:tilde},
the rank-four term of $\Theta([Ae_\ii])=XY^2Xv$ is $[2]b$.
Thus $P_b$ is the only summand up to shift with label of rank four,
and its graded multiplicity is $[2]$. Comparing rank-two terms in
\eqref{eq:flag} gives
\[
 [2]D_{-+}+M_{-+}=[2]qT,\qquad
 [2]D_{+-}+M_{+-}=[2]T .
\]
Since $(Ae_\ii)^\#\cong Ae_\ii$, both $M_{ij}$ are bar invariant
by \eqref{Pself}. The two equations show that both are divisible
by $[2]$. As $[2]qT$ has no negative powers, nonnegativity and
bar invariance force $M_{-+}$ to be constant, hence zero.
The only negative power in $[2]T$ is $q^{-1}$, with coefficient
one, and all powers are odd. Thus $M_{+-}\in\{0,[2]\}$.

Put $\mathbf s=(+,-,+,-)$ and write
$C_r(\mathbf t,\mathbf w)=e_{\mathbf t}\varepsilon_r e_{\mathbf w}$.
The two sequences $\ii$ and $\mathbf s$ are obtained by adding
the two boxes in either order and removing them in the order $-,+$.
Since the two charges have equal multiplicities and the level is
even, $\kappa=0$ for every $m$. By \eqref{eq:prefix-bubble},
$N_{-,1}(w)=1$, so $\pi_{-,1}^{(0)}=z_-(0)=2$ and
$\pi_{-,1}^{(t)}=0$ for $t>0$.
Using relations (R8c), (R10b) and (R9b) in turn, we obtain
\[
 \begin{aligned}
 C_1(\mathbf s,\ii)\psi_2 e_\ii C_1(\ii,\mathbf s)
 &= C_1(\mathbf s,\mathbf s)C_2(\mathbf s,\mathbf s)
       \psi_1e_\ii C_1(\ii,\mathbf s)\\
 &= 2C_1(\mathbf s,\mathbf s)C_2(\mathbf s,\mathbf s)
       C_1(\mathbf s,\mathbf s)
  = 2C_1(\mathbf s,\mathbf s).
 \end{aligned}
\]
Let $U:M_{(+,-)}\to M_{\mathbf s}$ insert the pair $(-,+)$ in
positions $2,3$, and let $D:M_{\mathbf s}\to M_{(+,-)}$ be the
corresponding cap. The triangle identities give
$DC_1(\mathbf s,\mathbf s)U=e_{(+,-)}$. Thus $2e_{(+,-)}$
factors through $e_\ii$. Since $E_2L_{a_{+-}}\cong S_{a_{+-}}$
is supported on $(+,-)$, we have $e_\ii L_{a_{+-}}\ne0$.
It follows from $\grHom_A(Ae_\ii,L_{a_{+-}})\cong e_\ii L_{a_{+-}}$
that a shift of $P_{a_{+-}}$ occurs in $Ae_\ii$. Hence $M_{+-}=[2]$,
so $D_{-+}=qT$ and $D_{+-}=T-1$. By \eqref{eq:BGG} and
\eqref{eq:graded-cell-identification}, the two contributions are
$D_{-+}$ and $qD_{+-}$, as required.
\end{example}

\appendix
\section{Low-rank examples}\label{app:low-rank-examples}
\subsection{The fixed vertex}

For $m_a>0$, the one-box components of residue $a$ have
$h$-values $m_a-1,m_a-2,\ldots,0$ in component order.
The rank-one tableau elements are therefore
$y_1^h\ee_{(a)}$, $0\leq h<m_a$, also for repeated zero charges.

At rank two, \eqref{S:eq:BCcomponent} and (R2) give the spanning
diagrams of $J_2$ for each pair of first colors $p,q$,
\[
 \GouterDots{p}{q}{i}{j}
    =y_1^i\eps_1((q,-q),(p,-p))y_1^j,\qquad
    0\le i<m_q,\quad 0\le j<m_p .
\]
Hence $\dim J_2\leq\sum_{p,q}m_p m_q=\ell^2$.
The quotient $H_2$ has dimension $2\ell^2$, so $\dim\A_2\leq3\ell^2$.

For $\uu=(0)$ write $00=(0,0)$ and work in $\ee_{00}\A_2 \ee_{00}$.
Put $s=\psi_1\ee_{00}$, $E=\eps_1(00,00)$ and $x=y_2\ee_{00}$.
By (R2), $y_1\ee_{00}=0$, so \eqref{S:eq:zerowindow} reads
$0=-E+E^2$.
To obtain $E=\ee_{00}$, use (R6) in the form $sx=\ee_{00}-E$.
Left multiplication by $s$ gives $0=s^2x=s-sE=s$, by (R11)
and (R10b). Hence $E=\ee_{00}$, and (R7a) gives $x=0$.
The other rank-two sequences in $S_2(\uu)$ are $(0,1)$ and $(0,-1)$.
For each of them the crossing has zero target by (R2), and
(R12) gives $y_2\ee_{(0,\pm1)}=0$. No cup--cap connects either
sequence to $00$.
For $\ii=(0,0)$, Lemma~\ref{D:lem:zero-loop} gives
$\beta_{a,1}^{(d)}(\ii)=\delta_{a,0}\delta_{d,0}\ee_\ii$.
Thus (R7b) also holds for every other middle color.
Each of the three sequences gives a character. Send its idempotent
to $1$, the other idempotents, dots and crossings to zero,
and $\eps_1$ to $1$ at $00$ and zero otherwise. These assignments satisfy all rank-two relations.
These three distinct characters and the bound $\dim\A_2\leq3$
give $\A_2\cong\C^3$.

\hypertarget{G9:example:first-removals}{}%
At rank three with $\uu=(0)$ take
\[
 \s=(\varnothing,(1),\varnothing,(1)),\qquad
 \ft=(\varnothing,(1),(2),(1)).
\]
Here $i=2$ and $j=3$. We keep the last step of $\s$ and
replace all of $\ft$ by the row-initial tableau of shape $(1)$.
Thus $\widehat\s=\widehat\ft=(\varnothing,(1))$. In
\eqref{S:eq:tableau-recursion}, $L_2$ and the two insertion
paths are identities, $R_3=\eps_2$ and
$\sh_2^{(0,0)}(\ee_{(0)})=\ee_{(0,0,0)}$. Thus for
$\alpha=(0,0,0)$ and $\beta=(0,1,-1)$ we obtain
\[
 \psi^{(1)}_{\s,\ft}=\eps_1(\alpha,\alpha)\eps_2(\alpha,\beta)
   =\GrankThreePair{0}{1}{-1}{0}
   \quad\text{in }\A_3 .
\]
Since $\lambda^{(2)}(\beta)=\kappa-[\alpha_0]=\kappa$,
$\eps_2(\alpha,\beta)$ has degree one and $\eps_1(\alpha,\alpha)$ has degree zero.
Only $\s$ has residue sequence $(0,0,0)$, and
$\ft$ is the only tableau of shape $(1)$ with residues $(0,1,-1)$.
By Corollary~\ref{C:cor:morphisms} this product is a basis of
$\ee_{(0,0,0)}\A_3 \ee_{(0,1,-1)}$.

\subsection{Rank two at a repeated integral charge}
\begin{example}\label{C:ex:repeated-integral-charge}
Let $\uu=(1,1)$ and $e=\ee_{(1,-1)}$. Then
\begin{multicols}{2}
\begin{itemize}\item [(1)]   $ e\A_2^0(\uu)e\cong M_2(\C)$ as ungraded algebras,
\item [(2)] $\operatorname{grdim}(e\A_2^0(\uu)e)=q^{-2}+2+q^2$.\end{itemize} \end{multicols}
\end{example}
\begin{proof}
Put $\ii=(1,-1)$, $E=\eps_1(\ii,\ii)$, $X=y_2e$ and $Y=y_1e$.
{By (R2), $\ee_{(-1,1)}=0$, so $\psi_1e=0$.
A nonzero cup--cap from $\ii$ has target $(a,-a)$ with $a=1$, hence target $\ii$.}
Hence $X,Y,E$ generate $e\A_2^0(\uu)e$. At $r=1$ we have
\[
 N_{1,1}(w;\ii)=w^{-2}e,\qquad z_1(\kappa)=1,\qquad
 D_{1,1}(w;\ii)=w^{-2}e,\qquad P_{-1,1}(w;\ii)=-w^2e .
\]
In fact $\beta_{a,1}^{(d)}(\ii)=\delta_{a,1}\delta_{d,1}e$.
For $a\ne1$ the series $D_{a,1}$ vanishes. In particular,
at $a=0$ the correction $e/(2w)$ cancels the term $-e/(2w)$.

Since $Q^\imath_{-1,1}=-1$, the two terms with $A+B=1$ in (R11)
give $e=-XE-EX$. By (R7a)--(R7b),
\[
 E^2=\GmiddleDot{1}{0}=0,\qquad
 EXE=\GmiddleDot{1}{1}=-\GmiddleDot{1}{2}=-E .
\]
The dot slide gives $(Y+X)E=0$. Since $X,Y$ commute,
multiplying $e=-XE-EX$ by $Y+X$ gives $Y=-X$ and hence
$X^2=0$ by (R2). Thus $e,X,E,XE$ span.

On $\C^2$ take
\[
 e=I_2,\qquad
 E=\begin{pmatrix}0&1\\0&0\end{pmatrix},\qquad
 X=\begin{pmatrix}0&0\\-1&0\end{pmatrix},\qquad
 y_1e=-X,\qquad \psi_1e=0,
\]
and send all other vertex idempotents and local generators to zero.
These matrices satisfy $XE+EX=-I_2$, $E^2=X^2=0$ and $EXE=-E$.
For (R7b) with middle color $1$, $EX^dE$ is nonzero only for
$d=1$, when it equals $-E$. For every other middle color both
the coefficient and the intermediate idempotent vanish.
Relation (R10) reduces to $EX^2=X^2E=0$, and both sides of (R6)
vanish at the transposed endpoint. Together with the square and
dot relations these verify the rank-two presentation. The images of
$e,X,E,XE$ are linearly independent, proving the isomorphism.
The two tableaux ending in $\varnothing$ give
$Y^aEY^b$ for $a,b\in\{0,1\}$, namely $E,-XE,-EX,-X$.
Since $\deg E=2g(-1;\kappa)=-2$ and $\deg Y=2$, their degrees
give the claimed graded dimension.
\end{proof}

\subsection{Rank two at the half-integral central edge}
Take $\ell=1$ and $u_1=h=\tfrac12$. Then
$\kappa=2\overline\Lambda_h$, $z_h(\kappa)=1$ and $z_{-h}(\kappa)=2$.
For $r=1$ we have $N_{h,1}(w;\ii)=w^{-1}\ee_\ii$ and
$N_{-h,1}(w;\ii)=w^2\ee_\ii$.
At rank two, the cyclotomic relation forces $i_1=h$ and $y_1=0$.
Every unequal-color crossing with nonzero source has zero target. For the pair with equal residues, the dot--crossing and square relations
force the idempotent to vanish. Relation (R12) also annihilates the idempotent of each remaining pair whose residues are neither opposite nor adjacent.
This leaves the two residue sequences $(\frac12,-\frac12)$ and $(\frac12,\frac32)$.

For the first sequence $\ii=(1/2,-1/2)$, put $e=\ee_{\ii}$, $X=y_2e$ and
$E=\eps_1(\ii,\ii)$. The relations give
\[
 E^2=E,\qquad XE=EX=0,\qquad
 0=-X+2(XE+EX),
\]
hence $X=0$. No cup--cap connects the two residue sequences.
For this $\ii$ we have $\beta_{a,1}^{(d)}(\ii)=\delta_{a,h}\delta_{d,0}e$, so (R7b) with any other middle color adds no condition.
The remaining relations hold for both
$E=0$ and $E=e$. Thus $e\A_2e\cong\C[t]/(t^2-t)$, where $E$ corresponds to $t$
and the identity $e$ corresponds to $1$.
At $(\frac12,\frac32)$, (R12) gives $y_2=0$,
and the remaining relations give a copy of $\C$.
{Taking the direct sum of these two algebras gives $\A_2\cong\C^3$.}

\begin{proposition}[A repeated charge at the central edge]
\label{S:prop:repeated-half-integral-charge}
Let $h=\tfrac12$, $\uu=(h,h)$, $\ii=(h,-h)$ and $e=\ee_\ii$.
Put $Y=y_1e$ and $E=\eps_1(\ii,\ii)$. There is a graded presentation
\[
 e\A_2^{1/2}(\uu)e
   \cong \C\langle E,Y\rangle/(E^2-E,\;Y^2,\;EYE),
 \qquad \deg E=0,\quad \deg Y=2 .
\]
The six elements $e,E,Y,EY,YE,YEY$ form a basis. The graded
dimension is $2+3q^2+q^4$.
\end{proposition}
\begin{proof}
By (R2), $\ee_{(a,b)}=0$ unless $a=h$. Hence the crossing between
$\ii$ and $(-h,h)$ vanishes in both directions.
{By (R3), dots preserve the residue sequence and the two colors at each end of a
cup--cap are opposite.}
Thus every nonzero cup--cap has $\ii$ at both ends.
{It follows that $e$ is central in $\A_2^{1/2}(\uu)$ and that $E,Y$ and $X=y_2e$
generate $e\A_2^{1/2}(\uu)e$.} Since $\kappa_h=2$, \eqref{faq}--\eqref{D:eq:pi-beta} give
\[
 D_{h,1}=w^{-1}e,\qquad P_{-h,1}=2w^2 e,\qquad
 \beta_{b,1}^{(d)}(\ii)=\delta_{b,h}\delta_{d,0}e .
\]
By (R7a)--(R7b),
\[
 E^2=\GmiddleDot{h}{0}=E,\qquad
 EXE=\GmiddleDot{h}{1}=-\GmiddleDot{h}{2}=0 .
\]
Relations (R2), (R7a) and (R11) give
\[
 Y^2=0,\qquad (X+Y)E=E(X+Y)=0,\qquad 0=Y-X+2(XE+EX).
\]
Here $Q^\imath_{-h,h}(X,Y)=Y-X$ and the coefficient $2$ occurs for
$(A,B)=(1,0),(0,1)$. It follows that $EYE=-EXE=0$ and
$X=Y-2(YE+EY)$.
{This gives a surjection from the stated two-generator algebra $D$ onto
$e\A_2^{1/2}(\uu)e$.}

To construct the inverse, put $S=YE+EY$ and $X=Y-2S$ in $D$.
Since $ES=EY$, $SE=YE$ and $YS=SY=S^2=YEY$, we have
$XY=YX$, $X^2=0$, $XE=-YE$ and $EX=-EY$.
{On the generators of $\A_2^{1/2}(\uu)$, set
\[
e\longmapsto 1_D,\qquad \eps_1(\ii,\ii)\longmapsto E,\qquad
y_1e\longmapsto Y,\qquad y_2e\longmapsto Y-2(YE+EY).
\]
Send all other vertex idempotents and local generators to zero.} For (R7b) the middle
color $h$ gives $E^2=E$ when $d=0$, $EXE=0$ when $d=1$, and
zero on both sides for $d\geq2$. All other middle colors have
zero coefficient. Both sides of (R6) have a zero endpoint,
(R10) gives $2EX^2=2X^2E=0$, and (R11) follows from the formula
for $X$. The vertex, dot and cyclotomic relations are immediate.
{On the generators of $e\A_2^{1/2}(\uu)e$, this representation is inverse to the
surjection from $D$.}

In each monomial replace every maximal power $E^r$ with $r\ge1$
by $E$. Send the resulting monomial to zero if it contains
$Y^2$ or $EYE$, and otherwise to the corresponding formal basis
vector. This linear map is unchanged by replacing $E^2$ with $E$
anywhere in a monomial and vanishes on the ideals generated by
$Y^2$ and $EYE$. It therefore factors through $D$ and sends the
six spanning monomials $1,E,Y,EY,YE,YEY$ to distinct basis vectors.
The degrees $\deg E=2g(-h;\kappa)=0$ and $\deg Y=2$
give the graded dimension.
\end{proof}

For $b=1,2$ let $\s(b)$ add and then remove the first box of
component $b$. Formula~\eqref{S:eq:tableau-recursion} gives
\[
 \psi^\varnothing_{\s(b),\s(c)}
     =\GouterDots{h}{h}{2-b}{2-c}=Y^{2-b}EY^{2-c}
     \qquad (b,c=1,2).
\]
The two standard tableaux with residues $(h,-h)$ are columns
of length two. The exponents in \eqref{S:eq:core} are
$(1,0)$ in component $1$ and $(0,0)$ in component $2$,
giving $Y$ and $e$, respectively.

Write $D=e\A_2^{1/2}(\uu)e$ and $F=e-E$. The ideal $D_{>0}$ is nilpotent and
$D/D_{>0}\cong\C\bar E\oplus\C\bar F$, where the bars denote images.
Thus $E,F$ are a complete set of primitive orthogonal idempotents of $D$.
{Applying the projections $x\mapsto pxp'$ for $p,p'\in\{E,F\}$ to the six basis
elements gives bases $\{E\}$ for $EDE$, $\{EY\}$ for $EDF$, $\{YE\}$ for $FDE$,
and $\{F,FYF,YEY\}$ for $FDF$.} Here $EYE=0$ gives
$FYF=Y-EY-YE$ and $F(YEY)F=YEY$.

Since $0\ne EY\in EDF$, the primitive idempotents $E$ and $F$
belong to the same block of $D$. They sum to $e$, so $D$ is
indecomposable and $e$ is a primitive central idempotent of
$\A_2^{1/2}(\uu)$. Ordering the idempotents as $E,F$ and placing
the simple modules in degree zero gives the graded Cartan matrix
of this block
\begin{equation}\label{S:eq:repeated-half-Cartan}
 \bigl(\operatorname{grdim}(pDp')\bigr)_{p,p'\in\{E,F\}}
 =\begin{pmatrix}1&q^2\\ q^2&1+q^2+q^4\end{pmatrix}.
\end{equation}

Let $S_E$ and $S_F$ be the heads of $DE$ and $DF$, concentrated in degree zero.
For this application use the isomorphism
$\Phi_2:D\xrightarrow{\sim}\End^\bullet_{\Q}(M_\ii)$ obtained
by restricting the map of Corollary~\ref{S:prop:unrestricted-identification}.
In $\Q$ let $u$ and $d$ be the degree-zero cup and cap
\[
 X_0=1_\kappa\xrightarrow{\ u\ }M_\ii\xrightarrow{\ d\ }X_0.
\]
Their composites satisfy
\[
 u\circ d=\GnineCapCup{GnineCategory}{h}{h}=\Phi_2(E),
 \qquad d\circ u=\GlegDots{h}{}{2}=1_{X_0}
\]
by Theorem~\ref{C:thm:realization} and Lemma~\ref{C:lem:bubble-leg},
since $\beta_{h,1}^{(0)}(\emptyset)=\ee_{\emptyset}$.
Put $\bar\Delta_{\varnothing}^{(2)}:=1_2\overline\Delta_0(\C)$.
Since $T_0=\C$, we have
\[
 e\bar\Delta_{\varnothing}^{(2)}
 \cong\Hom^\bullet_{\Q}(X_0,M_\ii)\xrightarrow{\sim} DE,\qquad
 f\longmapsto\Phi_2^{-1}(f\circ d),\qquad
 \text{with inverse } x\longmapsto\Phi_2(x)\circ u .
\]
The left ideal $DE$ has basis $E,YE$. Its radical $\C YE$ is
annihilated by $E$ and $Y$ and lies in degree two. This gives the nonsplit exact sequence
\[
 0\longrightarrow S_F\langle2\rangle\longrightarrow
 e\bar\Delta_{\varnothing}^{(2)}\longrightarrow S_E\longrightarrow0 .
\]
Since $e$ is central and $eS_F=S_F$, projection by $e$ preserves
the graded multiplicity of $S_F$.

{To see the same coefficient in the Bao--Wang basis, let $v$ be the highest weight
vector of $V(2\Lambda_h)$ and put $b=F_{-h}F_hv$. This is the ordinary canonical basis
vector indexed by the projective cover of $S_F$ in the rank-two stratum. Its block is
$D/DED\cong\C[Y]/(Y^2)$.
Conjugating the operators in \eqref{eq:tilde} by the ordinary bar
gives the Bao--Wang normalization. In particular $B_hv=F_hv$ and
$B_{-h}=F_{-h}+E_hK_{-h}^{-1}$. Since $K_{-h}^{-1}F_hv=q^{-1}F_hv$ and
$E_hF_hv=(q+q^{-1})v$, we obtain $B_{-h}B_hv=b+q^{-1}(q+q^{-1})v$.
Subtracting $v$ gives an $\imath$-bar-invariant lift of $b$ with lower coefficient in
$q^{-1}\mathbb Z[q^{-1}]$, so
\[
 b^{\imath}=b+q^{-2}v,\qquad
 [\bar\Delta_{\varnothing}^{(2)}:S_F]_q
 =[e\bar\Delta_{\varnothing}^{(2)}:S_F]_q=q^2 .
\]
Thus the graded multiplicity is the coefficient of $v$ in $b^{\imath}$ evaluated at $q^{-1}$,
as in Corollary~\ref{cor:truncation-decomposition}.}

\subsection[A rank-three idempotent truncation at the central edge]
{A rank-three idempotent truncation at the central edge}
\hypertarget{S:ex:rank-three-central}{}
Keep $h=\tfrac12$ and $\uu=(h,h)$, and put
$\ii=(h,-h,h)$ and $e=\ee_\ii$.
Let $A_b$ be the first box of component $b$ and $B_b$ the box
immediately below it. Consider the up--down tableaux with steps
\[
 \s=(+A_2,-A_2,+A_2),\qquad
 \ft=(+A_2,+B_2,-B_2).
\]
The first removals occur at $(i,j)=(2,3)$ and the final shape
$\lambda$ consists of $A_2$. Both initial tableaux are row-initial
and $h(A_2)=h(B_2)=0$, so the two insertion paths in
\eqref{S:eq:tableau-recursion} are identities.
Here $w=\ee_{(h)}\in\widetilde{\F}_1$ and $p=q=h$. In
$\widetilde{\F}_3$ we have
\[
 \sh_2^{(h,-h)}(w)=\ee_\ii,\qquad L_2=\ee_\ii,\qquad
 \eps_{q,p;(h)}=\eps_1(\ii,\ii),\qquad R_3=\eps_2(\ii,\ii).
\]
Passing to $\A_3^{1/2}(\uu)$ gives
\[
 \psi^\lambda_{\s,\ft}=\eps_1(\ii,\ii)\eps_2(\ii,\ii)
     =\GrankThreePair{h}{-h}{h}{-h}\in e\A_3^{1/2}(\uu)e .
\]
In (R15), $-d(h,-h)=1$. The two leading exponents
$b_{h,2}$ and $b_{-h,1}$ are both $2$, since
$(\kappa-[\alpha_h])_h=-1$ and $\kappa_{-h}=-2$.
By Lemma~\ref{U:lem:parameters},
$z_h(\kappa-[\alpha_h])=-1$ and $z_{-h}(\kappa)=2$.
Thus only $A=B=C=0$ contributes to each coefficient sum.
Since $\psi_1e=0$ by (R2), the braid relation becomes
\[
 \psi_2\psi_1\psi_2e
    = e+\eps_1(\ii,\ii)\eps_2(\ii,\ii)+\eps_2(\ii,\ii)\eps_1(\ii,\ii)-\eps_2(\ii,\ii)-2\eps_1(\ii,\ii).
\]

For each final shape $\{A_b\}$ there are three up--down tableaux
with residue sequence $\ii$. Formula~\eqref{S:eq:Cplus} gives
\[
 \begin{array}{c|ccc}
 \mathfrak r &(+A_1,-A_1,+A_b)&(+A_2,-A_2,+A_b)&(+A_b,+B_b,-B_b)\\ \hline
 \deg C_{\mathfrak r}&2&0&0
 \end{array}
\]
The caps for removing $A_c$ and $B_b$ have degree zero since
$g(-h;\kappa)=g(h;\kappa-[\alpha_h])=0$.
Only the removal of $A_1$ contributes a dot.
The two standard tableaux have shapes $((1,1),(1))$ and
$((1),(1,1))$, with $\deg P_T=0$ and $-1$, respectively.
In the second tableau the final $h$-strand crosses the $-h$-
and $h$-strands, of crossing degrees $1$ and $-2$.
The dot monomial $m_\lambda$ has degree $2$ for either three-box
shape and degrees $2,0$ for the one-box shapes in components $1,2$.
Applying Lemma~\ref{S:lem:closing} and the basis theorem
(Theorem~\ref{U:thm:spanning}) therefore gives
\[
 \operatorname{grdim}(e\A_3^{1/2}(\uu)e)
  =(1+q^2)(2+q^2)^2+(1+q^2)
  =5+9q^2+5q^4+q^6 .
\]

\paragraph{The rank-one layer of the central-edge example.}
Take $h=\tfrac12$, $\uu=(h,h)$ and $\ii=(h,-h,h)$ as in the
\hyperlink{S:ex:rank-three-central}{rank-three example} following
Proposition~\ref{S:prop:repeated-half-integral-charge}. Here
$T_1=\End^\bullet_{\Q}(M_{(h)})\cong\C[x]/(x^2)$ with $\deg x=2$.
Put
\[
 U=\Hom^\bullet_{\Q}(M_{(h)},M_\ii),\qquad
 V=\Hom^\bullet_{\Q}(M_\ii,M_{(h)}).
\]
Parity excludes rank zero. Since $X_1=M_{(h)}$, these are projective
right and left $T_1$-modules by Lemma~\ref{C:lem:rank-layer-multiplication}.
Adjunction for the last strand of color $h$ has degree shift
$g(-h;\kappa)=0$, so
Proposition~\ref{S:prop:repeated-half-integral-charge} gives
\[
 \operatorname{grdim}U=\operatorname{grdim}V
 =\operatorname{grdim}\bigl(\ee_{(h,-h)}\A_2^{1/2}(\uu)\ee_{(h,-h)}\bigr)
 =(1+q^2)(2+q^2).
\]
Over the graded local algebra $T_1$ both are free on generators
of degrees $0,0,2$. Thus the rank-one layer contributes
$(1+q^2)(2+q^2)^2$. The two standard tableaux have distinct
shapes and contribute $q^2+1$ in rank three.

In Proposition~\ref{S:prop:repeated-half-integral-charge}, $Y$ and $Y+EY$
lift the same rank-two class in degree $2$. Since $EY,YE$ are
distinct basis elements of shape $\varnothing$,
\[
 Y^*=Y,\qquad (Y+EY)^*-(Y+EY)=YE-EY\ne0.
\]

\end{document}